\documentclass[11pt,a4paper]{amsart}
\usepackage[a4paper,margin=27mm]{geometry}
\usepackage{amsmath,amsthm,amsfonts,amssymb,mathtools}
\usepackage[numbers,square]{natbib}
\usepackage{mathrsfs}
\usepackage{xcolor}
\newif\ifshowrevisions
\showrevisionstrue

\usepackage[
colorlinks=true,
linkcolor=blue,
citecolor=blue,
urlcolor=blue
]{hyperref}
\usepackage[T1]{fontenc}
\usepackage[utf8]{inputenc}
\usepackage{enumitem}
\usepackage{textcase}
\newcommand{\E}{\mathbb E}

\newcommand{\HS}{\mathrm{HS}}

\newcommand{\op}{\,\mathrm{op}}
\newcommand{\1}{\mathbf{1}}

\usepackage{etoolbox}

\theoremstyle{plain}
\newtheorem{theorem}{Theorem}[section]
\newtheorem{assumption}[theorem]{Assumption}
\newtheorem{proposition}[theorem]{Proposition}
\newtheorem{lemma}[theorem]{Lemma}
\newtheorem{corollary}[theorem]{Corollary}

\theoremstyle{definition}

\newtheorem{remark}{Remark}[section]

\makeatletter
\patchcmd{\@setauthors}
{\MakeUppercase{\authors}}
{{\scshape\authors}}
{}{}
\makeatother

\title[Berry--Esseen bounds for weakly dependent sums]{Sharp Berry--Esseen bounds for weakly dependent sums under Bartlett studentization}
\author{Zhi-Jun Cai} 
\address{Department of Statistics and Data Science,
	The Chinese University of Hong Kong,
	Shatin, Hong Kong SAR, China}
\email{zhijuncai@cuhk.edu.hk}
\author{Chao Lu}
\address{School of Mathematics and Physics and
    Operations Research and Data Science Laboratory,
    Anhui Jianzhu University, Hefei, 230601, China}
\email{luchao2022@ustc.edu.cn}
\author{Zhuo-Song Zhang}
\address{Department of Statistics and Data Science and Shenzhen International
	Center for Mathematics, Southern University of Science and Technology,
	Shenzhen, 518055, China}
\email{zhangzs3@sustech.edu.cn}


\date{}
\numberwithin{equation}{section}
\begin{document}
\begin{abstract}
In this paper, we study normal approximation for sums of centered, weakly dependent random variables studentized by the Bartlett variance estimator,
allowing for nonstationarity and two-sided dependence.
Suppose that the third absolute moments are uniformly bounded and that the variances of block sums
admit a common lower bound that grows linearly with block length.
If the physical dependence coefficients are summable with weight $1+|h|$ at lag $h$,
we obtain a Berry--Esseen bound of order $n^{-1/2}$ for the bandwidth $\lfloor\sqrt{n}\rfloor$.
The proof combines $m$-dependent approximation and Stein's method with a randomized
concentration inequality approach.
We also show that the exponent $1$ in the dependence condition is sharp.
For every variance estimator based only on the observations, we construct a stationary
Gaussian process with an unknown mean for which the studentized sum fails to attain the $n^{-1/2}$ rate,
although the dependence condition holds with weight $(1+|h|)^{a}$ for every $0\le a<1$.
\end{abstract}
\maketitle

\begingroup
\hypersetup{linktoc=page}
\tableofcontents
\endgroup

\section{Introduction}\label{chapter:introduction}
The central limit theorem establishes asymptotic normality for suitably normalized sums, while Berry–Esseen bounds quantify the accuracy of the normal approximation. Let \(X_{1},\ldots,X_{n}\) be a sequence of random variables, and put \(S_{n}=\sum_{i=1}^{n}X_{i}\). A Berry–Esseen bound typically takes the form
\[
\sup_{z\in\mathbb{R}}\Bigl|\mathbb{P}\Bigl(\frac{S_{n}-\mathbb{E}S_{n}}{\sqrt{\operatorname{Var}(S_{n})}}\leq z\Bigr)-\Phi(z)\Bigr|\leq\delta_{n},
\]
where \(\Phi\) denotes the standard normal distribution function and the order of \(\delta_{n}\) determines the rate of normal approximation. The classical results of Berry~\cite{berry1941} and
Esseen~\cite{esseen1942} show that, for independent and identically distributed random variables with positive variance and a finite third absolute moment, one can take \(\delta_{n}=O(n^{-1/2})\). 

Rates of convergence in the central limit theorem have also been studied
for sums of dependent random variables.
Berry--Esseen bounds are available for martingale difference sequences 
\cite{bolthausen1982,haeusler1988,fanSu2025},
mixing sequences \cite{tikhomirov1981,rio1996},
locally dependent random variables \cite{csz2026,chenshao2004},
and weakly dependent stationary processes
\cite{jirak2016,jirak2023}. A particularly useful approach to studying weak dependence
is the physical dependence framework introduced by
Wu~\cite{wu2005}, which quantifies the effect of replacing
a single innovation by an independent copy.
Originally developed for stationary causal processes,
this framework motivates the more general setting
considered in this paper. Specifically, we consider
 a sequence of  random variables \(\{X_{i},i\in\mathbb{Z}\}\) of the form
\begin{align}\label{eq-tt-01}
 X_{i}=g_{i}\bigl(\{\varepsilon_{i+j},j\in\mathbb{Z}\}\bigr),
\qquad i\in\mathbb{Z},   
\end{align}
where  $\{\varepsilon_{j},j\in\mathbb{Z}\}$ are mutually independent but not necessarily identically distributed, and the measurable functions $g_{i}$ may vary with $i$.  

In practice, we often work with studentized sums because the standard
deviation of $S_{n}$ must be estimated from the data.
For independent random variables, Bentkus, Bloznelis and G\"{o}tze~\cite{bentkusbloznelisgoetze1996} established a Berry–Esseen bound for Student's statistic, and Shao \cite{shao2005} subsequently gave a direct proof with an explicit absolute constant using Stein's method. For dependent sequences, Peligrad and Shao \cite{peligradShao1994} established a self-normalized central limit theorem under weak dependence, and Fan and Shao \cite{fanShao2018} obtained Berry–Esseen bounds for self-normalized martingales. For more recent developments, see  \cite{gss2022,cswx2016,zhang2024} .  We also refer to de la Pe\~{n}a, Lai and Shao~\cite{delapena2009} and Shao and Wang~\cite{shaoWang2013} for broader accounts of self-normalized limit theory.

More closely related to the present paper,
Jirak~\cite{jirak} established, for a suitable bandwidth, a Berry--Esseen
bound of order $n^{-1/2}$ for studentized sums of
stationary and causal processes, using a long-run
variance estimator with rectangular lag weights. His assumptions require moments of order at least six and a weighted summability condition on the physical dependence coefficients with exponent greater than $13/6$. 
This motivates us to investigate whether the classical $n^{-1/2}$ rate
can be retained under weaker moment and dependence assumptions for studentized weakly  dependent sums. The idea
behind studentization is to estimate the unknown variance from the data so
that the statistic can be used in practice. This leaves us some freedom to
choose an estimator with desirable properties, and in this paper we focus on
the Bartlett variance estimator. The Bartlett kernel,
originating in the work of Bartlett~\cite{bartlett1950},
assigns linearly decreasing weights to empirical lag
covariances and yields a nonnegative variance estimator.
It is widely used in long-run variance estimation;
see Newey and West~\cite{neweywest1987} and
Andrews~\cite{andrews1991}.

We assume that $\mathbb{E}X_{i}=0$ for every $i\in\mathbb{Z}$.
Let $\widehat{v}_{n,b}^{2}$ denote the Bartlett variance
estimator (see Section~\ref{sec:main-result} for its definition), and write $$T_{n,b}=\frac{S_{n}}{\sqrt{n}\,\widehat{v}_{n,b}}$$ when $\widehat{v}_{n,b}>0$, with $T_{n,b}=0$ otherwise.  Under a uniform bound on the third absolute moments, summability of the physical dependence coefficients with weight $1+|h|$
at lag $h$, and a common lower bound on block variances that grows linearly
with block length, our main theorem shows that, for $b_{n}=\lfloor\sqrt{n}\rfloor$,
\[
\sup_{z\in\mathbb{R}}
\bigl|\mathbb{P}(T_{n,b_{n}}\le z)-\Phi(z)\bigr|
\le Cn^{-1/2},
\]
where  $C$ is a positive constant. % \textcolor{red}{As application,...}
The linear weight $1+|h|$ that we use for the physical dependence coefficients is sharp
(see~\eqref{eq-aa-03} for the full summability condition).
Proposition~\ref{prop:lb} shows that with the weaker weight $(1+|h|)^{a}$, $0\le a<1$,
no variance estimator based only on the observations can guarantee the $n^{-1/2}$ rate for every value of the mean,
even for stationary Gaussian processes.

Our proof combines $m$-dependent approximation with Stein's method.
For an application of this approach to products of random matrices, see Cai et al.~\cite{csxz2026}.
The idea of $m$-approximation is to approximate a dependent sequence
by one with a finite range of dependence and to control the approximation error as this range increases. An early treatment of this approach can be found in
Billingsley~\cite[Section~21]{billingsley1968}; see also Lin and Liu~\cite{linLiu2012} for an overview
of the method, and Jirak~\cite{jirak2016} and
Cuny et al.~\cite{cdmp2023} for applications to
Berry--Esseen bounds. Stein's method, introduced by Stein~\cite{stein1972}, provides a flexible approach to obtaining quantitative bounds for normal approximation, particularly for dependent random variables. An important development is the concentration inequality approach, which controls normal approximation errors by bounding the probability that a sum lies in a short interval; see, e.g., Chen and Shao~\cite{chenshao2001,chenshao2007}. In this paper, we prove a randomized concentration inequality for weakly dependent sums
when the endpoints of the random interval are determined by the Bartlett variance estimator
(Proposition~\ref{prop:random-concentration}).

Throughout the paper, we use the following notation. For a random variable $X$
taking values in a Hilbert space and $p\ge 1$, we write
$\|X\|_{p}=(\E\|X\|^{p})^{1/p}$ for its $L^{p}$ norm.
For a matrix $A$, we write $\|A\|_{\op}$ and $\|A\|_{\HS}$
for its operator norm and Hilbert--Schmidt norm, respectively. 
For real random variables $U$ and $V$, we write
$d_{K}(U,V)=\sup_{x\in\mathbb{R}}\bigl|\mathbb{P}(U\le x)-\mathbb{P}(V\le x)\bigr|$
for their Kolmogorov distance.
The letter $Z$ denotes a standard normal random variable,
while $C$ denotes a positive constant whose value may
change from line to line.

We first present the assumptions and main results in Section~\ref{sec:main-result}.
We then prove the main theorem and its corollary for weakly stationary processes in Section~\ref{sec:outline}
and construct the Gaussian counterexample of Proposition~\ref{prop:lb} in Section~\ref{sec:lb}.
Sections~\ref{sec:proof-prepared}--\ref{sec:stein-proof} establish the three propositions used in the proof of the main theorem,
while the proofs of several auxiliary lemmas are deferred to Appendices~\ref{app:concentration-lemmas} and~\ref{app:aux-stein}.

\section{Main results}\label{sec:main-result}
Let $\{\varepsilon_{j}, j\in\mathbb{Z}\}$ be a sequence of independent, not necessarily identically distributed random variables.
We consider the process
\begin{equation}\label{eq-aa-01}
X_{i}=g_{i}\bigl(\{\varepsilon_{i+j},j\in\mathbb{Z}\}\bigr),\qquad i\in\mathbb{Z},
\end{equation}
where $g_{i}$, $i\in\mathbb{Z}$, are measurable functions.
Let
\[
S_{n}=\sum_{i=1}^{n} X_{i},\qquad \bar{X}_{n}=\frac{S_{n}}{n}.
\]
For integers $k$ and $b$ with $0\le k<n$ and $1\le b\le n$, the Bartlett estimator $\widehat{v}_{n,b}^{2}$ is defined by
\begin{align}
\widehat{\gamma}_{n}(k)
&=\frac{1}{n}\sum_{i=1}^{n-k}(X_{i}-\bar{X}_{n})(X_{i+k}-\bar{X}_{n}),\qquad
\widehat{v}_{n,b}^{2}
=\widehat{\gamma}_{n}(0)+2\sum_{k=1}^{b-1}\biggl(1-\frac{k}{b}\biggr)\widehat{\gamma}_{n}(k).
\notag\end{align}
Let $\widehat{v}_{n,b}$ be the nonnegative square root of $\widehat{v}_{n,b}^{2}$, and set
\begin{equation}\label{eq-aa-02}
T_{n,b}=\begin{cases}
\displaystyle\frac{S_{n}}{\sqrt{n}\,\widehat{v}_{n,b}},&\widehat{v}_{n,b}>0,\\[1ex]
0,&\widehat{v}_{n,b}=0.
\end{cases}
\end{equation}
Let $\{\varepsilon_{k}',k\in\mathbb{Z}\}$ be an independent copy of $\{\varepsilon_{k},k\in\mathbb{Z}\}.$
For each $k\in\mathbb{Z}$, define
\[
\varepsilon_{j}^{(k)}
=
\begin{cases}
\varepsilon'_{k}, & j=k,\\
\varepsilon_{j}, & j\ne k,
\end{cases}
\qquad j\in\mathbb{Z},
\]
and let
\[
X_{i}^{(k)}
=
g_{i}\bigl(\{\varepsilon_{i+j}^{(k)},j\in\mathbb{Z}\}\bigr),
\qquad i,k\in\mathbb{Z}.
\]
We make the following standing assumption.

\begin{assumption}\label{ass:main}
The process $\{X_{i},i\in\mathbb{Z}\}$ defined
in~\eqref{eq-aa-01} satisfies the following conditions.
\begin{enumerate}[label=(A\arabic*),leftmargin=*,align=left]
% \item\label{assumption1} $\mathbb{E}X_{i}=0$ for every $i\in\mathbb{Z}$
\item\label{assumption2} $\mathbb{E}X_{i}=0$ for every $i\in\mathbb{Z}$, and
\begin{equation}\label{eq-aa-03}
M_{0}:=\sup_{i\in\mathbb{Z}}\|X_{i}\|_{3}
+\sum_{k\in\mathbb{Z}}(1+|k|)
\sup_{i\in\mathbb{Z}}\|X_{i}-X_{i}^{(i-k)}\|_{3}<\infty.
\end{equation}
\item\label{assumption3} There exist constants $\sigma>0$ and $0\le C_{0}<\infty$
such that, for every $\ell\in\mathbb{N}_{+}$ and
$a\in\mathbb{Z}$,
\begin{equation}\label{eq-aa-04}
\operatorname{Var}\biggl(\sum_{i=a+1}^{a+\ell}X_{i}\biggr)
\ge\ell\sigma^{2}-C_{0}.
\end{equation}
\end{enumerate}
\end{assumption}

The following theorem is the main result of this paper.
\begin{theorem}\label{thm-main}
	Let $b_{n}=\lfloor\sqrt{n}\rfloor$. Under Assumption~\ref{ass:main}, for every $n\ge1$, we have
\begin{equation}\label{eq-aa-05}
\sup_{z\in\mathbb{R}}|\mathbb{P}(T_{n,b_{n}}\leq z)-\Phi(z)|
\le\frac{C}{\sqrt{n}},
\end{equation}
where $C>0$ is a constant depending only on $\sigma$, $C_{0}$ and $M_{0}$.
\end{theorem}

Suppose that $\{X_{i},i\in\mathbb{Z}\}$ is weakly stationary and that
$\sum_{h\in\mathbb{Z}}|\operatorname{Cov}(X_{0},X_{h})|<\infty$.
Write $\tau^{2}=\sum_{h\in\mathbb{Z}}\operatorname{Cov}(X_{0},X_{h})$.
Then condition~\ref{assumption3} holds if and only if $\tau^{2}>0$.
By weak stationarity, the variance of the sum in~\eqref{eq-aa-04}
equals $\operatorname{Var}(S_{\ell})$ for every starting point $a$. Since $\operatorname{Var}(S_{\ell})/\ell\to\tau^{2}$,
\eqref{eq-aa-04} implies $\tau^{2}\ge\sigma^{2}>0$. Conversely, if
$\tau^{2}>0$, fix $0<\sigma^{2}<\tau^{2}$. There exists an integer
$\ell_{0}\ge1$ such that $\operatorname{Var}(S_{\ell})\ge\ell\sigma^{2}$
for every $\ell\ge\ell_{0}$. Taking $C_{0}=(\ell_{0}-1)\sigma^{2}$ gives
$\ell\sigma^{2}-C_{0}\le0\le\operatorname{Var}(S_{\ell})$ for
$1\le\ell<\ell_{0}$. Thus~\eqref{eq-aa-04} holds for every $\ell\ge1$.
We now state the stationary version of Theorem~\ref{thm-main}.
\begin{corollary}\label{cor:stationary}
Suppose that $\{X_{i},i\in\mathbb{Z}\}$ is weakly stationary
and satisfies \ref{assumption2}. If the long-run variance
$\tau^{2}=\sum_{h=-\infty}^{\infty}
\operatorname{Cov}(X_{0},X_{h})$ is positive,
 then~\eqref{eq-aa-05} holds with a constant $C$
depending only on $M_{0}$ and $\tau$.
\end{corollary}

\begin{remark}\label{rem:jirak-comparison}
Jirak~\cite{jirak} considers a strictly stationary sequence
of mean-zero random variables of the form
$X_{i}=g_{i}(\varepsilon_{i},\varepsilon_{i-1},\ldots)$,
where $\{\varepsilon_{i},i\in\mathbb{Z}\}$ are independent
and identically distributed. The moment and dependence
condition in Assumption~2.1 of Jirak~\cite{jirak} requires
\[
\|X_{0}\|_{p}
+\sum_{h=1}^{\infty}h^{a}
\sup_{i\in\mathbb{Z}}
\|X_{i}-X_{i}^{(i-h)}\|_{p}<\infty
\]
for some $p\ge6$ and $a>13/6$.
For such a process, $X_{i}^{(k)}=X_{i}$ for $k>i$.
Since
$\sup_{i\in\mathbb{Z}}\|X_{i}-X_{i}^{(i)}\|_{3}
\le2\|X_{0}\|_{3}$
and $1+h\le2h^{a}$ for $h\ge1$, it follows that
\[
M_{0}
\le3\|X_{0}\|_{6}
+2\sum_{h=1}^{\infty}h^{a}
\sup_{i\in\mathbb{Z}}
\|X_{i}-X_{i}^{(i-h)}\|_{6}
<\infty.
\]
If the long-run variance is positive, then
\eqref{eq-aa-04} holds with $C_{0}=M_{0}^{2}$
by the proof of Corollary~\ref{cor:stationary}.
Consequently, the Berry--Esseen bound in
Theorem~\ref{thm-main} also holds with Bartlett
studentization.
Compared with Jirak~\cite{jirak}, our result requires
only third moments and a weaker dependence condition,
with the linear weight $1+|h|$ instead of $h^{a}$
for $a>13/6$. Moreover, our theorem allows two-sided
dependence and nonstationarity.
\end{remark}

We next consider whether the $n^{-1/2}$ rate in~\eqref{eq-aa-05}
can be retained when the linear weight $1+|h|$ in~\eqref{eq-aa-03}
is replaced by $(1+|h|)^{a}$ for some $0\le a<1$.
The following proposition shows that~\eqref{eq-aa-05} can fail even for
a stationary Gaussian process satisfying the weaker dependence condition
for every $0\le a<1$.

\begin{proposition}\label{prop:lb}
Let $D_{n}\colon\mathbb{R}^{n}\to[0,\infty)$ be a Borel function for
each $n\ge1$. There exist $\mu\in[-1,1]$, a measurable function $g$,
and a sequence of i.i.d.\ standard normal random variables
$\{\varepsilon_{i},i\in\mathbb{Z}\}$ such that the process
\[
 X_{i}=g(\varepsilon_{i},\varepsilon_{i-1},\ldots),\qquad i\in\mathbb{Z},
\]
is a strictly stationary Gaussian linear process with
$X_{i}\sim N(0,1)$ for every $i$, and the following three statements hold.
\begin{enumerate}[label=\textup{(\roman*)},leftmargin=*]
\item For every $0\le a<1$, we have
\[
 \sum_{h\in\mathbb{Z}}(1+|h|)^{a}
 \sup_{i\in\mathbb{Z}}\|X_{i}-X_{i}^{(i-h)}\|_{3}<\infty
\]
and
\[
 \sum_{r=1}^{\infty}r^{a}\sup_{h\ge r}
 \sup_{i\in\mathbb{Z}}\|X_{i}-X_{i}^{(i-h)}\|_{3}<\infty.
\]
\item For every $k\in\mathbb{Z}$ and every integer $\ell\ge1$,
\[
 \operatorname{Var}\biggl(\sum_{i=k+1}^{k+\ell}X_{i}\biggr)\ge\ell,
\]
and the long-run variance
$\tau^{2}=\sum_{h\in\mathbb{Z}}\operatorname{Cov}(X_{0},X_{h})$
is at least one, with the series converging absolutely.
\item For the observations $Y_{i}=\mu+X_{i}$, let
\[
 T_{n}(\mu)=\frac{\sum_{i=1}^{n}(Y_{i}-\mu)}
                   {\sqrt{n}\,D_{n}(Y_{1},\ldots,Y_{n})}
 \quad\text{if }D_{n}(Y_{1},\ldots,Y_{n})>0,
\]
and set $T_{n}(\mu)=0$ otherwise. Then
\begin{equation}\label{eq-lb-01}
 \limsup_{n\to\infty}\sqrt{n}\,
 \sup_{x\in\mathbb{R}}\bigl|\mathbb{P}(T_{n}(\mu)\le x)-\Phi(x)\bigr|
 =\infty.
\end{equation}
If $D_{n}(y+s\boldsymbol{1})=D_{n}(y)$ for all $n$, $y\in\mathbb{R}^{n}$
and $s\in\mathbb{R}$, one may take $\mu=0$.
\end{enumerate}
\end{proposition}

For $b_{n}=\lfloor\sqrt{n}\rfloor$, taking $D_{n}=\widehat{v}_{n,b_{n}}$ in
Proposition~\ref{prop:lb}\textup{(iii)} gives~\eqref{eq-lb-01} for the Bartlett statistic
$T_{n,b_{n}}=T_{n}(0)$, since $\widehat{v}_{n,b_{n}}$ is invariant under translations.
Thus, among the weights $(1+|h|)^{a}$, the exponent $a=1$ in
Theorem~\ref{thm-main} is sharp even when the Bartlett estimator is replaced
by an arbitrary denominator based on the observations.

\begin{remark}\label{rem:lb}
For a centered stationary causal process driven by i.i.d.\ random variables,
suppose that $\tau^{2}>0$, $\|X_{0}\|_{p}<\infty$ and
\begin{equation}\label{eq:lb-tail-dependence}
 \sum_{k=1}^{\infty}k^{a}\sup_{h\ge k}\sup_{i\in\mathbb{Z}}
 \|X_{i}-X_{i}^{(i-h)}\|_{p}<\infty.
\end{equation}
For the deterministically normalized sum $S_{n}/(\tau\sqrt{n})$,
the optimal Berry--Esseen rate $n^{-1/2}$ can hold with $a<1$.
Jirak~\cite[Proposition~2.2 and Theorem~2.3]{jirak2023} obtains this rate
for $p\ge3$ and $1/2+1/(2p)<a<1$, and
Jirak~\cite[Theorem~2.2]{jirak2026nonuniform} obtains it for $p=3$ and $a=1/2$.

For studentized sums, however, no variance estimator based only on the observations
can guarantee the $n^{-1/2}$ rate under~\eqref{eq:lb-tail-dependence} for any
$0\le a<1$. Indeed, for every choice of the denominator $D_{n}$,
Proposition~\ref{prop:lb} gives a mean $\mu$ and a stationary Gaussian linear
process for which~\eqref{eq-lb-01} holds. This process satisfies~\eqref{eq:lb-tail-dependence}
for every $0\le a<1$ and every finite $p\ge3$, since the $L^{p}$ norm of each
centered Gaussian difference $X_{i}-X_{i}^{(i-h)}$ is a constant multiple of its $L^{3}$ norm.
\end{remark}

 \section{Proofs of  main results}
In this section, we first establish the $n^{-1/2}$ Berry--Esseen bound and
derive its corollary for weakly stationary processes in Section~\ref{sec:outline}.
We then construct a stationary Gaussian counterexample in Section~\ref{sec:lb}
to show that the same rate can fail when the exponent in~\eqref{eq-aa-03} is less than one.

\subsection{Proofs of Theorem \ref{thm-main} and Corollary \ref{cor:stationary}}
{\ifdefined\showkeyslabelformat\renewcommand{\showkeyslabelformat}[1]{}\fi
 \label{sec:outline}}
Throughout this subsection, $C$ denotes a positive constant depending only
on $M_{0}$, $\sigma$ and $C_{0}$, which may take different values in
different places, and $C_{p}$ denotes such a constant depending also
on $p$.
\begin{proof}[Proof of Theorem \ref{thm-main}]
     Without loss of generality, we assume that $n$ is sufficiently
large, since the bound in \eqref{eq-aa-05} holds for smaller $n$
after enlarging $C$ if necessary. Let $b=b_{n}:=\lfloor\sqrt{n}\rfloor$.
Let $K\in\mathbb{R}^{n\times n}$ be the matrix with entries
$K_{ij}=(1-|i-j|/b)_{+}$, and put
$\Pi=I-\boldsymbol{1}\boldsymbol{1}^{\mathsf{T}}/n$
and $A=\Pi K\Pi$. For a real sample $U=(U_{1},\ldots,U_{n})$, write
\[
 W(U)=\frac{1}{\sqrt{n}}\sum_{i=1}^{n}U_{i},
 \qquad
 V(U)=\bigl(n^{-1}U^{\mathsf{T}}AU\bigr)^{1/2},
\]
and let
\[
 T(U)=
 \begin{cases}
 \dfrac{W(U)}{V(U)}, & V(U)>0,\\[6pt]
 0, & V(U)=0.
 \end{cases}
\]
For $X=(X_{1},\ldots,X_{n})$, we have
$\widehat{v}_{n,b}^{2}=n^{-1}X^{\mathsf{T}}AX=V(X)^{2}$,
and hence $T(X)=T_{n,b}$.
Since $T(cU)=T(U)$ for $c>0$, replacing $X_{i}$ by
$X_{i}/\sigma$ leaves $T_{n,b}$ unchanged.
Thus, without loss of generality, we assume that $\sigma=1$.

Let $m=2^{\lceil(2/3)\log_{2}n\rceil}$.
For $r\ge1$, put
\[
 X_{i,r}
 =\mathbb{E}(X_{i}\mid\varepsilon_{k}:|k-i|<r),
 \qquad
 \mathcal{I}_{i,r}
 =[i-r+1,i+r-1]\cap\mathbb{Z}.
\]
Then $X_{i,r}$ is a function of
$\{\varepsilon_{k},k\in\mathcal{I}_{i,r}\}$.
For $r\in\{1,2,4,\ldots,m\}$, define
\[
 X_{i,[1]}=X_{i,1},
 \qquad
 X_{i,[r]}=X_{i,r}-X_{i,r/2}\quad(r\ge2),
\]
so that
$X_{i,m}=\sum_{r\in\{1,2,4,\ldots,m\}}X_{i,[r]}$.
For $\tau>0$, let
$\psi_{\tau}(u)=\max(-\tau,\min(u,\tau))$,
and put $\tau_{r}=\sqrt{n}/r$.
Define
\[
 \widetilde{X}_{i,[r]}
 =\psi_{\tau_{r}}(X_{i,[r]})
  -\mathbb{E}\psi_{\tau_{r}}(X_{i,[r]}),
 \qquad
 \widetilde{X}_{i}
 =\sum_{r\in\{1,2,4,\ldots,m\}}\widetilde{X}_{i,[r]},
\]
and
$v_{n}=\|n^{-1/2}\sum_{i=1}^{n}\widetilde{X}_{i}\|_{2}$.
For $v_{n}>0$, define
\[
 Y_{i,[r]}=\frac{\widetilde{X}_{i,[r]}}{v_{n}},
 \qquad
 Y_{i}=\frac{\widetilde{X}_{i}}{v_{n}}
 =\sum_{r\in\{1,2,4,\ldots,m\}}Y_{i,[r]},
\]
and put $Y=(Y_{1},\ldots,Y_{n})$.
The following proposition shows that $Y$ is well defined for
sufficiently large $n$ and that it suffices to establish the desired
normal approximation bound for $T(Y)$.

\begin{proposition}\label{prop-01}
For all sufficiently large $n$, we have $v_{n}\ge1/2$ and
\begin{equation}\label{eq-ab-09}
 d_{K}(T(X),Z)
 \le d_{K}(T(Y),Z)+Cn^{-1/2}.
\end{equation}
\end{proposition}

Let
\[
W=W(Y)=n^{-1/2}\sum_{i=1}^{n}Y_{i},
\qquad
Q=V(Y)^{2}=n^{-1}Y^{\mathsf{T}}AY.
\]
Then $\mathbb{E}W=0$, $\mathbb{E}W^{2}=1$ and $Q\ge0$.
For $x\in\mathbb{R}$, define
\begin{equation}\label{eq-ab-11}
G_{x}=W-\frac{x}{2}(Q-1).
\end{equation}
For $Q>0$, using the identity
\[
\sqrt{Q}-1-\frac{Q-1}{2}
=-\frac{(Q-1)^{2}}{2(1+\sqrt{Q})^{2}},
\]
we have, for every $x\in\mathbb{R}$,
\[
\begin{aligned}
T(Y)\le x
&\iff W\le x\sqrt{Q}\\
&\iff W-\frac{x}{2}(Q-1)
      \le x\sqrt{Q}-\frac{x}{2}(Q-1)\\
&\iff G_{x}\le x-
      \frac{x(Q-1)^{2}}{2(1+\sqrt{Q})^{2}}.
\end{aligned}
\]
Since $(1+\sqrt{Q})^{2}\ge1$, it follows that
\begin{equation}\label{eq-ab-14}
\begin{aligned}
&\bigl|\boldsymbol{1}_{\{T(Y)\le x\}}
      -\boldsymbol{1}_{\{G_{x}\le x\}}\bigr|\le\boldsymbol{1}_{\{Q=0\}}
+\boldsymbol{1}_{\{Q>0\}}
 \boldsymbol{1}_{\{|G_{x}-x|\le |x|(Q-1)^{2}/2\}}.
\end{aligned}
\end{equation}
To bound the difference between
$\mathbb{P}(T(Y)\le x)$ and $\mathbb{P}(G_{x}\le x)$,
we need to control the two probabilities on the right-hand
side of \eqref{eq-ab-14}. Both bounds follow from the
next proposition.

\begin{proposition}\label{prop:random-concentration}
For all sufficiently large $n$ and every $t\ge0$, we have
\begin{equation}\label{eq-ab-12}
 \sup_{x\in\mathbb{R}}
 \mathbb{P}\Bigl(
 |G_{x}-x|\le t+\frac{|x|}{2}(Q-1)^{2}
 \Bigr)
 \le C\bigl(t+n^{-1/2}\bigr).
\end{equation}
\end{proposition}

To bound $\mathbb{P}(Q=0)$, fix $a>0$.
On $\{Q=0\}$, we have
\[
 G_{a}-a=W-\frac{a}{2},
 \qquad
 G_{-a}+a=W+\frac{a}{2}.
\]
Thus, applying Proposition~\ref{prop:random-concentration}
with $t=0$ at $x=a$ and $x=-a$, we obtain
\[
 \begin{aligned}
 \mathbb{P}(Q=0,\ |W|\le a)
 &\le
 \mathbb{P}\Bigl(
 |G_{a}-a|\le\frac{a}{2}(Q-1)^{2}
 \Bigr)+
 \mathbb{P}\Bigl(
 |G_{-a}+a|\le\frac{a}{2}(Q-1)^{2}
 \Bigr)\\
 &\le Cn^{-1/2}.
 \end{aligned}
\]
Since $C$ does not depend on $a$, letting $a\to\infty$ gives
\begin{equation}\label{eq-ab-15}
 \mathbb{P}(Q=0)\le Cn^{-1/2}.
\end{equation}
Combining \eqref{eq-ab-14}, \eqref{eq-ab-15} and
Proposition~\ref{prop:random-concentration} with $t=0$,
we obtain, for every $x\in\mathbb{R}$,
\begin{align}\label{eq-ab-15a}
     \begin{aligned}
 &\bigl|
 \mathbb{P}(T(Y)\le x)-\mathbb{P}(G_{x}\le x)
 \bigr|\\
 &\qquad\le
 \mathbb{P}(Q=0)
 +\mathbb{P}\Bigl(
 |G_{x}-x|\le\frac{|x|}{2}(Q-1)^{2}
 \Bigr)\\
 &\qquad\le Cn^{-1/2}.
 \end{aligned}
\end{align}

It remains to compare $\mathbb{P}(G_{x}\le x)$ with $\Phi(x)$,
uniformly in $x$. The following proposition gives this estimate.

\begin{proposition}\label{prop:linearized-normal}
For all sufficiently large $n$, we have
\begin{equation}\label{eq-ab-13}
 \sup_{x\in\mathbb{R}}
 \bigl|\mathbb{P}(G_{x}\le x)-\Phi(x)\bigr|
 \le Cn^{-1/2}.
\end{equation}
\end{proposition}

By the triangle inequality, \eqref{eq-ab-15a} and
Proposition~\ref{prop:linearized-normal}, we have
\begin{equation}\label{eq-ab-16}
 \begin{aligned}
 d_{K}(T(Y),Z)
 &\le
 \sup_{x\in\mathbb{R}}
 \bigl|
 \mathbb{P}(T(Y)\le x)-\mathbb{P}(G_{x}\le x)
 \bigr|+
 \sup_{x\in\mathbb{R}}
 \bigl|
 \mathbb{P}(G_{x}\le x)-\Phi(x)
 \bigr|\\
 &\le Cn^{-1/2}.
 \end{aligned}
\end{equation}
Combining \eqref{eq-ab-16} with Proposition~\ref{prop-01}
completes the proof of Theorem~\ref{thm-main}.
\end{proof}
\begin{proof}[Proof of Corollary~\ref{cor:stationary}]
We first show that condition~\ref{assumption2} alone implies
\begin{equation}\label{eq-ad-01}
 \sup_{i\in\mathbb{Z}}\sum_{j\in\mathbb{Z}}(1+|i-j|)
       |\operatorname{Cov}(X_{i},X_{j})|\le M_{0}^{2}.
\end{equation}
Let $\mathscr{F}_{k}=\sigma(\varepsilon_{j}:j\le k)$. For $U\in L^{2}$,
write $P_{k}U=\mathbb{E}(U\mid\mathscr{F}_{k})
-\mathbb{E}(U\mid\mathscr{F}_{k-1})$.
Suppose that $U,V\in L^{2}$ are measurable with respect to
$\sigma(\varepsilon_{j}:j\in\mathbb{Z})$. For every $N\ge1$,
\[
 \sum_{k=-N}^{N}P_{k}U
 =\mathbb{E}(U\mid\mathscr{F}_{N})-\mathbb{E}(U\mid\mathscr{F}_{-N-1}).
\]
As $N\to\infty$, the first conditional expectation converges to $U$ in $L^{2}$,
and the second converges to $\mathbb{E}U$ in $L^{2}$ since
$\bigcap_{k\in\mathbb{Z}}\mathscr{F}_{k}$ is trivial by independence of
the $\varepsilon_{j}$. The same limits hold with $U$ replaced by $V$.

For $k<\ell$, the variable $P_{k}U$ is $\mathscr{F}_{\ell-1}$-measurable
and $\mathbb{E}(P_{\ell}V\mid\mathscr{F}_{\ell-1})=0$. Hence
\[
 \mathbb{E}[(P_{k}U)(P_{\ell}V)]
 =\mathbb{E}\bigl[(P_{k}U)\,
       \mathbb{E}(P_{\ell}V\mid\mathscr{F}_{\ell-1})\bigr]=0.
\]
For $k>\ell$, interchanging $(k,U)$ and $(\ell,V)$ gives the same equality.
Since the partial sums converge in $L^{2}$ to $U-\mathbb{E}U$ and
$V-\mathbb{E}V$, respectively, we obtain
\begin{equation}\label{eq:orth}
 \begin{aligned}
 \operatorname{Cov}(U,V)
 &=\lim_{N\to\infty}\sum_{k=-N}^{N}\sum_{\ell=-N}^{N}
          \mathbb{E}[(P_{k}U)(P_{\ell}V)]=\sum_{k\in\mathbb{Z}}\mathbb{E}[(P_{k}U)(P_{k}V)].
 \end{aligned}
\end{equation}

Since $\varepsilon_{k}$ is replaced by an independent copy in $X_{i}^{(k)}$,
$\mathbb{E}(X_{i}^{(k)}\mid\mathscr{F}_{k})
=\mathbb{E}(X_{i}\mid\mathscr{F}_{k-1})$. Thus
\[
 \|P_{k}X_{i}\|_{2}
 =\|\mathbb{E}(X_{i}-X_{i}^{(k)}\mid\mathscr{F}_{k})\|_{2}
 \le\|X_{i}-X_{i}^{(k)}\|_{3}.
\]
Taking $U=X_{i}$ and $V=X_{j}$ in~\eqref{eq:orth} and applying
Cauchy--Schwarz to each summand, we obtain
\[
 \begin{aligned}
 |\operatorname{Cov}(X_{i},X_{j})|
 &\le\sum_{k\in\mathbb{Z}}\|P_{k}X_{i}\|_{2}\,\|P_{k}X_{j}\|_{2}\le\sum_{k\in\mathbb{Z}}\|X_{i}-X_{i}^{(k)}\|_{3}
                          \|X_{j}-X_{j}^{(k)}\|_{3}.
 \end{aligned}
\]
Since $1+|i-j|\le(1+|i-k|)(1+|j-k|)$, for every $i\in\mathbb{Z}$ we have
\[
 \begin{aligned}
 &\sum_{j\in\mathbb{Z}}(1+|i-j|)|\operatorname{Cov}(X_{i},X_{j})|\\
 &\quad\le\sum_{k\in\mathbb{Z}}(1+|i-k|)\|X_{i}-X_{i}^{(k)}\|_{3}
       \sum_{j\in\mathbb{Z}}(1+|j-k|)\|X_{j}-X_{j}^{(k)}\|_{3}
 \le M_{0}^{2}.
 \end{aligned}
\]
% Indeed, taking $h=j-k$ in the inner sum gives
% $\sum_{h\in\mathbb{Z}}(1+|h|)\|X_{k+h}-X_{k+h}^{(k)}\|_{3}\le M_{0}$
% by~\eqref{eq-aa-03}. Taking $h=i-k$ gives the same bound for
% $\sum_{k\in\mathbb{Z}}(1+|i-k|)\|X_{i}-X_{i}^{(k)}\|_{3}$.
Taking the supremum over $i$ proves~\eqref{eq-ad-01}.

By weak stationarity, for every $a\in\mathbb{Z}$ and $\ell\in\mathbb{N}_{+}$,
\[
 \operatorname{Var}\biggl(\sum_{i=a+1}^{a+\ell}X_{i}\biggr)
 =\operatorname{Var}(S_{\ell})
 =\sum_{|h|<\ell}(\ell-|h|)\operatorname{Cov}(X_{0},X_{h}).
\]
Taking $i=0$ in~\eqref{eq-ad-01} gives absolute convergence of the
series defining $\tau^{2}$ and yields
\[
 \begin{aligned}
 \bigl|\ell\tau^{2}-\operatorname{Var}(S_{\ell})\bigr|
 &=\biggl|\sum_{h\in\mathbb{Z}}\min\{|h|,\ell\}
              \operatorname{Cov}(X_{0},X_{h})\biggr|\le\sum_{h\in\mathbb{Z}}|h|\,|\operatorname{Cov}(X_{0},X_{h})|
 \le M_{0}^{2}.
 \end{aligned}
\]
Thus condition~\ref{assumption3} holds with $\sigma^{2}=\tau^{2}$
and $C_{0}=M_{0}^{2}$. Theorem~\ref{thm-main} now gives~\eqref{eq-aa-05}
with a constant depending only on $M_{0}$ and $\tau$.
\end{proof}

\subsection{Proof of Proposition~\ref{prop:lb}}\label{sec:lb}

\begin{proof}
We first construct a family of Gaussian processes and verify \textup{(i)}
and \textup{(ii)} for every process in the family. A contradiction argument then shows that~\eqref{eq-lb-01} holds for one of these processes and
some $\mu\in[-1,1]$.
For $j\ge1$, put $w(j)=j/\log(ej)$. For a real sequence
$c=(c_{j})_{j\ge1}$, write
\[
 \|c\|_{*}=\sum_{j=1}^{\infty}w(j)\sup_{h\ge j}|c_{h}|,
 \qquad
 \mathcal{K}=\bigl\{c:c_{j}\ge0\text{ for all }j\ge1,\ \|c\|_{*}\le1/8\bigr\}.
\]
For each $c\in\mathcal{K}$, set $c_{0}=1$ and
$q(c)=(\sum_{j=0}^{\infty}c_{j}^{2})^{1/2}$. Let
$\{\varepsilon_{i},i\in\mathbb{Z}\}$ be i.i.d.\ standard normal variables and put
\[
 X_{i}=\frac{1}{q(c)}\sum_{j=0}^{\infty}c_{j}\varepsilon_{i-j},
 \qquad i\in\mathbb{Z}.
\]
Since $w(j)\ge1$ and $c\in\mathcal{K}$, we have
$\sum_{j=1}^{\infty}c_{j}\le\|c\|_{*}\le1/8$. The series
therefore defines a strictly stationary Gaussian process with
$X_{i}\sim N(0,1)$. Replacing $\varepsilon_{i-h}$ gives
$\|X_{i}-X_{i}^{(i-h)}\|_{3}=c_{h}\|\varepsilon_{0}-\varepsilon_{0}'\|_{3}/q(c)$
for every $i\in\mathbb{Z}$ and $h\ge0$. For $h<0$, we have
$X_{i}^{(i-h)}=X_{i}$. For every $0\le a<1$,
$(1+j)^{a}\le C_{a}w(j)$ for $j\ge1$. Consequently, we have
\[
 \sum_{h=1}^{\infty}(1+h)^{a}c_{h}
 \le \sum_{j=1}^{\infty}(1+j)^{a}\sup_{h\ge j}c_{h}
 \le C_{a}\|c\|_{*}.
\]
Since $c_{0}=1$, the term at $h=0$ is finite as well. This proves both
inequalities in part~\textup{(i)} of Proposition~\ref{prop:lb}.
Since $c_{j}\ge0$ for all $j\ge0$, for $h\ge0$ we have $\operatorname{Cov}(X_{0},X_{h})
=q(c)^{-2}\sum_{j=0}^{\infty}c_{j}c_{j+h}\ge0$. Hence
\[
 \operatorname{Var}\biggl(\sum_{i=k+1}^{k+\ell}X_{i}\biggr)
 =\ell+2\sum_{h=1}^{\ell-1}(\ell-h)\operatorname{Cov}(X_{0},X_{h})\ge\ell
\]
and
\[
 \sum_{h\in\mathbb{Z}}\operatorname{Cov}(X_{0},X_{h})
 =\frac{(\sum_{j=0}^{\infty}c_{j})^{2}}{q(c)^{2}}\ge1.
\]
The covariance series converges absolutely since its terms are nonnegative
and $\sum_{j=0}^{\infty}c_{j}<\infty$. This proves \textup{(ii)} for every
$c\in\mathcal{K}$.

It remains to prove \textup{(iii)}. For each $n\ge1$, define
\[
 \widetilde{D}_{n}(y)=
 \begin{cases}
  D_{n}(y), & D_{n}(y)>0,\\
  1, & D_{n}(y)=0,
 \end{cases}
 \qquad y\in\mathbb{R}^{n},
\]
and let
\[
 \widetilde{T}_{n}(\mu)
 =\frac{\sum_{i=1}^{n}(Y_{i}-\mu)}
        {\sqrt{n}\,\widetilde{D}_{n}(Y_{1},\ldots,Y_{n})}.
\]
For the process with coefficients $c\in\mathcal{K}$ and mean shift
$\mu\in[-1,1]$, let
\[
 \begin{aligned}
 r_{n}(c,\mu)
 &=\sup_{x\in\mathbb{R}}\bigl|\mathbb{P}(T_{n}(\mu)\le x)-\Phi(x)\bigr|,\\
 \widetilde{r}_{n}(c,\mu)
 &=\sup_{x\in\mathbb{R}}\bigl|\mathbb{P}(\widetilde{T}_{n}(\mu)\le x)-\Phi(x)\bigr|.
 \end{aligned}
\]
Since $\Phi$ is continuous at zero, we have
\[
 \mathbb{P}\bigl(D_{n}(Y_{1},\ldots,Y_{n})=0\bigr)
 \le\mathbb{P}(T_{n}(\mu)=0)
 =\mathbb{P}(T_{n}(\mu)\le0)-\mathbb{P}(T_{n}(\mu)<0)
 \le 2r_{n}(c,\mu).
\]
Since $\widetilde{T}_{n}(\mu)=T_{n}(\mu)$ whenever $D_{n}(Y_{1},\ldots,Y_{n})>0$, we have
\[
 \begin{aligned}
 \widetilde{r}_{n}(c,\mu)
 &\le \sup_{x\in\mathbb{R}}\bigl|\mathbb{P}(\widetilde{T}_{n}(\mu)\le x)
                     -\mathbb{P}(T_{n}(\mu)\le x)\bigr|+r_{n}(c,\mu)\\
 &\le \mathbb{P}\bigl(D_{n}(Y_{1},\ldots,Y_{n})=0\bigr)+r_{n}(c,\mu)\le 3r_{n}(c,\mu).
 \end{aligned}
\]

Thus it suffices to find one pair $(c,\mu)\in\mathcal{K}\times[-1,1]$ such
that $\limsup_{n\to\infty}\sqrt{n}\,\widetilde{r}_{n}(c,\mu)=\infty$.
Suppose, to the contrary, that for every $(c,\mu)\in\mathcal{K}\times[-1,1]$,
there exists an integer $m=m(c,\mu)\ge1$ such that
\[
 \widetilde{r}_{n}(c,\mu)\le\frac{m}{\sqrt{n}}
 \qquad\text{for every }n\ge1.
\]
We now derive a contradiction in four steps.

\smallskip\noindent\emph{Step 1. Obtain a uniform bound for $\widetilde{r}_{n}$ on a neighborhood.}
For each integer $m\ge1$, let
\[
 \mathcal{C}_{m}=\bigl\{(c,\mu)\in\mathcal{K}\times[-1,1]:
 \widetilde{r}_{n}(c,\mu)\le m/\sqrt{n}\text{ for all }n\ge1\bigr\}.
\]
Under our assumption, each pair $(c,\mu)$ belongs to
$\mathcal{C}_{m}$ for some integer $m=m(c,\mu)$. Thus
$\mathcal{K}\times[-1,1]=\bigcup_{m=1}^{\infty}\mathcal{C}_{m}$.
To apply the Baire category theorem, we verify that the parameter space
is complete and that each $\mathcal{C}_{m}$ is closed.

Let $(c^{(p)})_{p\ge1}$ be a Cauchy sequence in $\mathcal{K}$ under
$\|\cdot\|_{*}$. Fix $h\ge1$. Since $w(h)\ge1$, we have
\[
 |c_{h}^{(p)}-c_{h}^{(q)}|
 \le w(h)\sup_{k\ge h}|c_{k}^{(p)}-c_{k}^{(q)}|
 \le\|c^{(p)}-c^{(q)}\|_{*}.
\]
By the Cauchy assumption, $\|c^{(p)}-c^{(q)}\|_{*}\to0$ as $p,q\to\infty$.
Thus $(c_{h}^{(p)})_{p\ge1}$ is a Cauchy sequence in $\mathbb{R}$.
By completeness of $\mathbb{R}$, it converges to a limit $c_{h}$.
Since $c_{h}^{(p)}\ge0$ for every $p$, we also have $c_{h}\ge0$.
Write $c=(c_{h})_{h\ge1}$. For fixed $p$ and $j$, coordinatewise
convergence gives
\[
 \sup_{h\ge j}|c_{h}^{(p)}-c_{h}|
 \le \liminf_{q\to\infty}\sup_{h\ge j}|c_{h}^{(p)}-c_{h}^{(q)}|.
\]
Multiplying by $w(j)$, summing over $j$, and applying Fatou's lemma gives
\[
 \|c^{(p)}-c\|_{*}\le\liminf_{q\to\infty}\|c^{(p)}-c^{(q)}\|_{*}.
\]
For every $\epsilon>0$, the Cauchy property gives $N$ such that
$\|c^{(p)}-c^{(q)}\|_{*}\le\epsilon$ for all $p,q\ge N$. Hence
$\|c^{(p)}-c\|_{*}\le\epsilon$ for $p\ge N$, and
$\|c\|_{*}=\lim_{p\to\infty}\|c^{(p)}\|_{*}\le1/8$.
Thus $c\in\mathcal{K}$ and $\mathcal{K}$ is complete. Since $[-1,1]$
is also complete, so is $\mathcal{K}\times[-1,1]$.

To prove that $\mathcal{C}_{m}$ is closed, we first bound the eigenvalues of
the covariance matrix of $(X_{1},\ldots,X_{n})$ uniformly over $c\in\mathcal{K}$.
For $|z|=1$, we have $|\sum_{j=1}^{\infty}c_{j}z^{j}|
\le\sum_{j=1}^{\infty}c_{j}\le1/8$. The triangle inequality gives
\[
 \frac78\le 1-\biggl|\sum_{j=1}^{\infty}c_{j}z^{j}\biggr|
 \le\biggl|1+\sum_{j=1}^{\infty}c_{j}z^{j}\biggr|
 \le 1+\biggl|\sum_{j=1}^{\infty}c_{j}z^{j}\biggr|\le\frac98.
\]
Since $c_{0}=1$ and the cross terms in $(\sum_{j=0}^{\infty}c_{j})^{2}$
are nonnegative,
\[
 1=c_{0}^{2}\le q(c)^{2}=\sum_{j=0}^{\infty}c_{j}^{2}
 \le\biggl(1+\sum_{j=1}^{\infty}c_{j}\biggr)^{2}
 \le (9/8)^{2}.
\]

Fix $v\in\mathbb{R}^{n}$ and set $c_{j}=0$ for $j<0$.
By independence of the standard normal variables $\varepsilon_{k}$ and
Parseval's identity, we obtain
\[
 \begin{aligned}
 \operatorname{Var}\biggl(\sum_{r=1}^{n}v_{r}X_{r}\biggr)
 &=\frac{1}{q(c)^{2}}\sum_{k\in\mathbb{Z}}
       \biggl|\sum_{r=1}^{n}v_{r}c_{r-k}\biggr|^{2}=\frac{1}{2\pi}\int_{-\pi}^{\pi}
   \biggl|\sum_{r=1}^{n}v_{r}e^{\mathrm{i}rt}\biggr|^{2}
   \frac{\bigl|1+\sum_{j=1}^{\infty}c_{j}e^{-\mathrm{i}jt}\bigr|^{2}}
        {q(c)^{2}}\,\mathrm{d}t.
 \end{aligned}
\]
Taking $z=e^{-\mathrm{i}t}$ and using $1\le q(c)\le9/8$, we have
\[
 \frac79=\frac{7/8}{9/8}
 \le\frac{\bigl|1+\sum_{j=1}^{\infty}c_{j}e^{-\mathrm{i}jt}\bigr|}{q(c)}
 \le\frac98.
\]
Since $(2\pi)^{-1}\int_{-\pi}^{\pi}|\sum_{r=1}^{n}v_{r}e^{\mathrm{i}rt}|^{2}
\,\mathrm{d}t=\sum_{r=1}^{n}v_{r}^{2}$ by Parseval's identity, it follows that
\[
 (7/9)^{2}\sum_{r=1}^{n}v_{r}^{2}
 \le\operatorname{Var}\biggl(\sum_{r=1}^{n}v_{r}X_{r}\biggr)
 \le(9/8)^{2}\sum_{r=1}^{n}v_{r}^{2}.
\]
For a unit eigenvector $v$, the variance equals its eigenvalue, which
therefore lies in $[(7/9)^{2},(9/8)^{2}]$.

Fix an integer $m\ge1$ and let $(c^{(j)},\mu_{j})$ be a sequence in
$\mathcal{C}_{m}$ converging to $(c,\mu)$ in $\mathcal{K}\times[-1,1]$.
We show that $\widetilde{r}_{n}(c,\mu)\le m/\sqrt{n}$ for every $n\ge1$.
Fix $n\ge1$. Let $F_{j}$ and $F$ denote the distribution functions of
$\widetilde{T}_{n}(\mu_{j})$ and $\widetilde{T}_{n}(\mu)$ under
$(c^{(j)},\mu_{j})$ and $(c,\mu)$, respectively. Since each
$(c^{(j)},\mu_{j})$ belongs to $\mathcal{C}_{m}$, the same $m$ gives
\[
 |F_{j}(x)-\Phi(x)|\le m/\sqrt{n}
 \qquad\text{for every }j\ge1\text{ and }x\in\mathbb{R}.
\]

Recall from \textup{(iii)} that $Y_{i}=\mu+X_{i}$, where
$(X_{1},\ldots,X_{n})$ is the centered Gaussian vector constructed
in the proof of \textup{(i)} using the coefficients $c$. Thus
$(Y_{1},\ldots,Y_{n})$ is Gaussian with mean vector $\mu\boldsymbol{1}$
and the same covariance matrix as $(X_{1},\ldots,X_{n})$.
Under $(c^{(j)},\mu_{j})$, the observation vector has mean
$\mu_{j}\boldsymbol{1}$, which converges to $\mu\boldsymbol{1}$ since
$\mu_{j}\to\mu$ and $n$ is fixed.

To compare the covariance matrices, recall that the coefficient of
$\varepsilon_{i-h}$ in $X_{i}$ is $c_{h}^{(j)}/q(c^{(j)})$ under
$(c^{(j)},\mu_{j})$ and $c_{h}/q(c)$ under $(c,\mu)$. Since
$c_{0}^{(j)}=c_{0}=1$ and $w(h)\ge1$, the definition of
$\|\cdot\|_{*}$ gives
\[
 \sum_{h=0}^{\infty}|c_{h}^{(j)}-c_{h}|
 \le \sum_{h=1}^{\infty}w(h)\sup_{k\ge h}|c_{k}^{(j)}-c_{k}|
 =\|c^{(j)}-c\|_{*}\longrightarrow0.
\]
Since $q(c)=(\sum_{h=0}^{\infty}c_{h}^{2})^{1/2}$, the reverse
triangle inequality gives
\[
 |q(c^{(j)})-q(c)|
 \le \biggl(\sum_{h=0}^{\infty}|c_{h}^{(j)}-c_{h}|^{2}\biggr)^{1/2}
 \le \sum_{h=0}^{\infty}|c_{h}^{(j)}-c_{h}|\longrightarrow0.
\]
Both $q(c^{(j)})$ and $q(c)$ are at least one, and
$\sum_{h=0}^{\infty}|c_{h}|\le9/8$. Adding and subtracting
$c_{h}/q(c^{(j)})$ in each difference gives
\[
 \sum_{h=0}^{\infty}
 \biggl|\frac{c_{h}^{(j)}}{q(c^{(j)})}-\frac{c_{h}}{q(c)}\biggr|
 \le \frac{\sum_{h=0}^{\infty}|c_{h}^{(j)}-c_{h}|}{q(c^{(j)})}
 +\frac98\biggl|\frac{1}{q(c^{(j)})}-\frac{1}{q(c)}\biggr|
 \longrightarrow0.
\]
For $1\le r,s\le n$, put $d=|r-s|$. By the covariance formula in
the proof of \textup{(ii)}, the $(r,s)$ entry of the covariance matrix
of the observation vector satisfies
\[
 \sum_{h=0}^{\infty}
 \frac{c_{h}^{(j)}}{q(c^{(j)})}\frac{c_{h+d}^{(j)}}{q(c^{(j)})}
 \longrightarrow
 \sum_{h=0}^{\infty}\frac{c_{h}}{q(c)}\frac{c_{h+d}}{q(c)}.
\]
Indeed, each factor in the two sums is at most one in absolute value,
so the absolute difference between the sums is at most twice
$\sum_{h=0}^{\infty}|c_{h}^{(j)}/q(c^{(j)})-c_{h}/q(c)|$.

Let $p_{j}$ and $p$ denote the densities of $(Y_{1},\ldots,Y_{n})$
under $(c^{(j)},\mu_{j})$ and $(c,\mu)$, respectively. Since the mean
vectors and covariance matrices converge and the covariance eigenvalues
are bounded below by $(7/9)^{2}$, the Gaussian density formula gives
$p_{j}(y)\to p(y)$ for every $y\in\mathbb{R}^{n}$. Scheff\'e's lemma
then gives
\[
 \|p_{j}-p\|_{1}
 =\int_{\mathbb{R}^{n}}|p_{j}(y)-p(y)|\,\mathrm{d}y
 \longrightarrow 0.
\]

For each fixed $y\in\mathbb{R}^{n}$, the denominator is positive and
$\mu_{j}\to\mu$, so
\[
 \frac{\sum_{i=1}^{n}(y_{i}-\mu_{j})}{\sqrt{n}\,\widetilde{D}_{n}(y)}
 \longrightarrow
 \frac{\sum_{i=1}^{n}(y_{i}-\mu)}{\sqrt{n}\,\widetilde{D}_{n}(y)}.
\]
Fix a continuity point $x$ of $F$. Under $(c,\mu)$, we have
$\mathbb{P}(\widetilde{T}_{n}(\mu)=x)=F(x)-F(x-)=0$. Thus,
\[
 \sum_{i=1}^{n}(y_{i}-\mu)\ne x\sqrt{n}\,\widetilde{D}_{n}(y)
 \qquad\text{for }p\text{-almost every }y\in\mathbb{R}^{n}.
\]
For each such $y$, since $\sum_{i=1}^{n}(y_{i}-\mu_{j})\to
\sum_{i=1}^{n}(y_{i}-\mu)$, the indicators in the following integrals
agree for all sufficiently large $j$. Both indicators are bounded by
one, so dominated convergence gives
\[
 \begin{aligned}
 &\int_{\mathbb{R}^{n}}
 \boldsymbol{1}_{\{\sum_{i=1}^{n}(y_{i}-\mu_{j})\le x\sqrt{n}\,\widetilde{D}_{n}(y)\}}
 p(y)\,\mathrm{d}y\longrightarrow
 \int_{\mathbb{R}^{n}}
 \boldsymbol{1}_{\{\sum_{i=1}^{n}(y_{i}-\mu)\le x\sqrt{n}\,\widetilde{D}_{n}(y)\}}
 p(y)\,\mathrm{d}y=F(x).
 \end{aligned}
\]
Under $(c^{(j)},\mu_{j})$, the observation vector has density $p_{j}$.
Hence
\[
 \begin{aligned}
 &\biggl|F_{j}(x)-
 \int_{\mathbb{R}^{n}}
 \boldsymbol{1}_{\{\sum_{i=1}^{n}(y_{i}-\mu_{j})\le x\sqrt{n}\,\widetilde{D}_{n}(y)\}}
 p(y)\,\mathrm{d}y\biggr|\\
 &\qquad=
 \biggl|\int_{\mathbb{R}^{n}}
 \boldsymbol{1}_{\{\sum_{i=1}^{n}(y_{i}-\mu_{j})\le x\sqrt{n}\,\widetilde{D}_{n}(y)\}}
 \bigl(p_{j}(y)-p(y)\bigr)\,\mathrm{d}y\biggr|
 \le\|p_{j}-p\|_{1}\longrightarrow0.
 \end{aligned}
\]
It follows that $F_{j}(x)\to F(x)$ and hence
\[
 |F(x)-\Phi(x)|=\lim_{j\to\infty}|F_{j}(x)-\Phi(x)|\le m/\sqrt{n}.
\]
For any other $x$, take continuity points of $F$ decreasing to $x$ and
use the right continuity of $F$ and $\Phi$. The bound therefore holds
for every $x$. Since $n$ was arbitrary, $(c,\mu)\in\mathcal{C}_{m}$,
which proves that $\mathcal{C}_{m}$ is closed.

By the Baire category theorem (see, e.g., \citep[Theorem~5.9(b)]{folland1999}),
there exists an integer $m\ge1$ such that $\mathcal{C}_{m}$ contains a
nonempty relatively open rectangle. Fix a pair $(a,\mu_{0})$ in this
rectangle. To obtain a pair in this rectangle whose coefficient sequence
has finite support and norm strictly less than $1/8$, we first truncate
$a$. For $H\ge1$, let
$a^{[H]}=(a_{1},\ldots,a_{H},0,\ldots)$. Since $\sum_{h\ge1}a_{h}<\infty$,
we have $a_{h}\to0$. For each $j\ge1$, this gives
\[
 w(j)\sup_{h\ge j}|a_{h}-a_{h}^{[H]}|
 =w(j)\sup_{h\ge\max\{j,H+1\}}a_{h}\longrightarrow0
 \qquad(H\to\infty).
\]
The left-hand side is bounded by $w(j)\sup_{h\ge j}a_{h}$, whose sum
over $j$ is $\|a\|_{*}<\infty$. Dominated convergence therefore gives
$\|a^{[H]}-a\|_{*}\to0$. Taking $H$ sufficiently large and then choosing
$\lambda\in(0,1)$ sufficiently close to one, we fix
$c^{(0)}=\lambda a^{[H]}$ with $(c^{(0)},\mu_{0})$ in the rectangle and
$\|c^{(0)}\|_{*}\le\lambda/8<1/8$. Consequently, there exist $\rho>0$ and a closed
interval $\mathcal{J}\subset[-1,1]$ of positive length such that
\begin{equation}\label{eq-lb-02}
 \widetilde{r}_{n}(d,\mu)\le\frac{m}{\sqrt{n}}
 \quad\text{for every }n\ge1,\quad
 d\in\mathcal{K},\quad\|d-c^{(0)}\|_{*}<\rho,\quad\mu\in\mathcal{J}.
\end{equation}

\smallskip
\noindent\emph{Step 2. Construct two Gaussian processes with different long-run standard deviations.}
By construction, $c_{h}^{(0)}=0$ for $h>H$. Put
$b=\lfloor\sqrt{n\log(en)}\rfloor$ and $t=\eta\log(eb)/b$, where
$\eta>0$ will be fixed below. Set $c_{0}^{(0)}=c_{0}^{(1)}=1$ and define
\[
 c_{h}^{(1)}=c_{h}^{(0)}+\frac{t}{b}\boldsymbol{1}_{\{1\le h\le b\}},
 \qquad h\ge1.
\]
Since $w$ is increasing,
$\|c^{(1)}-c^{(0)}\|_{*}=(t/b)\sum_{h=1}^{b}w(h)\le tw(b)=\eta$.
Take $0<\eta<\min\{\rho,1/8-\|c^{(0)}\|_{*}\}$. Then both sequences
belong to $\mathcal{K}$, and~\eqref{eq-lb-02} applies to each of them
for every $\mu\in\mathcal{J}$. As $n\to\infty$ with $\eta$ fixed, we have
$t\asymp\sqrt{\log(n)/n}$, $n^{-1/2}=o(t)$ and $nt^{2}/b=O(t)$.

For $j=0,1$, put $q_{j}=q(c^{(j)})$ and
$d_{h}^{(j)}=c_{h}^{(j)}/q_{j}$ for $h\ge0$, with $d_{h}^{(j)}=0$ for
$h<0$. Let $\mathbb{P}_{j}$ be the law of the centered sample
$X=(X_{1},\ldots,X_{n})^{\mathsf{T}}$ for the coefficients $c^{(j)}$,
and write $\mathbb{E}_{j}$ for expectation under $\mathbb{P}_{j}$.
The long-run standard deviation is $s_{j}=\sum_{h\ge0}d_{h}^{(j)}$.
For $b\ge H$,
\[
 q_{1}^{2}-q_{0}^{2}=\frac{2t}{b}\sum_{h=1}^{H}c_{h}^{(0)}+\frac{t^{2}}{b}
 =O(t/b),\qquad
 s_{1}-s_{0}=\frac{t}{q_{0}}+O(t/b)\asymp t.
\]

For $j=0,1$, write $\gamma^{(j)}=(\gamma_{h}^{(j)})_{h\in\mathbb{Z}}$,
where $\gamma_{h}^{(j)}=\operatorname{Cov}(X_{0},X_{h})$ is the autocovariance
at lag $h$ of the stationary process with coefficients $c^{(j)}$.
Let $\Sigma_{j}$ denote the covariance matrix of $X$ under $\mathbb{P}_{j}$.
The difference $c_{h}^{(1)}-c_{h}^{(0)}$ equals $t/b$ for $1\le h\le b$
and zero otherwise. Hence
\[
 \|c^{(1)}-c^{(0)}\|_{\ell^{1}}=b(t/b)=t,\qquad
 \|c^{(1)}-c^{(0)}\|_{\ell^{2}}=\sqrt{b(t/b)^{2}}=t/\sqrt{b},
\]
where $\|a\|_{\ell^{1}}=\sum_{h}|a_{h}|$ and
$\|a\|_{\ell^{2}}=(\sum_{h}|a_{h}|^{2})^{1/2}$ for $a=(a_{h})_{h}$.
Since $d_{h}^{(j)}=c_{h}^{(j)}/q_{j}$ for $h\ge0$, $q_{0},q_{1}\ge1$
and $q_{1}-q_{0}=O(t/b)$, we obtain
$\|d^{(1)}-d^{(0)}\|_{\ell^{1}}=O(t)$ and
$\|d^{(1)}-d^{(0)}\|_{\ell^{2}}=O(t/\sqrt{b})$.
For $j=0,1$, the covariance formula in the proof of \textup{(ii)} gives
$\gamma_{h}^{(j)}=\sum_{k\in\mathbb{Z}}d_{k}^{(j)}d_{k+h}^{(j)}$
for every $h\in\mathbb{Z}$, with $d_{k}^{(j)}=0$ for $k<0$.
Also, $\|d^{(j)}\|_{\ell^{1}}=q_{j}^{-1}\sum_{k\ge0}|c_{k}^{(j)}|\le9/8$
for $j=0,1$.
Young's convolution inequality therefore gives
$\|\gamma^{(1)}-\gamma^{(0)}\|_{\ell^{1}}=O(t)$ and
$\|\gamma^{(1)}-\gamma^{(0)}\|_{\ell^{2}}=O(t/\sqrt{b})$.
By stationarity, $(\Sigma_{1}-\Sigma_{0})_{rs}
=\gamma_{s-r}^{(1)}-\gamma_{s-r}^{(0)}$ for $1\le r,s\le n$.
Since $\Sigma_{1}-\Sigma_{0}$ is symmetric, its operator norm is bounded
by its largest absolute row sum. Thus
\begin{equation}\label{eq:lb-cov-op}
 \|\Sigma_{1}-\Sigma_{0}\|_{\op}
 \le\max_{1\le r\le n}\sum_{s=1}^{n}|\gamma_{s-r}^{(1)}-\gamma_{s-r}^{(0)}|
 \le\|\gamma^{(1)}-\gamma^{(0)}\|_{\ell^{1}}\le Ct.
\end{equation}
For each $|h|<n$, exactly $n-|h|$ pairs $(r,s)$ satisfy $s-r=h$.
Summing the squared entries along each diagonal gives
\begin{equation}\label{eq:lb-cov-hs}
 \|\Sigma_{1}-\Sigma_{0}\|_{\HS}^{2}
 =\sum_{|h|<n}(n-|h|)|\gamma_{h}^{(1)}-\gamma_{h}^{(0)}|^{2}
 \le n\|\gamma^{(1)}-\gamma^{(0)}\|_{\ell^{2}}^{2}\le Cnt^{2}/b.
\end{equation}
Let $\lambda_{1},\ldots,\lambda_{n}$ be the eigenvalues of
$\Sigma_{0}^{-1/2}\Sigma_{1}\Sigma_{0}^{-1/2}-I
=\Sigma_{0}^{-1/2}(\Sigma_{1}-\Sigma_{0})\Sigma_{0}^{-1/2}$.
Since the eigenvalues of $\Sigma_{0}$ are at least $(7/9)^{2}$,
we have $\|\Sigma_{0}^{-1/2}\|_{\op}\le9/7$.
Thus~\eqref{eq:lb-cov-op} gives
$\max_{i}|\lambda_{i}|\le(9/7)^{2}\|\Sigma_{1}-\Sigma_{0}\|_{\op}\le Ct$,
and~\eqref{eq:lb-cov-hs} gives
$\sum_{i=1}^{n}\lambda_{i}^{2}\le(9/7)^{4}\|\Sigma_{1}-\Sigma_{0}\|_{\HS}^{2}\le Cnt^{2}/b$.
For sufficiently large $n$, $\max_{i}|\lambda_{i}|<1/2$.
Integrating the squared Gaussian likelihood ratio in the eigenbasis gives
\begin{equation}\label{eq-lb-03}
 \chi^{2}(\mathbb{P}_{1},\mathbb{P}_{0})
 =\mathbb{E}_{0}\biggl(\frac{\mathrm{d}\mathbb{P}_{1}}
                                    {\mathrm{d}\mathbb{P}_{0}}-1\biggr)^{2}
 =\prod_{i=1}^{n}(1-\lambda_{i}^{2})^{-1/2}-1
 =O(nt^{2}/b)=O(t),
\end{equation}
where the last estimate follows by taking logarithms of the product.

Let $u=n^{-1/2}\boldsymbol{1}$, where $\boldsymbol{1}\in\mathbb{R}^{n}$
has all entries equal to one. We show that $\|\Sigma_{j}u-s_{j}^{2}u\|=o(t)$
for $j=0,1$. Summing the autocovariance formula over $h$ gives
$\sum_{h\in\mathbb{Z}}\gamma_{h}^{(j)}
=(\sum_{k\ge0}d_{k}^{(j)})^{2}=s_{j}^{2}$.
Since $(\Sigma_{j})_{rs}=\gamma_{s-r}^{(j)}$, for $1\le r\le n$ we have
\[
 \sqrt{n}\,(\Sigma_{j}u-s_{j}^{2}u)_{r}
 =\sum_{s=1}^{n}(\Sigma_{j})_{rs}-s_{j}^{2}
 =\sum_{h=1-r}^{n-r}\gamma_{h}^{(j)}-\sum_{h\in\mathbb{Z}}\gamma_{h}^{(j)}
 =-\sum_{h<1-r\,\text{ or }\,h>n-r}\gamma_{h}^{(j)}.
\]
For $j=0$, we have $\gamma_{h}^{(0)}=0$ for $|h|>H$, since
$d_{k}^{(0)}=0$ for $k<0$ or $k>H$. If $H<r\le n-H$, then
$1-r\le-H$ and $n-r\ge H$. It follows that
$(\Sigma_{0}u-s_{0}^{2}u)_{r}=0$. There are at most $2H$ other rows.
In each of them,
$\sqrt{n}\,|(\Sigma_{0}u-s_{0}^{2}u)_{r}|
\le\sum_{h\in\mathbb{Z}}|\gamma_{h}^{(0)}|=s_{0}^{2}$,
since $\gamma_{h}^{(0)}\ge0$. Using $s_{0}\le9/8$, we obtain
\[
 \|\Sigma_{0}u-s_{0}^{2}u\|\le \sqrt{2H/n}\,s_{0}^{2}\le C\sqrt{H/n}.
\]

For $b\ge H$, we have $d_{k}^{(0)}=d_{k}^{(1)}=0$ for $k<0$ or $k>b$.
Hence $\gamma_{h}^{(1)}-\gamma_{h}^{(0)}=0$ for $|h|>b$.
Subtracting the formulas for $\sqrt{n}\,(\Sigma_{j}u-s_{j}^{2}u)_{r}$
gives
\[
 \sqrt{n}\,\bigl((\Sigma_{1}-\Sigma_{0})u-(s_{1}^{2}-s_{0}^{2})u\bigr)_{r}
 =-\sum_{h<1-r\,\text{ or }\,h>n-r}
       (\gamma_{h}^{(1)}-\gamma_{h}^{(0)}).
\]
For $b<r\le n-b$, the sum is zero. In each of the other rows, its
absolute value is at most $\|\gamma^{(1)}-\gamma^{(0)}\|_{\ell^{1}}$.
There are at most $2b$ such rows, so
\[
 \|(\Sigma_{1}-\Sigma_{0})u-(s_{1}^{2}-s_{0}^{2})u\|
 \le \sqrt{2b/n}\,\|\gamma^{(1)}-\gamma^{(0)}\|_{\ell^{1}}
 \le Ct\sqrt{b/n}.
\]
The triangle inequality now gives
\[
 \begin{aligned}
 \|\Sigma_{1}u-s_{1}^{2}u\|
 &\le \|\Sigma_{0}u-s_{0}^{2}u\|
 +\|(\Sigma_{1}-\Sigma_{0})u-(s_{1}^{2}-s_{0}^{2})u\|\\
 &\le C\sqrt{H/n}+Ct\sqrt{b/n}.
 \end{aligned}
\]
Since $H$ is fixed, $n^{-1/2}=o(t)$ and $b/n\to0$, we conclude that
$\|\Sigma_{j}u-s_{j}^{2}u\|=o(t)$ for $j=0,1$.

Recall that $S_{n}=\sum_{i=1}^{n}X_{i}$ and $\bar{X}_{n}=S_{n}/n$.
Write $R=X-\bar{X}_{n}\boldsymbol{1}=(I-uu^{\mathsf{T}})X$. Since
$u^{\mathsf{T}}X=S_{n}/\sqrt{n}$, we have $X=(S_{n}/\sqrt{n})u+R$.
Fix $j\in\{0,1\}$ and let $Z$ be standard normal and independent of $X$
under $\mathbb{P}_{j}$. In an orthonormal basis with first vector $u$,
$X$ and $s_{j}Zu+R$ have the same last $n-1$ coordinates. The first
coordinate of $s_{j}Zu+R$ is $s_{j}Z$, which has variance $s_{j}^{2}$
and is independent of $R$. Thus the two covariance matrices can differ
only in the first row and column. Their first columns are the coordinates
of $\Sigma_{j}u$ and $s_{j}^{2}u$ in this basis, respectively. By symmetry,
\[
 \|\operatorname{Cov}_{j}(s_{j}Zu+R)-\Sigma_{j}\|_{\HS}^{2}
 \le 2\|\Sigma_{j}u-s_{j}^{2}u\|^{2}=o(t^{2}).
\]
Let $\mathcal{L}_{j}$ denote distribution under $\mathbb{P}_{j}$.
With $\mathcal{L}_{j}(X)$ as the reference law, the matrix in the
product formula~\eqref{eq-lb-03} is
$\Sigma_{j}^{-1/2}\{\operatorname{Cov}_{j}(s_{j}Zu+R)-\Sigma_{j}\}\Sigma_{j}^{-1/2}$.
Since $\|\Sigma_{j}^{-1/2}\|_{\op}\le9/7$, its eigenvalues have
sum of squares $o(t^{2})$. Hence~\eqref{eq-lb-03} gives
\[
 \chi^{2}\bigl(\mathcal{L}_{j}(s_{j}Zu+R),\mathcal{L}_{j}(X)\bigr)
 \le C\|\operatorname{Cov}_{j}(s_{j}Zu+R)-\Sigma_{j}\|_{\HS}^{2}
 =o(t^{2}).
\]
By Cauchy--Schwarz, the total variation distance between the laws of
$s_{j}Zu+R$ and $X$ is at most half the square root of this divergence.
The map $x\mapsto(u^{\mathsf{T}}x,(I-uu^{\mathsf{T}})x)$ sends $X$ to
$(S_{n}/\sqrt{n},R)$ and $s_{j}Zu+R$ to $(s_{j}Z,R)$.
Total variation cannot increase under this map. Since $Z$ is independent
of $R$, we obtain
\begin{equation}\label{eq-lb-04}
 d_{\mathrm{TV}}\bigl(\mathcal{L}_{j}(S_{n}/\sqrt{n},R),
             N(0,s_{j}^{2})\otimes\mathcal{L}_{j}(R)\bigr)=o(t),
 \qquad j=0,1,
\end{equation}
where $d_{\mathrm{TV}}$ denotes total variation distance.

\smallskip\noindent\emph{Step 3. Average over the mean parameter $\mu$.}
Let $U$ be uniform on $\mathcal{J}$ and independent of $(X,Z)$ under both
$\mathbb{P}_{0}$ and $\mathbb{P}_{1}$. Averaging~\eqref{eq-lb-02} over
$\mu\in\mathcal{J}$ gives, for $j=0,1$ and $x\in\mathbb{R}$,
\[
 \bigl|\mathbb{P}_{j}\{S_{n}/\sqrt{n}\le x \widetilde{D}_{n}(R+(U+\bar{X}_{n})\boldsymbol{1})\}
           -\Phi(x)\bigr|\le m/\sqrt{n},
\]
since $\widetilde{D}_{n}$ is positive and
$X+U\boldsymbol{1}=R+(U+\bar{X}_{n})\boldsymbol{1}$.
Put $D_{R,U}=\widetilde{D}_{n}(R+U\boldsymbol{1})$. Given $(S_{n},R)$,
$U+\bar{X}_{n}$ and $U$ are uniform on $\mathcal{J}+\bar{X}_{n}$
and $\mathcal{J}$, respectively. Their total variation distance is
$\min\{1,|\bar{X}_{n}|/|\mathcal{J}|\}$. Applying this bound to the set
of $v$ satisfying $S_{n}/\sqrt{n}\le x\widetilde{D}_{n}(R+v\boldsymbol{1})$
and taking expectations gives
\[
 \bigl|\mathbb{P}_{j}\{S_{n}/\sqrt{n}\le xD_{R,U}\}-\Phi(x)\bigr|
 \le \frac{m}{\sqrt{n}}+\frac{\mathbb{E}_{j}|\bar{X}_{n}|}{|\mathcal{J}|}
 =O(n^{-1/2}),
\]
since $\mathbb{E}_{j}|\bar{X}_{n}|\le(\mathbb{E}_{j}S_{n}^{2})^{1/2}/n$
and $\mathbb{E}_{j}S_{n}^{2}/n=u^{\mathsf{T}}\Sigma_{j}u\le (9/8)^{2}$.

For fixed $\mu\in\mathcal{J}$, we compare the probabilities that
$(S_{n}/\sqrt{n},R)$ and $(s_{j}Z,R)$ belong to the same set
$\{(w,r):w\le x\widetilde{D}_{n}(r+\mu\boldsymbol{1})\}$.
Their absolute difference is therefore bounded by the total variation
distance between the two joint laws. Since $Z$ is independent of $R$,
we obtain from~\eqref{eq-lb-04}
\[
 \begin{aligned}
 &\bigl|\mathbb{P}_{j}\{S_{n}/\sqrt{n}\le x\widetilde{D}_{n}(R+\mu\boldsymbol{1})\}
      -\mathbb{P}_{j}\{s_{j}Z\le x\widetilde{D}_{n}(R+\mu\boldsymbol{1})\}\bigr|\\
 &\qquad\le d_{\mathrm{TV}}\bigl(\mathcal{L}_{j}(S_{n}/\sqrt{n},R),
             \mathcal{L}_{j}(s_{j}Z,R)\bigr)\\
 &\qquad= d_{\mathrm{TV}}\bigl(\mathcal{L}_{j}(S_{n}/\sqrt{n},R),
             N(0,s_{j}^{2})\otimes\mathcal{L}_{j}(R)\bigr)=o(t).
 \end{aligned}
\]
The bound is the same for every $\mu\in\mathcal{J}$. Since $U$ is uniform
on $\mathcal{J}$ and independent of $(X,Z)$, averaging over $\mu$ gives
$|\mathbb{P}_{j}\{S_{n}/\sqrt{n}\le xD_{R,U}\}-\mathbb{P}_{j}\{s_{j}Z\le xD_{R,U}\}|=o(t)$.
Finally, $Z$ is independent of $(R,U)$, so
$\mathbb{P}_{j}(s_{j}Z\le xD_{R,U}\mid R,U)=\Phi(xD_{R,U}/s_{j})$.
Taking expectations and using $n^{-1/2}=o(t)$ gives
\begin{equation}\label{eq-lb-05}
 \bigl|\mathbb{E}_{j}\Phi(xD_{R,U}/s_{j})-\Phi(x)\bigr|=o(t),
 \qquad j=0,1,\quad x=1,2.
\end{equation}

\smallskip\noindent\emph{Step 4. Derive the contradiction.}
We first bound the variance of $\Phi(D_{R,U}/s_{0})$.
Put $W=\Phi(D_{R,U}/s_{0})$, $w_{*}=\Phi(1)$ and
$G(w)=\Phi(2\Phi^{-1}(w))$ for $1/2\le w<1$, with $G(1)=1$.
By~\eqref{eq-lb-05} with $j=0$, first at $x=1$ and then at $x=2$, we obtain
\begin{equation}\label{eq:lb-moments}
 \mathbb{E}_{0}W=w_{*}+o(t),\qquad
 \mathbb{E}_{0}G(W)=G(w_{*})+o(t).
\end{equation}
Since $G'(w)=2\exp\{-3(\Phi^{-1}(w))^{2}/2\}$ is strictly decreasing
on $(1/2,1)$ and $G''(w_{*})<0$, there exists a constant $c_{G}>0$ such that
\begin{equation}\label{eq:lb-tangent-bound}
 G(w_{*})+G'(w_{*})(w-w_{*})-G(w)\ge c_{G}(w-w_{*})^{2},
 \qquad 1/2\le w\le1.
\end{equation}
By Taylor's formula,
\[
 \lim_{w\to w_{*}}
 \frac{G(w_{*})+G'(w_{*})(w-w_{*})-G(w)}{(w-w_{*})^{2}}
 =-\tfrac12 G''(w_{*})>0.
\]
Since $G$ is strictly concave, the ratio is positive for $w\ne w_{*}$.
Extending the ratio at $w_{*}$ by its limit gives a positive continuous
function on $[1/2,1]$, whose minimum can be taken as $c_{G}$.

Substituting $w=W$ in~\eqref{eq:lb-tangent-bound} and taking expectations
under $\mathbb{P}_{0}$ gives
\[
 0\le c_{G}\mathbb{E}_{0}(W-w_{*})^{2}
 \le G(w_{*})-\mathbb{E}_{0}G(W)
     +G'(w_{*})(\mathbb{E}_{0}W-w_{*})=o(t),
\]
where the last equality follows from~\eqref{eq:lb-moments}.

Under $\mathbb{P}_{j}$, the centered sample $X$ has distribution
$N(0,\Sigma_{j})$ for $j=0,1$. Dividing the density of $N(0,\Sigma_{1})$
at $X$ by the density of $N(0,\Sigma_{0})$ at $X$ gives the likelihood ratio
\[
 \Lambda(X)=\frac{\mathrm{d}\mathbb{P}_{1}}{\mathrm{d}\mathbb{P}_{0}}(X)
 =\sqrt{\frac{\det\Sigma_{0}}{\det\Sigma_{1}}}\,
   \exp\bigl\{\tfrac12 X^{\mathsf{T}}(\Sigma_{0}^{-1}-\Sigma_{1}^{-1})X\bigr\}.
\]
The likelihood ratio for $(X,U)$ also equals $\Lambda(X)$ because $U$ is
independent of $X$ and has the same law under both measures.
Thus $\mathbb{E}_{1}W=\mathbb{E}_{0}[\Lambda(X)W]$ and $\mathbb{E}_{0}\Lambda(X)=1$.
Applying Cauchy--Schwarz with $\mathbb{E}_{0}(\Lambda(X)-1)^{2}=O(t)$
from~\eqref{eq-lb-03} and $\mathbb{E}_{0}(W-w_{*})^{2}=o(t)$, we obtain
\begin{equation}\label{eq:lb-mean-change}
 \begin{aligned}
 |\mathbb{E}_{1}W-\mathbb{E}_{0}W|
 &=\bigl|\mathbb{E}_{0}[(\Lambda(X)-1)(W-w_{*})]\bigr|\\
 &\le \bigl\{\mathbb{E}_{0}(\Lambda(X)-1)^{2}\,
             \mathbb{E}_{0}(W-w_{*})^{2}\bigr\}^{1/2}=o(t).
 \end{aligned}
\end{equation}
For every fixed $\varepsilon>0$, Markov's inequality gives
\[
 \mathbb{P}_{0}(|W-w_{*}|\ge\varepsilon)
 \le \varepsilon^{-2}\mathbb{E}_{0}(W-w_{*})^{2}\longrightarrow0,
\]
since $\mathbb{E}_{0}(W-w_{*})^{2}=o(t)$ and $t\to0$. Hence $W$ converges
to $w_{*}=\Phi(1)$ in $\mathbb{P}_{0}$-probability. By continuity of
$\Phi^{-1}$ at $w_{*}$, $D_{R,U}/s_{0}=\Phi^{-1}(W)$ converges to
$\Phi^{-1}(w_{*})=1$ in $\mathbb{P}_{0}$-probability. Thus
$\mathbb{P}_{0}(1/2\le D_{R,U}/s_{0}\le2)\to1$.
Using the likelihood ratio $\Lambda(X)$ for $(X,U)$ and the Cauchy--Schwarz inequality, we obtain
\[
 \begin{aligned}
 &\bigl|\mathbb{P}_{1}(1/2\le D_{R,U}/s_{0}\le2)
        -\mathbb{P}_{0}(1/2\le D_{R,U}/s_{0}\le2)\bigr|\\
 &\quad=\bigl|\mathbb{E}_{0}[(\Lambda(X)-1)\boldsymbol{1}_{\{1/2\le D_{R,U}/s_{0}\le2\}}]\bigr|\\
 &\quad\le\bigl\{\mathbb{E}_{0}(\Lambda(X)-1)^{2}\bigr\}^{1/2}
       \mathbb{P}_{0}(1/2\le D_{R,U}/s_{0}\le2)^{1/2}.
 \end{aligned}
\]
By~\eqref{eq-lb-03}, $\mathbb{E}_{0}(\Lambda(X)-1)^{2}=O(t)$, so the two
probabilities differ by at most $O(\sqrt{t})$. Hence
$\mathbb{P}_{1}(1/2\le D_{R,U}/s_{0}\le2)\to1$ as well.

Since $s_{1}-s_{0}\asymp t$, $t\to0$ and $1\le s_{0}\le 9/8$, we have
$0<s_{0}<s_{1}\le2$ for all sufficiently large $n$.
On $\{1/2\le D_{R,U}/s_{0}\le2\}$, the interval from $D_{R,U}/s_{1}$
to $D_{R,U}/s_{0}$ lies in $[0,2]$ and has length
$(D_{R,U}/s_{0})(s_{1}-s_{0})/s_{1}\ge(s_{1}-s_{0})/4$.
Since $\Phi'\ge\Phi'(2)$ on $[0,2]$ and $\Phi'\ge0$ everywhere, we obtain
\[
 \Phi(D_{R,U}/s_{0})-\Phi(D_{R,U}/s_{1})
 =\int_{D_{R,U}/s_{1}}^{D_{R,U}/s_{0}}\Phi'(v)\,\mathrm{d}v
 \ge \frac{\Phi'(2)}{4}(s_{1}-s_{0})
       \boldsymbol{1}_{\{1/2\le D_{R,U}/s_{0}\le2\}}.
\]
Taking expectations under $\mathbb{P}_{1}$ and using
$\mathbb{P}_{1}(1/2\le D_{R,U}/s_{0}\le2)\ge1/2$ for all sufficiently
large $n$, we obtain
\[
 \begin{aligned}
 \frac{\Phi'(2)}{8}(s_{1}-s_{0})
 &\le \mathbb{E}_{1}[\Phi(D_{R,U}/s_{0})-\Phi(D_{R,U}/s_{1})]\\
 &\le |\mathbb{E}_{1}W-\mathbb{E}_{0}W|+|\mathbb{E}_{0}W-w_{*}|
          +|\mathbb{E}_{1}\Phi(D_{R,U}/s_{1})-w_{*}|=o(t),
 \end{aligned}
\]
where the last equality follows from~\eqref{eq:lb-mean-change}, \eqref{eq:lb-moments}
and the case $j=x=1$ of~\eqref{eq-lb-05}.
Since $\Phi'(2)>0$, this contradicts $s_{1}-s_{0}\asymp t$.
Hence there exists a fixed pair $(c,\mu)\in\mathcal{K}\times[-1,1]$ for which
$\limsup_{n\to\infty}\sqrt{n}\,\widetilde{r}_{n}(c,\mu)=\infty$.
For this pair, $r_{n}(c,\mu)\ge\widetilde{r}_{n}(c,\mu)/3$ for every $n$,
so~\eqref{eq-lb-01} holds for the original statistic $T_{n}(\mu)$.
If each $D_{n}$ is translation invariant,
then $D_{n}(X+\mu\boldsymbol{1})=D_{n}(X)$ for every $\mu$, so we may
take $\mu=0$.
\end{proof}

\section{Proofs of Propositions \ref{prop-01}, \ref{prop:random-concentration} and \ref{prop:linearized-normal}}
In this section, we prove the three propositions used in Section~\ref{sec:outline}
to establish Theorem~\ref{thm-main}.

\subsection{Proof of Proposition \ref{prop-01}}
{\ifdefined\showkeyslabelformat\renewcommand{\showkeyslabelformat}[1]{}\fi
 \label{sec:proof-prepared}}
Throughout this subsection, $b=\lfloor\sqrt{n}\rfloor$ and
$\sigma=1$. For $h\in\mathbb{Z}$, put
$\delta_{h}=\sup_{i\in\mathbb{Z}}\|X_{i}-X_{i}^{(i-h)}\|_{3}$.
For $r\in\{1,2,4,\ldots,m\}$, define
\[
 \delta_{[r]}=\sum_{\lfloor r/2\rfloor\le |h|<r}\delta_{h}.
\]
In particular, $\delta_{[1]}=\delta_{0}$.

We first give upper bounds for the \(L^{3}\) norms of \(\sum_{i=1}^{n}a_{i}X_{i}\), \(\sum_{i=1}^{n}a_{i}(X_{i}-X_{i,s})\), and \(X_{i,[r]}\).

\begin{lemma}\label{lem:lin}
Suppose that \ref{assumption2} holds. For any real numbers
$a_{1},\ldots,a_{n}$ and any integer $s\ge1$, we have
\begin{equation}\label{eq-ac-01}
\begin{aligned}
 \Bigl\|\sum_{i=1}^{n}a_{i}X_{i}\Bigr\|_{3}
 &\le CM_{0}\Bigl(\sum_{i=1}^{n}a_{i}^{2}\Bigr)^{1/2},\qquad
 \Bigl\|\sum_{i=1}^{n}a_{i}(X_{i}-X_{i,s})\Bigr\|_{3}
 \le \frac{CM_{0}}{s}\Bigl(\sum_{i=1}^{n}a_{i}^{2}\Bigr)^{1/2}.
\end{aligned}
\end{equation}
Moreover, for every $r\in\{1,2,4,\ldots,m\}$, we have 
\begin{equation}\label{eq-ac-01a}
\sup_{i}\|X_{i,[r]}\|_{3}\le \delta_{[r]},\quad  \text{and} \quad
\sum_{r\in\{1,2,4,\ldots,m\}}r \delta_{[r]}\le2M_{0}.
\end{equation}
\end{lemma}

\begin{proof}
We first prove the second inequality of \eqref{eq-ac-01}. Fix an integer
$s\ge1$. For any integer $N>s$, by the triangle inequality, we have
\begin{equation}\label{eq-wa-01}
 \Big\|\sum_{i=1}^{n}a_{i}(X_{i,N}-X_{i,s})\Big\|_{3}
 =\Big\|\sum_{h=s}^{N-1}\sum_{i=1}^{n}a_{i}(X_{i,h+1}-X_{i,h})\Big\|_{3}\leq \sum_{h=s}^{N-1}\Big\|\sum_{i=1}^{n}a_{i}(X_{i,h+1}-X_{i,h})\Big\|_{3}.
\end{equation}
For $u\leq v$, define $\mathscr{F}_{u,v}=\sigma(\varepsilon_{k}:u\leq k\leq v)$, where $u$ and $v$ may be $-\infty$ and $\infty$, respectively.  Put
$X_{i,h}^{+}=\mathbb{E}(X_{i}\mid\mathscr{F}_{i-h+1,i+h})$ and write
\begin{align}\label{eq-wa-02}
 \sum_{i=1}^{n}a_{i}(X_{i,h+1}-X_{i,h})
 =\sum_{i=1}^{n}a_{i}(X_{i,h}^{+}-X_{i,h})+\sum_{i=1}^{n}a_{i}(X_{i,h+1}-X_{i,h}^{+}).
\end{align}
For the first term on the right-hand side of \eqref{eq-wa-02},  note that  $X_{i,h}^{+}-X_{i,h}$ is measurable with respect to
$\mathscr{F}_{-\infty,i+h}$. Moreover, 
by the independence of $\mathscr{F}_{-\infty,i-h}$ and
$\mathscr{F}_{i-h+1,i+h}$ and the tower property, we have
\[
\mathbb{E}(X_{i,h}^{+}\mid\mathscr{F}_{-\infty,i+h-1})
=\mathbb{E}(X_{i,h}^{+}\mid\mathscr{F}_{i-h+1,i+h-1})=X_{i,h}.
\]
Thus, $\{a_{i}(X_{i,h}^{+}-X_{i,h})\}_{i=1}^{n}$ is a martingale
difference sequence with respect to the filtration
$\{\mathscr{F}_{-\infty,i+h}\}_{i=0}^{n}$.  Similarly, $\{a_{i}(X_{i,h+1}-X_{i,h}^{+})\}_{i=1}^{n}$ is a
reverse martingale difference sequence with respect to the decreasing
filtration $\{\mathscr{F}_{i-h,\infty}\}_{i=1}^{n+1}$.  It follows from the definitions of $X_{i,h}$, $X_{i,h}^{+}$ and  $\delta_{h}$ that 
\begin{equation}\label{eq-wa-03}
\begin{aligned}
 \|X_{i,h}^{+}-X_{i,h}\|_{3}
 &=\bigl\|\mathbb{E}(X_{i}-X_{i}^{(i+h)}\mid\mathscr{F}_{i-h+1,i+h})\bigr\|_{3}
 \le\|X_{i}-X_{i}^{(i+h)}\|_{3}\le\delta_{-h},\\
 \|X_{i,h+1}-X_{i,h}^{+}\|_{3}
 &=\bigl\|\mathbb{E}(X_{i}-X_{i}^{(i-h)}\mid\mathscr{F}_{i-h,i+h})\bigr\|_{3}
 \le\|X_{i}-X_{i}^{(i-h)}\|_{3}\le\delta_{h}.
\end{aligned}
\end{equation}
Note that for martingale differences $D_{1},\ldots,D_{n}$, the
Burkholder--Davis--Gundy inequality
(see \cite[Theorem 2.10]{HallHeyde1980}) and the triangle inequality in
$L^{3/2}$ give
\begin{equation}\label{eq-wa-04}
 \Bigl\|\sum_{i=1}^{n}D_{i}\Bigr\|_{3}
 \le C\Bigl\|\sum_{i=1}^{n}D_{i}^{2}\Bigr\|_{3/2}^{1/2}
 \le C\Bigl(\sum_{i=1}^{n}\|D_{i}\|_{3}^{2}\Bigr)^{1/2}.
\end{equation}
Applying \eqref{eq-wa-04} to $\{a_{i}(X_{i,h}^{+}-X_{i,h})\}_{i=1}^{n}$
and $\{a_{i}(X_{i,h+1}-X_{i,h}^{+})\}_{i=1}^{n}$, respectively,
and then using \eqref{eq-wa-03}, we obtain
\begin{align}\label{eq-wa-05}
\begin{aligned}
	\biggl\|\sum_{i=1}^{n}a_{i}(X_{i,h+1}-X_{i,h})\biggr\|_{3}
	&\le \biggl\|\sum_{i=1}^{n}a_{i}(X_{i,h}^{+}-X_{i,h})\biggr\|_{3}
	+\biggl\|\sum_{i=1}^{n}a_{i}(X_{i,h+1}-X_{i,h}^{+})\biggr\|_{3}\\
	&\le C\biggl(\sum_{i=1}^{n}a_{i}^{2}\delta_{-h}^{2}\biggr)^{1/2}
	+C\biggl(\sum_{i=1}^{n}a_{i}^{2}\delta_{h}^{2}\biggr)^{1/2}\\
	&= C\biggl(\sum_{i=1}^{n}a_{i}^{2}\biggr)^{1/2}(\delta_{-h}+\delta_{h}).
\end{aligned}
\end{align}
Substituting \eqref{eq-wa-05} into \eqref{eq-wa-01}, we have
\begin{align}
	 \Big\|\sum_{i=1}^{n}a_{i}(X_{i,N}-X_{i,s})\Big\|_{3}\leq C\Bigl(\sum_{i=1}^{n}a_{i}^{2}\Bigr)^{1/2}
	 \sum_{h=s}^{N-1}(\delta_{-h}+\delta_{h})
\end{align}
For each fixed $i$, the $\sigma$-fields
$\mathscr{F}_{i-N+1,i+N-1}$ increase to $\mathscr{F}_{-\infty,\infty}$
as $N\to\infty$. Since $X_{i}$ is $\mathscr{F}_{-\infty,\infty}$-measurable
and belongs to $L^{3}$, by the martingale convergence theorem
(see, e.g., \citep[Theorem~5.5]{varadhan2001}), we have
$\|X_{i,N}-X_{i}\|_{3}\to0$.
Consequently, 
\begin{align}\label{eq-wa-06}
	\begin{aligned}
 \Bigl\|\sum_{i=1}^{n}a_{i}(X_{i}-X_{i,s})\Bigr\|_{3}
&\le C\Bigl(\sum_{i=1}^{n}a_{i}^{2}\Bigr)^{1/2}
\sum_{h=s}^{\infty}(\delta_{-h}+\delta_{h})\leq C\Bigl(\sum_{i=1}^{n}a_{i}^{2}\Bigr)^{1/2}
\sum_{|h|\geq s}\delta_{h}\\
&\leq  \frac{C}{s}\Bigl(\sum_{i=1}^{n}a_{i}^{2}\Bigr)^{1/2}\sum_{|h|\geq s}|h|\delta_{h}\leq \frac{CM_{0}}{s}\Bigl(\sum_{i=1}^{n}a_{i}^{2}\Bigr)^{1/2},
	\end{aligned}
\end{align}
where the last inequality follows from  \eqref{eq-aa-03}. This proves the second inequality of \eqref{eq-ac-01}.

To obtain the first inequality in \eqref{eq-ac-01}, write
$X_{i}=X_{i,1}+(X_{i}-X_{i,1})$, where
$X_{i,1}=\mathbb{E}(X_{i}\mid\varepsilon_{i})$. Since $X_{i}^{(i)}$
is independent of $\varepsilon_{i}$ with $\mathbb{E}X_{i}^{(i)}=0$, we have
\[
 \|X_{i,1}\|_{3}
 =\bigl\|\mathbb{E}(X_{i}-X_{i}^{(i)}\mid\varepsilon_{i})\bigr\|_{3}
 \le \|X_{i}-X_{i}^{(i)}\|_{3}\le\delta_{0}.
\]
Since $a_{1}X_{1,1},\ldots,a_{n}X_{n,1}$ are independent and centered,
applying  \eqref{eq-wa-04} with $D_{i}=a_{i}X_{i,1}$ and using  the second inequality
of \eqref{eq-ac-01} with $s=1$, we have
\[
\begin{aligned}
 \biggl\|\sum_{i=1}^{n}a_{i}X_{i}\biggr\|_{3}
 &\le \biggl\|\sum_{i=1}^{n}a_{i}X_{i,1}\biggr\|_{3}
      +\biggl\|\sum_{i=1}^{n}a_{i}(X_{i}-X_{i,1})\biggr\|_{3}\\
 &\le C\biggl(\sum_{i=1}^{n}a_{i}^{2}\biggr)^{1/2}
       \biggl(\delta_{0}+\sum_{|h|\ge1}\delta_{h}\biggr)
 \le CM_{0}\Bigl(\sum_{i=1}^{n}a_{i}^{2}\Bigr)^{1/2},
\end{aligned}
\]
where the last inequality follows from \eqref{eq-aa-03}.

Now, we prove  \eqref{eq-ac-01a}.
Since $X_{i,[1]}=X_{i,1}$, we have
$\|X_{i,[1]}\|_{3}\le\delta_{0}=\delta_{[1]}$.
For $r\in\{2,4,\ldots,m\}$, by the definitions of $X_{i,[r]}$ and \eqref{eq-wa-03}, we have
\[
 \|X_{i,[r]}\|_{3}
 \le\sum_{h=r/2}^{r-1}
      \bigl(\|X_{i,h}^{+}-X_{i,h}\|_{3}
           +\|X_{i,h+1}-X_{i,h}^{+}\|_{3}\bigr)
 \le\sum_{r/2\le |h|<r}\delta_{h}=\delta_{[r]}.
\]
Finally, by \eqref{eq-aa-03}, we have
\[
 \sum_{r\in\{1,2,4,\ldots,m\}}r\delta_{[r]}
 \le \delta_{0}+2\sum_{1\le |h|<m}|h|\delta_{h}\le2M_{0}.
\]
This completes the proof.
\end{proof}

We next bound the probability that the Bartlett denominator $\widehat{v}_{n,b}$ falls below a fixed positive constant.

\begin{lemma}\label{lem:den}
Under Assumption~\ref{ass:main}, there exists a constant $c_{0}>0$ such
that, for all sufficiently large $n$, we have
\begin{equation}\label{eq-ac-05}
 \mathbb{P}(\widehat{v}_{n,b}<c_{0})\le Cn^{-1/2}.
\end{equation}
\end{lemma}

\begin{proof}
	For $U=(U_{1},\ldots,U_{n})$, put
	$\bar{U}=n^{-1}\sum_{i=1}^{n}U_{i}$. By the definition of $V(U)^{2}$, we have 
	\begin{align}\label{eq-wb-01}
		\begin{aligned}
			V(U)^{2}
			&=\frac{1}{n}(\Pi U)^{\mathsf T}K(\Pi U)\\
			&=\frac{1}{n}\sum_{i=1}^{n}\sum_{j=1}^{n}
			\Bigl(1-\frac{|i-j|}{b}\Bigr)_{+}
			(U_{i}-\bar U)(U_{j}-\bar U)\\
			&=\frac{1}{nb}\sum_{i=1}^{n}\sum_{j=1}^{n}
			(b-|i-j|)_{+}(U_{i}-\bar U)(U_{j}-\bar U).
		\end{aligned}
	\end{align}
For $1\le t\le n+b-1$, let $\mathcal{I}_{t}=[t-b+1,t]\cap\{1,\ldots,n\}$.
For $1\le i,j\le n$, we have $i,j\in\mathcal{I}_{t}$ if and only if
$\max(i,j)\le t\le\min(i,j)+b-1$. Hence, 
\begin{align}\label{eq-wb-02}
	 \sum_{t=1}^{n+b-1}
	\boldsymbol{1}_{\{i\in\mathcal{I}_{t}\}}
	\boldsymbol{1}_{\{j\in\mathcal{I}_{t}\}}
	=(b-|i-j|)_{+}.
\end{align}
Substituting \eqref{eq-wb-02} into \eqref{eq-wb-01}, we obtain
\begin{equation}\label{eq-wb-03}
 V(U)^{2}=\frac{1}{nb}\sum_{t=1}^{n+b-1}
          \Bigl(\sum_{i\in \mathcal{I}_{t}}(U_{i}-\bar{U})\Bigr)^{2}.
\end{equation}
For $b\le t\le n$, put $B_{t}=\sum_{i=t-b+1}^{t}X_{i}$ and
$H=(n\sqrt{b})^{-1}\sum_{t=b}^{n}|B_{t}|$.
By  \eqref{eq-wb-03} and using
the Cauchy--Schwarz inequality with $n-b+1\le n$, we have
\begin{equation}\label{eq-wb-04}
\begin{aligned}
 \widehat{v}_{n,b}=V(X)
 &\ge \Bigl(\frac{1}{nb}\sum_{t=b}^{n}(B_{t}-b\bar{X}_{n})^{2}\Bigr)^{1/2}\\
 &\ge \frac{1}{n\sqrt{b}}\sum_{t=b}^{n}|B_{t}-b\bar{X}_{n}|
 \ge H-\sqrt{b}\,|\bar{X}_{n}|.
\end{aligned}
\end{equation}

We first give a lower bound for $\mathbb{E}H$. Since $\sigma=1$ and
$\mathbb{E}B_{t}=0$, \eqref{eq-aa-04} gives
$\mathbb{E}B_{t}^{2}\ge b-C_{0}\ge b/2$ for all sufficiently large $n$.
Applying Lemma~\ref{lem:lin} with
$a_{i}=\boldsymbol{1}_{\{t-b+1\le i\le t\}}$, we obtain
$\|B_{t}\|_{3}\le CM_{0}\sqrt{b}$.  By the Cauchy--Schwarz inequality, there exists a constant $c_{1}>0$,
independent of $n$ and $t$, such that for all sufficiently large $n$
and all $b\le t\le n$, 
\[
\mathbb{E}|B_{t}|
\ge \frac{(\mathbb{E}B_{t}^{2})^{2}}{\mathbb{E}|B_{t}|^{3}}
\ge \frac{(b/2)^{2}}{(CM_{0}\sqrt{b})^{3}}
\ge c_{1}\sqrt{b}.
\]
Since $n-b+1\ge n/2$, we have $\mathbb{E}H\ge c_{1}/2$.
Taking $c_{0}=c_{1}/6$, we have $\mathbb{E}H\ge c_{1}/2=3c_{0}$.

We next bound $\operatorname{Var}(H)$. For $k\in\mathbb{Z}$, let
$H^{(k)}$ be obtained from $H$ by replacing $\varepsilon_{k}$ with
$\varepsilon_{k}'$. By the triangle inequality and the definition of
$\delta_{i-k}$, we have
\begin{align}\label{eq-wb-05}
\begin{aligned}
	\|H-H^{(k)}\|_{2}
	&\le \frac{1}{n\sqrt{b}}\sum_{t=b}^{n}\sum_{i=t-b+1}^{t}
	\|X_{i}-X_{i}^{(k)}\|_{2}\\
	&=\frac{1}{n\sqrt{b}}\sum_{i=1}^{n}
	\|X_{i}-X_{i}^{(k)}\|_{2}
	\sum_{t=b}^{n}\boldsymbol{1}_{\{i\le t\le i+b-1\}}\\
	&\le \frac{b}{n\sqrt{b}}\sum_{i=1}^{n}
	\|X_{i}-X_{i}^{(k)}\|_{2}\\
	&\le \frac{\sqrt{b}}{n}\sum_{i=1}^{n}\delta_{i-k}.
\end{aligned}
\end{align}
With $\mathscr{F}_{k}$ and $P_{k}$ as in the proof of
Corollary~\ref{cor:stationary}, we have
$\mathbb{E}(H^{(k)}\mid\mathscr{F}_{k})
=\mathbb{E}(H\mid\mathscr{F}_{k-1})$ because $\varepsilon_{k}'$ is an
independent copy of $\varepsilon_{k}$. Thus
$P_{k}H=\mathbb{E}(H-H^{(k)}\mid\mathscr{F}_{k})$.
Since $H\in L^{2}$ is measurable with respect to
$\sigma(\varepsilon_{j}:j\in\mathbb{Z})$, taking $U=V=H$ in~\eqref{eq:orth} gives
\begin{equation}\label{eq-wb-06}
 \operatorname{Var}(H)
 =\sum_{k\in\mathbb{Z}}\|P_{k}H\|_{2}^{2}
 =\sum_{k\in\mathbb{Z}}\|\mathbb{E}(H-H^{(k)}\mid\mathscr{F}_{k})\|_{2}^{2}.
\end{equation}
Applying conditional Jensen's inequality in \eqref{eq-wb-06}
and using \eqref{eq-wb-05}, we obtain
\begin{align}\label{eq-wb-07}
\begin{aligned}
 \operatorname{Var}(H)
 &=\sum_{k\in\mathbb{Z}}
   \|\mathbb{E}(H-H^{(k)}\mid\mathscr{F}_{k})\|_{2}^{2}
 \le\sum_{k\in\mathbb{Z}}\|H-H^{(k)}\|_{2}^{2}\\
 &\le \frac{b}{n^{2}}\sum_{k\in\mathbb{Z}}
                 \biggl(\sum_{i=1}^{n}\delta_{i-k}\biggr)^{2}
 \le \frac{b}{n}\biggl(\sum_{h\in\mathbb{Z}}\delta_{h}\biggr)^{2}
 \le \frac{Cb}{n},
\end{aligned}
\end{align}
where we used $\sum_{i=1}^{n}\delta_{i-k}\le\sum_{h\in\mathbb{Z}}\delta_{h}$
and $\sum_{k\in\mathbb{Z}}\sum_{i=1}^{n}\delta_{i-k}
=n\sum_{h\in\mathbb{Z}}\delta_{h}$.

Finally, taking $a_{i}=1/n$ in \eqref{eq-ac-01}, we have
$\|\bar{X}_{n}\|_{2}\le\|\bar{X}_{n}\|_{3}\le C/\sqrt{n}$.
By \eqref{eq-wb-04}, \eqref{eq-wb-07}, $\mathbb{E}H\ge 3c_{0}$ and Chebyshev's
inequality, we obtain
\[
\begin{aligned}
 \mathbb{P}(\widehat{v}_{n,b}<c_{0})
 &\le \mathbb{P}(H<2c_{0})
     +\mathbb{P}(\sqrt{b}\,|\bar{X}_{n}|>c_{0})\\
 &\le \frac{\operatorname{Var}(H)+b\,\mathbb{E}|\bar{X}_{n}|^{2}}{c_{0}^{2}}
 \le \frac{Cb}{n}\le Cn^{-1/2},
\end{aligned}
\]
where the last inequality follows from $b=\lfloor\sqrt{n}\rfloor$.
\end{proof}

Now, we are ready to prove  Proposition~\ref{prop-01}.
\begin{proof}[Proof of Proposition~\ref{prop-01}]
For convenience, we write $X_{\cdot,m}=(X_{1,m},\ldots,X_{n,m})$ and
$\widetilde{X}=(\widetilde{X}_{1},\ldots,\widetilde{X}_{n})$.
We first prove that $v_{n}\ge 1/2$. Applying Lemma~\ref{lem:lin} with
$a_{i}=n^{-1/2}$ and $s=m$, we have
\begin{equation}\label{eq-wc-01}
 \|W(X)-W(X_{\cdot,m})\|_{3}
 =\biggl\|n^{-1/2}\sum_{i=1}^{n}(X_{i}-X_{i,m})\biggr\|_{3}
 \le \frac{CM_{0}}{m}.
\end{equation}
To bound $\|W(X_{\cdot,m})-W(\widetilde{X})\|_{2}$, put
$U_{i,r}=X_{i,[r]}-\widetilde{X}_{i,[r]}$ for $1\le i\le n$ and
$r\in\{1,2,4,\ldots,m\}$. Since $\mathbb{E}X_{i,[r]}=0$, we have
$\mathbb{E}U_{i,r}=0$ and
\begin{align}\label{eq-nn-01}
	\begin{aligned}
 \mathbb{E}U_{i,r}^{2}
 &=\operatorname{Var}\bigl(X_{i,[r]}-\psi_{\tau_{r}}(X_{i,[r]})\bigr)\\
 &\le \mathbb{E}\bigl[|X_{i,[r]}|^{2}
                     \boldsymbol{1}_{\{|X_{i,[r]}|>\tau_{r}\}}\bigr]
 \le \frac{\mathbb{E}|X_{i,[r]}|^{3}}{\tau_{r}}
 \le \frac{\delta_{[r]}^{3}}{\tau_{r}},
\end{aligned}
\end{align}
where the last inequality follows from Lemma~\ref{lem:lin}.
For fixed $r$, $U_{i,r}$ is a function of
$\{\varepsilon_{k}:k\in\mathcal{I}_{i,r}\}$, where we recall that  $\mathcal{I}_{i,r}
 =[i-r+1,i+r-1]\cap\mathbb{Z}$. The sets $\mathcal{I}_{i,r}$
and $\mathcal{I}_{j,r}$ are disjoint if $|i-j|\ge 2r-1$, in which case
$\mathbb{E}(U_{i,r}U_{j,r})=0$ by independence. For each $i$ there are
at most $4r-3$ integers $j$ satisfying $i-2r+2\le j\le i+2r-2$.
Hence, by \eqref{eq-nn-01} and  the Cauchy--Schwarz inequality, we have
\[
 \biggl\|\frac{1}{\sqrt{n}}\sum_{i=1}^{n}U_{i,r}\biggr\|_{2}^{2}
 =\frac{1}{n}\sum_{i=1}^{n}
   \sum_{\substack{1\le j\le n\\ |j-i|\le 2r-2}}\mathbb{E}(U_{i,r}U_{j,r})
 \le \frac{4r\delta_{[r]}^{3}}{\tau_{r}}.
\]
Since $\tau_{r}=\sqrt{n}/r$, the triangle inequality gives
\begin{align}\label{eq-nn-02}
\begin{aligned}
 \|W(X_{\cdot,m})-W(\widetilde{X})\|_{2}
 &\le \sum_{r\in\{1,2,4,\ldots,m\}}
          \biggl\|\frac{1}{\sqrt{n}}\sum_{i=1}^{n}U_{i,r}\biggr\|_{2}\\
 &\le 2n^{-1/4}\sum_{r\in\{1,2,4,\ldots,m\}}r\delta_{[r]}^{3/2}
 \le 2n^{-1/4}
       \biggl(\sum_{r\in\{1,2,4,\ldots,m\}}r\delta_{[r]}\biggr)^{3/2}\\
& \le Cn^{-1/4},
\end{aligned}
\end{align}
where the last inequality follows from \eqref{eq-ac-01a}.
Taking $a=0$ and $\ell=n$ in \eqref{eq-aa-04}, we have
$\|W(X)\|_{2}^{2}\ge 1-C_{0}/n$. Thus, by \eqref{eq-wc-01}, \eqref{eq-nn-02} and
$m\ge n^{2/3}$, for all sufficiently large $n$ we have
\[
\begin{aligned}
 v_{n}=\|W(\widetilde{X})\|_{2}
 &\ge \|W(X)\|_{2}-\|W(X)-W(X_{\cdot,m})\|_{2}
                   -\|W(X_{\cdot,m})-W(\widetilde{X})\|_{2}\\
 &\ge (1-C_{0}/n)^{1/2}-C/m-Cn^{-1/4}\ge 1/2.
\end{aligned}
\]

We next prove \eqref{eq-ab-09}. By \eqref{eq-wb-03} and the  triangle inequality, we have, for any $U,U'\in\mathbb{R}^{n}$
\begin{align}\label{eq-nn-03}
	|V(U)-V(U')|\le V(U-U').
\end{align}
For each $1\le t\le n+b-1$, put
$a_{i,t}=\boldsymbol{1}_{\{i\in\mathcal{I}_{t}\}}-|\mathcal{I}_{t}|/n$.
Taking $U=X-X_{\cdot,m}$ in \eqref{eq-wb-03} and using the definition
of $a_{i,t}$, we have
\[
 \sum_{i\in\mathcal{I}_{t}}(X_{i}-X_{i,m})
 -\frac{|\mathcal{I}_{t}|}{n}\sum_{i=1}^{n}(X_{i}-X_{i,m})
 =\sum_{i=1}^{n}a_{i,t}(X_{i}-X_{i,m}).
\]
Since $\sum_{i=1}^{n}a_{i,t}^{2}
=|\mathcal{I}_{t}|-|\mathcal{I}_{t}|^{2}/n\le|\mathcal{I}_{t}|$,
Lemma~\ref{lem:lin} with $a_{i}=a_{i,t}$ and $s=m$ gives
\begin{align}\label{eq-nn-04}
\Big\|\sum_{i=1}^{n}a_{i,t}(X_{i}-X_{i,m})\Big\|_{3}
\le \frac{CM_{0}|\mathcal{I}_{t}|^{1/2}}{m}.
\end{align}
Since $|\mathcal{I}_{t}|\le b$ and $b\le n$, we have
$\sum_{t=1}^{n+b-1}|\mathcal{I}_{t}|\le (n+b-1)b\le 2nb$. 
Applying \eqref{eq-nn-03} with $U=X$ and $U'=X_{\cdot,m}$ and using \eqref{eq-nn-04}, we obtain
\begin{align}\label{eq-nn-05}
	\begin{aligned}
 \|V(X)-V(X_{\cdot,m})\|_{3}^{2}
 &\le \|V(X-X_{\cdot,m})^{2}\|_{3/2}
 \le \frac{1}{nb}\sum_{t=1}^{n+b-1}
        \Bigl\|\sum_{i=1}^{n}a_{i,t}(X_{i}-X_{i,m})\Bigr\|_{3}^{2}\\
 &\le \frac{C}{nbm^{2}}\sum_{t=1}^{n+b-1}|\mathcal{I}_{t}|
 \leq \frac{C}{m^{2}}.
\end{aligned}
\end{align}
Using \eqref{eq-wc-01}, \eqref{eq-nn-05}, Markov's inequality and $m\ge n^{2/3}$, we obtain
\begin{equation}\label{eq-ac-03}
 \mathbb{P}\bigl(|W(X)-W(X_{\cdot,m})|+|V(X)-V(X_{\cdot,m})|>n^{-1/2}\bigr)
 \le Cn^{3/2}m^{-3}\le Cn^{-1/2}.
\end{equation}

Define the event
\[
 \mathcal{E}_{1}
 =\bigcap_{i=1}^{n}\,
  \bigcap_{r\in\{1,2,4,\ldots,m\}}
  \bigl\{|X_{i,[r]}|\le \tau_{r}\bigr\}.
\] By the union bound,
Markov's inequality and Lemma~\ref{lem:lin}, we have
\[
\begin{aligned}
 \mathbb{P}(\mathcal{E}_{1}^{c})
 &\le \sum_{i=1}^{n}\sum_{r\in\{1,2,4,\ldots,m\}}
        \frac{\mathbb{E}|X_{i,[r]}|^{3}}{\tau_{r}^{3}}
 \le n^{-1/2}\sum_{r\in\{1,2,4,\ldots,m\}}(r\delta_{[r]})^{3}\\
 &\le n^{-1/2}\Bigl(\sum_{r\in\{1,2,4,\ldots,m\}}r\delta_{[r]}\Bigr)^{3}
 \le Cn^{-1/2}.
\end{aligned}
\]
On $\mathcal{E}_{1}$ we have $\psi_{\tau_{r}}(X_{i,[r]})=X_{i,[r]}$.
Hence, by the definition of $\widetilde{X}_{i}$, we have
\begin{align}\label{eq-nn-06}
	X_{i,m}-\widetilde{X}_{i}
 =\sum_{r\in\{1,2,4,\ldots,m\}}\mathbb{E}\psi_{\tau_{r}}(X_{i,[r]})
 =:\mu_{i}.
\end{align}
Since $\mathbb{E}X_{i,[r]}=0$ and
$|\psi_{\tau}(u)-u|\le |u|^{3}/\tau^{2}$, we have
\[
 \max_{1\le i\le n}|\mu_{i}|
 \le \sum_{r\in\{1,2,4,\ldots,m\}}\frac{\delta_{[r]}^{3}}{\tau_{r}^{2}}
 =\frac{1}{n}\sum_{r\in\{1,2,4,\ldots,m\}}r^{2}\delta_{[r]}^{3}
 \le \frac{1}{n}\biggl(\sum_{r\in\{1,2,4,\ldots,m\}}r\delta_{[r]}\biggr)^{3}
 \le \frac{C}{n}.
\]
It follows that on $\mathcal{E}_{1}$,
\begin{align}\label{eq-nn-07}
	|W(X_{\cdot,m})-W(\widetilde{X})|
\le\sqrt{n}\max_{1\le i\le n}|\mu_{i}|\le Cn^{-1/2}.
\end{align}
Since $|\mu_{i}-n^{-1}\sum_{j=1}^{n}\mu_{j}|
\le 2\max_{1\le j\le n}|\mu_{j}|$, \eqref{eq-wb-03}, \eqref{eq-nn-03} and  \eqref{eq-nn-06} give, on $\mathcal{E}_{1}$,
\begin{align}\label{eq-nn-08}
\begin{aligned}
 |V(X_{\cdot,m})-V(\widetilde{X})|^{2}
 &\le V(X_{\cdot,m}-\widetilde{X})^{2}
=\frac{1}{nb}\sum_{t=1}^{n+b-1}
 \Bigl(\sum_{i\in\mathcal{I}_{t}}
   \Bigl(\mu_{i}-\frac{1}{n}\sum_{j=1}^{n}\mu_{j}\Bigr)\Bigr)^{2}\\
 &\le \frac{1}{nb}\sum_{t=1}^{n+b-1}
       \bigl(2|\mathcal{I}_{t}|\max_{1\le i\le n}|\mu_{i}|\bigr)^{2}\\
 &\le 8b\max_{1\le i\le n}|\mu_{i}|^{2}\le Cn^{-3/2},
\end{aligned}
\end{align}
where we used $|\mathcal{I}_{t}|\le b\le\sqrt{n}$ and
$\sum_{t=1}^{n+b-1}|\mathcal{I}_{t}|\leq 2nb$.
Combining  \eqref{eq-ac-03}, \eqref{eq-nn-07}, \eqref{eq-nn-08} and
$\mathbb{P}(\mathcal{E}_{1}^{c})\le Cn^{-1/2}$, we obtain, for some
constant $c_{2}>0$,
\begin{equation}\label{eq-ac-04}
 \mathbb{P}\bigl(|W(X)-W(\widetilde{X})|+
                 |V(X)-V(\widetilde{X})|>c_{2}n^{-1/2}\bigr)
 \le Cn^{-1/2}.
\end{equation}

Let $c_{0}$ be the constant in Lemma~\ref{lem:den}, and define the event
\[
 \mathcal{E}_{2}
 =\{V(X)\ge c_{0}\}
 \cap \bigl\{|W(X)-W(\widetilde{X})|
            +|V(X)-V(\widetilde{X})|\le c_{2}n^{-1/2}\bigr\}.
\]
Since $V(X)=\widehat{v}_{n,b}$, Lemma~\ref{lem:den} and \eqref{eq-ac-04} give
$\mathbb{P}(\mathcal{E}_{2}^{c})\le Cn^{-1/2}$.
On $\mathcal{E}_{2}$, $V(\widetilde{X})\ge c_{0}-c_{2}n^{-1/2}\ge c_{0}/2$
for all sufficiently large $n$. Thus, on $\mathcal{E}_{2}$, for every $x\in\mathbb{R}$ we have
\[
 T(X)\le x
 \quad\Longleftrightarrow\quad
 T(\widetilde{X})\le x+
 \frac{x\{V(X)-V(\widetilde{X})\}+W(\widetilde{X})-W(X)}
      {V(\widetilde{X})}.
\]
On $\mathcal{E}_{2}$, for all sufficiently large $n$, we have
\begin{align*}
	 &\Bigl|
 \frac{x\{V(X)-V(\widetilde{X})\}+W(\widetilde{X})-W(X)}
      {V(\widetilde{X})}
 \Bigr|\\
 &\quad\le \frac{2}{c_{0}}
      \bigl(|x|\,|V(X)-V(\widetilde{X})|
            +|W(\widetilde{X})-W(X)|\bigr)
 \le \eta_{n}(1+|x|),
\end{align*}
where $\eta_{n}=2c_{2}/(c_{0}\sqrt{n})$.
Since $T(\widetilde{X})=T(\widetilde{X}/v_{n})=T(Y)$, we obtain
\begin{equation}\label{eq-wc-02}
\begin{aligned}
 \mathbb{P}\bigl(T(Y)\le x-\eta_{n}(1+|x|)\bigr)-Cn^{-1/2}
 &\le \mathbb{P}(T(X)\le x)\\
 &\le \mathbb{P}\bigl(T(Y)\le x+\eta_{n}(1+|x|)\bigr)+Cn^{-1/2}.
\end{aligned}
\end{equation}
For $0\le\eta\le 1/2$, the distance from $x$ to $x\pm\eta|x|$ is
$\eta|x|$, and every point $u$ between them satisfies $|u|\ge |x|/2$.
Applying the mean value theorem first to the shift by $\pm\eta$ and
then to the shift by $\pm\eta|x|$, we have
\begin{align}\label{eq-nn-09}
	\begin{aligned}
			 \bigl|\Phi(x\pm\eta(1+|x|))-\Phi(x)\bigr|
&\le |\Phi(x\pm\eta(1+|x|))-\Phi(x\pm\eta|x|)|+|\Phi(x\pm\eta|x|)-\Phi(x)|\\
& \le \eta\sup_{u\in\mathbb{R}}\Phi'(u)
       +2\eta\sup_{u\in\mathbb{R}}|u|\Phi'(u)
 \le C\eta.
	\end{aligned}
\end{align}
For all sufficiently large $n$, we have $\eta_{n}\le 1/2$.
Combining \eqref{eq-wc-02} and \eqref{eq-nn-09} yields
\[
 \bigl|\mathbb{P}(T(X)\le x)-\Phi(x)\bigr|
 \le d_{K}(T(Y),Z)+C\eta_{n}+Cn^{-1/2}
 \le d_{K}(T(Y),Z)+Cn^{-1/2}.
\]
Taking the supremum over $x\in\mathbb{R}$, we obtain \eqref{eq-ab-09}.
\end{proof}
\subsection{Proof of Proposition \ref{prop:random-concentration}}
{\ifdefined\showkeyslabelformat\renewcommand{\showkeyslabelformat}[1]{}\fi
 \label{sec:concentration-proof}}

In this section, we provide the proof of Proposition~\ref{prop:random-concentration}.
We begin with the notation needed to state the auxiliary lemmas.

Throughout this subsection, we take $n$ sufficiently large that $v_{n}\ge1/2$
by Proposition~\ref{prop-01}. Recall that $\sigma=1$,
$b=\lfloor\sqrt{n}\rfloor$ and $m=2^{\lceil(2/3)\log_{2}n\rceil}$.
Write $\mathcal{R}_{m}=\{2^{j}:j=0,\ldots,\log_{2}m\}$, and let
$\ell_{m}=1+\log(2m)$.
Let $\xi_{i}=Y_{i}/\sqrt{n}$ for $1\le i\le n$ and put
$\xi=(\xi_{1},\ldots,\xi_{n})^{\mathsf{T}}$. By~\eqref{eq-wb-03},
$u^{\mathsf{T}}Au=nV(u)^{2}\ge0$ for every $u\in\mathbb{R}^{n}$.
Writing $A^{1/2}$ for the positive semidefinite square root of $A$, we have
\begin{equation}\label{eq-ad-02}
 W=\boldsymbol{1}^{\mathsf{T}}\xi,\qquad
 F=A^{1/2}\xi=n^{-1/2}A^{1/2}Y,\qquad Q=\|F\|^{2}.
\end{equation}

For a finite $\mathcal{D}\subset\mathbb{Z}$ and a function $U$ of the
variables $\varepsilon_{k}$, put
\[
 \mathscr{G}=\sigma(\varepsilon_{k}:k\in\mathbb{Z}),\qquad
 P_{\mathcal{D}}U=\mathbb{E}\bigl(U\mid\sigma(\varepsilon_{k}:k\notin\mathcal{D})\bigr).
\]
Write
$W_{\mathcal{D}}=P_{\mathcal{D}}W$, $F_{\mathcal{D}}=P_{\mathcal{D}}F$,
and $Q_{\mathcal{D}}=\|F_{\mathcal{D}}\|^{2}$.
We remark that it suffices to take $\mathcal{D}=\varnothing$ in the proof of
Proposition~\ref{prop:random-concentration}. We allow nonempty $\mathcal{D}$
in the statements of the lemmas because the proof of
Proposition~\ref{prop:linearized-normal} also requires estimates for such sets.

To keep the main argument clear, we state the five lemmas here and give
their proofs in Appendix~\ref{app:concentration-lemmas}.
The first lemma gives moment bounds for $W$, $F$ and the changes in
$W$, $F$ and $Q$ when the coordinates in $\mathcal{D}$ are integrated out.

\begin{lemma}
\label{lem:denominator-interface}\label{appendix:random-denominator}
Let $\mathcal{D}\subset\mathbb{Z}$ be finite.
There exist positive constants $C=C(M_{0},C_{0})$ and $C_{p}=C_{p}(M_{0},C_{0},p)$
such that the following statements hold.
\begin{enumerate}[label=\textup{(\roman*)},leftmargin=*,nosep]
\item For every $p\ge2$, we have
\[
 \|W\|_{p}+\|F\|_{p}+\|W_{\mathcal{D}}\|_{p}+\|F_{\mathcal{D}}\|_{p}\le C_{p}.
\]
\item If $\mathcal{D}$ is a union of at most four intervals of integers with $s=|\mathcal{D}|\le4m$, then
\[
 Q_{\mathcal{D}}\ge0,\qquad P_{\mathcal{D}}Q-Q_{\mathcal{D}}=P_{\mathcal{D}}\|F-F_{\mathcal{D}}\|^{2}\ge0,
\]
and
\[
 \begin{gathered}
 \|W-W_{\mathcal{D}}\|_{3}+\|Q-Q_{\mathcal{D}}\|_{3}\le C\sqrt{s/n},\\
 \|F-F_{\mathcal{D}}\|_{6}\le C\{\sqrt{s/n}+s^{1/6}n^{-1/4}\}.
 \end{gathered}
\]
For every $p>3$, we also have
\[
 \|W-W_{\mathcal{D}}\|_{p}+\|F-F_{\mathcal{D}}\|_{p}
 \le C_{p}\big\{\sqrt{s/n}+s^{1/p}n^{-3/(2p)}\big\}.
\]
\end{enumerate}
\end{lemma}

For a function $U$ of the variables $\varepsilon_{j}$, let
$U^{(k)}$ denote its value after replacing $\varepsilon_{k}$ by
$\varepsilon_{k}'$.
The following lemma expands $Q_{\mathcal{D}}^{(k)}-Q_{\mathcal{D}}$ in terms of
$W_{\mathcal{D}}^{(k)}-W_{\mathcal{D}}$ and bounds the remainder in $L^{3/2}$ and in $L^{2}$.

\begin{lemma}\label{prep:midpoint}
For every finite set $\mathcal{D}\subset\mathbb{Z}$, there exist random variables
$L_{k}^{\mathcal{D}}$ and $E_{k}^{\mathcal{D}}$, $k\in\mathbb{Z}$, such that
\begin{equation}\label{eq-ad-04}
 Q_{\mathcal{D}}^{(k)}-Q_{\mathcal{D}}
 =2L_{k}^{\mathcal{D}}\bigl(W_{\mathcal{D}}^{(k)}-W_{\mathcal{D}}\bigr)+E_{k}^{\mathcal{D}},
\end{equation}
where the coefficients $L_{k}^{\mathcal{D}}$ satisfy
\begin{equation}\label{eq-ad-05}
 \|L_{k}^{\mathcal{D}}\|_{3}\le C\sqrt{b/n},\qquad
 \|L_{k}^{\mathcal{D}}\|_{p}
 \le C_{p}\{\sqrt{b/n}+n^{-3/(2p)}b^{1/p}\}\quad(p>3),
\end{equation}
and the remainders $E_{k}^{\mathcal{D}}$ satisfy
\begin{equation}\label{eq-ad-06}
 \begin{aligned}
 \sum_{k\in\mathbb{Z}}\|E_{k}^{\mathcal{D}}\|_{3/2}
 &\le C\ell_{m} b^{-1/2},\quad
 \sum_{k\in\mathbb{Z}}\|E_{k}^{\mathcal{D}}\|_{2}
 \le C\ell_{m}\{b^{-1/2}+n^{1/4}b^{-5/6}\}.
 \end{aligned}
\end{equation}
\end{lemma}

Let $q=2^{\lfloor(1/2)\log_{2}n\rfloor}$ be the largest power of two
at most $\sqrt{n}$. Put
\[
 W^{\le q}=\frac{1}{\sqrt{n}}\sum_{i=1}^{n}
              \sum_{\substack{r\in\mathcal{R}_{m}\\r\le q}}Y_{i,[r]}.
\]
To construct the coordinate replacements, put
$\mathcal{N}_{q}=\{2-q,\ldots,n+q-1\}$. This is the union of
$\mathcal{I}_{i,q}$ over $1\le i\le n$.
For finite sets $\mathcal{D}_{1},\ldots,\mathcal{D}_{v_{0}}\subset\mathbb{Z}$ and $w_{1},\ldots,w_{v_{0}}\ge0$ with $\sum_{v=1}^{v_{0}}w_{v}=1$, define
\begin{equation}\label{eq-ad-03}
 W_{*}=\sum_{v=1}^{v_{0}}w_{v}W_{\mathcal{D}_{v}},\qquad
 W_{*}^{\le q}=\sum_{v=1}^{v_{0}}w_{v}P_{\mathcal{D}_{v}}W^{\le q}.
\end{equation}
For a function $U$ of the variables $\varepsilon_{j}$, write $\Delta_{k}U=U^{(k)}-U$.
For $0<2\kappa_{-}<\kappa_{+}$, define the even cutoff function $\chi:\mathbb{R}\to[0,1]$ by
\begin{equation*}
 \chi(u)=
 \begin{cases}
  0, & |u|\le\kappa_{-},\\
  (|u|-\kappa_{-})/\kappa_{-}, & \kappa_{-}<|u|<2\kappa_{-},\\
  1, & 2\kappa_{-}\le|u|\le\kappa_{+},\\
  (2\kappa_{+}-|u|)/\kappa_{+}, & \kappa_{+}<|u|<2\kappa_{+},\\
  0, & |u|\ge2\kappa_{+}.
 \end{cases}
\end{equation*}

The next lemma bounds the moments of $S_{\mathrm{ex}}$ and the probability
that $B_{\mathrm{ex}}$ falls below a fixed positive constant.

\begin{lemma}\label{prep:score}
Let $v_{0}\in\{1,2\}$, let $\mathcal{D}_{1},\ldots,\mathcal{D}_{v_{0}}$ be finite subsets of $\mathbb{Z}$ with $|\bigcup_{v=1}^{v_{0}}\mathcal{D}_{v}|\le4m$, and let $W_{*}^{\le q}$ be defined as in~\eqref{eq-ad-03}. For $0<2\kappa_{-}<\kappa_{+}$, let
\[
 \zeta_{k}=\sqrt{n}\Delta_{k}W_{*}^{\le q},\qquad \Xi_{k}=\zeta_{k}\chi(\zeta_{k})/\sqrt{n},
\]
and put
\[
 S_{\mathrm{ex}}=-\sum_{k\in\mathcal{N}_{q}}\mathbb{E}(\Xi_{k}\mid\mathscr{G}),\qquad
 B_{\mathrm{ex}}=n^{-1}\sum_{k\in\mathbb{Z}}\mathbb{E}[\zeta_{k}^{2}\chi(\zeta_{k})\mid\mathscr{G}].
\]
We can choose $\kappa_{-}$, $\kappa_{+}$ and $c_{*}>0$, depending only on $M_{0}$ and $C_{0}$,
so that the following statements hold.
\begin{enumerate}[label=\textup{(\roman*)},leftmargin=*,nosep]
\item We have $\Xi_{k}=0$ for $k\notin\mathcal{N}_{q}$. For every $k\in\mathbb{Z}$,
\[
 |\Xi_{k}|\le Cn^{-1/2},\qquad
 0\le \Xi_{k}\Delta_{k}W_{*}^{\le q}=\zeta_{k}^{2}\chi(\zeta_{k})/n\le C/n.
\]
\item We have $\mathbb{E}S_{\mathrm{ex}}=0$ and $\|S_{\mathrm{ex}}\|_{p}\le C_{p}$ for every $p\ge2$.
\item We have
\[
 \mathbb{E}B_{\mathrm{ex}}\ge2c_{*},\qquad
 \operatorname{Var}(B_{\mathrm{ex}})\le C/n,\qquad
 \mathbb{P}(B_{\mathrm{ex}}<c_{*})\le C/n.
\]
\end{enumerate}
\end{lemma}

We next bound the change in the discarded sum $W_{*}-W_{*}^{\le q}$
and its effect on $\Delta_{k}W_{*}$.

\begin{lemma}
\label{prep:bad-update}
Let $W_{*}$, $W_{*}^{\le q}$, $\Xi_{k}$, $\kappa_{-}$ and $\kappa_{+}$ be as in Lemma~\ref{prep:score}. For $k\in\mathbb{Z}$, put
$\mathcal{B}_{k}=\bigl\{\sqrt{n}\,|\Delta_{k}(W_{*}-W_{*}^{\le q})|>\kappa_{-}/2\bigr\}$.
Then there exist real numbers $\omega_{k}\ge0$, $k\in\mathbb{Z}$, and $0\le d_{>q}\le Cq^{-1/2}$ such that the following bounds hold.
\begin{enumerate}[label=\textup{(\roman*)},leftmargin=*,nosep]
\item We have
\begin{equation}\label{eq-ad-08}
 \sqrt{n}\,\|\Delta_{k}(W_{*}-W_{*}^{\le q})\|_{3}\le \omega_{k},\qquad
 \sum_{k\in\mathbb{Z}}\omega_{k}^{a}\le nd_{>q}^{a}\quad(a\ge1).
\end{equation}
\item For every $k\in\mathbb{Z}$, we have
\[|\Xi_{k}\Delta_{k}W_{*}|\le Cn^{-1}\bigl(1+\sqrt{n}\,|\Delta_{k}(W_{*}-W_{*}^{\le q})|\bigr).\]
On $\{\Xi_{k}\ne0\}\cap \mathcal{B}_{k}^{c}$, we have
\begin{equation}\label{eq-ad-09}
 \tfrac{1}{2}\Xi_{k}\Delta_{k}W_{*}^{\le q}\le \Xi_{k}\Delta_{k}W_{*}
 \le\tfrac{3}{2}\Xi_{k}\Delta_{k}W_{*}^{\le q},\qquad
 |\Delta_{k}W_{*}|\le(2\kappa_{+}+\kappa_{-}/2)n^{-1/2}.
\end{equation}
\item For $3/2\le p\le3$, let $\gamma=3(1-1/p)$. For any random variables $V_{k}$, $k\in\mathbb{Z}$, we have
\begin{equation}\label{eq-ad-10}
 \frac{1}{n}\sum_{k\in\mathbb{Z}}\mathbb{E}\bigl[
 |V_{k}|\bigl(1+\sqrt{n}\,|\Delta_{k}(W_{*}-W_{*}^{\le q})|\bigr)\boldsymbol{1}_{\mathcal{B}_{k}}\bigr]
 \le C\sup_{k}\|V_{k}\|_{p}\,d_{>q}^{\gamma}.
\end{equation}
\end{enumerate}
\end{lemma}

The last lemma bounds the second moment of $Q-1$ with weights
$1$, $W^{2}$ and $S_{\mathrm{ex}}^{2}$.

\begin{lemma}\label{prep:weighted-joint}
With $S_{\mathrm{ex}}$ as in Lemma~\ref{prep:score}, we have
\begin{equation}\label{eq-ad-11}
 \mathbb{E}\bigl[(1+W^{2}+S_{\mathrm{ex}}^{2})(Q-1)^{2}\bigr]\le Cn^{-1/2}.
\end{equation}
\end{lemma}

Now, we give the proof of Proposition \ref{prop:random-concentration}.
\begin{proof}[Proof of Proposition~\ref{prop:random-concentration}]
\phantomsection{\ifdefined\showkeyslabelformat\renewcommand{\showkeyslabelformat}[1]{}\fi
\label{proof:random-interval}}%

Let $n$ be sufficiently large. We first assume that $x\ge0$ and $0\le t\le1$.

In Lemmas~\ref{prep:score} and~\ref{prep:bad-update}, take $v_{0}=1$ and
$\mathcal{D}_{1}=\varnothing$, so that $W_{*}=W$ and $W_{*}^{\le q}=W^{\le q}$.
Let $\kappa_{-}$, $\kappa_{+}$ and $c_{*}$ be the constants in Lemma~\ref{prep:score}.
Define
\[
 H_{t}=t+\frac{x}{2}\{(Q-1)^{2}\wedge\tfrac{1}{4}\},\qquad
 s_{n}=(4\kappa_{+}+\kappa_{-})n^{-1/2},\qquad \mathcal{R}_{t}=\{|G_{x}-x|\le H_{t}\}.
\]
For $g\in\mathbb{R}$ and $h\ge0$, define the test function
\[
 \varphi_{x}(g;h)=
 \begin{cases}
  0,             & g\le x-h-s_{n},\\
  g-x+h+s_{n},   & x-h-s_{n}<g<x+h+s_{n},\\
  2(h+s_{n}),    & g\ge x+h+s_{n},
 \end{cases}
\]
and put $\varphi_{*}=\varphi_{x}(G_{x};H_{t})$.
For fixed $x,t$, the random variable $\varphi_{*}$ is $\mathscr{G}$-measurable
and bounded by $2(t+x/8+s_{n})$.

Let $\Psi$ be an integrable $\mathscr{G}$-measurable random variable.
Interchanging $\varepsilon_{k}$ and its independent copy $\varepsilon_{k}'$ preserves
the joint distribution of the coordinates and interchanges $\Psi$ and $\Psi^{(k)}$.
The same interchange sends $\zeta_{k}$ to $-\zeta_{k}$ and, since $\chi$ is even,
$\Xi_{k}$ to $-\Xi_{k}$. Hence $\mathbb{E}(\Xi_{k}\Psi^{(k)})=-\mathbb{E}(\Xi_{k}\Psi)$.
By the definition of $S_{\mathrm{ex}}$ and the $\mathscr{G}$-measurability of $\Psi$, we obtain
\begin{equation}\label{eq-ad-15}
 \mathbb{E}(S_{\mathrm{ex}}\Psi)
 =-\sum_{k\in\mathcal{N}_{q}}\mathbb{E}(\Xi_{k}\Psi)
 =\frac{1}{2}\sum_{k\in\mathcal{N}_{q}}\mathbb{E}(\Xi_{k}\Delta_{k}\Psi).
\end{equation}
Taking $\Psi=\varphi_{*}$ in~\eqref{eq-ad-15}, we obtain
\begin{equation}\label{eq-ad-25}
 \begin{aligned}
 2\,\mathbb{E}(S_{\mathrm{ex}}\varphi_{*})
 &=\sum_{k\in\mathcal{N}_{q}}\mathbb{E}[\Xi_{k}(\varphi_{*}^{(k)}-\varphi_{*})]=\sum_{k\in\mathcal{N}_{q}}\mathbb{E}(J_{1,k}+J_{2,k}+J_{3,k}),
 \end{aligned}
\end{equation}
where
\[
 \begin{aligned}
 J_{1,k}&=\Xi_{k}(\varphi_{*}^{(k)}-\varphi_{*})\boldsymbol{1}_{\mathcal{B}_{k}},\\
 J_{2,k}&=\Xi_{k}\{\varphi_{x}(G_{x}^{(k)};H_{t})-\varphi_{x}(G_{x};H_{t})\}\boldsymbol{1}_{\mathcal{B}_{k}^{c}},\\
 J_{3,k}&=\Xi_{k}\{\varphi_{x}(G_{x}^{(k)};H_{t}^{(k)})-\varphi_{x}(G_{x}^{(k)};H_{t})\}\boldsymbol{1}_{\mathcal{B}_{k}^{c}}.
 \end{aligned}
\]
In what follows, we derive an upper bound for $|\mathbb{E}(S_{\mathrm{ex}}\varphi_{*})|$,
a lower bound for $\sum_{k\in\mathcal{N}_{q}}\mathbb{E}J_{2,k}$,
and upper bounds for $\sum_{k\in\mathcal{N}_{q}}\mathbb{E}|J_{3,k}|$
and $\sum_{k\in\mathcal{N}_{q}}\mathbb{E}|J_{1,k}|$.

\medskip
\noindent\emph{(i) Upper bound for $\bigl|\mathbb{E}(S_{\mathrm{ex}}\varphi_{*})\bigr|$.}
Let $(W',Q')$ be either $(W,Q)$ or $(W^{(k)},Q^{(k)})$, let $G'=W'-x(Q'-1)/2$, and let $0\le h\le t+x/8$ and $|a|\le s_{n}$. Since $Q'\ge0$, if $\varphi_{x}(G'+a;h)>0$, then
\[
 W'=G'+\frac{x}{2}(Q'-1)>\frac{x}{2}-h-s_{n}-a\ge\frac{3x}{8}-t-2s_{n},
\]
and hence, as $0\le t\le1$,
\begin{equation}\label{eq-ad-23}
 x\le C(1+|W'|)\qquad\text{on }\{\varphi_{x}(G'+a;h)>0\}.
\end{equation}
Since $H_{t}\le t+x/8$, taking $(W',Q',a,h)=(W,Q,0,H_{t})$ in~\eqref{eq-ad-23}
gives $x\le C(1+|W|)$ on $\{\varphi_{*}>0\}$. Since $\varphi_{*}\le2(H_{t}+s_{n})$, we have
\[
 \varphi_{*}\le2t+2s_{n}+C(1+|W|)(Q-1)^{2}.
\]
By the Cauchy--Schwarz inequality, the bound $\|S_{\mathrm{ex}}\|_{2}\le C$
in Lemma~\ref{prep:score}(ii) and~\eqref{eq-ad-11}, we obtain
\begin{equation}\label{eq-ad-24}
 \begin{aligned}
 |\mathbb{E}(S_{\mathrm{ex}}\varphi_{*})|
 &\le(2t+2s_{n})\mathbb{E}|S_{\mathrm{ex}}|
 +C\bigl\{\mathbb{E}[S_{\mathrm{ex}}^{2}(Q-1)^{2}]\,\mathbb{E}[(1+W^{2})(Q-1)^{2}]\bigr\}^{1/2}\\
 &\le C(t+n^{-1/2}).
 \end{aligned}
\end{equation}

\medskip
\noindent\emph{(ii) Lower bound for $\sum_{k\in\mathcal{N}_{q}}\mathbb{E}J_{2,k}$.}
For simplicity, we write $L_{k}=L_{k}^{\varnothing}$ and $E_{k}=E_{k}^{\varnothing}$.
By Lemma~\ref{prep:midpoint} with $\mathcal{D}=\varnothing$ and~\eqref{eq-ab-11}, we have
\begin{equation}\label{eq-ad-18}
 \Delta_{k}Q=2L_{k}\Delta_{k}W+E_{k},\qquad
 \Delta_{k}G_{x}=(1-xL_{k})\Delta_{k}W-\frac{x}{2}E_{k}.
\end{equation}
For fixed $h\ge0$, the function $g\mapsto\varphi_{x}(g;h)$ has slope one on
$[x-h-s_{n},x+h+s_{n}]$ and is constant on either side. In particular,
\begin{equation}\label{eq-ad-21}
 |\varphi_{x}(g;h)-\varphi_{x}(\widetilde{g};h)|\le|g-\widetilde{g}|.
\end{equation}
Let $a_{k}=(1-xL_{k})\Delta_{k}W$. By~\eqref{eq-ad-18} and~\eqref{eq-ad-21}, we have
\begin{equation}\label{eq-ad-29}
 |\varphi_{x}(G_{x}^{(k)};H_{t})-\varphi_{x}(G_{x}+a_{k};H_{t})|\le\frac{x}{2}|E_{k}|.
\end{equation}
First, consider the event $\mathcal{A}_{1,k}=\{\Xi_{k}\ne0\}\cap\mathcal{B}_{k}^{c}\cap\{|xL_{k}|\le1/4\}$. By~\eqref{eq-ad-09}, on $\mathcal{A}_{1,k}$, we have
\[
 |a_{k}|\le\tfrac{5}{4}(2\kappa_{+}+\kappa_{-}/2)n^{-1/2}<s_{n},\qquad
 \Xi_{k}a_{k}\ge\tfrac{3}{8}\Xi_{k}\Delta_{k}W^{\le q}\ge0.
\]
By monotonicity, and since $g$ and $g+a$ both belong to
$[x-h-s_{n},x+h+s_{n}]$ when $|g-x|\le h$ and $|a|\le s_{n}$, we have
\begin{equation}\label{eq-ad-22}
 \begin{gathered}
 a\{\varphi_{x}(g+a;h)-\varphi_{x}(g;h)\}\ge0,\\
 \varphi_{x}(g+a;h)-\varphi_{x}(g;h)=a\quad\text{if }|g-x|\le h\text{ and }|a|\le s_{n}.
 \end{gathered}
\end{equation}
Since $\varphi_{x}(\cdot;H_{t})$ is nondecreasing and $\Xi_{k}a_{k}\ge0$ on $\mathcal{A}_{1,k}$, the product
$\Xi_{k}\{\varphi_{x}(G_{x}+a_{k};H_{t})-\varphi_{x}(G_{x};H_{t})\}$ is nonnegative on $\mathcal{A}_{1,k}$.
On $\mathcal{A}_{1,k}\cap\mathcal{R}_{t}$, \eqref{eq-ad-22} gives
$\varphi_{x}(G_{x}+a_{k};H_{t})-\varphi_{x}(G_{x};H_{t})=a_{k}$.
Hence, on $\mathcal{A}_{1,k}$, we have
\[
 \Xi_{k}\{\varphi_{x}(G_{x}+a_{k};H_{t})-\varphi_{x}(G_{x};H_{t})\}
 \ge\Xi_{k}a_{k}\boldsymbol{1}_{\mathcal{R}_{t}}
 \ge\tfrac{3}{8}\Xi_{k}\Delta_{k}W^{\le q}\boldsymbol{1}_{\mathcal{R}_{t}}.
\]
If $\varphi_{x}(G_{x}^{(k)};H_{t})\ne\varphi_{x}(G_{x}+a_{k};H_{t})$, at least one of the two values is positive. In~\eqref{eq-ad-23} take
$(W',Q',a)=(W^{(k)},Q^{(k)},0)$ when $\varphi_{x}(G_{x}^{(k)};H_{t})>0$, or
$(W',Q',a)=(W,Q,a_{k})$ when $\varphi_{x}(G_{x}+a_{k};H_{t})>0$. In either case
$x\le C(1+|W|+|W^{(k)}|)$. Therefore, by~\eqref{eq-ad-29}, on $\mathcal{A}_{1,k}$, we have
\begin{equation}\label{eq-ad-30}
 J_{2,k}\ge\tfrac{3}{8}\Xi_{k}\Delta_{k}W^{\le q}\boldsymbol{1}_{\mathcal{R}_{t}}
 -C(1+|W|+|W^{(k)}|)|\Xi_{k}E_{k}|.
\end{equation}
Next, consider the event $\mathcal{A}_{2,k}=\{\Xi_{k}\ne0\}\cap\mathcal{B}_{k}^{c}\cap\{|xL_{k}|>1/4\}$. If $\varphi_{x}(G_{x}^{(k)};H_{t})\ne\varphi_{x}(G_{x};H_{t})$, then by~\eqref{eq-ad-23} and~\eqref{eq-ad-09}, $x\le C(1+|W|+|W^{(k)}|)\le C(1+|W|)$ on $\mathcal{A}_{2,k}$. By Lemma~\ref{prep:score}(i) and~\eqref{eq-ad-09}, we have $|\Xi_{k}\Delta_{k}W|\le C/n$ on $\mathcal{A}_{2,k}$. Since $(1+|u|)\boldsymbol{1}_{\{|u|>1/4\}}\le20u^{2}$, it follows from~\eqref{eq-ad-18} and~\eqref{eq-ad-21} that,
on $\mathcal{A}_{2,k}\cap\{J_{2,k}\ne0\}$,
\[
 |J_{2,k}|\le|\Xi_{k}\Delta_{k}W|(1+|xL_{k}|)+\frac{x}{2}|\Xi_{k}E_{k}|
 \le\frac{C}{n}(1+W^{2})L_{k}^{2}+C(1+|W|)|\Xi_{k}E_{k}|.
\]
The final bound for $|J_{2,k}|$ also holds when $J_{2,k}=0$.
To bound the term $\Xi_{k}\Delta_{k}W^{\le q}\boldsymbol{1}_{\mathcal{R}_{t}}$,
note that on $\mathcal{R}_{t}$ we have $W=G_{x}+x(Q-1)/2\ge x/2-H_{t}\ge3x/8-t$, and hence $x\le C(1+|W|)$. Since $1\le16x^{2}L_{k}^{2}$ on $\mathcal{A}_{2,k}$,
Lemma~\ref{prep:score}(i) gives
\[
 \Xi_{k}\Delta_{k}W^{\le q}\boldsymbol{1}_{\mathcal{R}_{t}}
 \le\frac{C}{n}x^{2}L_{k}^{2}\boldsymbol{1}_{\mathcal{R}_{t}}\le\frac{C}{n}(1+W^{2})L_{k}^{2}.
\]
Hence, on $\mathcal{A}_{2,k}$, we have
\begin{equation}\label{eq-ad-31}
 J_{2,k}\ge\tfrac{3}{8}\Xi_{k}\Delta_{k}W^{\le q}\boldsymbol{1}_{\mathcal{R}_{t}}
 -\frac{C}{n}(1+W^{2})L_{k}^{2}-C(1+|W|)|\Xi_{k}E_{k}|.
\end{equation}
Since $J_{2,k}=0$ on $\{\Xi_{k}=0\}\cup\mathcal{B}_{k}$ and $0\le\Xi_{k}\Delta_{k}W^{\le q}\le C/n$, by~\eqref{eq-ad-30} and~\eqref{eq-ad-31}, for every $k\in\mathcal{N}_{q}$, we have
\begin{equation}\label{eq-ad-32}
 J_{2,k}\ge\tfrac{3}{8}\Xi_{k}\Delta_{k}W^{\le q}\boldsymbol{1}_{\mathcal{R}_{t}}
 -\frac{C}{n}\boldsymbol{1}_{\mathcal{B}_{k}}-\frac{C}{n}(1+W^{2})L_{k}^{2}
 -C(1+|W|+|W^{(k)}|)|\Xi_{k}E_{k}|.
\end{equation}
Since
$\Xi_{k}\Delta_{k}W^{\le q}=n^{-1}\zeta_{k}^{2}\chi(\zeta_{k})$ and $\Xi_{k}=0$
for $k\notin\mathcal{N}_{q}$, the definition of $B_{\mathrm{ex}}$ gives
\begin{equation}\label{eq-ad-14}
 B_{\mathrm{ex}}=\sum_{k\in\mathcal{N}_{q}}\mathbb{E}(\Xi_{k}\Delta_{k}W^{\le q}\mid\mathscr{G})\ge0.
\end{equation}
Since $\mathcal{R}_{t}\in\mathscr{G}$, by~\eqref{eq-ad-14} and the bound
$\mathbb{P}(B_{\mathrm{ex}}<c_{*})\le C/n$ in Lemma~\ref{prep:score}(iii), we have
\begin{equation}\label{eq-ad-33}
 \begin{aligned}
 \sum_{k\in\mathcal{N}_{q}}\mathbb{E}[\Xi_{k}\Delta_{k}W^{\le q}\boldsymbol{1}_{\mathcal{R}_{t}}]
 &=\mathbb{E}\biggl[\boldsymbol{1}_{\mathcal{R}_{t}}\!
   \sum_{k\in\mathcal{N}_{q}}\mathbb{E}(\Xi_{k}\Delta_{k}W^{\le q}\mid\mathscr{G})\biggr]\\
 &=\mathbb{E}(B_{\mathrm{ex}}\boldsymbol{1}_{\mathcal{R}_{t}})
 \ge c_{*}\mathbb{P}(\mathcal{R}_{t}\cap\{B_{\mathrm{ex}}\ge c_{*}\})\\
 &\ge c_{*}\mathbb{P}(\mathcal{R}_{t})-c_{*}\mathbb{P}(B_{\mathrm{ex}}<c_{*})\\
 &\ge c_{*}\mathbb{P}(\mathcal{R}_{t})-C/n.
 \end{aligned}
\end{equation}
By Markov's inequality and Lemma~\ref{prep:bad-update}, we have
\begin{equation}\label{eq-ad-34}
 \begin{aligned}
 \frac{1}{n}\sum_{k\in\mathcal{N}_{q}}\mathbb{P}(\mathcal{B}_{k})
 &\le\frac{C}{n}\sum_{k\in\mathcal{N}_{q}}
   \bigl(\sqrt{n}\,\|\Delta_{k}(W-W^{\le q})\|_{3}\bigr)^{3}\\
 &\le\frac{C}{n}\sum_{k\in\mathcal{N}_{q}}\omega_{k}^{3}\le Cd_{>q}^{3}\le Cq^{-1}.
 \end{aligned}
\end{equation}
By Lemmas~\ref{lem:denominator-interface} and~\ref{prep:midpoint}, H\"{o}lder's inequality and $|\mathcal{N}_{q}|\le Cn$, we have
\begin{equation}\label{eq-ad-19}
 \frac{1}{n}\sum_{k\in\mathcal{N}_{q}}\mathbb{E}[(1+W^{2})L_{k}^{2}]
 \le\frac{1}{n}\sum_{k\in\mathcal{N}_{q}}\|1+W^{2}\|_{3}\|L_{k}\|_{3}^{2}\le\frac{Cb}{n},
\end{equation}
and, since $W^{(k)}\overset{d}{=}W$ and $|\Xi_{k}|\le Cn^{-1/2}$ by Lemma~\ref{prep:score}(i), we have
\begin{equation}\label{eq-ad-20}
 \begin{aligned}
 \sum_{k\in\mathcal{N}_{q}}\mathbb{E}[(1+|W|+|W^{(k)}|)|\Xi_{k}E_{k}|]
 &\le Cn^{-1/2}\sum_{k\in\mathcal{N}_{q}}\|1+|W|+|W^{(k)}|\|_{3}\|E_{k}\|_{3/2}\\
 &\le C\ell_{m}(nb)^{-1/2}.
 \end{aligned}
\end{equation}
We take expectations in~\eqref{eq-ad-32} and sum over $k\in\mathcal{N}_{q}$.
Using the lower bound~\eqref{eq-ad-33} for
$\sum_{k\in\mathcal{N}_{q}}\mathbb{E}[\Xi_{k}\Delta_{k}W^{\le q}\boldsymbol{1}_{\mathcal{R}_{t}}]$
and the upper bound~\eqref{eq-ad-34} for
$n^{-1}\sum_{k\in\mathcal{N}_{q}}\mathbb{P}(\mathcal{B}_{k})$, we obtain
\begin{equation}\label{eq-ad-26}
 \begin{aligned}
 \sum_{k\in\mathcal{N}_{q}}\mathbb{E}J_{2,k}
 &\ge \tfrac{3}{8}c_{*}\mathbb{P}(\mathcal{R}_{t})-C/n-Cq^{-1}-\frac{C}{n}\sum_{k\in\mathcal{N}_{q}}\mathbb{E}[(1+W^{2})L_{k}^{2}]\\
 &\quad-C\sum_{k\in\mathcal{N}_{q}}\mathbb{E}[(1+|W|+|W^{(k)}|)|\Xi_{k}E_{k}|]\\
 & \ge \tfrac{3}{8}c_{*}\mathbb{P}(\mathcal{R}_{t})
   -C\{q^{-1}+b/n+\ell_{m}(nb)^{-1/2}\},
 \end{aligned}
\end{equation}
where the last inequality follows from \eqref{eq-ad-19} and~\eqref{eq-ad-20} and  $n^{-1}\le q^{-1}$.

\medskip
\noindent\emph{(iii) Upper bound for $\sum_{k\in\mathcal{N}_{q}}\mathbb{E}|J_{3,k}|$.}
For fixed $g$, $\varphi_{x}(g;h)$ is the minimum of $(g-x+h+s_{n})_{+}$
and $2(h+s_{n})$. As functions of $h$, these have Lipschitz constants one and two,
respectively. Hence, for $h,\widetilde{h}\ge0$,
\begin{equation}\label{eq:rc-test-width}
 |\varphi_{x}(g;h)-\varphi_{x}(g;\widetilde{h})|\le 2|h-\widetilde{h}|.
\end{equation}
By definition, $H_{t}^{(k)}-H_{t}=\frac{x}{2}\Delta_{k}\{(Q-1)^{2}\wedge\tfrac{1}{4}\}$. For $u,v\in\mathbb{R}$, we have
\begin{equation}\label{eq-ad-35}
 \bigl|\{(v+u)^{2}\wedge\tfrac{1}{4}\}-\{v^{2}\wedge\tfrac{1}{4}\}\bigr|\le\min\{2|v||u|+u^{2},\,|u|\}.
\end{equation}
Indeed, taking the minimum with $1/4$ can only decrease
$|(v+u)^{2}-v^{2}|\le2|v||u|+u^{2}$. Also, $v\mapsto v^{2}\wedge(1/4)$
has slope of absolute value at most one on each of
$(-\infty,-1/2)$, $(-1/2,1/2)$ and $(1/2,\infty)$, and is continuous.
In~\eqref{eq-ad-35}, first take $v=Q-1+2L_{k}\Delta_{k}W$ and
$u=E_{k}$ and use the bound $|u|$. Then take $v=Q-1$ and
$u=2L_{k}\Delta_{k}W$ and use the bound $2|v||u|+u^{2}$.
By~\eqref{eq-ad-18} and the triangle inequality, we have
\[
 |\Delta_{k}\{(Q-1)^{2}\wedge\tfrac{1}{4}\}|
 \le4|Q-1||L_{k}\Delta_{k}W|+4L_{k}^{2}(\Delta_{k}W)^{2}+|E_{k}|.
\]
On $\{\Xi_{k}\ne0\}\cap\mathcal{B}_{k}^{c}$, if $\varphi_{x}(G_{x}^{(k)};H_{t}^{(k)})\ne\varphi_{x}(G_{x}^{(k)};H_{t})$, then, since $H_{t},H_{t}^{(k)}\le t+x/8$, \eqref{eq-ad-23} and~\eqref{eq-ad-09} give $x\le C(1+|W^{(k)}|)\le C(1+|W|)$. Hence, by~\eqref{eq:rc-test-width}, Lemma~\ref{prep:score}(i) and~\eqref{eq-ad-09}, we obtain
\begin{align}\label{eq-ee-01} 
	 \begin{aligned}
 |J_{3,k}|
 &\le x|\Xi_{k}|\,|\Delta_{k}\{(Q-1)^{2}\wedge\tfrac{1}{4}\}|\boldsymbol{1}_{\{J_{3,k}\ne0\}}\\
 &\le\frac{C}{n}(1+|W|)|Q-1||L_{k}|+Cn^{-3/2}(1+|W|)L_{k}^{2}+C(1+|W|)|\Xi_{k}E_{k}|.
 \end{aligned}
\end{align}
By the Cauchy--Schwarz inequality, \eqref{eq-ad-11} and Lemma~\ref{prep:midpoint}, we have
\[
 \begin{aligned}
 \frac{1}{n}\sum_{k\in\mathcal{N}_{q}}\mathbb{E}[(1+|W|)|Q-1||L_{k}|]
 &\le C\biggl\{\mathbb{E}[(1+W^{2})(Q-1)^{2}]\,
 \frac{1}{n}\sum_{k\in\mathcal{N}_{q}}\mathbb{E}L_{k}^{2}\biggr\}^{1/2}\\
 &\le Cn^{-1/4}\sqrt{b/n}\le Cn^{-1/2}.
 \end{aligned}
\]
For the second term of \eqref{eq-ee-01}, using
$1+|W|\le 2(1+W^{2})$ and~\eqref{eq-ad-19}, we have
\[
 n^{-3/2}\sum_{k\in\mathcal{N}_{q}}\mathbb{E}[(1+|W|)L_{k}^{2}]
 \le Cn^{-1/2}b/n\le Cn^{-1/2}.
\]
For the last term of \eqref{eq-ee-01}, \eqref{eq-ad-20} gives
$\sum_{k\in\mathcal{N}_{q}}\mathbb{E}[(1+|W|)|\Xi_{k}E_{k}|]
\le C\ell_{m}(nb)^{-1/2}$. Hence, we have
\begin{equation}\label{eq-ad-27}
 \sum_{k\in\mathcal{N}_{q}}\mathbb{E}|J_{3,k}|
 \le C\{n^{-1/2}+\ell_{m}(nb)^{-1/2}\}.
\end{equation}

\medskip
\noindent\emph{(iv) Upper bound for $\sum_{k\in\mathcal{N}_{q}}\mathbb{E}|J_{1,k}|$.}
Using the bound $|u|$ in~\eqref{eq-ad-35} with $v=Q-1$ and $u=\Delta_{k}Q$, we obtain
\[
 2|H_{t}^{(k)}-H_{t}|
 =x\bigl|\Delta_{k}\{(Q-1)^{2}\wedge\tfrac{1}{4}\}\bigr|
 \le x|\Delta_{k}Q|.
\]
Since $\Delta_{k}G_{x}=\Delta_{k}W-\tfrac{x}{2}\Delta_{k}Q$ by~\eqref{eq-ab-11},
the Lipschitz bounds~\eqref{eq-ad-21} and~\eqref{eq:rc-test-width} give
\[
 \begin{aligned}
 |\varphi_{*}^{(k)}-\varphi_{*}|
 &\le |\Delta_{k}G_{x}|+2|H_{t}^{(k)}-H_{t}|\\
 &\le |\Delta_{k}W|+\tfrac{x}{2}|\Delta_{k}Q|+x|\Delta_{k}Q|
 =|\Delta_{k}W|+\tfrac{3x}{2}|\Delta_{k}Q|.
 \end{aligned}
\]
If $\varphi_{*}^{(k)}\ne\varphi_{*}$, then $x\le C(1+|W|+|W^{(k)}|)$ by~\eqref{eq-ad-23}. Moreover, by~\eqref{eq-ad-18}, we have $|\Xi_{k}||\Delta_{k}Q|\le2|L_{k}||\Xi_{k}\Delta_{k}W|+|\Xi_{k}E_{k}|$. Applying Lemma~\ref{prep:bad-update}(ii) to $|\Xi_{k}\Delta_{k}W|$, we obtain
\[
 \begin{aligned}
 |J_{1,k}|&\le\frac{C}{n}V_{k}\bigl(1+\sqrt{n}\,|\Delta_{k}(W-W^{\le q})|\bigr)\boldsymbol{1}_{\mathcal{B}_{k}}+C(1+|W|+|W^{(k)}|)|\Xi_{k}E_{k}|,
 \end{aligned}
\]
where $V_{k}=1+(1+|W|+|W^{(k)}|)|L_{k}|$.
By H\"{o}lder's inequality and Lemmas~\ref{lem:denominator-interface} and~\ref{prep:midpoint}, we have $\|V_{k}\|_{3}\le1+\|1+|W|+|W^{(k)}|\|_{6}\|L_{k}\|_{6}\le C$. By~\eqref{eq-ad-10} with $p=3$ and~\eqref{eq-ad-20}, we have
\begin{equation}\label{eq-ad-28}
 \sum_{k\in\mathcal{N}_{q}}\mathbb{E}|J_{1,k}|\le Cd_{>q}^{2}+C\ell_{m}(nb)^{-1/2}\le Cq^{-1}+C\ell_{m}(nb)^{-1/2}.
\end{equation}

\medskip
Finally, rearranging~\eqref{eq-ad-25} and using~ \eqref{eq-ad-24}, \eqref{eq-ad-26}, \eqref{eq-ad-27} and~\eqref{eq-ad-28}, we obtain
\[
\begin{aligned}
 \tfrac{3}{8}c_{*}\mathbb{P}(\mathcal{R}_{t})
 &\le 2|\mathbb{E}(S_{\mathrm{ex}}\varphi_{*})|
 +\sum_{k\in\mathcal{N}_{q}}\mathbb{E}(|J_{1,k}|+|J_{3,k}|)+C\{q^{-1}+b/n+\ell_{m}(nb)^{-1/2}\}\\
 &\leq C\{t+n^{-1/2}+b/n+\ell_{m}(nb)^{-1/2}+q^{-1}\}.
\end{aligned}
\]
Since $\sqrt{n}/2\le b,q\le\sqrt{n}$ and $\ell_{m}\le C\log n$,
we have $b/n\le n^{-1/2}$, $q^{-1}\le2n^{-1/2}$, and
$\ell_{m}(nb)^{-1/2}\le Cn^{-3/4}\log n\le Cn^{-1/2}$. It follows that
\[
 \mathbb{P}\biggl(|G_{x}-x|\le t+\frac{x}{2}\{(Q-1)^{2}\wedge\tfrac{1}{4}\}\biggr)\le C(t+n^{-1/2}).
\]
Note that $(Q-1)^{2}\wedge\tfrac{1}{4}=(Q-1)^{2}$ on $\{|Q-1|\le1/2\}$ and, by Markov's inequality and~\eqref{eq-ad-11}, $\mathbb{P}(|Q-1|>1/2)\le4\mathbb{E}(Q-1)^{2}\le Cn^{-1/2}$. Therefore,
\[
 \mathbb{P}\biggl(|G_{x}-x|\le t+\frac{x}{2}(Q-1)^{2}\biggr)
 \le\mathbb{P}(\mathcal{R}_{t})+\mathbb{P}(|Q-1|>1/2).
\]
For $x\ge0$ and $0\le t\le1$, we obtain
\begin{equation}\label{eq-ad-36}
 \mathbb{P}\biggl(|G_{x}-x|\le t+\frac{x}{2}(Q-1)^{2}\biggr)\le C(t+n^{-1/2}).
\end{equation}
For $t>1$, \eqref{eq-ad-36} holds because the left-hand side is at most $1$. For $x<0$, note that $\{-X_{i},i\in\mathbb{Z}\}$ satisfies Assumption~\ref{ass:main} with the same constants, and its prepared sample is $-Y$, with numerator $-W$ and the same $Q$. Since $-W-\frac{(-x)}{2}(Q-1)=-G_{x}$, applying~\eqref{eq-ad-36} to $\{-X_{i},i\in\mathbb{Z}\}$ with $-x>0$ gives
\[
 \mathbb{P}\biggl(|G_{x}-x|\le t+\frac{|x|}{2}(Q-1)^{2}\biggr)\le C(t+n^{-1/2}).
\]
Taking the supremum over $x\in\mathbb{R}$, we obtain~\eqref{eq-ab-12}.
\end{proof}

\subsection{Proof of Proposition \ref{prop:linearized-normal}}
{\ifdefined\showkeyslabelformat\renewcommand{\showkeyslabelformat}[1]{}\fi
 \label{sec:stein-proof}}
We prove Proposition~\ref{prop:linearized-normal} by Stein's method.
We begin with six auxiliary lemmas, whose proofs are given in Appendix~\ref{app:aux-stein}.

The first lemma follows from the bounds for the solution of Stein's equation in
\citet*[Lemma~2.3]{chenGoldsteinShao2011} and
\citet*[Lemmas~A.3 and~A.4]{leungShaoZhang2024}.
For $x\in\mathbb{R}$, let $f_{x}$ denote the bounded solution of
\begin{equation}\label{eq-ae-01}
 f_{x}'(y)-yf_{x}(y)=\boldsymbol{1}_{\{y\le x\}}-\Phi(x).
\end{equation}
Let $\phi$ denote the standard normal density. By~\citet*[Lemma~2.2, Eq.~(2.3)]{chenGoldsteinShao2011}, we have
\[
 f_{x}(y)=
 \begin{cases}
  (1-\Phi(x))\Phi(y)/\phi(y), & y\le x,\\
  \Phi(x)(1-\Phi(y))/\phi(y), & y>x.
 \end{cases}
\]
We also use the function $h_{x}(y)=yf_{x}(y)$ and its derivative
$h_{x}'(y)=f_{x}(y)+yf_{x}'(y)$, where both derivatives are taken from the left at $y=x$.

\begin{lemma}\label{lem:stein-path}
Let $x\ge0$. For every integer $j\ge0$, there exists a constant $C_{j}$,
depending only on $j$, such that the following bounds hold.
\begin{enumerate}[label=(\roman*),leftmargin=*]
\item Let $w\in\mathbb{R}$, $q\ge0$ and $y=w-x(q-1)/2$. Then $|h_{x}(y)|\le1$ and
\begin{equation}\label{eq-ae-06}
 \begin{aligned}
 x^{j}\bigl(|f_{x}(y)|+|f_{x}'(y)|+|h_{x}(y)|\bigr)&\le C_{j}(1+|w|^{j}),\\
 x^{j}|h_{x}'(y)|&\le C_{j}(1+|w|^{j+1}).
 \end{aligned}
\end{equation}
\item Let $w_{0},w_{1}\in\mathbb{R}$ and $q_{0},q_{1}\ge0$. For every $y$
in the closed interval with endpoints $w_{0}-x(q_{0}-1)/2$ and $w_{1}-x(q_{1}-1)/2$, we have
\[
 \begin{aligned}
 x^{j}\bigl(|f_{x}(y)|+|f_{x}'(y)|+|h_{x}(y)|\bigr)&\le C_{j}(1+|w_{0}|^{j}+|w_{1}|^{j}),\\
 x^{j}|h_{x}'(y)|&\le C_{j}(1+|w_{0}|^{j+1}+|w_{1}|^{j+1}).
 \end{aligned}
\]
\end{enumerate}
\end{lemma}

For the rest of this subsection, we take $n$ sufficiently large that
$v_{n}\ge1/2$ by Proposition~\ref{prop-01}. To state the next lemma, let
$\mathcal{A}=\{1,\ldots,n\}\times\mathcal{R}_{m}$, where $\mathcal{R}_{m}=\{2^{j}:0\le j\le\log_{2}m,\ j\in\mathbb{Z}\}$. For $\alpha=(i,r)\in\mathcal{A}$ and $\beta=(j,u)\in\mathcal{A}$, let
\[
 \xi_{\alpha}=Y_{i,[r]}/\sqrt{n},\qquad \mathcal{I}_{\alpha}=\mathcal{I}_{i,r},\qquad
 A_{\alpha\beta}=A_{ij}.
\]
We write $\alpha\sim\beta$ if $\mathcal{I}_{\alpha}\cap\mathcal{I}_{\beta}\ne\varnothing$, and $\alpha\preceq\beta$ if $\alpha\sim\beta$ and $|\mathcal{I}_{\alpha}|\le|\mathcal{I}_{\beta}|$. We write $\sum_{\alpha}$ for the sum over $\alpha\in\mathcal{A}$, and $\sum_{\alpha\sim\beta}$ and $\sum_{\alpha\preceq\beta}$ for the sums over all ordered pairs $(\alpha,\beta)\in\mathcal{A}^{2}$ with $\alpha\sim\beta$ and with $\alpha\preceq\beta$, respectively.
Recall that $P_{\mathcal{D}}$, $W_{\mathcal{D}}$ and $Q_{\mathcal{D}}$ are defined in Section~\ref{sec:concentration-proof}, and that $W_{\mathcal{D}}$ and $Q_{\mathcal{D}}$ are functions of $\{\varepsilon_{k},k\notin\mathcal{D}\}$.
For $\alpha,\beta\in\mathcal{A}$, let
\[
 \eta_{\alpha\beta}=\xi_{\beta}-P_{\mathcal{I}_{\alpha}}\xi_{\beta}
\]
and define
\begin{equation}\label{eq-ae-05}
 L_{\alpha}=\sum_{\substack{\gamma\in\mathcal{A}\\\mathcal{I}_{\gamma}\cap\mathcal{I}_{\alpha}=\varnothing}}A_{\alpha\gamma}\xi_{\gamma},
 \qquad
 L_{\alpha\beta}=\sum_{\substack{\gamma\in\mathcal{A}\\\mathcal{I}_{\gamma}\cap(\mathcal{I}_{\alpha}\cup\mathcal{I}_{\beta})=\varnothing}}A_{\alpha\gamma}\xi_{\gamma}.
\end{equation}
Note that $L_{\alpha}$ is a function of $\{\varepsilon_{k},k\notin\mathcal{I}_{\alpha}\}$, and that $L_{\alpha\beta}$ and $L_{\beta\alpha}$ are functions of $\{\varepsilon_{k},k\notin\mathcal{I}_{\alpha}\cup\mathcal{I}_{\beta}\}$.

The next lemma gives moment bounds for $Q-Q_{\mathcal{I}_{\alpha}}$ and for
products such as $\xi_{\alpha}\eta_{\alpha\beta}$. Part~(v) gives a weighted bound
for the error in approximating $Q-Q_{\mathcal{I}_{\alpha}}$ by
$2\sum_{\beta:\,\beta\sim\alpha}\eta_{\alpha\beta}L_{\beta\alpha}$.

\begin{lemma}\label{lem:stein-moments}
For sufficiently large $n$, the following statements hold.
\begin{enumerate}[label=(\roman*),leftmargin=*]
\item For $\alpha,\beta\in\mathcal{A}$ with $\alpha\sim\beta$, we have
\begin{equation}\label{eq-ae-07}
 \|L_{\alpha}\|_{3}+\|L_{\alpha\beta}\|_{3}\le Cn^{-1/4}.
\end{equation}
\item For $\alpha=(i,r)\in\mathcal{A}$, we have
\begin{equation}\label{eq-ae-08}
 \|Q-Q_{\mathcal{I}_{\alpha}}\|_{12/7}\le C\{r^{7/12}n^{-3/4}+r^{5/6}n^{-7/8}+r/n\}.
\end{equation}
\item For $\alpha,\beta\in\mathcal{A}$ with $\alpha\sim\beta$, we have
\begin{equation}\label{eq-ae-09}
 \|W_{\mathcal{I}_{\beta}}-W_{\mathcal{I}_{\alpha}\cup\mathcal{I}_{\beta}}\|_{3}
 +\|Q_{\mathcal{I}_{\beta}}-Q_{\mathcal{I}_{\alpha}\cup\mathcal{I}_{\beta}}\|_{3}\le C(|\mathcal{I}_{\alpha}|/n)^{1/2}.
\end{equation}
\item We have
\begin{equation}\label{eq-ae-10}
 \begin{aligned}
 \sum_{\alpha\preceq\beta}\bigl\{&|\mathcal{I}_{\beta}|^{1/2}(\|\xi_{\alpha}\eta_{\alpha\beta}\|_{3/2}+\|\eta_{\beta\alpha}\eta_{\alpha\beta}\|_{3/2})\\
 &+|\mathcal{I}_{\alpha}|^{1/2}(\|\xi_{\alpha}P_{\mathcal{I}_{\alpha}}\xi_{\beta}\|_{3}+\|\eta_{\beta\alpha}P_{\mathcal{I}_{\alpha}}\xi_{\beta}\|_{3})\bigr\}\le C.
 \end{aligned}
\end{equation}
\item We have
\begin{equation}\label{eq-ae-11}
 \begin{aligned}
 &\sum_{\alpha\sim\beta}\mathbb{E}\bigl[|\xi_{\alpha}\eta_{\alpha\beta}(L_{\alpha}-L_{\alpha\beta})|(1+|W|+|W_{\mathcal{I}_{\alpha}}|)\bigr]\\
 &\quad+\sum_{\alpha}\mathbb{E}\biggl[|\xi_{\alpha}|\,\biggl|Q-Q_{\mathcal{I}_{\alpha}}-2\sum_{\beta:\,\beta\sim\alpha}\eta_{\alpha\beta}L_{\beta\alpha}\biggr|(1+|W_{\mathcal{I}_{\alpha}}|)\biggr]\le Cn^{-1/2}.
 \end{aligned}
\end{equation}
\end{enumerate}
\end{lemma}

We also need $L^{2}$ bounds for the two sums obtained by multiplying
$\xi_{\alpha}\eta_{\alpha\beta}$ by $L_{\alpha\beta}$ and $L_{\beta\alpha}$,
respectively.

\begin{lemma}\label{sep:main}
For sufficiently large $n$, we have
\begin{equation}\label{eq-ae-12}
 \biggl\|\sum_{\alpha\sim\beta}\xi_{\alpha}\eta_{\alpha\beta}L_{\alpha\beta}\biggr\|_{2}
 +\biggl\|\sum_{\alpha\sim\beta}\xi_{\alpha}\eta_{\alpha\beta}L_{\beta\alpha}\biggr\|_{2}\le Cn^{-1/2}.
\end{equation}
\end{lemma}

For $x\in\mathbb{R}$, recall from~\eqref{eq-ab-11} that $G_{x}=W-x(Q-1)/2$,
where $\mathbb{E}W=0$, $\mathbb{E}W^{2}=1$ and $Q=\|F\|^{2}\ge0$.
For a finite set $\mathcal{D}\subset\mathbb{Z}$, let
\[
 G_{\mathcal{D}}=W_{\mathcal{D}}-\frac{x}{2}(Q_{\mathcal{D}}-1).
\]
For real numbers $a_{1},\ldots,a_{k}$, let $\operatorname{co}\{a_{1},\ldots,a_{k}\}=[\min_{1\le i\le k}a_{i},\max_{1\le i\le k}a_{i}]$.
Subtracting
\eqref{eq-ae-01} at $y=b$ from the same identity at $y=a$, we have
\begin{equation}\label{eq-ae-02}
 f_{x}'(a)-f_{x}'(b)=h_{x}(a)-h_{x}(b)+\boldsymbol{1}_{\{a\le x\}}-\boldsymbol{1}_{\{b\le x\}},
 \qquad a,b\in\mathbb{R}.
\end{equation}
The two indicators in~\eqref{eq-ae-02} can differ only if $x$ lies between $a$ and $b$.
The next lemma bounds sums of weighted probabilities for each of the two events
$x\in\operatorname{co}\{G_{x},G_{\mathcal{I}_{\alpha}\cup\mathcal{I}_{\beta}}\}$ and
$x\in\operatorname{co}\{G_{x},G_{\mathcal{D}},G_{x}-(W-W_{\mathcal{D}})\}$.

\begin{lemma}\label{lem:weak-interval}
For $\alpha\preceq\beta$, let $(M,\mathcal{D})$ be one of
\[
 \begin{gathered}
 (\xi_{\alpha}\eta_{\alpha\beta},\,\mathcal{I}_{\alpha}),\qquad
 (\xi_{\alpha}\eta_{\alpha\beta}-\mathbb{E}\xi_{\alpha}\eta_{\alpha\beta},\,\mathcal{I}_{\alpha}),\qquad
 (\eta_{\beta\alpha}\eta_{\alpha\beta},\,\mathcal{I}_{\beta}),\qquad
 (\eta_{\beta\alpha}\eta_{\alpha\beta}-\mathbb{E}\eta_{\beta\alpha}\eta_{\alpha\beta},\,\mathcal{I}_{\beta}),
 \end{gathered}
\]
where the same choice is made for all pairs $\alpha\preceq\beta$. Let $\mathcal{E}(x)$ be either of the events
\[
 \{x\in\operatorname{co}\{G_{x},G_{\mathcal{I}_{\alpha}\cup\mathcal{I}_{\beta}}\}\}
 \quad\text{or}\quad
 \{x\in\operatorname{co}\{G_{x},\,G_{\mathcal{D}},\,G_{x}-(W-W_{\mathcal{D}})\}\}.
\]
Then there exists a constant $C>0$, depending only on $M_{0}$ and $C_{0}$,
such that for all sufficiently large $n$ and both choices
$L=L_{\alpha\beta}$ and $L=L_{\beta\alpha}$, we have
\[
 \sup_{x\in\mathbb{R}}\sum_{\alpha\preceq\beta}
       \mathbb{E}[|M|\boldsymbol{1}_{\mathcal{E}(x)}]\le Cn^{-1/2},
 \qquad
 \sup_{x\in\mathbb{R}}|x|\sum_{\alpha\preceq\beta}
       \mathbb{E}[|ML|\boldsymbol{1}_{\mathcal{E}(x)}]
       \le Cn^{-3/4}.
\]
\end{lemma}

For $\alpha\preceq\beta$ and $0\le t\le1$, define the event
\begin{equation}\label{eq-ae-13}
 \mathcal{E}_{t}^{\mathrm{num}}(x)=\bigl\{x\in\operatorname{co}\bigl\{G_{x}-t(W-W_{\mathcal{I}_{\beta}}),
   G_{\mathcal{I}_{\alpha}}-t(W_{\mathcal{I}_{\alpha}}-W_{\mathcal{I}_{\alpha}\cup\mathcal{I}_{\beta}})\bigr\}\bigr\}.
\end{equation}

We next bound
$\sum_{\alpha\preceq\beta}\mathbb{E}\bigl[|\eta_{\beta\alpha}P_{\mathcal{I}_{\alpha}}\xi_{\beta}|\boldsymbol{1}_{\mathcal{E}_{t}^{\mathrm{num}}(x)}\bigr]$
uniformly over $x\in\mathbb{R}$ and $0\le t\le1$.

\begin{lemma}\label{lem:compensated-interval}
There exists a constant $C>0$, depending only on $M_{0}$ and $C_{0}$,
such that for all sufficiently large $n$ we have
\[
 \sup_{\substack{x\in\mathbb{R}\\0\le t\le1}}
       \sum_{\alpha\preceq\beta}\mathbb{E}\bigl[|\eta_{\beta\alpha}P_{\mathcal{I}_{\alpha}}\xi_{\beta}|\boldsymbol{1}_{\mathcal{E}_{t}^{\mathrm{num}}(x)}\bigr]
       \le Cn^{-1/2}.
\]
\end{lemma}

For $\alpha\preceq\beta$ and $0\le t\le1$, we  define
\begin{equation}\label{eq:stein-denominator-event}
 \mathcal{E}_{t}^{\mathrm{den}}(x)=\bigl\{x\in\operatorname{co}\bigl\{G_{\mathcal{I}_{\beta}}-\tfrac{tx}{2}(Q-Q_{\mathcal{I}_{\beta}}),
   G_{\mathcal{I}_{\alpha}\cup\mathcal{I}_{\beta}}-\tfrac{tx}{2}(Q_{\mathcal{I}_{\alpha}}-Q_{\mathcal{I}_{\alpha}\cup\mathcal{I}_{\beta}})\bigr\}\bigr\}.
\end{equation}
In both~\eqref{eq-ae-13} and~\eqref{eq:stein-denominator-event}, the second point is obtained from the first by replacing $W$, $Q$, $W_{\mathcal{I}_{\beta}}$ and $Q_{\mathcal{I}_{\beta}}$ by $W_{\mathcal{I}_{\alpha}}$, $Q_{\mathcal{I}_{\alpha}}$, $W_{\mathcal{I}_{\alpha}\cup\mathcal{I}_{\beta}}$ and $Q_{\mathcal{I}_{\alpha}\cup\mathcal{I}_{\beta}}$, respectively. Thus the second point is a function of $\{\varepsilon_{k},k\notin\mathcal{I}_{\alpha}\}$.
Note that $\mathcal{E}_{0}^{\mathrm{num}}(x)=\{x\in\operatorname{co}\{G_{x},G_{\mathcal{I}_{\alpha}}\}\}$.

The next lemma gives uniform bounds in $x$ when the weight in
Lemma~\ref{lem:compensated-interval} is multiplied by $|xL_{\beta\alpha}|$ in the estimate
for $\mathcal{E}_{t}^{\mathrm{num}}(x)$ and by $|xL_{\alpha\beta}|$ in the estimate
for $\mathcal{E}_{t}^{\mathrm{den}}(x)$.

\begin{lemma}\label{lem:far-interval}
There exists a constant $C>0$, depending only on $M_{0}$ and $C_{0}$,
such that for all sufficiently large $n$ we have
\[
 \begin{aligned}
 \sup_{x\in\mathbb{R}}|x|\sum_{\alpha\preceq\beta}
 \mathbb{E}\biggl[|\eta_{\beta\alpha}P_{\mathcal{I}_{\alpha}}\xi_{\beta}L_{\beta\alpha}|\biggl\{
     \int_{0}^{1}\boldsymbol{1}_{\mathcal{E}_{t}^{\mathrm{num}}(x)}\,dt
       +\boldsymbol{1}_{\mathcal{E}_{0}^{\mathrm{num}}(x)}\biggr\}\biggr]
 &\le Cn^{-1/2},\\
 \sup_{x\in\mathbb{R}}|x|\sum_{\alpha\preceq\beta}
 \mathbb{E}\biggl[|\eta_{\beta\alpha}P_{\mathcal{I}_{\alpha}}\xi_{\beta}L_{\alpha\beta}|\biggl\{
     \int_{0}^{1}\boldsymbol{1}_{\mathcal{E}_{t}^{\mathrm{den}}(x)}\,dt
       +\boldsymbol{1}_{\mathcal{E}_{0}^{\mathrm{num}}(x)}\biggr\}\biggr]
 &\le Cn^{-1/2}.
 \end{aligned}
\]
\end{lemma}
Now, we provide the proof of Proposition \ref{prop:linearized-normal}.
\begin{proof}[Proof of Proposition~\ref{prop:linearized-normal}]
Let $n$ be sufficiently large. We first assume that $x\ge0$. Taking expectations in Stein's equation~\eqref{eq-ae-01} with $y=G_{x}$, we obtain
\begin{equation}\label{eq-ae-14}
 \mathbb{P}(G_{x}\le x)-\Phi(x)=\mathbb{E}[f_{x}'(G_{x})-G_{x}f_{x}(G_{x})].
\end{equation}
Writing $W$ and $Q$ in terms of the variables $\xi_{\alpha}$, we have
\begin{equation}\label{eq-ae-03}
 W=\sum_{\alpha}\xi_{\alpha},\qquad
 Q=\sum_{\alpha,\beta\in\mathcal{A}}A_{\alpha\beta}\xi_{\alpha}\xi_{\beta}.
\end{equation}
By the definition of the centered variable $Y_{i,[r]}$, we have
$\mathbb{E}\xi_{\alpha}=0$ and $\xi_{\alpha}$ is measurable with respect
to $\sigma(\varepsilon_{k}:k\in\mathcal{I}_{\alpha})$. If $\alpha\not\sim\beta$,
then the two sets of coordinates are disjoint. The independence of the
$\varepsilon_{k}$ therefore gives $\mathbb{E}(\xi_{\alpha}\xi_{\beta})=0$.
Combining~\eqref{eq-ae-03} and~\eqref{eq-ae-05}, we have
\[
 Q-\mathbb{E}Q=\sum_{\alpha}\xi_{\alpha}L_{\alpha}
 +\sum_{\alpha\sim\beta}A_{\alpha\beta}(\xi_{\alpha}\xi_{\beta}-\mathbb{E}\xi_{\alpha}\xi_{\beta}),
\]
and hence
\begin{equation}\label{eq-ae-15}
 G_{x}=\sum_{\alpha}\xi_{\alpha}(1-xL_{\alpha}/2)
 -\frac{x}{2}\sum_{\alpha\sim\beta}A_{\alpha\beta}(\xi_{\alpha}\xi_{\beta}-\mathbb{E}\xi_{\alpha}\xi_{\beta})
 -\frac{x}{2}(\mathbb{E}Q-1).
\end{equation}
Note that $\xi_{\alpha}$ and $\xi_{\beta}$ depend only on the coordinates in
$\mathcal{I}_{\alpha}$ and $\mathcal{I}_{\beta}$, respectively.
Moreover, $L_{\alpha}$ and $G_{\mathcal{I}_{\alpha}}$ depend only on the coordinates
outside $\mathcal{I}_{\alpha}$, and $G_{\mathcal{I}_{\alpha}\cup\mathcal{I}_{\beta}}$
depends only on the coordinates outside $\mathcal{I}_{\alpha}\cup\mathcal{I}_{\beta}$.
By independence of the coordinates, $\xi_{\alpha}$ is independent of $(L_{\alpha},G_{\mathcal{I}_{\alpha}})$, and $\xi_{\alpha}\xi_{\beta}$ is independent of $G_{\mathcal{I}_{\alpha}\cup\mathcal{I}_{\beta}}$. Since $\mathbb{E}\xi_{\alpha}=0$, we have
\[
 \mathbb{E}[\xi_{\alpha}(1-xL_{\alpha}/2)f_{x}(G_{\mathcal{I}_{\alpha}})]=0,\qquad
 \mathbb{E}[(\xi_{\alpha}\xi_{\beta}-\mathbb{E}\xi_{\alpha}\xi_{\beta})f_{x}(G_{\mathcal{I}_{\alpha}\cup\mathcal{I}_{\beta}})]=0.
\]
Hence, by~\eqref{eq-ae-15}, we have
\begin{equation}\label{eq-ae-16}
 \mathbb{E}[G_{x}f_{x}(G_{x})]
 =\sum_{\alpha}\mathbb{E}[\xi_{\alpha}(1-xL_{\alpha}/2)\{f_{x}(G_{x})-f_{x}(G_{\mathcal{I}_{\alpha}})\}]-I_{1}-I_{2},
\end{equation}
where
\begin{align*}
 I_{1}&=\frac{x}{2}(\mathbb{E}Q-1)\,\mathbb{E}f_{x}(G_{x}),\\
 I_{2}&=\frac{x}{2}\sum_{\alpha\sim\beta}A_{\alpha\beta}\,
        \mathbb{E}[(\xi_{\alpha}\xi_{\beta}-\mathbb{E}\xi_{\alpha}\xi_{\beta})\{f_{x}(G_{x})-f_{x}(G_{\mathcal{I}_{\alpha}\cup\mathcal{I}_{\beta}})\}].
\end{align*}
To expand $f_{x}(G_{x})-f_{x}(G_{\mathcal{I}_{\alpha}})$ in the first term
on the right-hand side of~\eqref{eq-ae-16}, note that
\[
 G_{x}-(W-W_{\mathcal{I}_{\alpha}})
 =G_{\mathcal{I}_{\alpha}}-\frac{x}{2}(Q-Q_{\mathcal{I}_{\alpha}}).
\]
By the absolute continuity of $f_{x}$ on each finite interval, we have
\[
\begin{aligned}
 f_{x}(G_{x})-f_{x}\bigl(G_{x}-(W-W_{\mathcal{I}_{\alpha}})\bigr)
 &=(W-W_{\mathcal{I}_{\alpha}})\int_{0}^{1}
       f_{x}'\bigl(G_{x}-t(W-W_{\mathcal{I}_{\alpha}})\bigr)\,dt,\\
 f_{x}\bigl(G_{x}-(W-W_{\mathcal{I}_{\alpha}})\bigr)-f_{x}(G_{\mathcal{I}_{\alpha}})
 &=-\frac{x}{2}(Q-Q_{\mathcal{I}_{\alpha}})
    \int_{0}^{1} f_{x}'\bigl(G_{\mathcal{I}_{\alpha}}
                   -\tfrac{tx}{2}(Q-Q_{\mathcal{I}_{\alpha}})\bigr)\,dt .
\end{aligned}
\]
Consequently, we have
\begin{equation}\label{eq-ae-17}
 \begin{aligned}
 f_{x}(G_{x})-f_{x}(G_{\mathcal{I}_{\alpha}})
 &=(W-W_{\mathcal{I}_{\alpha}})\int_{0}^{1}\{f_{x}'(G_{x}-t(W-W_{\mathcal{I}_{\alpha}}))-f_{x}'(G_{x})\}\,dt\\
 &\quad+(W-W_{\mathcal{I}_{\alpha}})f_{x}'(G_{x})-\frac{x}{2}(Q-Q_{\mathcal{I}_{\alpha}})\Psi_{\alpha},
 \end{aligned}
\end{equation}
where
\[
 \Psi_{\alpha}=\int_{0}^{1}f_{x}'\bigl(G_{\mathcal{I}_{\alpha}}-\tfrac{tx}{2}(Q-Q_{\mathcal{I}_{\alpha}})\bigr)\,dt.
\]
Since $P_{\mathcal{I}_{\alpha}}\xi_{\beta}$ is independent of $\xi_{\alpha}$, we have
\begin{equation}\label{eq-ae-18}
 \mathbb{E}[\xi_{\alpha}\eta_{\alpha\beta}]=\mathbb{E}\xi_{\alpha}\xi_{\beta},\qquad
 \sum_{\alpha\sim\beta}\mathbb{E}\xi_{\alpha}\xi_{\beta}=\mathbb{E}W^{2}=1.
\end{equation}
Moreover, $\xi_{\alpha}\eta_{\alpha\beta}$ is a function of $\{\varepsilon_{k},k\in\mathcal{I}_{\alpha}\cup\mathcal{I}_{\beta}\}$, and hence independent of $G_{\mathcal{I}_{\alpha}\cup\mathcal{I}_{\beta}}$. Consequently, we have
\[
 \mathbb{E}\bigl[(\xi_{\alpha}\eta_{\alpha\beta}
       -\mathbb{E}\xi_{\alpha}\xi_{\beta})
       f_{x}'(G_{\mathcal{I}_{\alpha}\cup\mathcal{I}_{\beta}})\bigr]=0 .
\]
If $\alpha\not\sim\beta$, then $P_{\mathcal{I}_{\alpha}}\xi_{\beta}=\xi_{\beta}$ and $\eta_{\alpha\beta}=0$. Hence
\begin{equation}\label{eq-ae-04}
 W-W_{\mathcal{I}_{\alpha}}=\sum_{\beta:\,\beta\sim\alpha}\eta_{\alpha\beta}.
\end{equation}
By~\eqref{eq-ae-04}, \eqref{eq-ae-18} and the independence of
$\xi_{\alpha}\eta_{\alpha\beta}$ and $G_{\mathcal{I}_{\alpha}\cup\mathcal{I}_{\beta}}$, we have
\begin{equation}\label{eq-ae-19}
 \begin{aligned}
 &\sum_{\alpha}\mathbb{E}\bigl[\xi_{\alpha}(W-W_{\mathcal{I}_{\alpha}})f_{x}'(G_{x})\bigr]\\
 &\quad=\sum_{\alpha\sim\beta}\mathbb{E}\bigl[\xi_{\alpha}\eta_{\alpha\beta}f_{x}'(G_{x})\bigr]\\
 &\quad=\underbrace{\biggl(\sum_{\alpha\sim\beta}\mathbb{E}[\xi_{\alpha}\xi_{\beta}]\biggr)}_{=1}
     \mathbb{E}f_{x}'(G_{x})
   +\sum_{\alpha\sim\beta}\mathbb{E}\bigl[
     (\xi_{\alpha}\eta_{\alpha\beta}-\mathbb{E}[\xi_{\alpha}\xi_{\beta}])f_{x}'(G_{x})\bigr]\\
 &\quad=\mathbb{E}f_{x}'(G_{x})
   +\sum_{\alpha\sim\beta}\mathbb{E}\bigl[
     (\xi_{\alpha}\eta_{\alpha\beta}-\mathbb{E}[\xi_{\alpha}\xi_{\beta}])
     \{f_{x}'(G_{x})-f_{x}'(G_{\mathcal{I}_{\alpha}\cup\mathcal{I}_{\beta}})\}\bigr].
 \end{aligned}
\end{equation}
We now  rewrite the first term on the right-hand side of~\eqref{eq-ae-16}.
For each $\alpha\in\mathcal{A}$, we have
\begin{align}\label{eq-ae-19a}
	\begin{aligned}
 (Q-Q_{\mathcal{I}_{\alpha}})\Psi_{\alpha}
 &=\biggl(Q-Q_{\mathcal{I}_{\alpha}}
       -2\sum_{\beta:\,\beta\sim\alpha}\eta_{\alpha\beta}L_{\beta\alpha}\biggr)\Psi_{\alpha}\\
 &\quad+2\sum_{\beta:\,\beta\sim\alpha}\eta_{\alpha\beta}L_{\beta\alpha}
                 \{\Psi_{\alpha}-f_{x}'(G_{x})\}
       +2\sum_{\beta:\,\beta\sim\alpha}\eta_{\alpha\beta}L_{\beta\alpha} f_{x}'(G_{x}),
\end{aligned}
\end{align}
and, by~\eqref{eq-ae-04},
\begin{align}\label{eq-ae-19b}
\begin{aligned}
 &-x\xi_{\alpha}\sum_{\beta:\,\beta\sim\alpha}\eta_{\alpha\beta}L_{\beta\alpha}f_{x}'(G_{x})
   -\frac{x}{2}\xi_{\alpha}L_{\alpha}(W-W_{\mathcal{I}_{\alpha}})f_{x}'(G_{x})\\
 &\qquad=-x\sum_{\beta:\,\beta\sim\alpha}\xi_{\alpha}\eta_{\alpha\beta}
          (L_{\beta\alpha}+L_{\alpha}/2)f_{x}'(G_{x}).
\end{aligned}
\end{align}
Multiplying~\eqref{eq-ae-17} by $\xi_{\alpha}(1-xL_{\alpha}/2)$, taking expectations,
summing over $\alpha\in\mathcal{A}$, and applying~\eqref{eq-ae-19}--\eqref{eq-ae-19b}, we obtain
\begin{equation}\label{eq-ae-20}
 \sum_{\alpha}\mathbb{E}[\xi_{\alpha}(1-xL_{\alpha}/2)\{f_{x}(G_{x})-f_{x}(G_{\mathcal{I}_{\alpha}})\}]
 =\mathbb{E}f_{x}'(G_{x})-I_{3}-I_{4}-I_{5}-I_{6}-I_{7}-I_{8},
\end{equation}
where
\begin{align*}
 I_{3}&=-\sum_{\alpha\sim\beta}
  \mathbb{E}[(\xi_{\alpha}\eta_{\alpha\beta}-\mathbb{E}\xi_{\alpha}\xi_{\beta})\{f_{x}'(G_{x})-f_{x}'(G_{\mathcal{I}_{\alpha}\cup\mathcal{I}_{\beta}})\}],\\
 I_{4}&=x\sum_{\alpha\sim\beta}
  \mathbb{E}[\xi_{\alpha}\eta_{\alpha\beta}(L_{\beta\alpha}+L_{\alpha}/2)f_{x}'(G_{x})],\\
 I_{5}&=-\sum_{\alpha}
  \mathbb{E}\biggl[\xi_{\alpha}(1-xL_{\alpha}/2)(W-W_{\mathcal{I}_{\alpha}})\int_{0}^{1}\{f_{x}'(G_{x}-t(W-W_{\mathcal{I}_{\alpha}}))-f_{x}'(G_{x})\}\,dt\biggr],\\
 I_{6}&=x\sum_{\alpha\sim\beta}
  \mathbb{E}[\xi_{\alpha}\eta_{\alpha\beta}L_{\beta\alpha}\{\Psi_{\alpha}-f_{x}'(G_{x})\}],\\
 I_{7}&=\frac{x}{2}\sum_{\alpha}\mathbb{E}\biggl[\xi_{\alpha}\biggl\{Q-Q_{\mathcal{I}_{\alpha}}-2\sum_{\beta:\,\beta\sim\alpha}\eta_{\alpha\beta}L_{\beta\alpha}\biggr\}\Psi_{\alpha}\biggr],\\
 I_{8}&=-\frac{x^{2}}{4}\sum_{\alpha}\mathbb{E}[\xi_{\alpha}L_{\alpha}(Q-Q_{\mathcal{I}_{\alpha}})\Psi_{\alpha}].
\end{align*}
Combining~\eqref{eq-ae-14}, \eqref{eq-ae-16} and~\eqref{eq-ae-20}, we have
\begin{equation}\label{eq-ae-21}
 \mathbb{P}(G_{x}\le x)-\Phi(x)=I_{1}+I_{2}+I_{3}+I_{4}+I_{5}+I_{6}+I_{7}+I_{8}.
\end{equation}
It suffices to prove that \[|I_{k}|\le Cn^{-1/2} \text{ for } 1\le k\le8.\]
To prove this, we first prove some preliminary inequalities and identities. Let $\mathcal{D}$ be $\mathcal{I}_{\alpha}$ or $\mathcal{I}_{\alpha}\cup\mathcal{I}_{\beta}$ with $\alpha\sim\beta$. Then $\mathcal{D}$ is an interval of integers with $|\mathcal{D}|\le4m$. By Lemma~\ref{lem:denominator-interface}, we have $Q_{\mathcal{D}}\ge0$ and
\begin{equation}\label{eq-ae-22}
 \begin{gathered}
 \|W-W_{\mathcal{D}}\|_{3}+\|Q-Q_{\mathcal{D}}\|_{3}\le C(|\mathcal{D}|/n)^{1/2},\qquad
 \|W\|_{p}+\|W_{\mathcal{D}}\|_{p}\le C_{p}\quad(p\ge2),\\
 \|W-W_{\mathcal{D}}\|_{p}\le C_{p}\{(|\mathcal{D}|/n)^{1/2}+|\mathcal{D}|^{1/p}n^{-3/(2p)}\}\quad(p>3).
 \end{gathered}
\end{equation}
For $\alpha=(i,r)\in\mathcal{A}$, we have $|\mathcal{I}_{\alpha}|=2r-1$. By~\eqref{eq:conc-shell} and Lemma~\ref{lem:lin}, we have
\begin{equation}\label{eq-ae-23}
 \|\xi_{\alpha}\|_{3}\le C\delta_{[r]}n^{-1/2},\qquad
 \sum_{r\in\mathcal{R}_{m}}r\,\delta_{[r]}\le C.
\end{equation}
For $a,b\in\mathbb{R}$, we have
\begin{equation}\label{eq-ae-24}
 |\boldsymbol{1}_{\{a\le x\}}-\boldsymbol{1}_{\{b\le x\}}|\le\boldsymbol{1}_{\{x\in\operatorname{co}\{a,b\}\}}.
\end{equation}
Every ordered pair $(\alpha,\beta)\in\mathcal{A}^{2}$ with $\alpha\sim\beta$ satisfies $\alpha\preceq\beta$ or $\beta\preceq\alpha$. Hence, for every function $g$ on $\mathcal{A}^{2}$, we have
\begin{equation}\label{eq-ae-25}
 \biggl|\sum_{\alpha\sim\beta}g(\alpha,\beta)\biggr|
 \le\sum_{\alpha\preceq\beta}\{|g(\alpha,\beta)|+|g(\beta,\alpha)|\}.
\end{equation}
Let $\alpha\preceq\beta$. Since $\xi_{\beta}=\eta_{\alpha\beta}+P_{\mathcal{I}_{\alpha}}\xi_{\beta}$, we have
\begin{equation}\label{eq-ae-26}
 \xi_{\alpha}\xi_{\beta}=\xi_{\alpha}\eta_{\alpha\beta}+\xi_{\alpha}P_{\mathcal{I}_{\alpha}}\xi_{\beta},\qquad
 \xi_{\beta}\eta_{\beta\alpha}=\eta_{\beta\alpha}\eta_{\alpha\beta}+\eta_{\beta\alpha}P_{\mathcal{I}_{\alpha}}\xi_{\beta}.
\end{equation}
Note that $\xi_{\alpha}$ and $\eta_{\beta\alpha}=\xi_{\alpha}-P_{\mathcal{I}_{\beta}}\xi_{\alpha}$ are functions of $\{\varepsilon_{k},k\in\mathcal{I}_{\alpha}\}$ with mean zero, and that $P_{\mathcal{I}_{\alpha}}\xi_{\beta}$ is a function of $\{\varepsilon_{k},k\notin\mathcal{I}_{\alpha}\}$. Hence, for every random variable $U$ such that $U$ is a function of $\{\varepsilon_{k},k\notin\mathcal{I}_{\alpha}\}$ and $\mathbb{E}|U|<\infty$, we have
\begin{equation}\label{eq-ae-27}
 \mathbb{E}[\xi_{\alpha}P_{\mathcal{I}_{\alpha}}\xi_{\beta}\,U]=0,\qquad
 \mathbb{E}[\eta_{\beta\alpha}P_{\mathcal{I}_{\alpha}}\xi_{\beta}\,U]=0.
\end{equation}
By~\eqref{eq-ae-18}, \eqref{eq-ae-26} and~\eqref{eq-ae-27} with $U=1$, we have
\begin{equation}\label{eq-ae-28}
 \mathbb{E}[\xi_{\alpha}\eta_{\alpha\beta}]=\mathbb{E}[\eta_{\beta\alpha}\eta_{\alpha\beta}]=\mathbb{E}[\xi_{\beta}\eta_{\beta\alpha}]=\mathbb{E}\xi_{\alpha}\xi_{\beta}.
\end{equation}

With these preliminary estimates in hand, we return to bounding $I_{1},\ldots,I_{8}$.

\medskip
\noindent\emph{(i) Upper bound for $I_{1}$.} Taking $j=1$, $w=W$ and $q=Q$ in Lemma~\ref{lem:stein-path}(i) gives
\begin{equation}\label{eq-ae-29}
 x|f_{x}(G_{x})|+x|f_{x}'(G_{x})|\le C(1+|W|).
\end{equation}
Since $\mathbb{E}|W|\le(\mathbb{E}W^{2})^{1/2}=1$, applying
\eqref{eq-ae-29} and Lemma~\ref{lem:rc-bias} to the definition of $I_{1}$, we have
\begin{equation}\label{eq-ae-30}
 |I_{1}|\le C|\mathbb{E}Q-1|\,\mathbb{E}(1+|W|)\le Cn^{-1/2}.
\end{equation}

\medskip
\noindent\emph{(ii) Upper bound for $I_{2}$.} Let $\mathcal{D}=\mathcal{I}_{\alpha}$ or
$\mathcal{D}=\mathcal{I}_{\alpha}\cup\mathcal{I}_{\beta}$ with $\alpha\sim\beta$.
We first prove that
\begin{equation}\label{eq-ae-31}
 x|f_{x}(G_{x})-f_{x}(G_{\mathcal{D}})|+|h_{x}(G_{x})-h_{x}(G_{\mathcal{D}})|
 \le C(|W-W_{\mathcal{D}}|+|Q-Q_{\mathcal{D}}|)(1+W_{\mathcal{D}}^{2}).
\end{equation}
Note that $G_{x}-G_{\mathcal{D}}=(W-W_{\mathcal{D}})-\frac{x}{2}(Q-Q_{\mathcal{D}})$ and
\[
 G_{\mathcal{D}}+t(G_{x}-G_{\mathcal{D}})=(1-t)W_{\mathcal{D}}+tW-\frac{x}{2}\{(1-t)Q_{\mathcal{D}}+tQ-1\},\qquad 0\le t\le1.
\]
At points of this segment, Lemma~\ref{lem:stein-path}(ii) with $j=1,2$
bounds $x|f_{x}'|$ and $x^{2}|f_{x}'|$ by $C(1+W^{2}+W_{\mathcal{D}}^{2})$.
Taking $j=0,1$ gives the same bound for $|h_{x}'|$ and $x|h_{x}'|$.
Integrating along the segment and using
$|G_{x}-G_{\mathcal{D}}|\le|W-W_{\mathcal{D}}|+x|Q-Q_{\mathcal{D}}|/2$, we have
\[
 x|f_{x}(G_{x})-f_{x}(G_{\mathcal{D}})|+|h_{x}(G_{x})-h_{x}(G_{\mathcal{D}})|
 \le C(|W-W_{\mathcal{D}}|+|Q-Q_{\mathcal{D}}|)(1+W^{2}+W_{\mathcal{D}}^{2}).
\]
If $|W-W_{\mathcal{D}}|\le1$, then $W^{2}\le2W_{\mathcal{D}}^{2}+2$, and~\eqref{eq-ae-31} follows. If $|W-W_{\mathcal{D}}|>1$, then, by Lemma~\ref{lem:stein-path}, we have
\[
 x|f_{x}(G_{x})-f_{x}(G_{\mathcal{D}})|+|h_{x}(G_{x})-h_{x}(G_{\mathcal{D}})|
 \le C(1+|W|+|W_{\mathcal{D}}|)\le C(1+|W_{\mathcal{D}}|)|W-W_{\mathcal{D}}|.
\]
This proves~\eqref{eq-ae-31}.

Let $\alpha\preceq\beta$, and let $g$ be either $xf_{x}$ or $h_{x}$. Let $M$ be either $\xi_{\alpha}\eta_{\alpha\beta}$ or $\eta_{\beta\alpha}\eta_{\alpha\beta}$. Then $M$ is a function of $\{\varepsilon_{k},k\in\mathcal{I}_{\alpha}\cup\mathcal{I}_{\beta}\}$, and hence independent of $W_{\mathcal{I}_{\alpha}\cup\mathcal{I}_{\beta}}$. In particular,
\[
 \|(M-\mathbb{E}M)(1+W_{\mathcal{I}_{\alpha}\cup\mathcal{I}_{\beta}}^{2})\|_{3/2}
 =\|M-\mathbb{E}M\|_{3/2}\|1+W_{\mathcal{I}_{\alpha}\cup\mathcal{I}_{\beta}}^{2}\|_{3/2}.
\]
Applying H\"{o}lder's inequality with exponents $3/2$ and $3$ to
\eqref{eq-ae-31} with $\mathcal{D}=\mathcal{I}_{\alpha}\cup\mathcal{I}_{\beta}$,
and using \eqref{eq-ae-22} and $|\mathcal{I}_{\alpha}\cup\mathcal{I}_{\beta}|\le2|\mathcal{I}_{\beta}|$, we have
\begin{equation}\label{eq-ae-32}
 \begin{aligned}
 &|\mathbb{E}[(M-\mathbb{E}M)\{g(G_{x})-g(G_{\mathcal{I}_{\alpha}\cup\mathcal{I}_{\beta}})\}]|\\
 &\qquad\le C\|M-\mathbb{E}M\|_{3/2}\|1+W_{\mathcal{I}_{\alpha}\cup\mathcal{I}_{\beta}}^{2}\|_{3/2}
      (\|W-W_{\mathcal{I}_{\alpha}\cup\mathcal{I}_{\beta}}\|_{3}+\|Q-Q_{\mathcal{I}_{\alpha}\cup\mathcal{I}_{\beta}}\|_{3})\\
 &\qquad\le C\|M\|_{3/2}(|\mathcal{I}_{\beta}|/n)^{1/2}.
 \end{aligned}
\end{equation}
Let $N$ be either $\xi_{\alpha}P_{\mathcal{I}_{\alpha}}\xi_{\beta}$ or $\eta_{\beta\alpha}P_{\mathcal{I}_{\alpha}}\xi_{\beta}$. By~\eqref{eq-ae-27} with $U=g(G_{\mathcal{I}_{\alpha}\cup\mathcal{I}_{\beta}})$ and with $U=g(G_{\mathcal{I}_{\alpha}})$, we have $\mathbb{E}[Ng(G_{\mathcal{I}_{\alpha}\cup\mathcal{I}_{\beta}})]=\mathbb{E}[Ng(G_{\mathcal{I}_{\alpha}})]=0$. Hence, by~\eqref{eq-ae-31} with $\mathcal{D}=\mathcal{I}_{\alpha}$, H\"{o}lder's inequality and~\eqref{eq-ae-22}, we obtain
\begin{equation}\label{eq-ae-33}
 \begin{aligned}
 |\mathbb{E}[N\{g(G_{x})-g(G_{\mathcal{I}_{\alpha}\cup\mathcal{I}_{\beta}})\}]|
 &=|\mathbb{E}[N\{g(G_{x})-g(G_{\mathcal{I}_{\alpha}})\}]|\\
 &\le C\|N\|_{3}\|1+W_{\mathcal{I}_{\alpha}}^{2}\|_{3}
      (\|W-W_{\mathcal{I}_{\alpha}}\|_{3}+\|Q-Q_{\mathcal{I}_{\alpha}}\|_{3})\\
 &\le C\|N\|_{3}(|\mathcal{I}_{\alpha}|/n)^{1/2}.
 \end{aligned}
\end{equation}
In the definition of $I_{2}$, the terms indexed by $(\alpha,\beta)$ and $(\beta,\alpha)$
are equal since $A_{\alpha\beta}=A_{\beta\alpha}$ and the expectation depends on the pair
only through $\xi_{\alpha}\xi_{\beta}$ and $\mathcal{I}_{\alpha}\cup\mathcal{I}_{\beta}$.
Thus, applying~\eqref{eq-ae-25} to the sum defining $I_{2}$ gives
\[
 |I_{2}|\le\sum_{\alpha\preceq\beta}|A_{\alpha\beta}|\,
 \bigl|\mathbb{E}\bigl[(\xi_{\alpha}\xi_{\beta}-\mathbb{E}\xi_{\alpha}\xi_{\beta})\,
 x\{f_{x}(G_{x})-f_{x}(G_{\mathcal{I}_{\alpha}\cup\mathcal{I}_{\beta}})\}\bigr]\bigr|.
\]
Using $|A_{\alpha\beta}|\le4$ from~\eqref{eq:conc-bartlett-matrix} and expanding
$\xi_{\alpha}\xi_{\beta}-\mathbb{E}\xi_{\alpha}\xi_{\beta}$ by~\eqref{eq-ae-26}
and~\eqref{eq-ae-28}, we obtain
\[
 |I_{2}|\le4\sum_{\alpha\preceq\beta}
 \bigl|\mathbb{E}\bigl[(\xi_{\alpha}\eta_{\alpha\beta}-\mathbb{E}\xi_{\alpha}\eta_{\alpha\beta}+\xi_{\alpha}P_{\mathcal{I}_{\alpha}}\xi_{\beta})\,x\{f_{x}(G_{x})-f_{x}(G_{\mathcal{I}_{\alpha}\cup\mathcal{I}_{\beta}})\}\bigr]\bigr|.
\]
By~\eqref{eq-ae-32} with $M=\xi_{\alpha}\eta_{\alpha\beta}$ and~\eqref{eq-ae-33} with $N=\xi_{\alpha}P_{\mathcal{I}_{\alpha}}\xi_{\beta}$, where $g=xf_{x}$, and by \eqref{eq-ae-10} in Lemma~\ref{lem:stein-moments}, we have
\begin{equation}\label{eq-ae-34}
 |I_{2}|\le C\sum_{\alpha\preceq\beta}\bigl\{\|\xi_{\alpha}\eta_{\alpha\beta}\|_{3/2}(|\mathcal{I}_{\beta}|/n)^{1/2}
 +\|\xi_{\alpha}P_{\mathcal{I}_{\alpha}}\xi_{\beta}\|_{3}(|\mathcal{I}_{\alpha}|/n)^{1/2}\bigr\}\le Cn^{-1/2}.
\end{equation}

\medskip
\noindent\emph{(iii) Upper bound for $I_{3}$.} Using~\eqref{eq-ae-02}, we write $I_{3}=I_{31}+I_{32}$, where
\begin{align*}
 I_{31}&=-\sum_{\alpha\sim\beta}
  \mathbb{E}[(\xi_{\alpha}\eta_{\alpha\beta}-\mathbb{E}\xi_{\alpha}\xi_{\beta})\{h_{x}(G_{x})-h_{x}(G_{\mathcal{I}_{\alpha}\cup\mathcal{I}_{\beta}})\}],\\
 I_{32}&=-\sum_{\alpha\sim\beta}
  \mathbb{E}[(\xi_{\alpha}\eta_{\alpha\beta}-\mathbb{E}\xi_{\alpha}\xi_{\beta})
  (\boldsymbol{1}_{\{G_{x}\le x\}}-\boldsymbol{1}_{\{G_{\mathcal{I}_{\alpha}\cup\mathcal{I}_{\beta}}\le x\}})].
\end{align*}
Let $\alpha\preceq\beta$. It follows from~\eqref{eq-ae-26} and~\eqref{eq-ae-28} that
\begin{equation}\label{eq-ae-35}
 \xi_{\beta}\eta_{\beta\alpha}-\mathbb{E}\xi_{\alpha}\xi_{\beta}
 =(\eta_{\beta\alpha}\eta_{\alpha\beta}-\mathbb{E}\eta_{\beta\alpha}\eta_{\alpha\beta})+\eta_{\beta\alpha}P_{\mathcal{I}_{\alpha}}\xi_{\beta}.
\end{equation}
Hence, by~\eqref{eq-ae-25}, by~\eqref{eq-ae-32} and~\eqref{eq-ae-33} with $g=h_{x}$, and by~\eqref{eq-ae-10}, we obtain
\[
 \begin{aligned}
 |I_{31}|&\le C\sum_{\alpha\preceq\beta}\bigl\{(\|\xi_{\alpha}\eta_{\alpha\beta}\|_{3/2}+\|\eta_{\beta\alpha}\eta_{\alpha\beta}\|_{3/2})(|\mathcal{I}_{\beta}|/n)^{1/2}
 +\|\eta_{\beta\alpha}P_{\mathcal{I}_{\alpha}}\xi_{\beta}\|_{3}(|\mathcal{I}_{\alpha}|/n)^{1/2}\bigr\}\\
 &\le Cn^{-1/2}.
 \end{aligned}
\]
For $I_{32}$, taking $U=\boldsymbol{1}_{\{G_{\mathcal{I}_{\alpha}}\le x\}}-\boldsymbol{1}_{\{G_{\mathcal{I}_{\alpha}\cup\mathcal{I}_{\beta}}\le x\}}$ in~\eqref{eq-ae-27} gives
\[
 \mathbb{E}[\eta_{\beta\alpha}P_{\mathcal{I}_{\alpha}}\xi_{\beta}(\boldsymbol{1}_{\{G_{x}\le x\}}-\boldsymbol{1}_{\{G_{\mathcal{I}_{\alpha}\cup\mathcal{I}_{\beta}}\le x\}})]
 =\mathbb{E}[\eta_{\beta\alpha}P_{\mathcal{I}_{\alpha}}\xi_{\beta}(\boldsymbol{1}_{\{G_{x}\le x\}}-\boldsymbol{1}_{\{G_{\mathcal{I}_{\alpha}}\le x\}})].
\]
Hence, by~\eqref{eq-ae-25}, \eqref{eq-ae-35} and~\eqref{eq-ae-24}, by Lemma~\ref{lem:weak-interval} with $\mathcal{E}(x)=\{x\in\operatorname{co}\{G_{x},G_{\mathcal{I}_{\alpha}\cup\mathcal{I}_{\beta}}\}\}$, and by Lemma~\ref{lem:compensated-interval} with $t=0$, we obtain
\[
 \begin{aligned}
 |I_{32}|
 &\le\sum_{\alpha\preceq\beta}\mathbb{E}\bigl[\bigl(|\xi_{\alpha}\eta_{\alpha\beta}-\mathbb{E}\xi_{\alpha}\eta_{\alpha\beta}|
 +|\eta_{\beta\alpha}\eta_{\alpha\beta}-\mathbb{E}\eta_{\beta\alpha}\eta_{\alpha\beta}|\bigr)\boldsymbol{1}_{\{x\in\operatorname{co}\{G_{x},G_{\mathcal{I}_{\alpha}\cup\mathcal{I}_{\beta}}\}\}}\bigr]\\
 &\quad+\sum_{\alpha\preceq\beta}\mathbb{E}\bigl[|\eta_{\beta\alpha}P_{\mathcal{I}_{\alpha}}\xi_{\beta}|\boldsymbol{1}_{\{x\in\operatorname{co}\{G_{x},G_{\mathcal{I}_{\alpha}}\}\}}\bigr]
 \le Cn^{-1/2}.
 \end{aligned}
\]
Therefore,
\begin{equation}\label{eq-ae-36}
 |I_{3}|\le|I_{31}|+|I_{32}|\le Cn^{-1/2}.
\end{equation}

\medskip
\noindent\emph{(iv) Upper bound for $I_{4}$.} Since $L_{\alpha}=L_{\alpha\beta}+(L_{\alpha}-L_{\alpha\beta})$, we have $I_{4}=I_{41}+I_{42}$, where
\begin{align*}
 I_{41}&=x\,\mathbb{E}\biggl[\biggl\{\sum_{\alpha\sim\beta}\xi_{\alpha}\eta_{\alpha\beta}L_{\beta\alpha}
        +\frac{1}{2}\sum_{\alpha\sim\beta}\xi_{\alpha}\eta_{\alpha\beta}L_{\alpha\beta}\biggr\}f_{x}'(G_{x})\biggr],\\
 I_{42}&=\frac{x}{2}\sum_{\alpha\sim\beta}\mathbb{E}[\xi_{\alpha}\eta_{\alpha\beta}(L_{\alpha}-L_{\alpha\beta})f_{x}'(G_{x})].
\end{align*}
By~\eqref{eq-ae-29}, the Cauchy--Schwarz inequality, $\|W\|_{2}=1$ and Lemma~\ref{sep:main}, we have
\[
 |I_{41}|\le C\|1+|W|\|_{2}\biggl\{\biggl\|\sum_{\alpha\sim\beta}\xi_{\alpha}\eta_{\alpha\beta}L_{\beta\alpha}\biggr\|_{2}
 +\biggl\|\sum_{\alpha\sim\beta}\xi_{\alpha}\eta_{\alpha\beta}L_{\alpha\beta}\biggr\|_{2}\biggr\}\le Cn^{-1/2}.
\]
By~\eqref{eq-ae-29} and~\eqref{eq-ae-11}, we have
\[
 |I_{42}|\le C\sum_{\alpha\sim\beta}\mathbb{E}\bigl[|\xi_{\alpha}\eta_{\alpha\beta}(L_{\alpha}-L_{\alpha\beta})|(1+|W|)\bigr]\le Cn^{-1/2}.
\]
Therefore,
\begin{equation}\label{eq-ae-37}
 |I_{4}|\le|I_{41}|+|I_{42}|\le Cn^{-1/2}.
\end{equation}

\medskip
\noindent\emph{(v) Upper bound for $I_{5}$.} By~\eqref{eq-ae-02}, \eqref{eq-ae-04} and $L_{\alpha}=L_{\alpha\beta}+(L_{\alpha}-L_{\alpha\beta})$, we have $I_{5}=I_{51}+I_{52}+I_{53}+I_{54}$, where
\begin{align*}
 I_{51}&=-\sum_{\alpha}
  \mathbb{E}\biggl[\xi_{\alpha}(1-xL_{\alpha}/2)(W-W_{\mathcal{I}_{\alpha}})\int_{0}^{1}\{h_{x}(G_{x}-t(W-W_{\mathcal{I}_{\alpha}}))-h_{x}(G_{x})\}\,dt\biggr],\\
 I_{52}&=-\sum_{\alpha\sim\beta}
  \mathbb{E}\biggl[\xi_{\alpha}\eta_{\alpha\beta}\int_{0}^{1}(\boldsymbol{1}_{\{G_{x}-t(W-W_{\mathcal{I}_{\alpha}})\le x\}}-\boldsymbol{1}_{\{G_{x}\le x\}})\,dt\biggr],\\
 I_{53}&=\frac{x}{2}\sum_{\alpha\sim\beta}
  \mathbb{E}\biggl[\xi_{\alpha}\eta_{\alpha\beta}L_{\alpha\beta}\int_{0}^{1}(\boldsymbol{1}_{\{G_{x}-t(W-W_{\mathcal{I}_{\alpha}})\le x\}}-\boldsymbol{1}_{\{G_{x}\le x\}})\,dt\biggr],\\
 I_{54}&=\frac{x}{2}\sum_{\alpha\sim\beta}
  \mathbb{E}\biggl[\xi_{\alpha}\eta_{\alpha\beta}(L_{\alpha}-L_{\alpha\beta})\int_{0}^{1}(\boldsymbol{1}_{\{G_{x}-t(W-W_{\mathcal{I}_{\alpha}})\le x\}}-\boldsymbol{1}_{\{G_{x}\le x\}})\,dt\biggr].
\end{align*}
We first consider $I_{51}$. Let $\alpha=(i,r)$. Since $G_{x}-t(W-W_{\mathcal{I}_{\alpha}})=(1-t)W+tW_{\mathcal{I}_{\alpha}}-x(Q-1)/2$, by Lemma~\ref{lem:stein-path}, for $0\le t\le1$, we have
\[
 \begin{aligned}
 |h_{x}(G_{x}-t(W-W_{\mathcal{I}_{\alpha}}))-h_{x}(G_{x})|&\le C|W-W_{\mathcal{I}_{\alpha}}|(1+|W|+|W_{\mathcal{I}_{\alpha}}|),\\
 x|h_{x}(G_{x}-t(W-W_{\mathcal{I}_{\alpha}}))-h_{x}(G_{x})|&\le C|W-W_{\mathcal{I}_{\alpha}}|(1+W^{2}+W_{\mathcal{I}_{\alpha}}^{2}).
 \end{aligned}
\]
Since $|W|\le|W_{\mathcal{I}_{\alpha}}|+|W-W_{\mathcal{I}_{\alpha}}|$, it follows that
\begin{equation}\label{eq-ae-38}
 \begin{aligned}
 |I_{51}|\le C\sum_{\alpha}\mathbb{E}\bigl\{&|\xi_{\alpha}|(W-W_{\mathcal{I}_{\alpha}})^{2}(1+|W_{\mathcal{I}_{\alpha}}|+|W-W_{\mathcal{I}_{\alpha}}|)\\
 &+|\xi_{\alpha}L_{\alpha}|(W-W_{\mathcal{I}_{\alpha}})^{2}(1+W_{\mathcal{I}_{\alpha}}^{2}+(W-W_{\mathcal{I}_{\alpha}})^{2})\bigr\}.
 \end{aligned}
\end{equation}
Recall that $\xi_{\alpha}$ is independent of $(L_{\alpha},W_{\mathcal{I}_{\alpha}})$.
For example, in the third expectation below, first apply the Cauchy--Schwarz
inequality to $|\xi_{\alpha}L_{\alpha}|(1+W_{\mathcal{I}_{\alpha}}^{2})$
and $(W-W_{\mathcal{I}_{\alpha}})^{2}$. For the first factor, independence
and H\"{o}lder's inequality give
\[
 \|\xi_{\alpha}L_{\alpha}(1+W_{\mathcal{I}_{\alpha}}^{2})\|_{2}
 =\|\xi_{\alpha}\|_{2}\|L_{\alpha}(1+W_{\mathcal{I}_{\alpha}}^{2})\|_{2}
 \le\|\xi_{\alpha}\|_{2}\|L_{\alpha}\|_{3}\|1+W_{\mathcal{I}_{\alpha}}^{2}\|_{6}.
\]
Applying the same independence when a product of $\xi_{\alpha}$ and an
outside factor occurs, and using H\"{o}lder's inequality, \eqref{eq-ae-23}, \eqref{eq-ae-07} and~\eqref{eq-ae-22} with $p=9/2$, $4$ and $6$, we have
\[
 \begin{aligned}
 \mathbb{E}\{|\xi_{\alpha}|(W-W_{\mathcal{I}_{\alpha}})^{2}(1+|W_{\mathcal{I}_{\alpha}}|)\}
 &\le\|\xi_{\alpha}\|_{3}\|1+|W_{\mathcal{I}_{\alpha}}|\|_{3}\|W-W_{\mathcal{I}_{\alpha}}\|_{3}^{2}\\
 &\le C\delta_{[r]}n^{-1/2}\,r/n,\\
 \mathbb{E}\{|\xi_{\alpha}||W-W_{\mathcal{I}_{\alpha}}|^{3}\}
 &\le\|\xi_{\alpha}\|_{3}\|W-W_{\mathcal{I}_{\alpha}}\|_{9/2}^{3}\\
 &\le C\delta_{[r]}n^{-1/2}\{r^{3/2}n^{-3/2}+r^{2/3}n^{-1}\},\\
 \mathbb{E}\{|\xi_{\alpha}L_{\alpha}|(W-W_{\mathcal{I}_{\alpha}})^{2}(1+W_{\mathcal{I}_{\alpha}}^{2})\}
 &\le\|\xi_{\alpha}\|_{2}\|L_{\alpha}\|_{3}\|1+W_{\mathcal{I}_{\alpha}}^{2}\|_{6}\|W-W_{\mathcal{I}_{\alpha}}\|_{4}^{2}\\
 &\le C\delta_{[r]}n^{-3/4}\{r/n+r^{1/2}n^{-3/4}\},\\
 \mathbb{E}\{|\xi_{\alpha}L_{\alpha}|(W-W_{\mathcal{I}_{\alpha}})^{4}\}
 &\le\|\xi_{\alpha}\|_{3}\|L_{\alpha}\|_{3}\|W-W_{\mathcal{I}_{\alpha}}\|_{6}^{4}\\
 &\le C\delta_{[r]}n^{-3/4}\{r^{2}/n^{2}+r^{2/3}/n\}.
 \end{aligned}
\]
Since $1\le r\le m\le2n^{2/3}$, each of the four expectations is bounded by
$Cr\delta_{[r]}n^{-3/2}$. Summing over $\alpha=(i,r)\in\mathcal{A}$ in~\eqref{eq-ae-38}
and using~\eqref{eq-ae-23}, we obtain
\[
 |I_{51}|\le C\sum_{r\in\mathcal{R}_{m}}\sum_{i=1}^{n}r\delta_{[r]}n^{-3/2}
 = Cn^{-1/2}\sum_{r\in\mathcal{R}_{m}}r\delta_{[r]}\le Cn^{-1/2}.
\]

Next, we consider $I_{52}$ and $I_{53}$. Let $\alpha\preceq\beta$ and $0\le t\le1$. By~\eqref{eq-ae-24}, for $\mathcal{D}=\mathcal{I}_{\alpha}$ and for $\mathcal{D}=\mathcal{I}_{\beta}$, we have
\begin{equation}\label{eq-ae-39}
 |\boldsymbol{1}_{\{G_{x}-t(W-W_{\mathcal{D}})\le x\}}-\boldsymbol{1}_{\{G_{x}\le x\}}|
 \le\boldsymbol{1}_{\{x\in\operatorname{co}\{G_{x},\,G_{\mathcal{D}},\,G_{x}-(W-W_{\mathcal{D}})\}\}}.
\end{equation}
Let $U'=1$ or $U'=L_{\beta\alpha}$. Since $U'$ and
$G_{\mathcal{I}_{\alpha}}-t(W_{\mathcal{I}_{\alpha}}-W_{\mathcal{I}_{\alpha}\cup\mathcal{I}_{\beta}})$
depend only on $\{\varepsilon_{k},k\notin\mathcal{I}_{\alpha}\}$, the second identity
in~\eqref{eq-ae-27} gives
\[
 \mathbb{E}\bigl[\eta_{\beta\alpha}P_{\mathcal{I}_{\alpha}}\xi_{\beta}\,U'
 \boldsymbol{1}_{\{G_{\mathcal{I}_{\alpha}}-t(W_{\mathcal{I}_{\alpha}}-W_{\mathcal{I}_{\alpha}\cup\mathcal{I}_{\beta}})\le x\}}\bigr]=0.
\]
Subtracting this zero expectation and using~\eqref{eq-ae-24} and the definition
of $\mathcal{E}_{t}^{\mathrm{num}}(x)$ in~\eqref{eq-ae-13}, we obtain
\begin{align}\label{eq-ae-39a}
	\begin{aligned}
 &\bigl|\mathbb{E}\bigl[\eta_{\beta\alpha}P_{\mathcal{I}_{\alpha}}\xi_{\beta}\,U'
    \boldsymbol{1}_{\{G_{x}-t(W-W_{\mathcal{I}_{\beta}})\le x\}}\bigr]\bigr|\\
 &=\bigl|\mathbb{E}\bigl[\eta_{\beta\alpha}P_{\mathcal{I}_{\alpha}}\xi_{\beta}\,U'
   \bigl(\boldsymbol{1}_{\{G_{x}-t(W-W_{\mathcal{I}_{\beta}})\le x\}}
   -\boldsymbol{1}_{\{G_{\mathcal{I}_{\alpha}}-t(W_{\mathcal{I}_{\alpha}}-W_{\mathcal{I}_{\alpha}\cup\mathcal{I}_{\beta}})\le x\}}\bigr)\bigr]\bigr|\\
 &\le\mathbb{E}\bigl[|\eta_{\beta\alpha}P_{\mathcal{I}_{\alpha}}\xi_{\beta}\,U'|
    \boldsymbol{1}_{\mathcal{E}_{t}^{\mathrm{num}}(x)}\bigr].
 \end{aligned}
\end{align}
Applying \eqref{eq-ae-39a} at $t$ and at $0$ and using the triangle inequality, we obtain
\begin{equation}\label{eq-ae-40}
 \begin{aligned}
 &\bigl|\mathbb{E}\bigl[\eta_{\beta\alpha}P_{\mathcal{I}_{\alpha}}\xi_{\beta}\,U'(\boldsymbol{1}_{\{G_{x}-t(W-W_{\mathcal{I}_{\beta}})\le x\}}-\boldsymbol{1}_{\{G_{x}\le x\}})\bigr]\bigr|\\
 &\qquad\le\mathbb{E}\bigl[|\eta_{\beta\alpha}P_{\mathcal{I}_{\alpha}}\xi_{\beta}\,U'|(\boldsymbol{1}_{\mathcal{E}_{t}^{\mathrm{num}}(x)}+\boldsymbol{1}_{\mathcal{E}_{0}^{\mathrm{num}}(x)})\bigr].
 \end{aligned}
\end{equation}
By~\eqref{eq-ae-25}, \eqref{eq-ae-26}, \eqref{eq-ae-39} and~\eqref{eq-ae-40} with $U'=1$, and by Lemmas~\ref{lem:weak-interval} and~\ref{lem:compensated-interval}, we have
\[
 \begin{aligned}
 |I_{52}|
 &\le\sum_{\alpha\preceq\beta}\mathbb{E}\bigl[|\xi_{\alpha}\eta_{\alpha\beta}|\boldsymbol{1}_{\{x\in\operatorname{co}\{G_{x},\,G_{\mathcal{I}_{\alpha}},\,G_{x}-(W-W_{\mathcal{I}_{\alpha}})\}\}}\bigr]\\
 &\quad+\sum_{\alpha\preceq\beta}\mathbb{E}\bigl[|\eta_{\beta\alpha}\eta_{\alpha\beta}|\boldsymbol{1}_{\{x\in\operatorname{co}\{G_{x},\,G_{\mathcal{I}_{\beta}},\,G_{x}-(W-W_{\mathcal{I}_{\beta}})\}\}}\bigr]\\
 &\quad+2\sup_{0\le t\le1}\sum_{\alpha\preceq\beta}\mathbb{E}\bigl[|\eta_{\beta\alpha}P_{\mathcal{I}_{\alpha}}\xi_{\beta}|\boldsymbol{1}_{\mathcal{E}_{t}^{\mathrm{num}}(x)}\bigr]
 \le Cn^{-1/2}.
 \end{aligned}
\]
Similarly, by~\eqref{eq-ae-25}, \eqref{eq-ae-26}, \eqref{eq-ae-39} and~\eqref{eq-ae-40} with $U'=L_{\beta\alpha}$, and by Lemmas~\ref{lem:weak-interval} and~\ref{lem:far-interval}, we have
\[
 \begin{aligned}
 |I_{53}|
 &\le x\sum_{\alpha\preceq\beta}\mathbb{E}\bigl[|\xi_{\alpha}\eta_{\alpha\beta}L_{\alpha\beta}|\boldsymbol{1}_{\{x\in\operatorname{co}\{G_{x},\,G_{\mathcal{I}_{\alpha}},\,G_{x}-(W-W_{\mathcal{I}_{\alpha}})\}\}}\bigr]\\
 &\quad+x\sum_{\alpha\preceq\beta}\mathbb{E}\bigl[|\eta_{\beta\alpha}\eta_{\alpha\beta}L_{\beta\alpha}|\boldsymbol{1}_{\{x\in\operatorname{co}\{G_{x},\,G_{\mathcal{I}_{\beta}},\,G_{x}-(W-W_{\mathcal{I}_{\beta}})\}\}}\bigr]\\
 &\quad+x\sum_{\alpha\preceq\beta}\mathbb{E}\biggl[|\eta_{\beta\alpha}P_{\mathcal{I}_{\alpha}}\xi_{\beta}L_{\beta\alpha}|\biggl\{\int_{0}^{1}\boldsymbol{1}_{\mathcal{E}_{t}^{\mathrm{num}}(x)}\,dt+\boldsymbol{1}_{\mathcal{E}_{0}^{\mathrm{num}}(x)}\biggr\}\biggr]
 \le Cn^{-1/2}.
 \end{aligned}
\]

Finally, we consider $I_{54}$. Note that $G_{x}\le x$ if and only if $W\le x(1+Q)/2$, and $G_{x}-t(W-W_{\mathcal{I}_{\alpha}})\le x$ if and only if $(1-t)W+tW_{\mathcal{I}_{\alpha}}\le x(1+Q)/2$. If $\boldsymbol{1}_{\{G_{x}-t(W-W_{\mathcal{I}_{\alpha}})\le x\}}\ne\boldsymbol{1}_{\{G_{x}\le x\}}$, then $x(1+Q)/2\in\operatorname{co}\{W,(1-t)W+tW_{\mathcal{I}_{\alpha}}\}$. Since $Q\ge0$, this implies that $x\le2(|W|+|W_{\mathcal{I}_{\alpha}}|)$. Hence, by~\eqref{eq-ae-11}, we have
\[
 |I_{54}|\le\sum_{\alpha\sim\beta}
 \mathbb{E}\bigl[|\xi_{\alpha}\eta_{\alpha\beta}(L_{\alpha}-L_{\alpha\beta})|(|W|+|W_{\mathcal{I}_{\alpha}}|)\bigr]\le Cn^{-1/2}.
\]
Therefore,
\begin{equation}\label{eq-ae-41}
 |I_{5}|\le|I_{51}|+|I_{52}|+|I_{53}|+|I_{54}|\le Cn^{-1/2}.
\end{equation}

\medskip
\noindent\emph{(vi) Upper bound for $I_{6}$.} By~\eqref{eq-ae-02} and the definition of $\Psi_{\alpha}$, we have $I_{6}=I_{61}+I_{62}$, where
\begin{align*}
 I_{61}&=x\sum_{\alpha\sim\beta}
  \mathbb{E}\biggl[\xi_{\alpha}\eta_{\alpha\beta}L_{\beta\alpha}\int_{0}^{1}\bigl\{h_{x}\bigl(G_{\mathcal{I}_{\alpha}}-\tfrac{tx}{2}(Q-Q_{\mathcal{I}_{\alpha}})\bigr)-h_{x}(G_{x})\bigr\}\,dt\biggr],\\
 I_{62}&=x\sum_{\alpha\sim\beta}
  \mathbb{E}\biggl[\xi_{\alpha}\eta_{\alpha\beta}L_{\beta\alpha}\int_{0}^{1}\bigl(\boldsymbol{1}_{\{G_{\mathcal{I}_{\alpha}}-\frac{tx}{2}(Q-Q_{\mathcal{I}_{\alpha}})\le x\}}-\boldsymbol{1}_{\{G_{x}\le x\}}\bigr)\,dt\biggr].
\end{align*}
To bound $I_{61}$, we first prove that for $\alpha\sim\beta$ and $0\le t\le1$,
\begin{equation}\label{eq-ae-42}
 \begin{aligned}
 &x\bigl|h_{x}\bigl(G_{\mathcal{I}_{\alpha}}-\tfrac{tx}{2}(Q-Q_{\mathcal{I}_{\alpha}})\bigr)-h_{x}(G_{x})\bigr|\\
 &\qquad\le C(1+|W_{\mathcal{I}_{\alpha}\cup\mathcal{I}_{\beta}}|^{3})
 \bigl(|W-W_{\mathcal{I}_{\alpha}}|+|Q-Q_{\mathcal{I}_{\alpha}}|\\
 &\hspace{11em}+|W-W_{\mathcal{I}_{\alpha}\cup\mathcal{I}_{\beta}}|+|W_{\mathcal{I}_{\alpha}}-W_{\mathcal{I}_{\alpha}\cup\mathcal{I}_{\beta}}|\bigr).
 \end{aligned}
\end{equation}
Note that $G_{x}=W-x(Q-1)/2$ and $G_{\mathcal{I}_{\alpha}}-\frac{tx}{2}(Q-Q_{\mathcal{I}_{\alpha}})=W_{\mathcal{I}_{\alpha}}-x\{(1-t)Q_{\mathcal{I}_{\alpha}}+tQ-1\}/2$. Hence, by Lemma~\ref{lem:stein-path}, we have
\begin{equation}\label{eq-ae-43}
 \begin{aligned}
 &x\bigl|h_{x}\bigl(G_{\mathcal{I}_{\alpha}}-\tfrac{tx}{2}(Q-Q_{\mathcal{I}_{\alpha}})\bigr)-h_{x}(G_{x})\bigr|\\
 &\qquad\le C(|W-W_{\mathcal{I}_{\alpha}}|+|Q-Q_{\mathcal{I}_{\alpha}}|)(1+|W|^{3}+|W_{\mathcal{I}_{\alpha}}|^{3}).
 \end{aligned}
\end{equation}
The triangle inequality gives
\[
 |W|+|W_{\mathcal{I}_{\alpha}}|
 \le 2|W_{\mathcal{I}_{\alpha}\cup\mathcal{I}_{\beta}}|
   +|W-W_{\mathcal{I}_{\alpha}\cup\mathcal{I}_{\beta}}|
   +|W_{\mathcal{I}_{\alpha}}-W_{\mathcal{I}_{\alpha}\cup\mathcal{I}_{\beta}}|.
\]
If the last two terms have sum at most one, then \eqref{eq-ae-42} follows
from \eqref{eq-ae-43}. If their sum exceeds one, then, by
Lemma~\ref{lem:stein-path} with $j=1$ at the two arguments of $h_{x}$, we have
\[
 \begin{aligned}
 &x\bigl|h_{x}\bigl(G_{\mathcal{I}_{\alpha}}-\tfrac{tx}{2}(Q-Q_{\mathcal{I}_{\alpha}})\bigr)-h_{x}(G_{x})\bigr|\\
 &\quad\le C(1+|W|+|W_{\mathcal{I}_{\alpha}}|)\\
 &\quad\le C(1+|W_{\mathcal{I}_{\alpha}\cup\mathcal{I}_{\beta}}|)
 \bigl(|W-W_{\mathcal{I}_{\alpha}\cup\mathcal{I}_{\beta}}|
       +|W_{\mathcal{I}_{\alpha}}-W_{\mathcal{I}_{\alpha}\cup\mathcal{I}_{\beta}}|\bigr).
 \end{aligned}
\]
This proves~\eqref{eq-ae-42}.

Since $W_{\mathcal{I}_{\alpha}}-W_{\mathcal{I}_{\alpha}\cup\mathcal{I}_{\beta}}=P_{\mathcal{I}_{\alpha}}(W-W_{\mathcal{I}_{\alpha}\cup\mathcal{I}_{\beta}})$, Jensen's inequality and~\eqref{eq-ae-22} give
\begin{equation}\label{eq-ae-44}
 \begin{aligned}
 &\|W-W_{\mathcal{I}_{\alpha}}\|_{3}+\|Q-Q_{\mathcal{I}_{\alpha}}\|_{3}+\|W-W_{\mathcal{I}_{\alpha}\cup\mathcal{I}_{\beta}}\|_{3}+\|W_{\mathcal{I}_{\alpha}}-W_{\mathcal{I}_{\alpha}\cup\mathcal{I}_{\beta}}\|_{3}\\
 &\quad\le C(|\mathcal{I}_{\alpha}\cup\mathcal{I}_{\beta}|/n)^{1/2}.
 \end{aligned}
\end{equation}

Now let $\alpha\preceq\beta$. Let $M$ be either $\xi_{\alpha}\eta_{\alpha\beta}$ or $\eta_{\beta\alpha}\eta_{\alpha\beta}$, and let $L$ be either $L_{\alpha\beta}$ or $L_{\beta\alpha}$. Then $M$ is a function of $\{\varepsilon_{k},k\in\mathcal{I}_{\alpha}\cup\mathcal{I}_{\beta}\}$, and hence independent of $(L,W_{\mathcal{I}_{\alpha}\cup\mathcal{I}_{\beta}})$.
Thus, by independence followed by H\"{o}lder's inequality,
\[
\begin{aligned}
 \|ML(1+|W_{\mathcal{I}_{\alpha}\cup\mathcal{I}_{\beta}}|^{3})\|_{3/2}
 &=\|M\|_{3/2}\|L(1+|W_{\mathcal{I}_{\alpha}\cup\mathcal{I}_{\beta}}|^{3})\|_{3/2}\\
 &\le\|M\|_{3/2}\|L\|_{3}\|1+|W_{\mathcal{I}_{\alpha}\cup\mathcal{I}_{\beta}}|^{3}\|_{3}.
\end{aligned}
\]
By~\eqref{eq-ae-42}, applied to $(\alpha,\beta)$ and to $(\beta,\alpha)$, by H\"{o}lder's inequality, \eqref{eq-ae-44}, \eqref{eq-ae-07} and $|\mathcal{I}_{\alpha}\cup\mathcal{I}_{\beta}|\le2|\mathcal{I}_{\beta}|$, for $\mathcal{D}=\mathcal{I}_{\alpha}$ and for $\mathcal{D}=\mathcal{I}_{\beta}$, we have
\begin{equation}\label{eq-ae-45}
 \begin{aligned}
 &\bigl|\mathbb{E}\bigl[ML\,x\bigl\{h_{x}\bigl(G_{\mathcal{D}}-\tfrac{tx}{2}(Q-Q_{\mathcal{D}})\bigr)-h_{x}(G_{x})\bigr\}\bigr]\bigr|\\
 &\qquad\le C\|M\|_{3/2}\|L\|_{3}\|1+|W_{\mathcal{I}_{\alpha}\cup\mathcal{I}_{\beta}}|^{3}\|_{3}(|\mathcal{I}_{\beta}|/n)^{1/2}\\
 &\qquad\le C\|M\|_{3/2}n^{-1/4}(|\mathcal{I}_{\beta}|/n)^{1/2}.
 \end{aligned}
\end{equation}
Next, by~\eqref{eq-ae-27} with $U=L_{\alpha\beta}\bigl\{h_{x}\bigl(G_{\mathcal{I}_{\alpha}\cup\mathcal{I}_{\beta}}-\tfrac{tx}{2}(Q_{\mathcal{I}_{\alpha}}-Q_{\mathcal{I}_{\alpha}\cup\mathcal{I}_{\beta}})\bigr)-h_{x}(G_{\mathcal{I}_{\alpha}})\bigr\}$, we have
\begin{equation}\label{eq-ae-46}
 \begin{aligned}
 &\mathbb{E}\bigl[\eta_{\beta\alpha}P_{\mathcal{I}_{\alpha}}\xi_{\beta}L_{\alpha\beta}\bigl\{h_{x}\bigl(G_{\mathcal{I}_{\beta}}-\tfrac{tx}{2}(Q-Q_{\mathcal{I}_{\beta}})\bigr)-h_{x}(G_{x})\bigr\}\bigr]\\
 &\quad=\mathbb{E}\bigl[\eta_{\beta\alpha}P_{\mathcal{I}_{\alpha}}\xi_{\beta}L_{\alpha\beta}\bigl\{h_{x}\bigl(G_{\mathcal{I}_{\beta}}-\tfrac{tx}{2}(Q-Q_{\mathcal{I}_{\beta}})\bigr)\\
 &\hspace{9em}-h_{x}\bigl(G_{\mathcal{I}_{\alpha}\cup\mathcal{I}_{\beta}}-\tfrac{tx}{2}(Q_{\mathcal{I}_{\alpha}}-Q_{\mathcal{I}_{\alpha}\cup\mathcal{I}_{\beta}})\bigr)\bigr\}\bigr]\\
 &\qquad-\mathbb{E}[\eta_{\beta\alpha}P_{\mathcal{I}_{\alpha}}\xi_{\beta}L_{\alpha\beta}\{h_{x}(G_{x})-h_{x}(G_{\mathcal{I}_{\alpha}})\}].
 \end{aligned}
\end{equation}
By Lemma~\ref{lem:stein-path}, we have
\[
 \begin{aligned}
 &x\bigl|h_{x}\bigl(G_{\mathcal{I}_{\beta}}-\tfrac{tx}{2}(Q-Q_{\mathcal{I}_{\beta}})\bigr)
   -h_{x}\bigl(G_{\mathcal{I}_{\alpha}\cup\mathcal{I}_{\beta}}-\tfrac{tx}{2}(Q_{\mathcal{I}_{\alpha}}-Q_{\mathcal{I}_{\alpha}\cup\mathcal{I}_{\beta}})\bigr)\bigr|\\
 &\qquad\le C\{|W_{\mathcal{I}_{\beta}}-W_{\mathcal{I}_{\alpha}\cup\mathcal{I}_{\beta}}|+|Q_{\mathcal{I}_{\beta}}-Q_{\mathcal{I}_{\alpha}\cup\mathcal{I}_{\beta}}|+|Q-Q_{\mathcal{I}_{\alpha}}|\}
   (1+|W_{\mathcal{I}_{\beta}}|^{3}+|W_{\mathcal{I}_{\alpha}\cup\mathcal{I}_{\beta}}|^{3}),
 \end{aligned}
\]
and 
\[
 \begin{aligned}
	 x|h_{x}(G_{x})-h_{x}(G_{\mathcal{I}_{\alpha}})|
 \le C\{|W-W_{\mathcal{I}_{\alpha}}|+|Q-Q_{\mathcal{I}_{\alpha}}|\}(1+|W|^{3}+|W_{\mathcal{I}_{\alpha}}|^{3}).
 \end{aligned}	
\]
By~\eqref{eq-ae-09} and~\eqref{eq-ae-22}, the $L^{3}$ norms of $W_{\mathcal{I}_{\beta}}-W_{\mathcal{I}_{\alpha}\cup\mathcal{I}_{\beta}}$, $Q_{\mathcal{I}_{\beta}}-Q_{\mathcal{I}_{\alpha}\cup\mathcal{I}_{\beta}}$, $W-W_{\mathcal{I}_{\alpha}}$ and $Q-Q_{\mathcal{I}_{\alpha}}$ are at most $C(|\mathcal{I}_{\alpha}|/n)^{1/2}$. Moreover, $\eta_{\beta\alpha}P_{\mathcal{I}_{\alpha}}\xi_{\beta}$ is a function of $\{\varepsilon_{k},k\in\mathcal{I}_{\alpha}\cup\mathcal{I}_{\beta}\}$, and hence independent of $L_{\alpha\beta}$, so that $\|\eta_{\beta\alpha}P_{\mathcal{I}_{\alpha}}\xi_{\beta}L_{\alpha\beta}\|_{3}\le C\|\eta_{\beta\alpha}P_{\mathcal{I}_{\alpha}}\xi_{\beta}\|_{3}n^{-1/4}$ by~\eqref{eq-ae-07}. Therefore, by~\eqref{eq-ae-46} and H\"{o}lder's inequality, we obtain
\begin{equation}\label{eq-ae-47}
 \begin{aligned}
 &\bigl|\mathbb{E}\bigl[\eta_{\beta\alpha}P_{\mathcal{I}_{\alpha}}\xi_{\beta}L_{\alpha\beta}\,x\bigl\{h_{x}\bigl(G_{\mathcal{I}_{\beta}}-\tfrac{tx}{2}(Q-Q_{\mathcal{I}_{\beta}})\bigr)-h_{x}(G_{x})\bigr\}\bigr]\bigr|\\
 &\qquad\le C\|\eta_{\beta\alpha}P_{\mathcal{I}_{\alpha}}\xi_{\beta}\|_{3}n^{-1/4}(|\mathcal{I}_{\alpha}|/n)^{1/2}.
 \end{aligned}
\end{equation}
By~\eqref{eq-ae-25} and~\eqref{eq-ae-26}, by~\eqref{eq-ae-45} with $(M,L,\mathcal{D})=(\xi_{\alpha}\eta_{\alpha\beta},L_{\beta\alpha},\mathcal{I}_{\alpha})$ and with $(M,L,\mathcal{D})=(\eta_{\beta\alpha}\eta_{\alpha\beta},L_{\alpha\beta},\mathcal{I}_{\beta})$, and by~\eqref{eq-ae-47} and~\eqref{eq-ae-10}, we have
\[
 \begin{aligned}
 |I_{61}|
 &\le Cn^{-1/4}\sum_{\alpha\preceq\beta}\bigl\{(\|\xi_{\alpha}\eta_{\alpha\beta}\|_{3/2}+\|\eta_{\beta\alpha}\eta_{\alpha\beta}\|_{3/2})(|\mathcal{I}_{\beta}|/n)^{1/2}
 +\|\eta_{\beta\alpha}P_{\mathcal{I}_{\alpha}}\xi_{\beta}\|_{3}(|\mathcal{I}_{\alpha}|/n)^{1/2}\bigr\}\\
 &\le Cn^{-3/4}.
 \end{aligned}
\]

Next, we consider $I_{62}$. Let $\alpha\preceq\beta$ and $0\le t\le1$. Since $G_{\mathcal{D}}-\frac{x}{2}(Q-Q_{\mathcal{D}})=G_{x}-(W-W_{\mathcal{D}})$, by~\eqref{eq-ae-24}, for $\mathcal{D}=\mathcal{I}_{\alpha}$ and for $\mathcal{D}=\mathcal{I}_{\beta}$, we have
\begin{equation}\label{eq-ae-48}
 \bigl|\boldsymbol{1}_{\{G_{\mathcal{D}}-\frac{tx}{2}(Q-Q_{\mathcal{D}})\le x\}}-\boldsymbol{1}_{\{G_{x}\le x\}}\bigr|
 \le\boldsymbol{1}_{\{x\in\operatorname{co}\{G_{x},\,G_{\mathcal{D}},\,G_{x}-(W-W_{\mathcal{D}})\}\}}.
\end{equation}
By the second identity in~\eqref{eq-ae-27}, we have
\[
 \mathbb{E}\bigl[\eta_{\beta\alpha}P_{\mathcal{I}_{\alpha}}\xi_{\beta}L_{\alpha\beta}
 \bigl(\boldsymbol{1}_{\{G_{\mathcal{I}_{\alpha}\cup\mathcal{I}_{\beta}}-\frac{tx}{2}(Q_{\mathcal{I}_{\alpha}}-Q_{\mathcal{I}_{\alpha}\cup\mathcal{I}_{\beta}})\le x\}}
       -\boldsymbol{1}_{\{G_{\mathcal{I}_{\alpha}}\le x\}}\bigr)\bigr]=0,
\]
since $L_{\alpha\beta}$ and both indicators depend only on
$\{\varepsilon_{k},k\notin\mathcal{I}_{\alpha}\}$.
By~\eqref{eq-ae-24} and the definitions of $\mathcal{E}_{t}^{\mathrm{den}}(x)$
in~\eqref{eq:stein-denominator-event} and $\mathcal{E}_{0}^{\mathrm{num}}(x)$
in~\eqref{eq-ae-13}, we have
\[
 \begin{aligned}
 &\bigl|\boldsymbol{1}_{\{G_{\mathcal{I}_{\beta}}-\frac{tx}{2}(Q-Q_{\mathcal{I}_{\beta}})\le x\}}
       -\boldsymbol{1}_{\{G_{\mathcal{I}_{\alpha}\cup\mathcal{I}_{\beta}}-\frac{tx}{2}(Q_{\mathcal{I}_{\alpha}}-Q_{\mathcal{I}_{\alpha}\cup\mathcal{I}_{\beta}})\le x\}}\bigr|
 \le\boldsymbol{1}_{\mathcal{E}_{t}^{\mathrm{den}}(x)},\\
 &\bigl|\boldsymbol{1}_{\{G_{x}\le x\}}-\boldsymbol{1}_{\{G_{\mathcal{I}_{\alpha}}\le x\}}\bigr|
 \le\boldsymbol{1}_{\mathcal{E}_{0}^{\mathrm{num}}(x)}.
 \end{aligned}
\]
Subtracting the zero expectation and using the triangle inequality and the two
indicator bounds, we obtain
\begin{equation}\label{eq-ae-49}
 \begin{aligned}
 &\bigl|\mathbb{E}\bigl[\eta_{\beta\alpha}P_{\mathcal{I}_{\alpha}}\xi_{\beta}L_{\alpha\beta}\bigl(\boldsymbol{1}_{\{G_{\mathcal{I}_{\beta}}-\frac{tx}{2}(Q-Q_{\mathcal{I}_{\beta}})\le x\}}-\boldsymbol{1}_{\{G_{x}\le x\}}\bigr)\bigr]\bigr|\\
 &\qquad\le\mathbb{E}\bigl[|\eta_{\beta\alpha}P_{\mathcal{I}_{\alpha}}\xi_{\beta}L_{\alpha\beta}|(\boldsymbol{1}_{\mathcal{E}_{t}^{\mathrm{den}}(x)}+\boldsymbol{1}_{\mathcal{E}_{0}^{\mathrm{num}}(x)})\bigr].
 \end{aligned}
\end{equation}
By~\eqref{eq-ae-25}, \eqref{eq-ae-26}, \eqref{eq-ae-48} and~\eqref{eq-ae-49}, and by Lemmas~\ref{lem:weak-interval} and~\ref{lem:far-interval}, we have
\[
 \begin{aligned}
 |I_{62}|
 &\le x\sum_{\alpha\preceq\beta}\mathbb{E}\bigl[|\xi_{\alpha}\eta_{\alpha\beta}L_{\beta\alpha}|\boldsymbol{1}_{\{x\in\operatorname{co}\{G_{x},\,G_{\mathcal{I}_{\alpha}},\,G_{x}-(W-W_{\mathcal{I}_{\alpha}})\}\}}\bigr]\\
 &\quad+x\sum_{\alpha\preceq\beta}\mathbb{E}\bigl[|\eta_{\beta\alpha}\eta_{\alpha\beta}L_{\alpha\beta}|\boldsymbol{1}_{\{x\in\operatorname{co}\{G_{x},\,G_{\mathcal{I}_{\beta}},\,G_{x}-(W-W_{\mathcal{I}_{\beta}})\}\}}\bigr]\\
 &\quad+x\sum_{\alpha\preceq\beta}\mathbb{E}\biggl[|\eta_{\beta\alpha}P_{\mathcal{I}_{\alpha}}\xi_{\beta}L_{\alpha\beta}|\biggl\{\int_{0}^{1}\boldsymbol{1}_{\mathcal{E}_{t}^{\mathrm{den}}(x)}\,dt+\boldsymbol{1}_{\mathcal{E}_{0}^{\mathrm{num}}(x)}\biggr\}\biggr]
 \le Cn^{-1/2}.
 \end{aligned}
\]
Therefore,
\begin{equation}\label{eq-ae-50}
 |I_{6}|\le|I_{61}|+|I_{62}|\le Cn^{-1/2}.
\end{equation}

\medskip
\noindent\emph{(vii) Upper bound for $I_{7}$.} Since $G_{\mathcal{I}_{\alpha}}-\frac{tx}{2}(Q-Q_{\mathcal{I}_{\alpha}})=W_{\mathcal{I}_{\alpha}}-x\{(1-t)Q_{\mathcal{I}_{\alpha}}+tQ-1\}/2$, Lemma~\ref{lem:stein-path} with $j=1$ and $j=2$ gives
\begin{equation}\label{eq-ae-51}
 x|\Psi_{\alpha}|\le C(1+|W_{\mathcal{I}_{\alpha}}|),\qquad
 x^{2}|\Psi_{\alpha}|\le C(1+W_{\mathcal{I}_{\alpha}}^{2}).
\end{equation}
By~\eqref{eq-ae-51} and~\eqref{eq-ae-11}, we have
\begin{equation}\label{eq-ae-52}
 |I_{7}|\le C\sum_{\alpha}\mathbb{E}\biggl[|\xi_{\alpha}|\,\biggl|Q-Q_{\mathcal{I}_{\alpha}}-2\sum_{\beta:\,\beta\sim\alpha}\eta_{\alpha\beta}L_{\beta\alpha}\biggr|(1+|W_{\mathcal{I}_{\alpha}}|)\biggr]\le Cn^{-1/2}.
\end{equation}

\medskip
\noindent\emph{(viii) Upper bound for $I_{8}$.} Let $\alpha=(i,r)$. Since $\xi_{\alpha}$ is independent of $(L_{\alpha},W_{\mathcal{I}_{\alpha}})$, by H\"{o}lder's inequality, \eqref{eq-ae-23}, \eqref{eq-ae-07} and~\eqref{eq-ae-22}, we have
\begin{equation}\label{eq-ae-53}
 \begin{aligned}
 \|\xi_{\alpha}L_{\alpha}(1+W_{\mathcal{I}_{\alpha}}^{2})\|_{12/5}
 &=\|\xi_{\alpha}\|_{12/5}\|L_{\alpha}(1+W_{\mathcal{I}_{\alpha}}^{2})\|_{12/5}\\
 &\le\|\xi_{\alpha}\|_{3}\|L_{\alpha}\|_{3}\|1+W_{\mathcal{I}_{\alpha}}^{2}\|_{12}
 \le C\delta_{[r]}n^{-3/4}.
 \end{aligned}
\end{equation}
Combining~\eqref{eq-ae-51}, H\"{o}lder's inequality, \eqref{eq-ae-53}, \eqref{eq-ae-08} and~\eqref{eq-ae-23}, we have
\begin{equation}\label{eq-ae-54}
 \begin{aligned}
 |I_{8}|
 &\le C\sum_{\alpha}\|\xi_{\alpha}L_{\alpha}(1+W_{\mathcal{I}_{\alpha}}^{2})\|_{12/5}\|Q-Q_{\mathcal{I}_{\alpha}}\|_{12/7}\\
 &\le C\sum_{r\in\mathcal{R}_{m}}n\delta_{[r]}n^{-3/4}\{r^{7/12}n^{-3/4}+r^{5/6}n^{-7/8}+r/n\}\\
 &\le C\sum_{r\in\mathcal{R}_{m}}\delta_{[r]}
        \{r^{7/12}n^{-1/2}+r^{5/6}n^{-5/8}+r n^{-3/4}\}\\
 &\le Cn^{-1/2}\sum_{r\in\mathcal{R}_{m}}r\,\delta_{[r]}\le Cn^{-1/2}.
 \end{aligned}
\end{equation}

\medskip
Combining \eqref{eq-ae-21}, \eqref{eq-ae-30}, \eqref{eq-ae-34}, \eqref{eq-ae-36}, \eqref{eq-ae-37}, \eqref{eq-ae-41}, \eqref{eq-ae-50}, \eqref{eq-ae-52}, and~ \eqref{eq-ae-54},  we obtain, for every $x\ge0$, 
\begin{equation}\label{eq-ae-55}
 |\mathbb{P}(G_{x}\le x)-\Phi(x)|\le\sum_{k=1}^{8}|I_{k}|\le Cn^{-1/2}.
\end{equation}
Now let $x<0$. Note that $\{-X_{i},i\in\mathbb{Z}\}$ satisfies Assumption~\ref{ass:main} with the same constants, and its prepared sample is $-Y$, with numerator $-W$ and the same $Q$. Since $-W-\frac{(-x)}{2}(Q-1)=-G_{x}$, applying~\eqref{eq-ae-55} to $\{-X_{i},i\in\mathbb{Z}\}$ with $-x>0$ gives $|\mathbb{P}(-G_{x}\le-x)-\Phi(-x)|\le Cn^{-1/2}$. Moreover, by Proposition~\ref{prop:random-concentration} with $t=0$, we have
\[
 \mathbb{P}(G_{x}=x)
 \le\mathbb{P}\bigl(|G_{x}-x|\le\tfrac{|x|}{2}(Q-1)^{2}\bigr)
 \le Cn^{-1/2}.
\]
Using $\Phi(-x)=1-\Phi(x)$ and accounting for the atom at $x$, we obtain
\[
 \begin{aligned}
 |\mathbb{P}(G_{x}\le x)-\Phi(x)|
 &=|\Phi(-x)-\mathbb{P}(-G_{x}<-x)|\\
 &\le|\Phi(-x)-\mathbb{P}(-G_{x}\le-x)|+\mathbb{P}(G_{x}=x)\le Cn^{-1/2}.
 \end{aligned}
\]
Taking the supremum over $x\in\mathbb{R}$, we obtain~\eqref{eq-ab-13}.
\end{proof}

\begingroup
\renewcommand{\addcontentsline}[3]{}
\section*{AI Statement}
\endgroup
The main mathematical ideas and proof strategies in this paper
were developed by the authors. We used ChatGPT (OpenAI,
GPT-6 Astra and GPT-6.2 Astra) to assist with calculations
based on these ideas and to check individual steps in the proofs.
The counterexample in Proposition~\ref{prop:lb} was developed jointly
with ChatGPT, building on a counterexample constructed by the authors
in an earlier version of the manuscript.
We also used ChatGPT to edit the English, prepare the \LaTeX{}
manuscript, and clarify the presentation of several proofs.
We take full responsibility for the mathematical arguments
and the final manuscript.

\bibliographystyle{plainnat}
\bibliography{myref}

\clearpage
\appendix
\section{Proofs of auxiliary lemmas for Proposition~\ref{prop:random-concentration}}
{\ifdefined\showkeyslabelformat\renewcommand{\showkeyslabelformat}[1]{}\fi
 \label{app:concentration-lemmas}}
Throughout this appendix, we use the notation of Section~\ref{sec:concentration-proof}
and take $n$ sufficiently large that $v_{n}\ge1/2$ by Proposition~\ref{prop-01}.

\subsection{Proofs of Lemmas~\ref{lem:denominator-interface}--\ref{prep:bad-update}}

For every integer $s\ge1$, the variables $X_{i,s}$ are centered and
$\|X_{i,s}\|_{3}\le\|X_{i}\|_{3}$ by conditional Jensen's inequality.
If $k\notin\mathcal{I}_{i,s}$, then $X_{i,s}^{(k)}=X_{i,s}$. If
$k\in\mathcal{I}_{i,s}$, conditioning $X_{i}-X_{i}^{(k)}$ on
$\{\varepsilon_{j},j\in\mathcal{I}_{i,s}\}$ and $\varepsilon_{k}'$
gives $X_{i,s}-X_{i,s}^{(k)}$. Hence
$\|X_{i,s}-X_{i,s}^{(k)}\|_{3}\le\|X_{i}-X_{i}^{(k)}\|_{3}$
for every $i,k$. Applying~\eqref{eq-ad-01} to the process
$\{X_{i,s},i\in\mathbb{Z}\}$ therefore gives
\begin{equation}\label{eq-rc-bias-cov}
 \sup_{i\in\mathbb{Z}}\sum_{j\in\mathbb{Z}}(1+|i-j|)
       |\mathbb{E}(X_{i,s}X_{j,s})|\le M_{0}^{2}.
\end{equation}
By \eqref{eq-aa-04} and \eqref{eq-ad-01},
$1-C_{0}/n\le n^{-1}\operatorname{Var}(S_{n})\le M_{0}^{2}$, so $M_{0}\ge1$
on letting $n\to\infty$.

The following lemma bounds the dependence coefficients that occur upon replacing one or two coordinates.

\begin{lemma}\label{prep:endpoint}
For $r\in\mathcal{R}_{m}$, put
\[
\begin{aligned}
 d_{r}&=\sum_{|h|<r}\min(\delta_{[r]},\delta_{h}),\qquad
 \tilde{d}_{r}=\sum_{|h|<r}\sqrt{\min(\delta_{[r]},\delta_{h})},\\
 d_{r}^{(2)}&=\sum_{\substack{|u|<r\\|v|<r}}
                   \min(\delta_{[r]},\delta_{u},\delta_{v}).
\end{aligned}
\]
Let $\ell_{m}=1+\log(2m)$. The following statements hold.
\begin{enumerate}[label=(\roman*),leftmargin=*]
\item We have
\[
 \sum_{u,v\in\mathbb{Z}}\min(\delta_{u},\delta_{v})
     \le4\sum_{h\in\mathbb{Z}}(1+|h|)\delta_{h}
\]
and
\[
 \sum_{r\in\mathcal{R}_{m}}\sqrt{r}\,d_{r}\le C,\qquad
 \sum_{r\in\mathcal{R}_{m}}d_{r}^{(2)}\le C\ell_{m}.
\]
\item For each $r\in\mathcal{R}_{m}$, we have
\[
 \tilde{d}_{r}\le C\sqrt{1+\log(2r)},
\]
and the sums over $r$ satisfy
\[
 \sum_{r\in\mathcal{R}_{m}}r^{-\eta}\tilde{d}_{r}\le C_{\eta}\quad(\eta>0),
 \qquad \sum_{r\in\mathcal{R}_{m}}\tilde{d}_{r}\le C\ell_{m}^{3/2}.
\]
\item For $h\in\mathbb{Z}$ let
$\theta_{h}=\sum_{r\in\mathcal{R}_{m},\,r>|h|}\min(\delta_{[r]},\delta_{h})$.
Then
\[
\begin{gathered}
 \sum_{h\in\mathbb{Z}}\theta_{h}\le C,\qquad
 \sum_{h\in\mathbb{Z}}(1+|h|)^{a}\theta_{h}\le C_{a}\quad(0<a<1),\qquad
 \sum_{h\in\mathbb{Z}}(1+|h|)\theta_{h}\le C\ell_{m}.
\end{gathered}
\]
\end{enumerate}
\end{lemma}
\begin{proof}
(i) We first bound the double sum over $u$ and $v$.
For $|u|\le |v|$, we have $\min(\delta_{u},\delta_{v})\le\delta_{v}$.
There are $2|v|+1$ such integers $u$ for each $v$. Interchanging $u$
and $v$ in the sum over $|u|>|v|$, we obtain
\[
 \sum_{u,v\in\mathbb{Z}}\min(\delta_{u},\delta_{v})
 \le 2\sum_{v\in\mathbb{Z}}(2|v|+1)\delta_{v}
 \le 4\sum_{v\in\mathbb{Z}}(1+|v|)\delta_{v}\le4M_{0}.
\]

To bound $\sum_{r\in\mathcal{R}_{m}}\sqrt{r}\,d_{r}$, let
$\mathcal{H}_{s}=\{h\in\mathbb{Z}:\lfloor s/2\rfloor\le|h|<s\}$
for $s\in\mathcal{R}_{m}$. By definition,
$\sum_{h\in\mathcal{H}_{s}}\delta_{h}=\delta_{[s]}$, including $s=1$,
for which $\mathcal{H}_{1}=\{0\}$ and $\delta_{[1]}=\delta_{0}$.
Also $|\mathcal{H}_{s}|\le2s$. Bounding each minimum first by
$\delta_{[r]}$ and then by $\delta_{h}$, we have
\[
 \sqrt{r}\sum_{h\in\mathcal{H}_{s}}\min(\delta_{[r]},\delta_{h})
 \le 2\min\bigl(s\sqrt{r}\,\delta_{[r]},\sqrt{r}\,\delta_{[s]}\bigr).
\]
Write $r=2^{j}$ and $s=2^{k}$. Since $s/\sqrt{r}=2^{k-j/2}$, we have
\[
\begin{aligned}
 \min\bigl(s\sqrt{r}\,\delta_{[r]},\sqrt{r}\,\delta_{[s]}\bigr)
 &=\min\bigl(2^{k-j/2}r\delta_{[r]},2^{j/2-k}s\delta_{[s]}\bigr)\\
 &\le
 \begin{cases}
    2^{-|k-j/2|}r\delta_{[r]},&k\le j/2,\\
    2^{-|k-j/2|}s\delta_{[s]},&k>j/2.
 \end{cases}
\end{aligned}
\]
For fixed $j$ and each integer $l\ge0$, there are at most two integers
$k\ge0$ with $l\le |k-j/2|<l+1$. For fixed $k$, there are at most two
integers $j\ge0$ with $|2k-j|=l$. Consequently,
\[
 \sum_{k=0}^{\infty}2^{-|k-j/2|}\le2\sum_{l=0}^{\infty}2^{-l},
 \qquad \sum_{j=0}^{\infty}2^{-|k-j/2|}\le2\sum_{l=0}^{\infty}2^{-l/2}.
\]
For $r=2^{j}$, the sets $\mathcal{H}_{2^{k}}$, $0\le k\le j$,
partition $\{h\in\mathbb{Z}:|h|<r\}$. Summing the bound for each
$\mathcal{H}_{2^{k}}$ and using \eqref{eq-ac-01a}, we obtain
\[
\begin{aligned}
 \sum_{r\in\mathcal{R}_{m}}\sqrt{r}\,d_{r}
 &\le C\sum_{j=0}^{\log_{2}m}\sum_{k=0}^{j}2^{-|k-j/2|}
      \bigl(2^{j}\delta_{[2^{j}]}+2^{k}\delta_{[2^{k}]}\bigr)\\
 &\le C\sum_{j=0}^{\log_{2}m}2^{j}\delta_{[2^{j}]}
      +C\sum_{k=0}^{\log_{2}m}2^{k}\delta_{[2^{k}]}
 \le C.
\end{aligned}
\]
Next, each summand of $d_{r}^{(2)}$ is bounded by
$\min(\delta_{u},\delta_{v})$. Since $|\mathcal{R}_{m}|=1+\log_{2}m$,
the bound for the sum over $u,v$ gives
\[
 \sum_{r\in\mathcal{R}_{m}}d_{r}^{(2)}
 \le (1+\log_{2}m)\sum_{u,v\in\mathbb{Z}}\min(\delta_{u},\delta_{v})
 \le 4M_{0}(1+\log_{2}m)\le C\ell_{m}.
\]

\medskip
\noindent(ii) We first bound $\tilde{d}_{r}$ for fixed $r\in\mathcal{R}_{m}$.
For each $s\in\mathcal{R}_{m}$ with $s\le r$, the Cauchy--Schwarz
inequality gives
\[
 \biggl(\sum_{h\in\mathcal{H}_{s}}\sqrt{\min(\delta_{[r]},\delta_{h})}\biggr)^{2}
 \le |\mathcal{H}_{s}|\sum_{h\in\mathcal{H}_{s}}\delta_{h}
 \le 2s\delta_{[s]}.
\]
Summing over $s\le r$ and applying the Cauchy--Schwarz inequality
and \eqref{eq-ac-01a}, we have
\[
\begin{aligned}
 \tilde{d}_{r}
 &\le \sum_{\substack{s\in\mathcal{R}_{m}\\s\le r}}\sqrt{2s\delta_{[s]}}
 \le \biggl(\sum_{\substack{s\in\mathcal{R}_{m}\\s\le r}}1\biggr)^{1/2}
      \biggl(\sum_{\substack{s\in\mathcal{R}_{m}\\s\le r}}2s\delta_{[s]}\biggr)^{1/2}
 \le C\sqrt{1+\log(2r)}.
\end{aligned}
\]
Substituting $r=2^{j}$ gives, for every $\eta>0$,
\[
\begin{aligned}
 \sum_{r\in\mathcal{R}_{m}}r^{-\eta}\tilde{d}_{r}
 &\le C\sum_{j=0}^{\infty}2^{-\eta j}\sqrt{1+j}\le C_{\eta},\\
 \sum_{r\in\mathcal{R}_{m}}\tilde{d}_{r}
 &\le C\sum_{j=0}^{\log_{2}m}\sqrt{1+j}
 \le C(1+\log_{2}m)^{3/2}\le C\ell_{m}^{3/2}.
\end{aligned}
\]

\medskip
\noindent(iii) We first consider the unweighted sum of $\theta_{h}$ and the sum with weight $1+|h|$.
Interchanging the sums over $h$ and $r$, we obtain
\[
\begin{aligned}
 \sum_{h\in\mathbb{Z}}\theta_{h}
 &=\sum_{r\in\mathcal{R}_{m}}d_{r}
 \le 2\sum_{r\in\mathcal{R}_{m}}r\delta_{[r]}\le C,\\
 \sum_{h\in\mathbb{Z}}(1+|h|)\theta_{h}
 &\le \sum_{r\in\mathcal{R}_{m}}\sum_{h=1-r}^{r-1}(1+|h|)\delta_{h}
 \le(1+\log_{2}m)M_{0}\le C\ell_{m}.
\end{aligned}
\]
Fix $0<a<1$. For $|h|\le\sqrt{r}$, bound the minimum by $\delta_{[r]}$.
For $\sqrt{r}<|h|<r$, use $(1+|h|)^{a-1}\le r^{-(1-a)/2}$ and
bound the minimum by $\delta_{h}$. We have
\[
\begin{aligned}
 \sum_{h=1-r}^{r-1}(1+|h|)^{a}\min(\delta_{[r]},\delta_{h})
 &\le (2\sqrt{r}+1)(1+\sqrt{r})^{a}\delta_{[r]}
    +r^{-(1-a)/2}\sum_{h\in\mathbb{Z}}(1+|h|)\delta_{h}\\
 &\le C r^{(a+1)/2}\delta_{[r]}+M_{0}r^{-(1-a)/2}.
\end{aligned}
\]
Finally,
\[
\begin{aligned}
 \sum_{r\in\mathcal{R}_{m}}r^{(a+1)/2}\delta_{[r]}
 &=\sum_{r\in\mathcal{R}_{m}}r\delta_{[r]}r^{-(1-a)/2}
 \le\sum_{r\in\mathcal{R}_{m}}r\delta_{[r]}\le C,\\
 \sum_{r\in\mathcal{R}_{m}}r^{-(1-a)/2}
 &\le\sum_{j=0}^{\infty}2^{-j(1-a)/2}
 =\frac{1}{1-2^{-(1-a)/2}}.
\end{aligned}
\]
Summing the bound for $\sum_{h=1-r}^{r-1}(1+|h|)^{a}\min(\delta_{[r]},\delta_{h})$
over $r\in\mathcal{R}_{m}$ gives $\sum_{h\in\mathbb{Z}}(1+|h|)^{a}\theta_{h}\le C_{a}$.
\end{proof}

For $1\le i\le n$ and $r\in\mathcal{R}_{m}$, write
$\xi_{i,[r]}=Y_{i,[r]}/\sqrt{n}$, so that
$\xi_{i}=\sum_{r\in\mathcal{R}_{m}}\xi_{i,[r]}$.

By independence, $P_{\mathcal{D}}$ integrates out precisely the coordinates
indexed by $\mathcal{D}$. Integrating twice therefore gives
$P_{\mathcal{D}}P_{\mathcal{J}}U=P_{\mathcal{D}\cup\mathcal{J}}U$.
The following lemma bounds the $L^{p}$ norms of linear forms in
$\xi_{i,[r]}$, $P_{\mathcal{D}}\xi_{i,[r]}$, and
$(P_{\mathcal{D}}-P_{\mathcal{J}})\xi_{i,[r]}$.

\begin{lemma}\label{prep:hilbert}
Let $h_{i,r}$, $1\le i\le n$, $r\in\mathcal{R}_{m}$, be deterministic
vectors in a Hilbert space. For $p>3$ we have
\begin{equation}\label{eq-af-02}
\begin{aligned}
 &\biggl\|\sum_{r\in\mathcal{R}_{m}}\sum_{i=1}^{n}
                        h_{i,r}\xi_{i,[r]}\biggr\|_{p}\\
 &\quad\le C_{p}\sum_{r\in\mathcal{R}_{m}}\biggl\{
    \frac{\sqrt{r}\,\delta_{[r]}}{\sqrt{n}}
       \biggl(\sum_{i=1}^{n}\|h_{i,r}\|^{2}\biggr)^{1/2}
    +\frac{r^{2/p}\delta_{[r]}^{3/p}}{n^{3/(2p)}}
       \biggl(\sum_{i=1}^{n}\|h_{i,r}\|^{p}\biggr)^{1/p}\biggr\}.
\end{aligned}
\end{equation}
For $2\le p\le3$, the first term inside the braces suffices.
The same bounds hold when $\xi_{i,[r]}$ is replaced by
$P_{\mathcal{D}}\xi_{i,[r]}$ or $(P_{\mathcal{D}}-P_{\mathcal{J}})\xi_{i,[r]}$,
for any finite sets $\mathcal{D},\mathcal{J}\subset\mathbb{Z}$.
\end{lemma}
\begin{proof}
The variable $\xi_{i,[r]}$ is centered and measurable with respect to
$\sigma(\varepsilon_{k}:k\in\mathcal{I}_{i,r})$. By
Proposition~\ref{prop-01}, $v_{n}\ge1/2$ for all sufficiently large $n$.
Since $|\psi_{\tau_{r}}(u)|\le\min(|u|,\sqrt{n}/r)$,
Lemma~\ref{lem:lin} gives
\begin{equation}\label{eq:conc-shell}
 |\xi_{i,[r]}|\le 4/r,\qquad
 \|\xi_{i,[r]}\|_{3}\le 4\delta_{[r]}/\sqrt{n},\qquad
 \mathbb{E}|\xi_{i,[r]}|^{p}
 \le C_{p}r^{3-p}n^{-3/2}\delta_{[r]}^{3}\quad(p>3).
\end{equation}
The bound for $\mathbb{E}|\xi_{i,[r]}|^{p}$ follows by writing $|\xi_{i,[r]}|^{p}
=|\xi_{i,[r]}|^{p-3}|\xi_{i,[r]}|^{3}$.

Fix $r\in\mathcal{R}_{m}$ and put $\ell=2r-1$. For $1\le a\le\ell$,
let $\mathcal{J}_{a}=\{1\le i\le n:i\equiv a\pmod{\ell}\}$.
The intervals $\mathcal{I}_{i,r}$ for $i\in\mathcal{J}_{a}$ are
pairwise disjoint. Applying Rosenthal's inequality for independent
centered random vectors in a Hilbert space
(see, e.g., \citealp[Theorem~5.3]{pinelis}), we obtain, for $p\ge2$,
\[
\begin{aligned}
 \biggl\|\sum_{i\in\mathcal{J}_{a}}h_{i,r}\xi_{i,[r]}\biggr\|_{p}
 \le C_{p}\biggl\{&
 \biggl(\sum_{i\in\mathcal{J}_{a}}\|h_{i,r}\|^{2}
                                  \|\xi_{i,[r]}\|_{2}^{2}\biggr)^{1/2}\\
 &+\biggl(\sum_{i\in\mathcal{J}_{a}}\|h_{i,r}\|^{p}
                                  \|\xi_{i,[r]}\|_{p}^{p}\biggr)^{1/p}
 \biggr\}.
\end{aligned}
\]
For $p>3$, substitute \eqref{eq:conc-shell} into the two terms of
Rosenthal's inequality. For the sum of second moments in the first term,
Cauchy--Schwarz over the $\ell=2r-1$ classes gives
\[
 \sum_{a=1}^{\ell}
  \biggl(\sum_{i\in\mathcal{J}_{a}}\|h_{i,r}\|^{2}\biggr)^{1/2}
 \le\sqrt{\ell}\biggl(\sum_{i=1}^{n}\|h_{i,r}\|^{2}\biggr)^{1/2}
 \le\sqrt{2r}\biggl(\sum_{i=1}^{n}\|h_{i,r}\|^{2}\biggr)^{1/2}.
\]
Multiplying by $C\delta_{[r]}/\sqrt{n}$ gives the first term of
\eqref{eq-af-02} at scale $r$. For the sum of $p$th moments, H\"older's
inequality over the same classes gives
\[
 \sum_{a=1}^{\ell}
 \biggl(\sum_{i\in\mathcal{J}_{a}}\|h_{i,r}\|^{p}\biggr)^{1/p}
 \le\ell^{1-1/p}\biggl(\sum_{i=1}^{n}\|h_{i,r}\|^{p}\biggr)^{1/p}
 \le C_{p}r^{1-1/p}\biggl(\sum_{i=1}^{n}\|h_{i,r}\|^{p}\biggr)^{1/p}.
\]
By \eqref{eq:conc-shell},
$\|\xi_{i,[r]}\|_{p}\le C_{p}n^{-3/(2p)}r^{3/p-1}\delta_{[r]}^{3/p}$.
The coefficient in the second term at scale $r$ is therefore bounded by
\[
 C_{p}r^{1-1/p}n^{-3/(2p)}r^{3/p-1}\delta_{[r]}^{3/p}
 = C_{p}n^{-3/(2p)}r^{2/p}\delta_{[r]}^{3/p}.
\]
Summing over $r\in\mathcal{R}_{m}$ by the triangle inequality gives
\eqref{eq-af-02}.
For $2\le p\le3$, use $\|\xi_{i,[r]}\|_{p}\le
4\delta_{[r]}/\sqrt{n}$ and the inequality
$(\sum_{i\in\mathcal{J}_{a}}\|h_{i,r}\|^{p})^{1/p}
\le(\sum_{i\in\mathcal{J}_{a}}\|h_{i,r}\|^{2})^{1/2}$
before summing over $a$.

For the two projected variables the families in a single class
$\mathcal{J}_{a}$ remain independent. Indeed, after integrating out any
subset of its coordinates, $\xi_{i,[r]}$ is still a centered function of
the coordinates in $\mathcal{I}_{i,r}$. For each $p\ge2$, conditional
Jensen's inequality gives
\[
 \|P_{\mathcal{D}}\xi_{i,[r]}\|_{p}\le\|\xi_{i,[r]}\|_{p},\qquad
 \|(P_{\mathcal{D}}-P_{\mathcal{J}})\xi_{i,[r]}\|_{p}
 \le2\|\xi_{i,[r]}\|_{p}.
\]
Substituting these bounds for the second and $p$th moments in each
residue class and summing over $a$ and $r$ gives the two projected estimates.
\end{proof}

To apply Lemma~\ref{prep:hilbert} to the quadratic form $Q$, we need
bounds for the rows of $A$. By \eqref{eq-wb-03},
$u^{\mathsf{T}}Au=nV(u)^{2}\ge0$ for every $u\in\mathbb{R}^{n}$.
The entries of $K$ are nonnegative and its row sums are at most
$1+2\sum_{h=1}^{b-1}(1-h/b)=b$. Since $K$ is symmetric and $\Pi$ is an
orthogonal projection, $\|A\|_{\mathrm{op}}\le\|K\|_{\mathrm{op}}\le b$.
Expanding the diagonal entries of $\Pi K\Pi$, we obtain
\begin{equation}\label{eq-rc-matrix}
 A\succeq0,\qquad \|A\|_{\mathrm{op}}\le b,\qquad
 A_{ii}=1-\frac{2}{n}\sum_{j=1}^{n}K_{ij}
       +\frac{1}{n^{2}}\sum_{j,l=1}^{n}K_{jl}
 \le 1+\frac{b}{n}\le2.
\end{equation}
For a deterministic row $v$, write
$\|v\|_{\ell^{p}}=(\sum_{j=1}^{n}|v_{j}|^{p})^{1/p}$.
Expanding $A=\Pi K\Pi$ gives
\[
 A_{ij}=K_{ij}-n^{-1}\sum_{l=1}^{n}K_{il}
               -n^{-1}\sum_{l=1}^{n}K_{lj}
               +n^{-2}\sum_{l,s=1}^{n}K_{ls}.
\]
Since $0\le K_{ij}\le1$ and each row of $K$ has sum at most $b$, we have
\begin{equation}\label{eq:conc-bartlett-matrix}
 |A_{ij}|\le4,\qquad \sum_{j=1}^{n}|A_{ij}|\le4b,\qquad
 \|A_{i,\cdot}\|_{\ell^{p}}\le4b^{1/p}\quad(p\ge1).
\end{equation}
Indeed, each of the four terms in the expansion of $A_{ij}$ has absolute
value at most one and contributes at most $b$ after summation over $j$.
Thus $\sum_{j=1}^{n}|A_{ij}|^{p}\le4^{p-1}\sum_{j=1}^{n}|A_{ij}|\le4^{p}b$.

For a row vector $x$, write $\bar{x}=n^{-1}\sum_{l=1}^{n}x_{l}$. For $1\le i,j\le n$ and $d=|i-j|$, we have
\begin{equation}\label{eq-af-01}
 \|A_{i,\cdot}-A_{j,\cdot}\|_{\ell^{p}}
 \le C\min\{d b^{1/p-1},b^{1/p}\},\qquad p\ge1.
\end{equation}
Indeed, if $d\le b$, then $|K_{il}-K_{jl}|\le d/b$ for all $l$, and $K_{il}-K_{jl}=0$ unless $|l-i|<b$ or $|l-j|<b$. Hence
\[
 \biggl(\sum_{l=1}^{n}|K_{il}-K_{jl}|^{p}\biggr)^{1/p}
       \le(Cb)^{1/p}d/b.
\]
If $d>b$, we have
\[
 \|K_{i,\cdot}-K_{j,\cdot}\|_{\ell^{p}}
 \le\|K_{i,\cdot}\|_{\ell^{p}}+\|K_{j,\cdot}\|_{\ell^{p}}
 \le2(2b-1)^{1/p}.
\]
Moreover,
\[
 \begin{aligned}
 n^{1/p}|\bar{x}|&\le\|x\|_{\ell^{p}},
 &\|x\Pi\|_{\ell^{p}}&\le\|x\|_{\ell^{p}}+n^{1/p}|\bar{x}|\le2\|x\|_{\ell^{p}},\\
 A_{i,\cdot}-A_{j,\cdot}
 &=(K_{i,\cdot}-K_{j,\cdot})\Pi.
 \end{aligned}
\]
This proves~\eqref{eq-af-01}.

For $p>3$, by \eqref{eq-ac-01a} and the fact that
$\sup_{r\in\mathcal{R}_{m}}r\delta_{[r]}\le2M_{0}$, we have
\[
 \sum_{r\in\mathcal{R}_{m}}\sqrt{r}\,\delta_{[r]}\le 2M_{0},
 \qquad
 \sum_{r\in\mathcal{R}_{m}}r^{2/p}\delta_{[r]}^{3/p}
 \le (2M_{0})^{3/p}\sum_{j=0}^{\infty}2^{-j/p}\le C_{p}.
\]
Thus, for deterministic $h_{i}$ and any $\mathcal{J}\subset\mathcal{R}_{m}$,
applying Lemma~\ref{prep:hilbert} with
$h_{i,r}=h_{i}\boldsymbol{1}_{\{r\in\mathcal{J}\}}$, we obtain
\begin{equation}\label{eq:conc-fixed-coefficients}
 \biggl\|\sum_{r\in\mathcal{J}}\sum_{i=1}^{n}h_{i}\xi_{i,[r]}\biggr\|_{p}
 \le \frac{C_{p}}{\sqrt{n}}\biggl(\sum_{i=1}^{n}\|h_{i}\|^{2}\biggr)^{1/2}
 +\frac{C_{p}}{n^{3/(2p)}}\biggl(\sum_{i=1}^{n}\|h_{i}\|^{p}\biggr)^{1/p}
 \qquad(p>3).
\end{equation}
For $2\le p\le3$, the first term on the right suffices.
For $1\le i\le n$, let $Y_{i}^{\le q}=\sum_{r\in\mathcal{R}_{m},\,r\le q}Y_{i,[r]}$
and put $F^{\le q}=n^{-1/2}A^{1/2}(Y_{1}^{\le q},\ldots,Y_{n}^{\le q})^{\mathsf{T}}$.
Taking $\mathcal{J}=\mathcal{R}_{m}$ or
$\mathcal{J}=\{r\in\mathcal{R}_{m}:r\le q\}$ in
\eqref{eq:conc-fixed-coefficients} with $h_{i}=1$ and $h_{i}=A^{1/2}\boldsymbol{e}_{i}$, where
$\boldsymbol{e}_{i}$ is the $i$th coordinate vector and
$\|A^{1/2}\boldsymbol{e}_{i}\|^{2}=A_{ii}\le2$ by \eqref{eq-rc-matrix}, we have
\begin{equation}\label{eq:conc-core-moments}
 \|W\|_{p}+\|F\|_{p}+\|W^{\le q}\|_{p}+\|F^{\le q}\|_{p}\le C_{p},
 \qquad p\ge2.
\end{equation}

For any integer $s\ge1$ and $k\in\mathcal{I}_{j,s}$, the difference
$\Delta_{k}X_{j,s}$ is the conditional expectation of $\Delta_{k}X_{j}$
given $\{\varepsilon_{l}:l\in\mathcal{I}_{j,s}\}$ and
$\varepsilon_{k}'$, by independence of the variables outside
$\mathcal{I}_{j,s}$. For $k\notin\mathcal{I}_{j,s}$, the difference
vanishes. Applying conditional Jensen's inequality at $s=r$ and, for
$r\ge2$, at $s=r/2$, we have
$\|\Delta_{k}X_{j,[r]}\|_{3}\le2\delta_{j-k}
\boldsymbol{1}_{\{|j-k|<r\}}$.
Since $\psi_{\tau_{r}}$ is 1-Lipschitz and $v_{n}\ge1/2$,
combining this estimate with \eqref{eq:conc-shell} gives
\begin{equation}\label{eq:rc-coordinate-shell}
\begin{aligned}
 \|\Delta_{k}\xi_{j,[r]}\|_{3}
 &\le Cn^{-1/2}\min(\delta_{[r]},\delta_{j-k})
                    \boldsymbol{1}_{\{|j-k|<r\}},\\
 \|\Delta_{k}\xi_{j}\|_{3}
 &\le Cn^{-1/2}\theta_{j-k}.
\end{aligned}
\end{equation}

For a finite set $\mathcal{D}$, $\Delta_{k}P_{\mathcal{D}}U=0$ if
$k\in\mathcal{D}$. If $k\notin\mathcal{D}$, use the same independent
copies of the coordinates in $\mathcal{D}$ before and after replacing
$\varepsilon_{k}$. Then $\Delta_{k}P_{\mathcal{D}}U$ is the conditional
expectation of $\Delta_{k}U$ given $\varepsilon_{k}'$ and the coordinates
outside $\mathcal{D}$. Hence
$\|\Delta_{k}P_{\mathcal{D}}U\|_{p}\le\|\Delta_{k}U\|_{p}$ for $p\ge1$.

We next bound the contribution of the windows that meet a set $\mathcal{D}$
and the change in a linear form when the coordinates in $\mathcal{D}$ are integrated out.

\begin{lemma}\label{prep:deletion}
Let $h_{i,r}$, $1\le i\le n$, $r\in\mathcal{R}_{m}$, be deterministic vectors in a Hilbert space with $\|h_{i,r}\|\le C$, let $k_{0}\ge1$ be a fixed integer, and let $\mathcal{D}$ be a union of at most $k_{0}$ intervals of integers with $s=|\mathcal{D}|\ge1$. Let $M_{\mathcal{D}}=\sum_{r\in\mathcal{R}_{m}}\sum_{1\le i\le n:\,\mathcal{I}_{i,r}\cap\mathcal{D}\ne\varnothing}h_{i,r}\xi_{i,[r]}$. Then
\[
 \|M_{\mathcal{D}}\|_{2}+\|M_{\mathcal{D}}\|_{3}\le C\sqrt{s/n}.
\]
Moreover, for any finite set $\mathcal{D}\subset\mathbb{Z}$ with $s=|\mathcal{D}|\ge1$, let $V^{h}_{\mathcal{D}}=\sum_{i=1}^{n}\sum_{r\in\mathcal{R}_{m}}h_{i,r}(1-P_{\mathcal{D}})\xi_{i,[r]}$. Then
\[
 \|V^{h}_{\mathcal{D}}\|_{2}+\|V^{h}_{\mathcal{D}}\|_{3}\le C\sqrt{s/n},
\]
and, for every $p>3$,
\begin{equation}\label{eq-af-03}
 \|V^{h}_{\mathcal{D}}\|_{p}\le C_{p}\{\sqrt{s/n}+s^{1/p}n^{-3/(2p)}\}.
\end{equation}
The same bounds hold with $\xi_{i,[r]}$ replaced by $P_{\mathcal{D}'}\xi_{i,[r]}$ or $(P_{\mathcal{D}'}-P_{\mathcal{D}''})\xi_{i,[r]}$ for any finite sets $\mathcal{D}',\mathcal{D}''\subset\mathbb{Z}$.
\end{lemma}
\begin{proof}
We first prove that $\|W\|_{p}+\|F\|_{p}\le C_{p}$ for every $p\ge2$. Note that $W=\sum_{i=1}^{n}\sum_{r\in\mathcal{R}_{m}}h_{i}\xi_{i,[r]}$ with $h_{i}=1$, and $F=\sum_{i=1}^{n}\sum_{r\in\mathcal{R}_{m}}h_{i}\xi_{i,[r]}$ with $h_{i}=A^{1/2}\boldsymbol{e}_{i}$ and $\|A^{1/2}\boldsymbol{e}_{i}\|^{2}=A_{ii}\le 2$ by \eqref{eq-rc-matrix}.
By \eqref{eq-ac-01a}, we have
\[
 \sum_{r\in\mathcal{R}_{m}}\sqrt{r}\,\delta_{[r]}
 \le\sum_{r\in\mathcal{R}_{m}}r\,\delta_{[r]}\le C,
\]
and, by H\"{o}lder's inequality, for $p>3$, we have
\[
 \begin{aligned}
 \sum_{r\in\mathcal{R}_{m}}r^{-1/p}(r\,\delta_{[r]})^{3/p}
 &\le\biggl(\sum_{r\in\mathcal{R}_{m}}r\,\delta_{[r]}\biggr)^{3/p}
       \biggl(\sum_{r\in\mathcal{R}_{m}}r^{-1/(p-3)}\biggr)^{(p-3)/p}\\
 &\le C_{p}.
 \end{aligned}
\]
The sum of $r^{-1/(p-3)}$ is bounded uniformly in $m$, since
$\sum_{j=0}^{\infty}2^{-j/(p-3)}<\infty$. For each of the two choices of
$h_{i}$, Lemma~\ref{prep:hilbert} therefore gives, for $p>3$,
\[
 \begin{gathered}
 \sum_{i=1}^{n}\|h_{i}\|^{2}\le Cn,\qquad \sum_{i=1}^{n}\|h_{i}\|^{p}\le C_{p}n,\\
 \|W\|_{p}+\|F\|_{p}
 \le C_{p}\biggl\{\sum_{r\in\mathcal{R}_{m}}\sqrt{r} \delta_{[r]}
       +n^{-1/(2p)}\sum_{r\in\mathcal{R}_{m}}r^{-1/p}(r\,\delta_{[r]})^{3/p}\biggr\}\le C_{p}.
 \end{gathered}
\]

The same bound for $2\le p\le3$ follows from the $L^{4}$ bound.
Next, let $1\le j\le n$, let $\mathcal{S}$ be a subset of $\{1,\ldots,n\}\times\mathcal{R}_{m}$, and let $L_{j}=\sum_{(i,r)\in\mathcal{S}}A_{ji}\xi_{i,[r]}$. Take $h_{i,r}=A_{ji}\boldsymbol{1}_{\{(i,r)\in\mathcal{S}\}}$ in
Lemma~\ref{prep:hilbert}. For each $r$, \eqref{eq:conc-bartlett-matrix}
gives $\sum_{i=1}^{n}|h_{i,r}|^{2}\le Cb$ and
$\sum_{i=1}^{n}|h_{i,r}|^{p}\le C_{p}b$. Using the two sums over
$r$ estimated above, we obtain
\begin{equation}\label{eq-af-04}
 \|L_{j}\|_{3}\le C\sqrt{b/n},\qquad
 \|L_{j}\|_{p}\le C_{p}\{\sqrt{b/n}+n^{-3/(2p)}b^{1/p}\}\quad(p>3).
\end{equation}
Since $b\le\sqrt{n}$, it follows that
\begin{equation}\label{eq-af-05}
 \begin{gathered}
 \sqrt{b/n}=O(n^{-1/4}),\qquad
 n^{-3/(2p)}b^{1/p}=O(n^{-1/p}),\\
 \|L_{j}\|_{4}\le Cn^{-1/4},\quad \|L_{j}\|_{6}\le Cn^{-1/6},\quad
 \|L_{j}\|_{p}\le C_{p}(n^{-1/4}+n^{-1/p})\quad(p\ge4).
 \end{gathered}
\end{equation}
The bounds~\eqref{eq-af-04} and~\eqref{eq-af-05} also hold with $\xi_{i,[r]}$ replaced by $P_{\mathcal{D}}\xi_{i,[r]}$, $\xi_{i,[r]}^{(k)}$ or $\frac{1}{2}(\xi_{i,[r]}+\xi_{i,[r]}^{(k)})$.

To bound $M_{\mathcal{D}}$, write $\mathcal{D}$ as a union of at most
$k_{0}$ disjoint integer intervals. Extending each interval by $r-1$
indices at each end gives
\[
 \begin{aligned}
 [i-r+1,i+r-1]\cap[u,v]\ne\varnothing
 &\iff u-r+1\le i\le v+r-1,\\
 \#\{i:[i-r+1,i+r-1]\cap \mathcal{D}\ne\varnothing\}&\le s+2k_{0}(r-1)\le s+2k_{0}r.
 \end{aligned}
\]
Since $\mathcal{D}$ contains $s$ integers, its number of nonempty disjoint
intervals is at most $\min(k_{0},s)$. In particular, the count is also
at most $s+2s(r-1)=(2r-1)s$. Applying Lemma~\ref{prep:hilbert} with
$p=3$ to those indices whose windows meet $\mathcal{D}$, we obtain
\[
\begin{aligned}
 \|M_{\mathcal{D}}\|_{3}
 &\le \frac{C}{\sqrt{n}}\sum_{r\in\mathcal{R}_{m}}\delta_{[r]}
             \sqrt{r\bigl(s+2\min(k_{0},s)(r-1)\bigr)}\\
 &\le C\sqrt{\frac{s}{n}}\sum_{r\in\mathcal{R}_{m}}r\delta_{[r]}
 \le C\sqrt{\frac{s}{n}},
\end{aligned}
\]
where the last inequality follows from \eqref{eq-ac-01a}.

For an arbitrary finite $\mathcal{D}$, put $\zeta_{i,r}=(1-P_{\mathcal{D}})\xi_{i,[r]}$
and $f_{i,r}=\sqrt{n}\|\zeta_{i,r}\|_{3}$. Write
$\mathcal{D}=\{k_{1},\ldots,k_{s}\}$. For $0\le l\le s$, replace the first
$l$ of these coordinates by independent copies. The original and fully
replaced variables have the respective conditional expectations
$\xi_{i,[r]}$ and $P_{\mathcal{D}}\xi_{i,[r]}$ given all the original
coordinates. The difference of consecutive replacements has the same
$L^{3}$ norm as $\Delta_{k_{l}}\xi_{i,[r]}$, because all the inputs are
independent. By conditional Jensen's inequality, the triangle inequality
over these $s$ differences, and \eqref{eq:rc-coordinate-shell}, we have
\[
 \begin{aligned}
 \|\zeta_{i,r}\|_{3}&\le2\|\xi_{i,[r]}\|_{3}\le C\delta_{[r]}/\sqrt{n},\\
 \|\zeta_{i,r}\|_{3}&\le\sum_{k\in \mathcal{D}}\|\Delta_{k}\xi_{i,[r]}\|_{3}\\
 &\le Cn^{-1/2}\sum_{k\in \mathcal{D}}
       \min(\delta_{[r]},\delta_{i-k})\boldsymbol{1}_{\{|i-k|<r\}}.
 \end{aligned}
\]
Hence
\[
 |\zeta_{i,r}|\le C/r,\qquad
 f_{i,r}\le C\min\biggl\{\delta_{[r]},
       \sum_{k\in \mathcal{D}}\min(\delta_{[r]},\delta_{i-k})\boldsymbol{1}_{\{|i-k|<r\}}\biggr\},
\]
where $|\zeta_{i,r}|\le C/r$ follows from $|\xi_{i,[r]}|\le C/r$. Moreover,
\[
 \sum_{i=1}^{n}\sum_{k\in \mathcal{D}}\min(\delta_{[r]},\delta_{i-k})\boldsymbol{1}_{\{|i-k|<r\}}
 \le |\mathcal{D}|\sum_{h=1-r}^{r-1}\min(\delta_{[r]},\delta_{h})=sd_{r}.
\]
Since $f_{i,r}\le C\delta_{[r]}$, it follows that
\[
 \sum_{i=1}^{n}f_{i,r}\le Csd_{r},\qquad
 \sum_{i=1}^{n}f_{i,r}^{2}\le Cs\delta_{[r]}d_{r},\qquad
 \sum_{i=1}^{n}f_{i,r}^{3}\le Cs\delta_{[r]}^{2}d_{r}.
\]

Note that $\zeta_{i,r}$ is centered and is a function of $\{\varepsilon_{k},k\in\mathcal{I}_{i,r}\}$. For fixed $r$, partition $\{1,\ldots,n\}$ into residue classes modulo
$2r-1$. Within each class the windows are disjoint, so the
$h_{i,r}\zeta_{i,r}$ are independent and centered. The $p=3$ estimate
in the proof of Lemma~\ref{prep:hilbert} bounds the $L^{3}$ norm of each
class sum by $C$ times the square root of the sum of $\|\zeta_{i,r}\|_{3}^{2}$
in that class. Adding the class bounds and applying Cauchy--Schwarz to
the $2r-1$ square roots, we obtain
\[
 \biggl\|\sum_{i=1}^{n} h_{i,r}\zeta_{i,r}\biggr\|_{3}
 \le C\sqrt{r}\biggl(\sum_{i=1}^{n}\|\zeta_{i,r}\|_{3}^{2}\biggr)^{1/2}
 \le C\sqrt{s/n}\sqrt{r\,\delta_{[r]}d_{r}}.
\]
Since $d_{r}\le(2r-1)\delta_{[r]}\le2r\,\delta_{[r]}$ and $\sum_{r\in\mathcal{R}_{m}}r\,\delta_{[r]}\le C$ by~\eqref{eq-ac-01a}, summing over $r$ gives $\|V^{h}_{\mathcal{D}}\|_{3}\le C\sqrt{s/n}$. The bound for $\|V^{h}_{\mathcal{D}}\|_{2}$ follows from $\|V^{h}_{\mathcal{D}}\|_{2}\le\|V^{h}_{\mathcal{D}}\|_{3}$.

Now let $p>3$. Since $|\zeta_{i,r}|\le C/r$, we have
\[
 \mathbb{E}|\zeta_{i,r}|^{p}\le(C/r)^{p-3}\mathbb{E}|\zeta_{i,r}|^{3}=C_{p}r^{3-p}n^{-3/2}f_{i,r}^{3}.
\]
For $p>3$, apply Rosenthal's inequality within every residue class
modulo $2r-1$. The sum of the terms involving second moments is bounded
by $C_{p}\sqrt{s/n}\sqrt{r\,\delta_{[r]}d_{r}}$ by the preceding
calculation, since $\|\zeta_{i,r}\|_{2}\le\|\zeta_{i,r}\|_{3}$.
For the terms involving $p$th moments, H\"older's inequality in the sum
over the $2r-1$ classes gives the bound
\begin{equation}\label{eq-af-06}
 \begin{aligned}
 &C_{p} r^{1-1/p}
       \{r^{3-p}n^{-3/2}\sum_{i=1}^{n}f_{i,r}^{3}\}^{1/p}\\
 &\qquad\le C_{p} s^{1/p}n^{-3/(2p)}
       r^{2/p}\delta_{[r]}^{2/p}d_{r}^{1/p}
 =C_{p} s^{1/p}n^{-3/(2p)}(r^{2}\delta_{[r]}^{2}d_{r})^{1/p}.
 \end{aligned}
\end{equation}

Since $d_{r}\le(2r-1)\delta_{[r]}\le2r\,\delta_{[r]}$, we have
\begin{equation}\label{eq-af-07}
 \sum_{r\in\mathcal{R}_{m}}\sqrt{r\,\delta_{[r]}d_{r}}
 \le\sqrt{2}\sum_{r\in\mathcal{R}_{m}}r\,\delta_{[r]}\le C.
\end{equation}
Moreover, for every integer $J\ge1$, we have
\[
 d_{r}\le2J\delta_{[r]}+M_{0}/J,
\]
since
\[
 d_{r}\le\sum_{h=1-J}^{J-1}\delta_{[r]}+\sum_{\substack{h\in\mathbb{Z}\\|h|\ge J}}\delta_{h}
 \le2J\delta_{[r]}+J^{-1}\sum_{\substack{h\in\mathbb{Z}\\|h|\ge J}}|h|\delta_{h}.
\]
If $\delta_{[r]}=0$, the defining sum for $d_{r}$ is zero. Otherwise, taking
$J=\lceil\sqrt{M_{0}/\delta_{[r]}}\,\rceil$ and using $\delta_{[r]}\le2M_{0}/r$, we obtain $d_{r}\le C\sqrt{M_{0}\delta_{[r]}}\le CM_{0}r^{-1/2}$.

Since $r\,\delta_{[r]}\le C$, it follows that
\begin{equation}\label{eq-af-08}
 \sum_{r\in\mathcal{R}_{m}}(r^{2}\delta_{[r]}^{2}d_{r})^{1/p}
 \le C_{p}\sum_{r\in\mathcal{R}_{m}}r^{-1/(2p)}
 \le C_{p}\sum_{j=0}^{\infty}2^{-j/(2p)}<\infty.
\end{equation}
By the Rosenthal inequality, \eqref{eq-af-06}, \eqref{eq-af-07} and~\eqref{eq-af-08}, we obtain~\eqref{eq-af-03}.

Finally, for finite sets $\mathcal{D},\mathcal{J}\subset\mathbb{Z}$, we have
\[
 \begin{gathered}
 P_{\mathcal{J}}P_{\mathcal{D}}=P_{\mathcal{J}\cup \mathcal{D}}=P_{\mathcal{D}}P_{\mathcal{J}},\qquad
 (1-P_{\mathcal{D}})P_{\mathcal{J}}\xi=P_{\mathcal{J}}(1-P_{\mathcal{D}})\xi,\\
 \|(1-P_{\mathcal{D}})P_{\mathcal{J}}\xi\|_{p}\le\|(1-P_{\mathcal{D}})\xi\|_{p},\qquad
 \Delta_{k}P_{\mathcal{J}}\xi=0\quad(k\in \mathcal{J}).
 \end{gathered}
\]
Since the coefficients and the summation sets are deterministic,
replacing every $\xi_{i,[r]}$ by $P_{\mathcal{J}}\xi_{i,[r]}$ changes
$M_{\mathcal{D}}$ into $P_{\mathcal{J}}M_{\mathcal{D}}$. The commutation
identity above changes $V^{h}_{\mathcal{D}}$ into
$P_{\mathcal{J}}V^{h}_{\mathcal{D}}$. Conditional Jensen's inequality gives
the same bounds for these projections. Applying the triangle inequality
to two such projections proves the assertion for their difference.
\end{proof}

The bound for $Q-Q_{\mathcal{D}}$ also requires an estimate for
$\langle F_{\mathcal{D}},F-F_{\mathcal{D}}\rangle$.

\begin{lemma}\label{prep:cross}
Let $\mathcal{D}\subset\mathbb{Z}$ be a finite set with $1\le s=|\mathcal{D}|\le Cm$. Then
\begin{equation*}
 \|\langle F_{\mathcal{D}},F-F_{\mathcal{D}}\rangle\|_{3}\le C\sqrt{s/n},\qquad
 \|W-W_{\mathcal{D}}\|_{3}+\|Q-Q_{\mathcal{D}}\|_{3}+\|F-F_{\mathcal{D}}\|_{6}^{2}\le C\sqrt{s/n}.
\end{equation*}
The same bounds hold with $\xi$ replaced by $P_{\mathcal{J}}\xi$ for any finite set $\mathcal{J}\subset\mathbb{Z}$.
\end{lemma}
\begin{proof}
Let $C_{\mathcal{D}}=\langle F_{\mathcal{D}},F-F_{\mathcal{D}}\rangle$. Since $Q=\|F\|^{2}$ and $Q_{\mathcal{D}}=\|F_{\mathcal{D}}\|^{2}$, we have
\begin{equation}\label{eq-af-09}
 Q-Q_{\mathcal{D}}=2C_{\mathcal{D}}+\|F-F_{\mathcal{D}}\|^{2}.
\end{equation}
By Lemma~\ref{prep:deletion} with $h_{i,r}=A^{1/2}\boldsymbol{e}_{i}$, we have
\begin{equation*}
 \|F-F_{\mathcal{D}}\|_{3}^{2}\le Cs/n,\qquad
 \|F-F_{\mathcal{D}}\|_{6}^{2}\le C\{s/n+s^{1/3}n^{-1/2}\}.
\end{equation*}

Since $F-F_{\mathcal{D}}=A^{1/2}(\xi-P_{\mathcal{D}}\xi)$ and
$F_{\mathcal{D}}=A^{1/2}P_{\mathcal{D}}\xi$, their inner product is
$(\xi-P_{\mathcal{D}}\xi)^{\mathsf{T}}A P_{\mathcal{D}}\xi$.
Expanding its $i$th coordinate into scales $r$, we have
\[
 C_{\mathcal{D}}=\sum_{i=1}^{n}\sum_{r\in\mathcal{R}_{m}}(\xi_{i,[r]}-P_{\mathcal{D}}\xi_{i,[r]})L_{i,r}^{\mathcal{D}},
 \qquad L_{i,r}^{\mathcal{D}}=\sum_{j=1}^{n}\sum_{u\in\mathcal{R}_{m}}A_{ij}P_{\mathcal{D}}\xi_{j,[u]}.
\]

Since $L_{i,r}^{\mathcal{D}}$ is a function of $\{\varepsilon_{k},k\notin\mathcal{D}\}$, we have
\[
 \begin{aligned}
 P_{\mathcal{D}}L_{i,r}^{\mathcal{D}}&=L_{i,r}^{\mathcal{D}},\qquad
 P_{\mathcal{D}}(\xi_{i,[r]}-P_{\mathcal{D}}\xi_{i,[r]})=0,\\
 P_{\mathcal{D}}C_{\mathcal{D}}&=\sum_{i=1}^{n}\sum_{r\in\mathcal{R}_{m}}L_{i,r}^{\mathcal{D}}
              P_{\mathcal{D}}(\xi_{i,[r]}-P_{\mathcal{D}}\xi_{i,[r]})=0.
 \end{aligned}
\]
Write $\mathcal{D}=\{k_{1},\ldots,k_{s}\}$, and let $\mathcal{D}_{l}=\{k_{l+1},\ldots,k_{s}\}$ for $0\le l\le s$, so that $\mathcal{D}_{0}=\mathcal{D}$ and $\mathcal{D}_{s}=\varnothing$. Since $P_{\mathcal{D}}C_{\mathcal{D}}=0$ and $P_{\varnothing}C_{\mathcal{D}}=C_{\mathcal{D}}$, we have
\begin{equation}\label{eq-af-10}
 C_{\mathcal{D}}=\sum_{l=1}^{s}(P_{\mathcal{D}_{l}}-P_{\mathcal{D}_{l-1}})C_{\mathcal{D}},
\end{equation}
where the $l$th term is measurable with respect to
$\mathscr{F}_{l}^{\mathcal{D}}=\sigma(\varepsilon_{k}:k\notin\mathcal{D}_{l})$.
These $\sigma$-fields increase as $l$ runs from zero to $s$. By the tower
property, the conditional expectation of the $l$th term given
$\mathscr{F}_{l-1}^{\mathcal{D}}$ is zero. The terms in \eqref{eq-af-10}
are therefore a martingale difference sequence for this filtration.
Since $P_{\mathcal{D}_{l-1}}=P_{\mathcal{D}_{l}}P_{\{k_{l}\}}$ and
$P_{\{k\}}U=\mathbb{E}(U^{(k)}\mid\sigma(\varepsilon_{j}:j\in\mathbb{Z}))$,
two applications of conditional Jensen's inequality give, for $p\ge1$,
\begin{equation}\label{eq-af-11}
 \|(P_{\mathcal{D}_{l}}-P_{\mathcal{D}_{l-1}})C_{\mathcal{D}}\|_{p}
 \le\|C_{\mathcal{D}}-P_{\{k_{l}\}}C_{\mathcal{D}}\|_{p}
 \le\|\Delta_{k_{l}}C_{\mathcal{D}}\|_{p}.
\end{equation}
The Burkholder--Davis--Gundy inequality in \eqref{eq-wa-04}, applied
to the finite martingale in \eqref{eq-af-10}, bounds $\|C_{\mathcal{D}}\|_{3}$ by the $L^{3}$ norm of its square function.
Applying the triangle inequality in $L^{3/2}$ to the sum of squared
differences and then using \eqref{eq-af-11}, we obtain
\[
\begin{aligned}
 \|C_{\mathcal{D}}\|_{3}^{2}
 &\le C\biggl\|\sum_{l=1}^{s}
       |(P_{\mathcal{D}_{l}}-P_{\mathcal{D}_{l-1}})C_{\mathcal{D}}|^{2}\biggr\|_{3/2}\\
 &\le C\sum_{l=1}^{s}\|(P_{\mathcal{D}_{l}}-P_{\mathcal{D}_{l-1}})C_{\mathcal{D}}\|_{3}^{2}
 \le C\sum_{k\in\mathcal{D}}\|\Delta_{k}C_{\mathcal{D}}\|_{3}^{2}.
\end{aligned}
\]
In particular, $\|C_{\mathcal{D}}\|_{3}\le
 C(\sum_{k\in\mathcal{D}}\|\Delta_{k}C_{\mathcal{D}}\|_{3}^{2})^{1/2}$.

For $k\in\mathcal{D}$, we have $\Delta_{k}L_{i,r}^{\mathcal{D}}=0$ and $\Delta_{k}P_{\mathcal{D}}\xi_{i,[r]}=0$, and hence
\[
 \Delta_{k}C_{\mathcal{D}}=\sum_{i=1}^{n}\sum_{r\in\mathcal{R}_{m}}(\Delta_{k}\xi_{i,[r]})L_{i,r}^{\mathcal{D}}.
\]
Let $\mathcal{I}=\mathcal{I}_{i,r}$, and write $L_{i,r}^{\mathcal{D}}=P_{\mathcal{I}}L_{i,r}^{\mathcal{D}}+(1-P_{\mathcal{I}})L_{i,r}^{\mathcal{D}}$. Since $\Delta_{k}\xi_{i,[r]}$ is a function of $\{\varepsilon_{l},l\in\mathcal{I}\}$ and $\varepsilon_{k}'$, it is independent of $P_{\mathcal{I}}L_{i,r}^{\mathcal{D}}$. Hence, by \eqref{eq:rc-coordinate-shell} and~\eqref{eq-af-04}, we obtain
\[
 \|(\Delta_{k}\xi_{i,[r]})P_{\mathcal{I}}L_{i,r}^{\mathcal{D}}\|_{3}
 =\|\Delta_{k}\xi_{i,[r]}\|_{3}\,\|P_{\mathcal{I}}L_{i,r}^{\mathcal{D}}\|_{3}
 \le \frac{C}{\sqrt{n}}\min(\delta_{[r]},\delta_{i-k})
       \boldsymbol{1}_{\{|i-k|<r\}}\sqrt{b/n}.
\]

For the part involving $(1-P_{\mathcal{I}})L_{i,r}^{\mathcal{D}}$, use
$L_{i,r}^{\mathcal{D}}=\sum_{j=1}^{n}\sum_{u\in\mathcal{R}_{m}}A_{ij}P_{\mathcal{D}}\xi_{j,[u]}$.
The coefficients $h_{j,u}=A_{ij}$ are uniformly bounded by
\eqref{eq:conc-bartlett-matrix}. Lemma~\ref{prep:deletion}, applied with
these coefficients, the deleted set $\mathcal{I}$, $|\mathcal{I}|=2r-1$
and $p=6$, gives $\|(1-P_{\mathcal{I}})L_{i,r}^{\mathcal{D}}\|_{6}\le C\{\sqrt{r/n}+r^{1/6}n^{-1/4}\}$. Moreover $|\Delta_{k}\xi_{i,[r]}|\le C/r$, so that
$\mathbb{E}|\Delta_{k}\xi_{i,[r]}|^{6}\le(C/r)^{3}\mathbb{E}|\Delta_{k}\xi_{i,[r]}|^{3}$.
Taking the sixth root and applying \eqref{eq:rc-coordinate-shell}, we have
\[
 \|\xi_{i,[r]}^{(k)}-\xi_{i,[r]}\|_{6}
 \le Cn^{-1/4}r^{-1/2}\sqrt{\min(\delta_{[r]},\delta_{i-k})}
       \boldsymbol{1}_{\{|i-k|<r\}}.
\]

Hence, by H\"{o}lder's inequality, we have
\[
 \|(\Delta_{k}\xi_{i,[r]})(1-P_{\mathcal{I}})L_{i,r}^{\mathcal{D}}\|_{3}
 \le C\{n^{-3/4}+n^{-1/2}r^{-1/3}\}\sqrt{\min(\delta_{[r]},\delta_{i-k})}\,\boldsymbol{1}_{\{|i-k|<r\}}.
\]

Since $\sum_{i=1}^{n}\sqrt{\min(\delta_{[r]},\delta_{i-k})}\boldsymbol{1}_{\{|i-k|<r\}}\le\tilde{d}_{r}$ and $\sum_{i=1}^{n}\min(\delta_{[r]},\delta_{i-k})\boldsymbol{1}_{\{|i-k|<r\}}\le d_{r}$, summing over $i$ and $r$ and using Lemma~\ref{prep:endpoint}, we obtain
\[
 \begin{aligned}
 \|C_{\mathcal{D}}^{(k)}-C_{\mathcal{D}}\|_{3}
 &\le C\biggl\{n^{-3/4}\sum_{r\in\mathcal{R}_{m}}\tilde{d}_{r}+n^{-1/2}\sum_{r\in\mathcal{R}_{m}}r^{-1/3}\tilde{d}_{r}+\frac{\sqrt{b}}{n}\sum_{r\in\mathcal{R}_{m}}d_{r}\biggr\}\\
 &\le Cn^{-1/2}.
 \end{aligned}
\]

Here $\sum_{r\in\mathcal{R}_{m}}\tilde{d}_{r}\le C(1+\log(2m))^{3/2}$,
$\sum_{r\in\mathcal{R}_{m}}r^{-1/3}\tilde{d}_{r}\le C$ and
$\sum_{r\in\mathcal{R}_{m}}d_{r}\le C$ by Lemma~\ref{prep:endpoint}.
Since $m<2n^{2/3}$ and $b\le\sqrt{n}$, the first term is bounded by
$Cn^{-3/4}(1+\log n)^{3/2}\le Cn^{-1/2}$, and the third by $C\sqrt{b}/n\le Cn^{-3/4}$.
For $1\le s\le Cm$ we also have $s/n\le C\sqrt{s/n}$ and
$s^{1/3}n^{-1/2}\le\sqrt{s/n}$. It follows that
\[
 \begin{aligned}
 \|C_{\mathcal{D}}\|_{3}&\le C\biggl(\sum_{k\in \mathcal{D}}n^{-1}\biggr)^{1/2}
          =C\sqrt{s/n},\\
 \|F-F_{\mathcal{D}}\|_{6}^{2}&\le C\{s/n+s^{1/3}n^{-1/2}\}\le C\sqrt{s/n},\\
 \|Q-Q_{\mathcal{D}}\|_{3}&\le2\|C_{\mathcal{D}}\|_{3}+\|F-F_{\mathcal{D}}\|_{6}^{2}\le C\sqrt{s/n},
 \end{aligned}
\]
where the last line follows from~\eqref{eq-af-09}. The bound for $\|W-W_{\mathcal{D}}\|_{3}$ follows from Lemma~\ref{prep:deletion} with $h_{i,r}=1$. For the projected input $P_{\mathcal{J}}\xi$, if $k\in\mathcal{J}$, then
$\Delta_{k}P_{\mathcal{J}}\xi_{i,[r]}=0$. If $k\notin\mathcal{J}$,
integrating out the coordinates in $\mathcal{J}$ commutes with replacing
$\varepsilon_{k}$ and conditional Jensen's inequality gives
$\|\Delta_{k}P_{\mathcal{J}}\xi_{i,[r]}\|_{p}
\le\|\Delta_{k}\xi_{i,[r]}\|_{p}$ for $p=3,6$.
The row form now contains $P_{\mathcal{D}\cup\mathcal{J}}\xi_{j,[u]}$.
\eqref{eq-af-04} and Lemma~\ref{prep:deletion} give precisely the two row
bounds used above. Since $P_{\mathcal{J}}\xi_{i,[r]}$ still depends only
on coordinates in $\mathcal{I}_{i,r}$, the independence used for the
$P_{\mathcal{I}}$ part also holds. Substituting these bounds into the
same decomposition of $Q-Q_{\mathcal{D}}$ proves the projected estimates.
\end{proof}

We are now ready to prove Lemmas~\ref{lem:denominator-interface}--\ref{prep:bad-update}.

\begin{proof}[Proof of Lemma~\ref{lem:denominator-interface}]
By \eqref{eq:conc-core-moments}, $\|W\|_{p}+\|F\|_{p}\le C_{p}$ for every $p\ge2$.
By Jensen's inequality, we have $\|W_{\mathcal{D}}\|_{p}\le\|W\|_{p}$ and $\|F_{\mathcal{D}}\|_{p}\le\|F\|_{p}$.
By Lemma~\ref{prep:deletion} with $h_{i,r}=1$ and $h_{i,r}=A^{1/2}\boldsymbol{e}_{i}$, we have $\|W-W_{\mathcal{D}}\|_{3}\le C\sqrt{s/n}$ and $\|W-W_{\mathcal{D}}\|_{p}+\|F-F_{\mathcal{D}}\|_{p}\le C_{p}\{\sqrt{s/n}+s^{1/p}n^{-3/(2p)}\}$ for $p>3$. Taking $p=6$, we obtain $\|F-F_{\mathcal{D}}\|_{6}\le C\{\sqrt{s/n}+s^{1/6}n^{-1/4}\}$.
Since $P_{\mathcal{D}}(F-F_{\mathcal{D}})=0$ and $F_{\mathcal{D}}$ is a function of $\{\varepsilon_{k},k\notin\mathcal{D}\}$, we have
\[
 \begin{aligned}
 Q-Q_{\mathcal{D}}&=2\langle F_{\mathcal{D}},F-F_{\mathcal{D}}\rangle+\|F-F_{\mathcal{D}}\|^{2},\\
 P_{\mathcal{D}}Q-Q_{\mathcal{D}}&=P_{\mathcal{D}}\|F-F_{\mathcal{D}}\|^{2}\ge0.
 \end{aligned}
\]
By Lemma~\ref{prep:cross}, we have $\|Q-Q_{\mathcal{D}}\|_{3}\le C\sqrt{s/n}$ for $1\le s\le4m$.
If $s=0$, then $P_{\varnothing}$ is the identity and all three differences vanish.
\end{proof}

\begin{proof}[Proof of Lemma~\ref{prep:midpoint}]
Fix a finite set $\mathcal{D}\subset\mathbb{Z}$. For $k\in\mathbb{Z}$, let $a(k)$ be the integer in $\{1,\ldots,n\}$ nearest to $k$, and put
\[
 \bar{\xi}^{\mathcal{D},k}=\tfrac{1}{2}\bigl\{P_{\mathcal{D}}\xi+(P_{\mathcal{D}}\xi)^{(k)}\bigr\}.
\]
Since $A$ is symmetric and $Q_{\mathcal{D}}=(P_{\mathcal{D}}\xi)^{\mathsf{T}}A(P_{\mathcal{D}}\xi)$, subtracting the two quadratic forms gives
\[
 \Delta_{k}Q_{\mathcal{D}}
 =2\sum_{j=1}^{n}\Delta_{k}(P_{\mathcal{D}}\xi)_{j}(A\bar{\xi}^{\mathcal{D},k})_{j}.
\]
Since $\sum_{j=1}^{n}\Delta_{k}(P_{\mathcal{D}}\xi)_{j}=\Delta_{k}W_{\mathcal{D}}$,
we obtain~\eqref{eq-ad-04} by taking
\begin{equation}\label{eq:midpoint-construction}
 \begin{aligned}
 L_{k}^{\mathcal{D}}&=(A\bar{\xi}^{\mathcal{D},k})_{a(k)},\\
 E_{k}^{\mathcal{D}}&=2\sum_{j=1}^{n}\Delta_{k}(P_{\mathcal{D}}\xi)_{j}
       \bigl\{(A\bar{\xi}^{\mathcal{D},k})_{j}-L_{k}^{\mathcal{D}}\bigr\}.
 \end{aligned}
\end{equation}
For the bounds on $L_{k}^{\mathcal{D}}$, take the row with index $a(k)$
in \eqref{eq-af-04}. The random vectors $P_{\mathcal{D}}\xi$ and
$(P_{\mathcal{D}}\xi)^{(k)}$ have the same distribution. Applying
the triangle inequality to the average of the two linear forms gives
\eqref{eq-ad-05}. Since $b\le\sqrt{n}$, we have $\sqrt{b/n}\le n^{-1/4}$
and $n^{-3/(2p)}b^{1/p}\le n^{-1/p}$. Taking $p=4$ and $p=6$ in~\eqref{eq-ad-05} gives
$\|L_{k}^{\mathcal{D}}\|_{4}\le Cn^{-1/4}$ and $\|L_{k}^{\mathcal{D}}\|_{6}\le Cn^{-1/6}$, respectively.

We next estimate the changes in the coordinates of $\xi$.
Summing \eqref{eq:rc-coordinate-shell} over $r\in\mathcal{R}_{m}$ gives
the first bound below. For distinct $k,l$, the replacements at $k$
and $l$ commute. Taking a difference at $l$ of $\Delta_{k}\xi_{j}$
costs at most $2\|\Delta_{k}\xi_{j}\|_{3}$ by the triangle inequality.
Taking the differences in the other order gives $2\|\Delta_{l}\xi_{j}\|_{3}$.
Thus
\begin{equation}\label{eq-af-12}
\begin{aligned}
 \|\Delta_{k}\xi_{j}\|_{3}&\le Cn^{-1/2}\theta_{j-k},\\
 \|\Delta_{k}\Delta_{l}\xi_{j}\|_{3}
 &\le Cn^{-1/2}\min(\theta_{j-k},\theta_{j-l})\qquad(k\ne l).
\end{aligned}
\end{equation}
For $p>3$, the bound $|\Delta_{k}\xi_{j,[r]}|\le C/r$ also gives
\[
\begin{aligned}
 \|\Delta_{k}\xi_{j,[r]}\|_{p}
 &\le (C/r)^{1-3/p}\|\Delta_{k}\xi_{j,[r]}\|_{3}^{3/p}\\
 &\le C_{p}n^{-3/(2p)}r^{-1+3/p}
   \bigl\{\min(\delta_{[r]},\delta_{j-k})\boldsymbol{1}_{\{|j-k|<r\}}\bigr\}^{3/p}.
\end{aligned}
\]

For $W=\sum_{j=1}^{n}\xi_{j}$ and
$F=\sum_{j=1}^{n}A^{1/2}\boldsymbol{e}_{j}\xi_{j}$,
the coefficients have norms bounded by a constant. By \eqref{eq-af-12},
\[
 \|\Delta_{k}W\|_{3}+\|\Delta_{k}F\|_{3}
 \le \frac{C}{\sqrt{n}}\sum_{j=1}^{n}\theta_{j-k}.
\]
For fixed $k$ the sum over $j$ is at most $\sum_{h\in\mathbb{Z}}\theta_{h}$,
while summing further over $k$ gives $n\sum_{h\in\mathbb{Z}}\theta_{h}$.
Lemma~\ref{prep:endpoint} therefore gives
\begin{equation}\label{eq-af-13}
\begin{aligned}
 \sup_{k\in\mathbb{Z}}(\|\Delta_{k}W\|_{3}+\|\Delta_{k}F\|_{3})
 &\le C/\sqrt{n},\\
 \sum_{k\in\mathbb{Z}}(\|\Delta_{k}W\|_{3}+\|\Delta_{k}F\|_{3})
 &\le C\sqrt{n}.
\end{aligned}
\end{equation}

If $k\notin\mathcal{D}$, integrating out the coordinates in $\mathcal{D}$
commutes with replacing $\varepsilon_{k}$. For $l\ne k$,
conditional Jensen's inequality gives
$\|(I-P_{\{l\}})\Delta_{k}\xi_{j}\|_{3}
\le\|\Delta_{l}\Delta_{k}\xi_{j}\|_{3}$, integrating out
$\varepsilon_{l}'$ with the original coordinates and $\varepsilon_{k}'$ fixed.
Writing $P_{\mathcal{D}}$ as the product of the commuting operators
$P_{\{l\}}$, $l\in\mathcal{D}$, and telescoping the product, we have
\[
 \|\Delta_{k}(I-P_{\mathcal{D}})\xi_{j}\|_{3}
 \le\sum_{l\in\mathcal{D}}\|(I-P_{\{l\}})\Delta_{k}\xi_{j}\|_{3}
 \le\frac{C}{\sqrt{n}}\sum_{l\in\mathcal{D}}\min(\theta_{j-k},\theta_{j-l}).
\]
For each $l$, the pairs $(u,v)=(j-k,j-l)$ are distinct as $(j,k)$ varies.
Using the symmetry in $u,v$ and Lemma~\ref{prep:endpoint}, we have
\[
 \sum_{u,v\in\mathbb{Z}}\min(\theta_{u},\theta_{v})
 \le2\sum_{v\in\mathbb{Z}}\sum_{|u|\le|v|}\theta_{v}
 =2\sum_{v\in\mathbb{Z}}(2|v|+1)\theta_{v}\le C\ell_{m}.
\]
Consequently, summing the coordinate bound first over $j,k$ and then
over $l\in\mathcal{D}$ gives
\begin{equation}\label{eq-af-14}
\begin{aligned}
 &\sum_{k\in\mathbb{Z}\setminus\mathcal{D}}
 \bigl(\|\Delta_{k}(W-W_{\mathcal{D}})\|_{3}
       +\|\Delta_{k}(F-F_{\mathcal{D}})\|_{3}\bigr)\\
 &\qquad\le \frac{C}{\sqrt{n}}\sum_{l\in\mathcal{D}}
       \sum_{j=1}^{n}\sum_{k\in\mathbb{Z}\setminus\mathcal{D}}
                  \min(\theta_{j-k},\theta_{j-l})
 \le \frac{C\ell_{m}|\mathcal{D}|}{\sqrt{n}} .
\end{aligned}
\end{equation}
The estimates \eqref{eq-af-12}--\eqref{eq-af-14} also hold after replacing
$\xi$ by $P_{\mathcal{J}}\xi$ for any finite set $\mathcal{J}$.
Indeed, a difference at an index in $\mathcal{J}$ vanishes, and at the
remaining indices $P_{\mathcal{J}}$ commutes with both the replacement
and $P_{\mathcal{D}}$ and is a contraction in $L^{3}$.

For finite sets $\mathcal{I}\subseteq\mathcal{K}$,
$W_{\mathcal{K}}=P_{\mathcal{K}\setminus\mathcal{I}}W_{\mathcal{I}}$.
For $k\notin\mathcal{K}$, apply \eqref{eq-af-14} to $P_{\mathcal{I}}\xi$
with $\mathcal{D}=\mathcal{K}\setminus\mathcal{I}$. For
$k\in\mathcal{K}\setminus\mathcal{I}$, we have
$\Delta_{k}W_{\mathcal{K}}=0$ and $\|\Delta_{k}W_{\mathcal{I}}\|_{3}
\le C/\sqrt{n}$ by \eqref{eq-af-13}. Adding the two sums, we obtain
\begin{equation}\label{eq-af-15}
 \sum_{k\in\mathbb{Z}\setminus\mathcal{I}}
       \|\Delta_{k}(W_{\mathcal{I}}-W_{\mathcal{K}})\|_{3}
 \le C\ell_{m}|\mathcal{K}\setminus\mathcal{I}|/\sqrt{n}.
\end{equation}
The same argument applies to $P_{\mathcal{J}}\xi$ because the bounds
\eqref{eq-af-13} and \eqref{eq-af-14} hold for that vector.

To estimate $E_{k}^{\mathcal{D}}$, take $h_{i,r}=A_{ji}-A_{a(k),i}$ in
Lemma~\ref{prep:hilbert}. For the term with the sum of squares, the
coefficient after summation over $r$ is at most
$Cn^{-1/2}\sum_{r\in\mathcal{R}_{m}}\sqrt{r}\,\delta_{[r]}
\le Cn^{-1/2}$ by \eqref{eq-ac-01a}. For $p=6$, the coefficient of the
$\ell^{6}$ norm of the row difference is at most
\[
 Cn^{-1/4}\sum_{r\in\mathcal{R}_{m}}r^{1/3}\delta_{[r]}^{1/2}
 = Cn^{-1/4}\sum_{r\in\mathcal{R}_{m}}r^{-1/6}(r\delta_{[r]})^{1/2}
 \le Cn^{-1/4},
\]
since $r\delta_{[r]}\le 2M_{0}$ and the $r$ are powers of two.
Apply \eqref{eq-af-01} to the row difference with exponents two and six.
Averaging the resulting estimates for $P_{\mathcal{D}}\xi$ and
$(P_{\mathcal{D}}\xi)^{(k)}$, we have, with $h=|j-a(k)|$,
\[
\begin{aligned}
 \|(A\bar{\xi}^{\mathcal{D},k})_{j}-(A\bar{\xi}^{\mathcal{D},k})_{a(k)}\|_{3}
 &\le Cn^{-1/2}\min(h/\sqrt{b},\sqrt{b}),\\
 \|(A\bar{\xi}^{\mathcal{D},k})_{j}-(A\bar{\xi}^{\mathcal{D},k})_{a(k)}\|_{6}
 &\le Cn^{-1/2}\min(h/\sqrt{b},\sqrt{b})\\
 &\quad+Cn^{-1/4}\min(h/b^{5/6},b^{1/6}).
\end{aligned}
\]
For $(p,u)=(3/2,3)$ or $(2,6)$ we have $1/p=1/3+1/u$. Applying
H\"older's inequality to each term in $E_{k}^{\mathcal{D}}$, we obtain
\[
 \|E_{k}^{\mathcal{D}}\|_{p}
 \le2\sum_{j=1}^{n}\|\Delta_{k}(P_{\mathcal{D}}\xi)_{j}\|_{3}
   \|(A\bar{\xi}^{\mathcal{D},k})_{j}-(A\bar{\xi}^{\mathcal{D},k})_{a(k)}\|_{u}.
\]
Since $a(k)$ is the point in $[1,n]$ nearest to $k$, we have
$h=|j-a(k)|\le|j-k|$. Substituting the row estimates and \eqref{eq-af-12}
for $P_{\mathcal{D}}\xi$, and using
$\sum_{j=1}^{n}\sum_{k\in\mathbb{Z}}|j-k|\theta_{j-k}
=n\sum_{v\in\mathbb{Z}}|v|\theta_{v}$, we obtain
\[
\begin{aligned}
 \sum_{k\in\mathbb{Z}}\|E_{k}^{\mathcal{D}}\|_{3/2}
 &\le \frac{C}{n\sqrt{b}}\sum_{j=1}^{n}\sum_{k\in\mathbb{Z}}
           |j-k|\theta_{j-k}
 =\frac{C}{\sqrt{b}}\sum_{v\in\mathbb{Z}}|v|\theta_{v},\\
 \sum_{k\in\mathbb{Z}}\|E_{k}^{\mathcal{D}}\|_{2}
 &\le C\biggl(\frac{1}{n\sqrt{b}}+\frac{1}{n^{3/4}b^{5/6}}\biggr)
         \sum_{j=1}^{n}\sum_{k\in\mathbb{Z}}|j-k|\theta_{j-k}\\
 &=C(b^{-1/2}+n^{1/4}b^{-5/6})\sum_{v\in\mathbb{Z}}|v|\theta_{v}.
\end{aligned}
\]
Lemma~\ref{prep:endpoint} gives $\sum_{v\in\mathbb{Z}}|v|\theta_{v}\le C\ell_{m}$,
which proves \eqref{eq-ad-06}.
\end{proof}

\begin{proof}[Proof of Lemma~\ref{prep:score}]

Recall that $W_{*}=\sum_{v=1}^{v_{0}}w_{v}W_{\mathcal{D}_{v}}$ and $W_{*}^{\le q}=\sum_{v=1}^{v_{0}}w_{v}P_{\mathcal{D}_{v}}W^{\le q}$, where $v_{0}\le2$, $w_{v}\ge0$, $\sum_{v=1}^{v_{0}}w_{v}=1$ and
$|\bigcup_{v=1}^{v_{0}}\mathcal{D}_{v}|\le4m$.
The conditional expectation $P_{\mathcal{D}_{v}}$ averages over the coordinates
in $\mathcal{D}_{v}$. Thus $P_{\mathcal{D}_{v}}Y_{i}^{\le q}$ depends only
on the coordinates in $\mathcal{I}_{i,q}\setminus\mathcal{D}_{v}$.
In particular, $\Delta_{k}P_{\mathcal{D}_{v}}Y_{i}^{\le q}=0$ if
$k\in\mathcal{D}_{v}$. If $k\notin\mathcal{D}_{v}$, use the same values
of the averaged coordinates before and after replacing $\varepsilon_{k}$.
Jensen's inequality then gives
$\|\Delta_{k}P_{\mathcal{D}_{v}}Y_{i}^{\le q}\|_{p}
\le\|\Delta_{k}Y_{i}^{\le q}\|_{p}$ whenever the right side is finite.

Fix $0<2\kappa_{-}<\kappa_{+}$ for now. By the definition of $\chi$,
the function $u\mapsto u\chi(u)$ is bounded, odd and Lipschitz, and the function $u\mapsto u^{2}\chi(u)$ is bounded, nonnegative, even and Lipschitz.
For $k\in\mathbb{Z}$, put $U_{k}=-\mathbb{E}[\zeta_{k}\chi(\zeta_{k})\mid\mathscr{G}]$.
Interchanging $\varepsilon_{k}$ and $\varepsilon_{k}'$ gives
$\zeta_{k}\overset{d}{=}-\zeta_{k}$, so the oddness of $u\mapsto u\chi(u)$ gives $\mathbb{E}U_{k}=0$.
Since $\Xi_{k}=\zeta_{k}\chi(\zeta_{k})/\sqrt{n}$, we have
$S_{\mathrm{ex}}=n^{-1/2}\sum_{k\in\mathcal{N}_{q}}U_{k}$. Note that
\[
 \begin{gathered}
 \Delta_{k} Y_{i}^{\le q}\ne0\ \Longrightarrow\ k-q+1\le i\le k+q-1,\\
 \bigcup_{i=k-q+1}^{k+q-1}[i-q+1,i+q-1]
 =[k-2q+2,k+2q-2],\\
 [k-q+1,k+q-1]\cap[1,n]\ne\varnothing
 \ \Longrightarrow\ 2-q\le k\le n+q-1.
 \end{gathered}
\]
Hence $\zeta_{k}=0$ and $\Xi_{k}=0$ for $k\notin\mathcal{N}_{q}$, and $U_{k}$ and $\mathbb{E}[\zeta_{k}^{2}\chi(\zeta_{k})\mid\mathscr{G}]$ are functions of $\{\varepsilon_{l}:|l-k|\le2q-2\}$. Moreover, $|\Xi_{k}|\le2\kappa_{+}n^{-1/2}$ and $0\le\Xi_{k}\Delta_{k}W_{*}^{\le q}=\zeta_{k}^{2}\chi(\zeta_{k})/n\le4\kappa_{+}^{2}/n$.

We first bound the covariances before truncation. Put
\[
 \widetilde{W}_{*}^{\le q}=\frac{1}{v_{n}\sqrt{n}}
       \sum_{v=1}^{v_{0}}w_{v}\sum_{i=1}^{n}P_{\mathcal{D}_{v}}X_{i,q},
 \qquad \widetilde{\zeta}_{k}=\sqrt{n}\,\Delta_{k}\widetilde{W}_{*}^{\le q}.
\]
Let $\widetilde{U}_{k}$ and $\widetilde{B}_{\mathrm{ex}}$ be defined as
$U_{k}$ and $B_{\mathrm{ex}}$ with $\zeta_{k}$ replaced by
$\widetilde{\zeta}_{k}$. For $k,l\in\mathbb{Z}$, put
\[
 a_{kl}=\sum_{i=1}^{n}\min(\delta_{i-k},\delta_{i-l}).
\]
To bound the effect of replacing $\varepsilon_{l}$ in a conditional
expectation involving $\widetilde{\zeta}_{k}$, use the same independent
copy for the replacement at $k$ in its two arguments. Suppose first that
$l\ne k$. For $p=2,3$, conditioning on the variables in $\mathcal{I}_{i,q}$
and on $\varepsilon_{k}'$ gives
$\|\Delta_{k}X_{i,q}\|_{p}\le\delta_{i-k}$ when $k\in\mathcal{I}_{i,q}$.
The difference is zero otherwise. Since replacements at $k$ and $l$ commute,
the triangle inequality in each order gives
\[
 \|\Delta_{l}\Delta_{k}X_{i,q}\|_{p}
 \le 2\min(\|\Delta_{k}X_{i,q}\|_{p},\|\Delta_{l}X_{i,q}\|_{p})
 \le2\min(\delta_{i-k},\delta_{i-l}).
\]
If either index belongs to $\mathcal{D}_{v}$, then
$\Delta_{l}\Delta_{k}P_{\mathcal{D}_{v}}X_{i,q}=0$. Otherwise, applying
Jensen's inequality over the coordinates in $\mathcal{D}_{v}$ bounds its
$L^{p}$ norm by $\|\Delta_{l}\Delta_{k}X_{i,q}\|_{p}$. Summing over $i$
and $v$ in the definition of $\widetilde{W}_{*}^{\le q}$ yields
\[
 \|\widetilde{\zeta}_{k}^{(l)}-\widetilde{\zeta}_{k}\|_{p}
 \le v_{n}^{-1}\sum_{v=1}^{v_{0}}w_{v}
       \sum_{i=1}^{n}\|\Delta_{l}\Delta_{k}P_{\mathcal{D}_{v}}X_{i,q}\|_{p}
 \le Ca_{kl}.
\]

For $l=k$, let $\widetilde{W}_{*}^{\le q}(u)$ denote the value with
$\varepsilon_{k}=u$ and the other original coordinates fixed. To compare
the two conditional expectations, integrate over a third independent copy
$\varepsilon_{k}''$ in both. The two arguments are then
\[
 \sqrt{n}\bigl(\widetilde{W}_{*}^{\le q}(\varepsilon_{k}'')
                      -\widetilde{W}_{*}^{\le q}(\varepsilon_{k}')\bigr),
 \qquad
 \sqrt{n}\bigl(\widetilde{W}_{*}^{\le q}(\varepsilon_{k}'')
                      -\widetilde{W}_{*}^{\le q}(\varepsilon_{k})\bigr).
\]
Their difference is $-\sqrt{n}\,\Delta_{k}\widetilde{W}_{*}^{\le q}$.
For $p=2,3$, we have
\[
 \sqrt{n}\,\|\Delta_{k}\widetilde{W}_{*}^{\le q}\|_{p}
 \le v_{n}^{-1}\sum_{v=1}^{v_{0}}w_{v}\sum_{i=1}^{n}
      \|\Delta_{k}P_{\mathcal{D}_{v}}X_{i,q}\|_{p}
 \le C\sum_{i=1}^{n}\delta_{i-k}=Ca_{kk}.
\]
Consequently, for both $f(u)=u\chi(u)$ and $f(u)=u^{2}\chi(u)$,
the Lipschitz property and Jensen's inequality give, for all $k,l$,
\[
 \bigl\|\Delta_{l}\mathbb{E}[f(\widetilde{\zeta}_{k})\mid\mathscr{G}]\bigr\|_{p}
 \le Ca_{kl},\qquad p=2,3.
\]

Let $\bar{\delta}_{h}=\sum_{u=-\infty}^{\infty}\min(\delta_{h},\delta_{u})$. By Lemma~\ref{prep:endpoint}, we have $\sum_{h=-\infty}^{\infty}\bar{\delta}_{h}\le C$. Let $a_{l}=\sum_{k=-\infty}^{\infty}a_{kl}=\sum_{i=1}^{n}\bar{\delta}_{i-l}$. Then
\[
 a_{l}^{2}\le\biggl(\sum_{h=-\infty}^{\infty}\bar{\delta}_{h}\biggr)\sum_{i=1}^{n}\bar{\delta}_{i-l},
\]
and hence $\sum_{l=-\infty}^{\infty}a_{l}^{2}\le n(\sum_{h=-\infty}^{\infty}\bar{\delta}_{h})^{2}\le Cn$.

With $f(u)=u^{2}\chi(u)$, the bound $Ca_{kl}$ for the conditional
expectations gives
\[
 \|\Delta_{l}\widetilde{B}_{\mathrm{ex}}\|_{2}
 \le \frac{1}{n}\sum_{k\in\mathcal{N}_{q}}
     \bigl\|\Delta_{l}\mathbb{E}[f(\widetilde{\zeta}_{k})\mid\mathscr{G}]\bigr\|_{2}
 \le\frac{Ca_{l}}{n}.
\]
By the Efron--Stein inequality (see, e.g., \citealp[Proposition~1]{bblm2005}), we have
\begin{equation}\label{eq-af-16}
 \operatorname{Var}(\widetilde{B}_{\mathrm{ex}})
 \le\frac{1}{2}\sum_{l=-\infty}^{\infty}\|\Delta_{l}\widetilde{B}_{\mathrm{ex}}\|_{2}^{2}
 \le Cn^{-2}\sum_{l=-\infty}^{\infty}a_{l}^{2}\le C/n.
\end{equation}
For a square integrable function $H$ of the coordinates in
$\mathcal{N}_{q}$, write $P_{l}H=\mathbb{E}(H\mid\mathscr{F}_{-\infty,l})
-\mathbb{E}(H\mid\mathscr{F}_{-\infty,l-1})$. The conditional
expectations at times $1-q$ and $n+q-1$ are $\mathbb{E}H$ and $H$,
respectively. Thus $H-\mathbb{E}H=\sum_{l\in\mathcal{N}_{q}}P_{l}H$.
Since $\mathbb{E}(H^{(l)}\mid\mathscr{F}_{-\infty,l})
=\mathbb{E}(H\mid\mathscr{F}_{-\infty,l-1})$, Jensen's inequality gives
$\|P_{l}H\|_{2}\le\|\Delta_{l}H\|_{2}$.
Applying this decomposition to $\widetilde{U}_{k}$ and $\widetilde{U}_{j}$
and using orthogonality at distinct indices, we obtain
\[
 \operatorname{Cov}(\widetilde{U}_{k},\widetilde{U}_{j})
 =\sum_{l\in\mathcal{N}_{q}}\mathbb{E}[(P_{l}\widetilde{U}_{k})(P_{l}\widetilde{U}_{j})].
\]
Taking $f(u)=u\chi(u)$ in the bound on the conditional expectations gives
$\|P_{l}\widetilde{U}_{k}\|_{2}\le\|\Delta_{l}\widetilde{U}_{k}\|_{2}\le Ca_{kl}$.
By the Cauchy--Schwarz inequality, we have
\begin{equation}\label{eq-af-17}
 \sum_{k=-\infty}^{\infty}\sum_{j=-\infty}^{\infty}|\operatorname{Cov}(\widetilde{U}_{k},\widetilde{U}_{j})|
 \le\sum_{l=-\infty}^{\infty}\biggl(\sum_{k=-\infty}^{\infty}\|P_{l}\widetilde{U}_{k}\|_{2}\biggr)^{2}
 \le C\sum_{l=-\infty}^{\infty}a_{l}^{2}\le Cn.
\end{equation}

We next compare $\zeta_{k}$ with $\widetilde{\zeta}_{k}$. Since $|u-\psi_{\tau}(u)|\le|u|^{3}/\tau^{2}$ and $\tau_{r}=\sqrt{n}/r$, centering and Lemma~\ref{lem:lin} give
\[
 \|Y_{i,[r]}-X_{i,[r]}/v_{n}\|_{1}
 \le 2v_{n}^{-1}\mathbb{E}|X_{i,[r]}-\psi_{\tau_{r}}(X_{i,[r]})|
 \le C\delta_{[r]}^{3}r^{2}/n .
\]
Moreover, $\Delta_{k}Y_{i,[r]}=\Delta_{k}X_{i,[r]}=0$ for $|i-k|\ge r$. Since $X_{i,q}=\sum_{r\in\mathcal{R}_{m},\,r\le q}X_{i,[r]}$ and
$\sum_{v=1}^{v_{0}}w_{v}=1$, the triangle inequality and the contraction
of $P_{\mathcal{D}_{v}}$ give
\[
 \|\zeta_{k}-\widetilde{\zeta}_{k}\|_{1}
 \le2\sum_{r\in\mathcal{R}_{m},\,r\le q}\sum_{\substack{1\le i\le n\\|i-k|<r}}\|Y_{i,[r]}-X_{i,[r]}/v_{n}\|_{1}
 \le Cn^{-1}\sum_{r\in\mathcal{R}_{m},\,r\le q}(r\,\delta_{[r]})^{3}\le C/n.
\]
Since $u\mapsto u\chi(u)$ and $u\mapsto u^{2}\chi(u)$ are bounded and Lipschitz, by Jensen's inequality, we have
\[
 \begin{aligned}
 |x\chi(x)-y\chi(y)|^{2}+|x^{2}\chi(x)-y^{2}\chi(y)|^{2}&\le C|x-y|,\\
 \|U_{k}-\widetilde{U}_{k}\|_{2}^{2}
 &\le\mathbb{E}|\zeta_{k}\chi(\zeta_{k})-\widetilde{\zeta}_{k}\chi(\widetilde{\zeta}_{k})|^{2}\le C/n,\\
 \|U_{k}-\widetilde{U}_{k}\|_{1}&\le C\|\zeta_{k}-\widetilde{\zeta}_{k}\|_{1}\le C/n.
 \end{aligned}
\]
The same $L^{2}$ bound holds for the difference between the two conditional
expectations with $f(u)=u^{2}\chi(u)$. Indeed a bounded Lipschitz function
satisfies $|f(x)-f(y)|^{2}\le2\|f\|_{\infty}\operatorname{Lip}(f)|x-y|$.
For $|k-l|\ge4q$, $(U_{k},\widetilde{U}_{k})$ and $(U_{l},\widetilde{U}_{l})$ are independent, and $U_{k}=\widetilde{U}_{k}=0$ for $k\notin\mathcal{N}_{q}$. The same holds for the summands of $B_{\mathrm{ex}}$ and $\widetilde{B}_{\mathrm{ex}}$. For $|k-l|<4q$, the $L^{2}$ bounds for the differences and Cauchy--Schwarz bound their covariance in absolute value by $C/n$ for each
remaining pair. There are at most $(8q-1)(n+2q-2)\le Cnq$ such ordered
pairs. The variance on the left below contains the factor $n^{-2}$ from
averaging over $k$ twice. Therefore
\begin{equation}\label{eq-af-18}
 \operatorname{Var}(B_{\mathrm{ex}}-\widetilde{B}_{\mathrm{ex}})\le Cq/n^{2},\qquad
 \sum_{k=-\infty}^{\infty}\sum_{l=-\infty}^{\infty}|\operatorname{Cov}(U_{k}-\widetilde{U}_{k},U_{l}-\widetilde{U}_{l})|\le Cq.
\end{equation}
Moreover, since $\|\widetilde{U}_{k}\|_{2}\le C$ and $\|U_{l}-\widetilde{U}_{l}\|_{2}\le Cn^{-1/2}$, we have
\begin{equation}\label{eq-af-19}
 \sum_{k=-\infty}^{\infty}\sum_{l=-\infty}^{\infty}|\operatorname{Cov}(\widetilde{U}_{k},U_{l}-\widetilde{U}_{l})|
 \le Cnq\cdot n^{-1/2}\le Cn.
\end{equation}
By~\eqref{eq-af-16}--\eqref{eq-af-19} and $q\le\sqrt{n}$, we have
\begin{equation}\label{eq-af-20}
 \begin{aligned}
 \sum_{k=-\infty}^{\infty}\sum_{l=-\infty}^{\infty}|\operatorname{Cov}(U_{k},U_{l})|
 &\le Cn+2Cn+Cq\le Cn,\\
 \operatorname{Var}(B_{\mathrm{ex}})
 &\le2\operatorname{Var}(\widetilde{B}_{\mathrm{ex}})
       +2\operatorname{Var}(B_{\mathrm{ex}}-\widetilde{B}_{\mathrm{ex}})\\
 &\le C/n+Cq/n^{2}\le C/n.
 \end{aligned}
\end{equation}

Next, we prove the bounds for $B_{\mathrm{ex}}$. By Lemma~\ref{prep:hilbert} with $p=3$ and coefficients
$h_{i,r}=\boldsymbol{1}_{\{r>q\}}$ or
$h_{i,r}=A^{1/2}\boldsymbol{e}_{i}\boldsymbol{1}_{\{r>q\}}$,
and since $\sqrt{r}\le r/\sqrt{q}$ for $r>q$, we obtain
\begin{equation}\label{eq-af-23}
 \|W-W^{\le q}\|_{3}+\|F-F^{\le q}\|_{3}
 \le C\sum_{\substack{r\in\mathcal{R}_{m}\\r>q}}\sqrt{r}\,\delta_{[r]}
 \le Cq^{-1/2}\sum_{r\in\mathcal{R}_{m}}r\delta_{[r]}\le Cq^{-1/2}.
\end{equation}
Applying Lemma~\ref{prep:deletion} with
$h_{i,r}=\boldsymbol{1}_{\{r\le q\}}$ to each nonempty $\mathcal{D}_{v}$
gives $\|(1-P_{\mathcal{D}_{v}})W^{\le q}\|_{2}\le C\sqrt{|\mathcal{D}_{v}|/n}$.
For $\mathcal{D}_{v}=\varnothing$ the difference vanishes.
Since $|\mathcal{D}_{v}|\le4m$, we have
\[
 \biggl\|W^{\le q}-\sum_{v=1}^{v_{0}}w_{v}P_{\mathcal{D}_{v}}W^{\le q}\biggr\|_{2}
 \le\sum_{v=1}^{v_{0}}w_{v}\|(1-P_{\mathcal{D}_{v}})W^{\le q}\|_{2}
 \le C\sqrt{m/n}.
\]

Hence $\|W-W_{*}^{\le q}\|_{2}\le C(q^{-1/2}+\sqrt{m/n})$. Since $\mathbb{E}W_{*}^{\le q}=0$ and $\|W\|_{2}=1$, we have
\[
 \operatorname{Var}(W_{*}^{\le q})=\|W_{*}^{\le q}\|_{2}^{2}
 \ge\{1-\|W-W_{*}^{\le q}\|_{2}\}^{2}\ge c
\]
for sufficiently large $n$. In fact, $q\ge\sqrt{n}/2$ and $m<2n^{2/3}$, so that
$C(q^{-1/2}+\sqrt{m/n})\le1/2$ for sufficiently large $n$, and we may
take $c=1/4$.

By the Efron--Stein inequality (see, e.g., \citealp[Proposition~1]{bblm2005}) applied to $W_{*}^{\le q}$, and since $\zeta_{k}=\sqrt{n}\Delta_{k}W_{*}^{\le q}$, we have
\[
 \frac{1}{n}\sum_{k=-\infty}^{\infty}\mathbb{E}\zeta_{k}^{2}\ge2\operatorname{Var}(W_{*}^{\le q})\ge2c.
\]
For each $v$, expand $P_{\mathcal{D}_{v}}Y_{i}^{\le q}$ over
$r\le q$. Applying the $L^{3}$ bound for
$\Delta_{k}Y_{i,[r]}=\sqrt{n}\,\Delta_{k}\xi_{i,[r]}$ from \eqref{eq:rc-coordinate-shell} and integrating over $\mathcal{D}_{v}$ gives
\[
 \|\zeta_{k}\|_{3}
 \le C\sum_{v=1}^{v_{0}}w_{v}\sum_{i=1}^{n}
   \sum_{\substack{r\in\mathcal{R}_{m}\\|i-k|<r\le q}}
             \min(\delta_{[r]},\delta_{i-k})
 \le C\sum_{i=1}^{n}\theta_{i-k}.
\]
Since $\zeta_{k}=0$ for $k\notin\mathcal{N}_{q}$ and $|\mathcal{N}_{q}|=n+2q-2$, we have
\[
 \begin{aligned}
 \sum_{k=-\infty}^{\infty}\mathbb{E}|\zeta_{k}|^{3}
 &\le C\sum_{k=-\infty}^{\infty}\biggl(\sum_{i=1}^{n}\theta_{i-k}\biggr)^{3}\\
 &\le C\biggl(\sum_{h=-\infty}^{\infty}\theta_{h}\biggr)^{2}\sum_{k=-\infty}^{\infty}\sum_{i=1}^{n}\theta_{i-k}
 =Cn\biggl(\sum_{h=-\infty}^{\infty}\theta_{h}\biggr)^{3}\le Cn,\\
 \frac{1}{n}\sum_{k=-\infty}^{\infty}\mathbb{E}[\zeta_{k}^{2}\boldsymbol{1}_{\{|\zeta_{k}|<2\kappa_{-}\}}]
 &\le\frac{n+2q-2}{n}\,4\kappa_{-}^{2}\le12\kappa_{-}^{2},\\
 \frac{1}{n}\sum_{k=-\infty}^{\infty}\mathbb{E}[\zeta_{k}^{2}\boldsymbol{1}_{\{|\zeta_{k}|>\kappa_{+}\}}]
 &\le\frac{1}{n\kappa_{+}}\sum_{k=-\infty}^{\infty}\mathbb{E}|\zeta_{k}|^{3}\le C/\kappa_{+}.
 \end{aligned}
\]
Since $u^{2}\chi(u)\ge u^{2}-u^{2}\boldsymbol{1}_{\{|u|<2\kappa_{-}\}}-u^{2}\boldsymbol{1}_{\{|u|>\kappa_{+}\}}$, it follows that
\[
 \mathbb{E}B_{\mathrm{ex}}
 \ge\frac{1}{n}\sum_{k=-\infty}^{\infty}\mathbb{E}\zeta_{k}^{2}-C\kappa_{-}^{2}-C/\kappa_{+}
 \ge2c-C\kappa_{-}^{2}-C/\kappa_{+}.
\]
We choose $\kappa_{-}$ sufficiently small and then $\kappa_{+}$ sufficiently large such that $C\kappa_{-}^{2}+C/\kappa_{+}\le c$, and let $c_{*}=c/2$. Then $\mathbb{E}B_{\mathrm{ex}}\ge2c_{*}$. The constants $\kappa_{-}$, $\kappa_{+}$ and $c_{*}$ depend only on $M_{0}$ and $C_{0}$. By Chebyshev's inequality and~\eqref{eq-af-20}, we have
\[
 \mathbb{P}(B_{\mathrm{ex}}<c_{*})
 \le\mathbb{P}(|B_{\mathrm{ex}}-\mathbb{E}B_{\mathrm{ex}}|\ge c_{*})
 \le c_{*}^{-2}\operatorname{Var}(B_{\mathrm{ex}})\le C/n.
\]

It remains to prove $\|S_{\mathrm{ex}}\|_{p}\le C_{p}$. For $j\in\mathbb{Z}$, let $\mathcal{S}_{j}=\{jq+1,\ldots,(j+1)q\}$ and
\[
 \overline{U}_{j}=n^{-1/2}\sum_{k\in \mathcal{S}_{j}\cap \mathcal{N}_{q}}U_{k}.
\]
Then $S_{\mathrm{ex}}=\sum_{j\in\mathbb{Z}}\overline{U}_{j}$, $\mathbb{E}\overline{U}_{j}=0$ and $|\overline{U}_{j}|\le Cq/\sqrt{n}\le C$.
Since $U_{k}$ is a function of $\{\varepsilon_{l}:|l-k|\le2q-2\}$, $\overline{U}_{j}$ is a function of $\{\varepsilon_{l},l\in\mathcal{S}_{j-2}\cup\mathcal{S}_{j-1}\cup \mathcal{S}_{j}\cup \mathcal{S}_{j+1}\cup \mathcal{S}_{j+2}\}$. Hence, for each $a\in\{0,1,2,3,4\}$, the random variables $\{\overline{U}_{j}:j\equiv a\pmod{5}\}$ are independent.

By~\eqref{eq-af-20}, we have
\begin{equation}\label{eq-af-24}
 \sum_{j=-\infty}^{\infty}\mathbb{E}\overline{U}_{j}^{2}
 =\frac{1}{n}\sum_{j\in\mathbb{Z}}
 \sum_{k,l\in\mathcal{S}_{j}\cap\mathcal{N}_{q}}\operatorname{Cov}(U_{k},U_{l})
 \le\frac{1}{n}\sum_{k=-\infty}^{\infty}\sum_{l=-\infty}^{\infty}|\operatorname{Cov}(U_{k},U_{l})|\le C.
\end{equation}
Since $|\overline{U}_{j}|\le C$, by Rosenthal's inequality (see, e.g., \citep[Theorem~5.3]{pinelis}), for $p\ge2$, we have
\[
 \begin{aligned}
 \sum_{j=-\infty}^{\infty}\mathbb{E}|\overline{U}_{j}|^{p}&\le C_{p}\sum_{j=-\infty}^{\infty}\mathbb{E}\overline{U}_{j}^{2}\le C_{p},
  \end{aligned}
\]
and
\[
 \begin{aligned}
 \|S_{\mathrm{ex}}\|_{p}
 &\le\sum_{a=0}^{4}\biggl\|\sum_{\substack{j\in\mathbb{Z}\\j\equiv a\pmod{5}}}\overline{U}_{j}\biggr\|_{p}\\
 &\le C_{p}\sum_{a=0}^{4}\biggl\{
  \biggl(\sum_{\substack{j\in\mathbb{Z}\\j\equiv a\pmod{5}}}\mathbb{E}\overline{U}_{j}^{2}\biggr)^{1/2}
  +\biggl(\sum_{\substack{j\in\mathbb{Z}\\j\equiv a\pmod{5}}}\mathbb{E}|\overline{U}_{j}|^{p}\biggr)^{1/p}
 \biggr\}\le C_{p}.
 \end{aligned}
\]
\end{proof}

\begin{proof}[Proof of Lemma~\ref{prep:bad-update}]

Fix the constant $C$ in the $L^{3}$ bound for
$\sqrt{n}\,\Delta_{k}\xi_{i,[r]}$ in \eqref{eq:rc-coordinate-shell}. Put
\[
 \lambda_{h}=C\sum_{\substack{r\in\mathcal{R}_{m}\\r>q}}\min(\delta_{[r]},\delta_{h})\boldsymbol{1}_{\{|h|<r\}},
 \qquad d_{>q}=\sum_{h=-\infty}^{\infty}\lambda_{h},\qquad
 \omega_{k}=\sum_{i=1}^{n}\lambda_{i-k}.
\]
By Lemma~\ref{prep:endpoint}, we have
\[
 d_{>q}=C\sum_{\substack{r\in\mathcal{R}_{m}\\r>q}}d_{r}
 \le Cq^{-1/2}\sum_{r\in\mathcal{R}_{m}}\sqrt{r}\,d_{r}
 \le Cq^{-1/2}.
\]
Write $\nu_{k}=\sqrt{n}\,\Delta_{k}(W_{*}-W_{*}^{\le q})$.
Since $W_{*}-W_{*}^{\le q}=\sum_{v=1}^{v_{0}}w_{v}P_{\mathcal{D}_{v}}(W-W^{\le q})$ and $W-W^{\le q}=\sum_{i=1}^{n}\sum_{r\in\mathcal{R}_{m},\,r>q}\xi_{i,[r]}$, by \eqref{eq:rc-coordinate-shell} and Jensen's inequality, we have
\[
 \|\nu_{k}\|_{3}\le\sqrt{n}\sum_{i=1}^{n}\sum_{\substack{r\in\mathcal{R}_{m}\\r>q}}\|\Delta_{k}\xi_{i,[r]}\|_{3}\le \omega_{k}.
\]

Moreover, $0\le \omega_{k}\le d_{>q}$ and
\[
 \sum_{k=-\infty}^{\infty}\omega_{k}=\sum_{i=1}^{n}\sum_{k=-\infty}^{\infty}\lambda_{i-k}=nd_{>q}.
\]
For $a=1$, this is the sum in \eqref{eq-ad-08}. For $a>1$,
$\sum_{k=-\infty}^{\infty}\omega_{k}^{a}\le d_{>q}^{a-1}\sum_{k=-\infty}^{\infty}\omega_{k}=nd_{>q}^{a}$. This proves~\eqref{eq-ad-08}.

Next, note that $\sqrt{n}\Delta_{k}W_{*}=\zeta_{k}+\nu_{k}$ and $\Xi_{k}=\zeta_{k}\chi(\zeta_{k})/\sqrt{n}$. If $\Xi_{k}\ne0$, then $\kappa_{-}<|\zeta_{k}|<2\kappa_{+}$. On $\mathcal{B}_{k}^{c}$, we have $|\nu_{k}|\le\kappa_{-}/2$. Hence, on $\{\Xi_{k}\ne0\}\cap\mathcal{B}_{k}^{c}$, we have $|\nu_{k}|\le|\zeta_{k}|/2$ and
\[
 \tfrac{1}{2}\zeta_{k}^{2}\le \zeta_{k}(\zeta_{k}+\nu_{k})\le\tfrac{3}{2}\zeta_{k}^{2},\qquad
 |\zeta_{k}+\nu_{k}|\le2\kappa_{+}+\kappa_{-}/2.
\]
Multiplying the first inequality by $\chi(\zeta_{k})/n\ge0$, we obtain~\eqref{eq-ad-09}. Moreover, for every $k$, since $|\zeta_{k}|\chi(\zeta_{k})\le2\kappa_{+}$, we have $|\Xi_{k}\Delta_{k}W_{*}|=n^{-1}|\zeta_{k}|\chi(\zeta_{k})|\zeta_{k}+\nu_{k}|\le Cn^{-1}(1+|\nu_{k}|)$.

It remains to prove~\eqref{eq-ad-10}. Let $p'=p/(p-1)$. For $3/2\le p\le3$, we have $3/2\le p'\le3$ and $\gamma=3/p'\in[1,2]$. On $\mathcal{B}_{k}$, we have $1+|\nu_{k}|\le C|\nu_{k}|$ and $|\nu_{k}|^{p'}\le(\kappa_{-}/2)^{p'-3}|\nu_{k}|^{3}$.
Hence
\[
 \|(1+|\nu_{k}|)\boldsymbol{1}_{\mathcal{B}_{k}}\|_{p'}
 \le C(\mathbb{E}|\nu_{k}|^{3})^{1/p'}
 =C\|\nu_{k}\|_{3}^{3/p'}\le C\omega_{k}^{\gamma}.
\]
By H\"{o}lder's inequality and~\eqref{eq-ad-08} with $a=\gamma$, we have
\[
 \frac{1}{n}\sum_{k=-\infty}^{\infty}\mathbb{E}[|V_{k}|(1+|\nu_{k}|)\boldsymbol{1}_{\mathcal{B}_{k}}]
 \le\frac{C}{n}\sup_{k}\|V_{k}\|_{p}\sum_{k=-\infty}^{\infty}\omega_{k}^{\gamma}
 \le C\sup_{k}\|V_{k}\|_{p}\,d_{>q}^{\gamma}.
\]
This proves~\eqref{eq-ad-10}.
\end{proof}

\subsection{Proof of Lemma~\ref{prep:weighted-joint}}

The next lemma gives the bias bound for $Q$ used below to estimate
$|\mathbb{E}Q^{\le q}-1|$, where $Q^{\le q}=\|F^{\le q}\|^{2}$.

\begin{lemma}\label{lem:rc-bias}
For all sufficiently large $n$, we have
\begin{equation}\label{eq-rc-bias}
 |\mathbb{E}Q-1|\le Cn^{-1/2}.
\end{equation}
\end{lemma}
\begin{proof}
Since $\mathbb{E}W^{2}=1$ and $Y_{i}=\widetilde{X}_{i}/v_{n}$, we have
\[
 v_{n}^{2}(\mathbb{E}Q-1)
 =\frac{1}{n}\sum_{i,j=1}^{n}(A_{ij}-1)
                 \mathbb{E}(\widetilde{X}_{i}\widetilde{X}_{j}).
\]
We first replace $\widetilde{X}_{i}\widetilde{X}_{j}$ by $X_{i,m}X_{j,m}$.
Recall that $U_{i,r}=X_{i,[r]}-\widetilde{X}_{i,[r]}$.
Since $|u-\psi_{\tau}(u)|\le |u|^{2}/\tau$, by Lemma~\ref{lem:lin} we have
\[
 \|U_{i,r}\|_{3/2}\le 2\tau_{r}^{-1}\|X_{i,[r]}\|_{3}^{2}
 \le 2n^{-1/2}r\delta_{[r]}^{2},\qquad
 \|\widetilde{X}_{i,[r]}\|_{3}\le 2\delta_{[r]}.
\]
For $r,s\in\mathcal{R}_{m}$, the windows $\mathcal{I}_{i,r}$ and
$\mathcal{I}_{j,s}$ are disjoint if $|i-j|\ge r+s-1$.
Thus $\mathbb{E}(U_{i,r}X_{j,[s]})$ and
$\mathbb{E}(\widetilde{X}_{i,[s]}U_{j,r})$ both vanish for such $i,j$,
by independence and centering. For each $i$, there are at most $2(r+s)$
remaining indices $j$. Since
\[
 X_{i,m}X_{j,m}-\widetilde{X}_{i}\widetilde{X}_{j}
 =\sum_{r,s\in\mathcal{R}_{m}}
   (U_{i,r}X_{j,[s]}+\widetilde{X}_{i,[s]}U_{j,r}),
\]
H\"older's inequality gives
\begin{align}
 &\sup_{1\le i\le n}\sum_{j=1}^{n}
 \bigl|\mathbb{E}(X_{i,m}X_{j,m})-
             \mathbb{E}(\widetilde{X}_{i}\widetilde{X}_{j})\bigr|
 \notag\\
 &\quad\le \frac{C}{\sqrt{n}}\sum_{r,s\in\mathcal{R}_{m}}
 (r+s)r\delta_{[r]}^{2}\delta_{[s]}
 \le \frac{C}{\sqrt{n}}
      \biggl(\sum_{r\in\mathcal{R}_{m}}r\delta_{[r]}\biggr)^{3}
 \le Cn^{-1/2},\label{eq-rc-bias-clip}
\end{align}
where we used $(r+s)r\le 2r^{2}s$ for $r,s\ge1$,
$\sum_{r\in\mathcal{R}_{m}}(r\delta_{[r]})^{2}
\le(\sum_{r\in\mathcal{R}_{m}}r\delta_{[r]})^{2}$, and \eqref{eq-ac-01a}.

Taking $s=m$ in \eqref{eq-rc-bias-cov}, we have
$\sup_{1\le i\le n}\sum_{j=1}^{n}(1+|i-j|)|\mathbb{E}(X_{i,m}X_{j,m})|\le M_{0}^{2}$.

Each row of $K$ has sum at most $b$. Expanding $A=\Pi K\Pi$,
we have $|A_{ij}-K_{ij}|\le 3b/n$, and hence
$|A_{ij}-1|\le 3b/n+\min(1,|i-j|/b)\le 4$.
Separating the error from replacing $\widetilde{X}_{i}$ by $X_{i,m}$
and using \eqref{eq-rc-bias-clip}, we have
\[
\begin{aligned}
 v_{n}^{2}|\mathbb{E}Q-1|
 &\le Cn^{-1/2}+\frac{1}{n}\sum_{i,j=1}^{n}
       \biggl(\frac{3b}{n}+\frac{|i-j|}{b}\biggr)
               |\mathbb{E}(X_{i,m}X_{j,m})|\\
 &\le Cn^{-1/2}+M_{0}^{2}(3b/n+1/b)\le Cn^{-1/2},
\end{aligned}
\]
where we applied \eqref{eq-rc-bias-cov} to the sum over $j$ for each $i$.
By Proposition~\ref{prop-01}, $v_{n}\ge 1/2$ for all sufficiently large
$n$, which proves \eqref{eq-rc-bias}.
\end{proof}

We next bound $\operatorname{Var}(Q^{\le q})$ and the second moment of
$Q^{\le q}-\mathbb{E}Q^{\le q}$ with weight $(W^{\le q})^{2}$.

\begin{lemma}\label{prep:core-quadratic}
For $Q^{\le q}=\|F^{\le q}\|^{2}$, we have
\begin{align}
 \operatorname{Var}(Q^{\le q})&\le C\{n^{-1/2}+q/n+b/n\},\label{eq-af-25}\\
 \mathbb{E}[(W^{\le q})^{2}(Q^{\le q}-\mathbb{E}Q^{\le q})^{2}]
   &\le C\{n^{-1/2}+q/n+(q/n)^{2}+b/n+b^{2}/n^{2}\}.\label{eq-af-26}
\end{align}
In particular, since $q\le\sqrt{n}$ and $b\le\sqrt{n}$, the right-hand sides of~\eqref{eq-af-25} and~\eqref{eq-af-26} are at most $Cn^{-1/2}$.
\end{lemma}
\begin{proof}

Because $Q^{\le q}=\|F^{\le q}\|^{2}$, the two estimates involve moments
of orders four and six of $(W^{\le q},F^{\le q})$. For $1\le i\le n$, let $h_{i}=(1,A^{1/2}\boldsymbol{e}_{i})\in\mathbb{R}\oplus\mathbb{R}^{n}$. By~\eqref{eq-rc-matrix}, we have $\|h_{i}\|^{2}=1+A_{ii}\le3$. For $j\in\mathbb{Z}$, let $\mathcal{S}_{j}=\{jq+1,\ldots,(j+1)q\}$ and
\[
 \Upsilon_{j}=n^{-1/2}\sum_{i\in \mathcal{S}_{j}\cap\{1,\ldots,n\}}h_{i}Y_{i}^{\le q},
 \qquad \Upsilon=\sum_{\substack{j\in\mathbb{Z}\\\mathcal{S}_{j}\cap\{1,\ldots,n\}\ne\varnothing}}\Upsilon_{j}=(W^{\le q},F^{\le q}).
\]
Then $\Upsilon_{j}\ne0$ for at most $n/q+2$ values of $j$. Since $Y_{i}^{\le q}$ is a function of $\{\varepsilon_{k}:|k-i|<q\}$, $\Upsilon_{j}$ is a function of $\{\varepsilon_{k},k\in\mathcal{S}_{j-1}\cup \mathcal{S}_{j}\cup \mathcal{S}_{j+1}\}$. Hence $\{\Upsilon_{j},j\in\mathcal{J}_{1}\}$ and $\{\Upsilon_{j},j\in\mathcal{J}_{2}\}$ are independent if $|j_{1}-j_{2}|\ge3$ for all $j_{1}\in\mathcal{J}_{1}$ and $j_{2}\in\mathcal{J}_{2}$.

The sum defining $\Upsilon_{j}$ has at most $q$ nonzero coefficients $h_{i}$.
Taking $\mathcal{J}=\{r\in\mathcal{R}_{m}:r\le q\}$ in
\eqref{eq:conc-fixed-coefficients}, with coefficients
$h_{i}\boldsymbol{1}_{\{i\in\mathcal{S}_{j}\}}$, we obtain
\begin{equation}\label{eq-af-27}
 \|\Upsilon_{j}\|_{2}+\|\Upsilon_{j}\|_{3}\le C\sqrt{q/n},\qquad
 \|\Upsilon_{j}\|_{p}\le C_{p}\{\sqrt{q/n}+q^{1/p}n^{-3/(2p)}\},\quad p>3.
\end{equation}

We next recall the definition of joint cumulants. For random vectors $T_{1},\ldots,T_{k}$ in a finite-dimensional Hilbert space with $\mathbb{E}\|T_{j}\|^{k}<\infty$, let
\[
 \operatorname{cum}(T_{1},\ldots,T_{k})
 =\sum_{\substack{\mathcal{P}\text{ is a partition}\\\text{of }\{1,\ldots,k\}}}(-1)^{|\mathcal{P}|-1}(|\mathcal{P}|-1)!
       \bigotimes_{\mathcal{S}\in\mathcal{P}}\mathbb{E}\bigotimes_{j\in \mathcal{S}}T_{j},
\]
where the sum is over all partitions $\mathcal{P}$ of $\{1,\ldots,k\}$ into nonempty blocks, $|\mathcal{P}|$ is the number of blocks of $\mathcal{P}$, and the tensor factors are arranged in the original order. Then $\operatorname{cum}(T_{1},\ldots,T_{k})$ is multilinear in $(T_{1},\ldots,T_{k})$.

We shall use the following two properties.
\begin{enumerate}
\item[(i)] If $\{1,\ldots,k\}=\mathcal{K}_{1}\cup\mathcal{K}_{2}$, where $\mathcal{K}_{1}$ and $\mathcal{K}_{2}$ are nonempty and disjoint, and $\{T_{j},j\in\mathcal{K}_{1}\}$ and $\{T_{j},j\in\mathcal{K}_{2}\}$ are independent, then $\operatorname{cum}(T_{1},\ldots,T_{k})=0$.
\item[(ii)] We have
\[
 \mathbb{E}\bigotimes_{j=1}^{k}T_{j}
 =\sum_{\substack{\mathcal{P}\text{ is a partition}\\\text{of }\{1,\ldots,k\}}}\bigotimes_{\mathcal{S}\in\mathcal{P}}\operatorname{cum}(T_{j}:j\in \mathcal{S}).
\]
\end{enumerate}
It suffices to prove (i) and (ii) for real random variables $U_{1},\ldots,U_{k}$, since the general case follows by applying the real case to the coordinates. Let $t_{1},\ldots,t_{k}$ be formal variables with $t_{j}^{2}=0$, and let
\[
 p(t)=\mathbb{E}\prod_{j=1}^{k}(1+t_{j}U_{j}).
\]
Then $p$ is a polynomial in $t_{1},\ldots,t_{k}$ with $p(0)=1$ and $(p-1)^{k+1}=0$, and hence
\[
 \log p=\sum_{r=1}^{k}\frac{(-1)^{r-1}}{r}(p-1)^{r}
\]
is well defined. For $r\ge1$, the coefficient of $t_{1}\cdots t_{k}$ in $(p-1)^{r}$ is
\[
 r!\sum_{\mathcal{P}:|\mathcal{P}|=r}\prod_{\mathcal{S}\in\mathcal{P}}\mathbb{E}\prod_{j\in\mathcal{S}}U_{j}.
\]
Hence the coefficient of $t_{1}\cdots t_{k}$ in $\log p$ is $\operatorname{cum}(U_{1},\ldots,U_{k})$. Similarly, for every nonempty $\mathcal{S}\subseteq\{1,\ldots,k\}$, the coefficient of $\prod_{j\in\mathcal{S}}t_{j}$ in $\log p$ is $\operatorname{cum}(U_{j}:j\in\mathcal{S})$.

Under the assumption of (i), we have $p=p_{1}p_{2}$, where $p_{a}$ is a polynomial in $\{t_{j},j\in\mathcal{K}_{a}\}$, $a=1,2$. Hence $\log p=\log p_{1}+\log p_{2}$, and the coefficient of $t_{1}\cdots t_{k}$ in $\log p$ is zero. This proves (i). Comparing the coefficients of $t_{1}\cdots t_{k}$ on both sides of $p=\exp(\log p)=\sum_{r=0}^{k}(\log p)^{r}/r!$, we obtain
\[
 \mathbb{E}\prod_{j=1}^{k}U_{j}
    =\sum_{\substack{\mathcal{P}\text{ is a partition}\\\text{of }\{1,\ldots,k\}}}\prod_{\mathcal{S}\in\mathcal{P}}\operatorname{cum}(U_{j}:j\in \mathcal{S}).
\]
This proves (ii).

To bound a scalar obtained by applying a multilinear form to a tensor, we
use the projective tensor norm. For a deterministic tensor $T$ of order $k$,
write
\[
 \|T\|_{\pi}=\inf\biggl\{\sum_{l=1}^{s}\prod_{j=1}^{k}\|u_{lj}\|:
       s\in\mathbb{N},\ T=\sum_{l=1}^{s}u_{l1}\otimes\cdots\otimes u_{lk}\biggr\}.
\]

If $\vartheta$ is a $k$-linear form satisfying $|\vartheta(u_{1},\ldots,u_{k})|\le\prod_{j=1}^{k}\|u_{j}\|$, then for any representation $T=\sum_{l=1}^{s}u_{l1}\otimes\cdots\otimes u_{lk}$,
linearity and the triangle inequality give
\[
 |\vartheta(T)|\le\sum_{l=1}^{s}
       |\vartheta(u_{l1},\ldots,u_{lk})|
 \le\sum_{l=1}^{s}\prod_{j=1}^{k}\|u_{lj}\|.
\]
Taking the infimum gives $|\vartheta(T)|\le\|T\|_{\pi}$,
independently of the dimension of the space containing the vectors.
Moreover, by H\"{o}lder's inequality, we have
\[
 \bigl\|\mathbb{E}(T_{1}\otimes\cdots\otimes T_{k})\bigr\|_{\pi}
 \le\mathbb{E}\prod_{j=1}^{k}\|T_{j}\|
 \le\prod_{j=1}^{k}\|T_{j}\|_{k}.
\]
For deterministic tensors $D_{1},D_{2}$, multiplying their elementary tensor
decompositions and taking the infimum gives
$\|D_{1}\otimes D_{2}\|_{\pi}\le\|D_{1}\|_{\pi}\|D_{2}\|_{\pi}$.
Permuting factors preserves the projective norm, since the factors in any
elementary tensor decomposition can be permuted in the same way. Thus,
for every partition $\mathcal{P}$ of $\{1,\ldots,k\}$, we have
\[
 \biggl\|\bigotimes_{\mathcal{S}\in\mathcal{P}}
       \mathbb{E}\bigotimes_{j\in\mathcal{S}}T_{j}\biggr\|_{\pi}
 \le\prod_{\mathcal{S}\in\mathcal{P}}\prod_{j\in\mathcal{S}}\|T_{j}\|_{|\mathcal{S}|}
 \le\prod_{j=1}^{k}\|T_{j}\|_{k}.
\]

Hence, by the definition of $\operatorname{cum}(T_{1},\ldots,T_{k})$, we have
\begin{equation}\label{eq-af-28}
 \|\operatorname{cum}(T_{1},\ldots,T_{k})\|_{\pi}
      \le C_{k}\prod_{j=1}^{k}\|T_{j}\|_{k}.
\end{equation}

Let $\operatorname{cum}_{k}(\Upsilon)=\operatorname{cum}(\Upsilon,\ldots,\Upsilon)$ with $k$ arguments. By multilinearity, we have
\[
 \operatorname{cum}_{k}(\Upsilon)=\sum_{j_{1},\ldots,j_{k}\in\mathbb{Z}}\operatorname{cum}(\Upsilon_{j_{1}},\ldots,\Upsilon_{j_{k}}).
\]
If two consecutive values of the distinct elements of $\{j_{1},\ldots,j_{k}\}$, arranged in increasing order, differ by at least $3$, then $\operatorname{cum}(\Upsilon_{j_{1}},\ldots,\Upsilon_{j_{k}})=0$ by property (i).

Hence, if $\operatorname{cum}(\Upsilon_{j_{1}},\ldots,\Upsilon_{j_{k}})\ne0$, then $\max_{a}j_{a}-\min_{a}j_{a}\le2(k-1)$.
There are at most $n/q+2$ choices for the smallest index.
For a fixed minimum, all $k$ indices belong to an interval of length
$2k-1$. Counting ordered $k$-tuples in that interval, we obtain
\begin{equation}\label{eq-af-29}
 \#\{(j_{1},\ldots,j_{k}):\operatorname{cum}(\Upsilon_{j_{1}},\ldots,\Upsilon_{j_{k}})\ne0\}
 \le(n/q+2)(2k-1)^{k}\le C_{k}\,n/q.
\end{equation}

Let $\gamma_{k}=\|\operatorname{cum}_{k}(\Upsilon)\|_{\pi}$. By~\eqref{eq-af-27}, \eqref{eq-af-28} and~\eqref{eq-af-29}, we have
\begin{equation}\label{eq-af-30}
 \gamma_{2}\le C,\quad \gamma_{3}\le C\sqrt{q/n},\quad
 \gamma_{4}\le C(q/n+n^{-1/2}),\quad
 \gamma_{6}\le C((q/n)^{2}+n^{-1/2}).
\end{equation}
Indeed, $\gamma_{k}\le C_{k}(n/q)\max_{j}\|\Upsilon_{j}\|_{k}^{k}$, and
\[
 \begin{aligned}
 \frac{n}{q}\biggl(\frac{q}{n}\biggr)^{k/2}&=(q/n)^{k/2-1},\qquad k=2,3,\\
 \frac{n}{q}\bigl\{(q/n)^{2}+q n^{-3/2}\bigr\}&=q/n+n^{-1/2},\\
 \frac{n}{q}\bigl\{(q/n)^{3}+q n^{-3/2}\bigr\}&=(q/n)^{2}+n^{-1/2}.
 \end{aligned}
\]

We now prove~\eqref{eq-af-26}. For $y_{j}=(s_{j},v_{j})\in\mathbb{R}\oplus\mathbb{R}^{n}$, $1\le j\le6$, let $\vartheta(y_{1},\ldots,y_{6})=s_{1}s_{2}\langle v_{3},v_{4}\rangle\langle v_{5},v_{6}\rangle$. Then $|\vartheta(y_{1},\ldots,y_{6})|\le\prod_{j=1}^{6}\|y_{j}\|$ and $\vartheta(\Upsilon,\ldots,\Upsilon)=(W^{\le q})^{2}\|F^{\le q}\|^{4}$.

Note that
\[
 \begin{aligned}
 &\mathbb{E}[(W^{\le q})^{2}(\|F^{\le q}\|^{2}-\mathbb{E}\|F^{\le q}\|^{2})^{2}]\\
 &=\mathbb{E}[(W^{\le q})^{2}\|F^{\le q}\|^{4}]
 -2\mathbb{E}[(W^{\le q})^{2}\|F^{\le q}\|^{2}]\mathbb{E}\|F^{\le q}\|^{2}\\
 &\qquad+\mathbb{E}[(W^{\le q})^{2}](\mathbb{E}\|F^{\le q}\|^{2})^{2}.
 \end{aligned}
\]
The factors in this product occur in the order
$W^{\le q},W^{\le q},F_{i}^{\le q},F_{i}^{\le q},F_{j}^{\le q},F_{j}^{\le q}$
after summation over $i,j$, where $F_{i}^{\le q}$ denotes the $i$th
coordinate of $F^{\le q}$. In property (ii), subtracting
$\mathbb{E}[(F_{i}^{\le q})^{2}]$ removes every partition containing
$\{3,4\}$ as a block, and subtracting $\mathbb{E}[(F_{j}^{\le q})^{2}]$
removes the partitions containing $\{5,6\}$ as a block. The product of
the two means adds back the partitions subtracted twice. All partitions
containing a singleton vanish because $\mathbb{E}\Upsilon=0$. Consequently,
\begin{equation}\label{eq-af-31}
 \mathbb{E}[(W^{\le q})^{2}(Q^{\le q}-\mathbb{E}Q^{\le q})^{2}]
 =\sum_{\mathcal{P}\in\mathcal{A}_{6}}\vartheta\biggl(\bigotimes_{\mathcal{S}\in\mathcal{P}}\operatorname{cum}_{|\mathcal{S}|}(\Upsilon)\biggr),
\end{equation}
where $\mathcal{A}_{6}$ is the set of all partitions of $\{1,\ldots,6\}$ without blocks of size one that contain neither $\{3,4\}$ nor $\{5,6\}$ as a block, and the tensor factors are arranged according to the blocks of $\mathcal{P}$.

The block sizes of $\mathcal{P}\in\mathcal{A}_{6}$ are $6$, $4+2$, $3+3$ or $2+2+2$.

There is only one partition with a block of size six. When the sizes are
$4+2$, the choice of the pair determines the partition, with $\{3,4\}$
and $\{5,6\}$ excluded. This gives $\binom{6}{2}-2=13$ choices.
When the sizes are $3+3$, either of its triples determines the partition,
so there are $\tfrac12\binom{6}{3}=10$ choices. For each partition
$\mathcal{P}$, the bound on $\vartheta$ and the product inequality for the
projective norm give
\[
 \biggl|\vartheta\biggl(\bigotimes_{\mathcal{S}\in\mathcal{P}}
              \operatorname{cum}_{|\mathcal{S}|}(\Upsilon)\biggr)\biggr|
 \le\prod_{\mathcal{S}\in\mathcal{P}}\gamma_{|\mathcal{S}|}.
\]
Hence the absolute value of the sum of these $1+13+10$ terms in
\eqref{eq-af-31} is at most
\begin{equation}\label{eq-af-32}
 C(\gamma_{6}+\gamma_{4}\gamma_{2}+\gamma_{3}^{2})
       \le C\{n^{-1/2}+q/n+(q/n)^{2}\}.
\end{equation}

It remains to consider the partitions in $\mathcal{A}_{6}$ with block sizes $2+2+2$.

These pairings involve only covariances, so their contribution agrees with
that of a centered Gaussian vector with the covariance of
$(W^{\le q},F^{\le q})$. We compute the ten terms explicitly. Write
\[
 v=\mathbb{E}[(W^{\le q})^{2}],\qquad
 \Sigma=\mathbb{E}[F^{\le q}(F^{\le q})^{\mathsf{T}}],\qquad
 u=\mathbb{E}(W^{\le q}F^{\le q}).
\]
If $\{1,2\}$ is a pair, the remaining pairs must connect a factor from
$\{3,4\}$ to a factor from $\{5,6\}$. The two possibilities are
\[
 \{\{1,2\},\{3,5\},\{4,6\}\},\qquad
 \{\{1,2\},\{3,6\},\{4,5\}\}.
\]
For each choice, summing $v\Sigma_{ij}^{2}$ over $i,j$ gives
$v\operatorname{tr}(\Sigma^{2})$. If $\{1,2\}$ is not a pair,
indices $1$ and $2$ must be paired with factors from different squares,
since using both factors from one square would leave the other square as a
pair. There are four choices of partner for index $1$ and then two choices
from the other square for index $2$. The last two factors form a pair.
Each of these eight choices contributes $\sum_{i,j=1}^{n}u_{i}\Sigma_{ij}u_{j}
=u^{\mathsf{T}}\Sigma u$. The total contribution of all pairings is therefore
$2v\operatorname{tr}(\Sigma^{2})+8u^{\mathsf{T}}\Sigma u$.

Let $\Gamma^{\le q}$ be the covariance matrix of $(Y_{1}^{\le q},\ldots,Y_{n}^{\le q})$. Then
\[
 \Sigma=n^{-1}A^{1/2}\Gamma^{\le q}A^{1/2},\qquad
 u=n^{-1}A^{1/2}\Gamma^{\le q}\boldsymbol{1}.
\]
Hence the sum of the terms in~\eqref{eq-af-31} with block sizes $2+2+2$ is
\begin{equation}\label{eq-af-33}
 \frac{2v}{n^{2}}\operatorname{tr}(A\Gamma^{\le q}A\Gamma^{\le q})
  +\frac{8}{n^{3}}\boldsymbol{1}^{\mathsf{T}}\Gamma^{\le q}A\Gamma^{\le q}A\Gamma^{\le q}\boldsymbol{1}.
\end{equation}
Taking $\mathcal{J}=\{r\in\mathcal{R}_{m}:r\le q\}$ and the scalar
coefficients $a_{i}$ in the $p=2$ case of \eqref{eq:conc-fixed-coefficients},
and multiplying the squared bound by $n$, we have
\[
 a^{\mathsf{T}}\Gamma^{\le q}a
   =\mathbb{E}\biggl(\sum_{i=1}^{n}a_{i}Y_{i}^{\le q}\biggr)^{2}
   \le C\sum_{i=1}^{n}a_{i}^{2}.
\]
Thus $\|\Gamma^{\le q}\|_{\mathrm{op}}\le C$. Since $A$ is positive
semidefinite, \eqref{eq-rc-matrix} gives
$\|A\|_{\mathrm{F}}^{2}=\operatorname{tr}(A^{2})
\le \|A\|_{\mathrm{op}}\operatorname{tr}(A)\le 2nb$,
where $\|\cdot\|_{\mathrm{F}}$ denotes the Frobenius norm. By cyclicity
of the trace, we have
\begin{equation}\label{eq-af-34}
 \operatorname{tr}(A\Gamma^{\le q}A\Gamma^{\le q})
 =\|(\Gamma^{\le q})^{1/2}A(\Gamma^{\le q})^{1/2}\|_{\mathrm{F}}^{2}
 \le\|\Gamma^{\le q}\|_{\mathrm{op}}^{2}\|A\|_{\mathrm{F}}^{2}\le Cnb,
\end{equation}
and
\[
 |\boldsymbol{1}^{\mathsf{T}}\Gamma^{\le q}A\Gamma^{\le q}A\Gamma^{\le q}\boldsymbol{1}|
 \le n\|\Gamma^{\le q}\|_{\mathrm{op}}^{3}\|A\|_{\mathrm{op}}^{2}\le Cnb^{2}.
\]
By \eqref{eq:conc-core-moments} with $p=2$, $v\le C$. Hence the right-hand side of~\eqref{eq-af-33} is at most $C(b/n+b^{2}/n^{2})$. Together with~\eqref{eq-af-31} and~\eqref{eq-af-32}, this proves~\eqref{eq-af-26}.

Finally, to prove \eqref{eq-af-25}, apply property (ii) to the four
factors $F_{i}^{\le q},F_{i}^{\le q},F_{j}^{\le q},F_{j}^{\le q}$.
Centering removes the pairing $\{\{1,2\},\{3,4\}\}$, and each partition with
a singleton has a centered factor. There remain the block $\{1,2,3,4\}$
and the two pairings $\{\{1,3\},\{2,4\}\}$ and
$\{\{1,4\},\{2,3\}\}$. Each pairing gives $\Sigma_{ij}^{2}$, whereas
the sum of the fourth cumulants over $i,j$ is the value of the form
$\vartheta_{4}(y_{1},\ldots,y_{4})
=\langle v_{1},v_{2}\rangle\langle v_{3},v_{4}\rangle$
at $\operatorname{cum}_{4}(\Upsilon)$. By Cauchy--Schwarz,
$|\vartheta_{4}(y_{1},\ldots,y_{4})|\le\prod_{j=1}^{4}\|y_{j}\|$.
Consequently, by \eqref{eq-af-30} and \eqref{eq-af-34}, we obtain
\[
\begin{aligned}
 \operatorname{Var}(Q^{\le q})
 &= \vartheta_{4}(\operatorname{cum}_{4}(\Upsilon))
      +2\operatorname{tr}(\Sigma^{2})\\
 &\le \gamma_{4}+\frac{2}{n^{2}}\operatorname{tr}(A\Gamma^{\le q}A\Gamma^{\le q})
 \le C\{n^{-1/2}+q/n+b/n\}.
\end{aligned}
\]
\end{proof}

To introduce the weight $S_{\mathrm{ex}}^{2}$, we need the following
inequality for functions of independent random elements.

\begin{lemma}\label{prep:low-degree}
Let $N$ and $d$ be positive integers, and let $\eta_{1},\ldots,\eta_{N}$
be independent random elements. Suppose that $G$ is a finite sum of
square-integrable functions, each depending on at most $d$ of the
$\eta_{j}$. For $1\le j\le N$, let $Z_{j}$ be a centered function of
$\eta_{j}$ with $|Z_{j}|\le\bar{m}$. If
$\sum_{j=1}^{N}\mathbb{E}Z_{j}^{2}\le\bar{v}$, then
\begin{equation}\label{eq-af-35}
 \mathbb{E}\biggl[\biggl(\sum_{j=1}^{N}Z_{j}\biggr)^{2}G^{2}\biggr]
 \le C_{d}(\bar{v}+\bar{m}^{2})\mathbb{E}G^{2}.
\end{equation}
\end{lemma}
\begin{proof}
Let $\mathcal{I}=\{1,\ldots,N\}$ and let $\mathbb{E}_{j}$ denote
conditional expectation given $\sigma(\eta_{l}:l\in\mathcal{I}\setminus\{j\})$.
Since the $\eta_{j}$ are independent, $\mathbb{E}_{j}$ integrates out
the $j$th coordinate and the operators $\mathbb{E}_{j}$ commute.
Expanding $I=\prod_{j=1}^{N}\{\mathbb{E}_{j}+(I-\mathbb{E}_{j})\}$, we have
\[
 G=\sum_{\mathcal{J}\subseteq\mathcal{I}}G_{\mathcal{J}},\qquad
 G_{\mathcal{J}}=
 \biggl(\prod_{j\in\mathcal{J}}(I-\mathbb{E}_{j})
 \prod_{j\in\mathcal{I}\setminus\mathcal{J}}\mathbb{E}_{j}\biggr)G .
\]
The variable $G_{\mathcal{J}}$ depends only on the coordinates in
$\mathcal{J}$ and satisfies $\mathbb{E}_{j}G_{\mathcal{J}}=0$ for
every $j\in\mathcal{J}$. If $|\mathcal{J}|>d$, each summand of $G$
is constant in at least one coordinate $j\in\mathcal{J}$. The factor
$I-\mathbb{E}_{j}$ annihilates that summand, so $G_{\mathcal{J}}=0$.

We will use the following orthogonality property. Suppose $U$ depends
only on coordinates in $\mathcal{J}$ and satisfies $\mathbb{E}_{j}U=0$
for $j\in\mathcal{J}$, and $V$ satisfies the same conditions for a
different set $\mathcal{K}$. Interchanging $U$ and $V$ if necessary,
take $j\in\mathcal{J}\setminus\mathcal{K}$. Since $V$ is measurable
with respect to the coordinates other than $j$, we have
$\mathbb{E}(UV)=\mathbb{E}(V\mathbb{E}_{j}U)=0$. In particular,
$\sum_{\mathcal{J}\subseteq\mathcal{I}}\|G_{\mathcal{J}}\|_{2}^{2}=\|G\|_{2}^{2}$.

In the product $(\sum_{j=1}^{N}Z_{j})G$, we separate the terms with
$j\notin\mathcal{J}$ and split each term with $j\in\mathcal{J}$ at its
conditional expectation. Thus $(\sum_{j=1}^{N}Z_{j})G=H_{1}+H_{2}+H_{3}$,
where
\[
\begin{aligned}
 H_{1}&=\sum_{\mathcal{J}\subseteq\mathcal{I}}
       \sum_{j\in\mathcal{I}\setminus\mathcal{J}}Z_{j}G_{\mathcal{J}},\\
 H_{2}&=\sum_{\mathcal{J}\subseteq\mathcal{I}}
       \sum_{j\in\mathcal{J}}\mathbb{E}_{j}(Z_{j}G_{\mathcal{J}}),\\
 H_{3}&=\sum_{\mathcal{J}\subseteq\mathcal{I}}
       \sum_{j\in\mathcal{J}}(I-\mathbb{E}_{j})(Z_{j}G_{\mathcal{J}}).
\end{aligned}
\]

For $H_{1}$, the product $Z_{j}G_{\mathcal{J}}$ depends only on
$\mathcal{K}=\mathcal{J}\cup\{j\}$ and has conditional mean zero in
each coordinate in $\mathcal{K}$. Indeed, $Z_{j}$ is centered and
$G_{\mathcal{J}}$ does not depend on $\eta_{j}$, while averaging over
$l\in\mathcal{J}$ gives $Z_{j}\mathbb{E}_{l}G_{\mathcal{J}}=0$.
For a given $\mathcal{K}$ there are at most $|\mathcal{K}|\le d+1$
nonzero terms, since choosing $j\in\mathcal{K}$ determines
$\mathcal{J}=\mathcal{K}\setminus\{j\}$. By orthogonality for different
$\mathcal{K}$ and Cauchy--Schwarz for each fixed $\mathcal{K}$, we have
\[
\begin{aligned}
 \|H_{1}\|_{2}^{2}
 &=\sum_{\substack{\mathcal{K}\subseteq\mathcal{I}\\ |\mathcal{K}|\le d+1}}
   \biggl\|\sum_{j\in\mathcal{K}}
             Z_{j}G_{\mathcal{K}\setminus\{j\}}\biggr\|_{2}^{2}\\
 &\le (d+1)\sum_{\mathcal{J}\subseteq\mathcal{I}}
       \sum_{j\in\mathcal{I}\setminus\mathcal{J}}
       \mathbb{E}Z_{j}^{2}\,\|G_{\mathcal{J}}\|_{2}^{2}
 \le (d+1)\bar{v}\|G\|_{2}^{2},
\end{aligned}
\]
where the first inequality uses the independence of $Z_{j}$ and
$G_{\mathcal{J}}$ for $j\notin\mathcal{J}$.

For $H_{2}$, averaging over $j\in\mathcal{J}$ leaves a function
of the coordinates in $\mathcal{K}=\mathcal{J}\setminus\{j\}$. Its
conditional mean in every $l\in\mathcal{K}$ is zero, since
$\mathbb{E}_{l}\mathbb{E}_{j}(Z_{j}G_{\mathcal{J}})
=\mathbb{E}_{j}(Z_{j}\mathbb{E}_{l}G_{\mathcal{J}})=0$.
For fixed $\mathcal{K}$ and $j\notin\mathcal{K}$, conditional
Cauchy--Schwarz gives the pointwise inequality
\[
 |\mathbb{E}_{j}(Z_{j}G_{\mathcal{K}\cup\{j\}})|^{2}
 \le (\mathbb{E}_{j}Z_{j}^{2})\,\mathbb{E}_{j}(G_{\mathcal{K}\cup\{j\}}^{2}).
\]
Since $\mathbb{E}_{j}Z_{j}^{2}=\mathbb{E}Z_{j}^{2}$, taking expectations and square roots gives
\[
 \|\mathbb{E}_{j}(Z_{j}G_{\mathcal{K}\cup\{j\}})\|_{2}
 \le (\mathbb{E}Z_{j}^{2})^{1/2}\|G_{\mathcal{K}\cup\{j\}}\|_{2}.
\]
By orthogonality for different $\mathcal{K}$, the triangle inequality
in $L^{2}$, and Cauchy--Schwarz in the sum over $j$, we have
\[
\begin{aligned}
 \|H_{2}\|_{2}^{2}
 &=\sum_{\mathcal{K}\subseteq\mathcal{I}}
   \biggl\|\sum_{j\in\mathcal{I}\setminus\mathcal{K}}
      \mathbb{E}_{j}(Z_{j}G_{\mathcal{K}\cup\{j\}})\biggr\|_{2}^{2}\\
 &\le \sum_{\mathcal{K}\subseteq\mathcal{I}}
   \biggl(\sum_{j\in\mathcal{I}\setminus\mathcal{K}}
         (\mathbb{E}Z_{j}^{2})^{1/2}\|G_{\mathcal{K}\cup\{j\}}\|_{2}\biggr)^{2}\\
 &\le \bar{v}\sum_{\mathcal{K}\subseteq\mathcal{I}}
        \sum_{j\in\mathcal{I}\setminus\mathcal{K}}
        \|G_{\mathcal{K}\cup\{j\}}\|_{2}^{2}
 =\bar{v}\sum_{\mathcal{J}\subseteq\mathcal{I}}
       |\mathcal{J}|\,\|G_{\mathcal{J}}\|_{2}^{2}
 \le d\bar{v}\|G\|_{2}^{2}.
\end{aligned}
\]
The equality in the last line follows because each $j\in\mathcal{J}$
gives exactly one pair $(\mathcal{K},j)$ with
$\mathcal{K}=\mathcal{J}\setminus\{j\}$.

For $H_{3}$, each $(I-\mathbb{E}_{j})(Z_{j}G_{\mathcal{J}})$ depends
only on the coordinates in $\mathcal{J}$. Its conditional mean in $j$
is zero by construction, and it remains centered in every other
$l\in\mathcal{J}$ since $\mathbb{E}_{l}$ commutes with $\mathbb{E}_{j}$.
As $I-\mathbb{E}_{j}$ is an orthogonal projection in $L^{2}$, we have
$\|(I-\mathbb{E}_{j})(Z_{j}G_{\mathcal{J}})\|_{2}
\le \|Z_{j}G_{\mathcal{J}}\|_{2}\le\bar{m}\|G_{\mathcal{J}}\|_{2}$.
Grouping by $\mathcal{J}$ and using the triangle inequality within
each group, we obtain
\[
 \|H_{3}\|_{2}^{2}
 =\sum_{\mathcal{J}\subseteq\mathcal{I}}
     \biggl\|\sum_{j\in\mathcal{J}}
           (I-\mathbb{E}_{j})(Z_{j}G_{\mathcal{J}})\biggr\|_{2}^{2}
 \le\sum_{\mathcal{J}\subseteq\mathcal{I}}
      |\mathcal{J}|^{2}\bar{m}^{2}\|G_{\mathcal{J}}\|_{2}^{2}
 \le d^{2}\bar{m}^{2}\|G\|_{2}^{2}.
\]
Conversely, the expansion $G=\sum_{\mathcal{J}}G_{\mathcal{J}}$ shows
that the assumption on $G$ is equivalent to $G_{\mathcal{J}}=0$ whenever
$|\mathcal{J}|>d$, since each remaining $G_{\mathcal{J}}$ depends on at most
$d$ coordinates. Substituting the bounds for $H_{1}$, $H_{2}$ and $H_{3}$ into
$\|H_{1}+H_{2}+H_{3}\|_{2}^{2}\le3\sum_{l=1}^{3}\|H_{l}\|_{2}^{2}$
gives \eqref{eq-af-35}.
\end{proof}

Now, we provide the proof of Lemma~\ref{prep:weighted-joint}.
\begin{proof}[Proof of Lemma~\ref{prep:weighted-joint}]
We first bound $\mathbb{E}[S_{\mathrm{ex}}^{2}(Q^{\le q}-\mathbb{E}Q^{\le q})^{2}]$.
Let $U_{k}$ be as in the proof of Lemma~\ref{prep:score}. For $j\in\mathbb{Z}$, let
$\mathcal{S}_{j}=\{jq+1,\ldots,(j+1)q\}$ and
$\overline{U}_{j}=n^{-1/2}\sum_{k\in\mathcal{S}_{j}\cap\mathcal{N}_{q}}U_{k}$.
Grouping the terms of $S_{\mathrm{ex}}$ according to the residue of $j$ modulo five, we have
\[
 S_{\mathrm{ex}}=\sum_{a=0}^{4}S_{a},\qquad
 S_{a}=\sum_{\substack{j\in\mathbb{Z}\\ j\equiv a\pmod{5}}}\overline{U}_{j}.
\]
Fix $a\in\{0,1,2,3,4\}$. For each $j\equiv a\pmod{5}$, let
$\eta_{j}=(\varepsilon_{k}:k\in\bigcup_{l=j-2}^{j+2}\mathcal{S}_{l})$.
The corresponding intervals of $5q$ consecutive indices partition
$\mathbb{Z}$, so the vectors $\eta_{j}$ are independent. By the proof of
Lemma~\ref{prep:score}, $\overline{U}_{j}$ is a centered function of
$\eta_{j}$ with $|\overline{U}_{j}|\le Cq/\sqrt{n}$, and by \eqref{eq-af-24},
$\sum_{j\in\mathbb{Z}}\mathbb{E}\overline{U}_{j}^{2}\le C$.

For $1\le i\le n$, $Y_{i}^{\le q}$ depends only on the coordinates
$\varepsilon_{k}$ with $|k-i|<q$. These $2q-1$ consecutive indices meet
at most two of the intervals defining the $\eta_{j}$. Hence each summand in
\[
 Q^{\le q}-\mathbb{E}Q^{\le q}
 =\frac{1}{n}\sum_{i,l=1}^{n} A_{il}
     \bigl(Y_{i}^{\le q}Y_{l}^{\le q}-\mathbb{E}(Y_{i}^{\le q}Y_{l}^{\le q})\bigr)
\]
depends on at most four of the $\eta_{j}$. Only finitely many of the
$\eta_{j}$ occur in $Q^{\le q}$ or in $S_{a}$. Applying
Lemma~\ref{prep:low-degree} to these vectors with $d=4$ and
$Z_{j}=\overline{U}_{j}$, we obtain
\[
 \mathbb{E}\bigl[S_{a}^{2}(Q^{\le q}-\mathbb{E}Q^{\le q})^{2}\bigr]
 \le C(1+q^{2}/n)\operatorname{Var}(Q^{\le q})\le Cn^{-1/2},
\]
where the last inequality follows from \eqref{eq-af-25} and $q\le\sqrt{n}$.
Since $S_{\mathrm{ex}}^{2}\le5\sum_{a=0}^{4}S_{a}^{2}$ by the
Cauchy--Schwarz inequality, summing over $a$ gives
\begin{equation}\label{eq-af-36}
 \mathbb{E}\bigl[S_{\mathrm{ex}}^{2}(Q^{\le q}-\mathbb{E}Q^{\le q})^{2}\bigr]
 \le Cn^{-1/2}.
\end{equation}

Let $W^{>q}=W-W^{\le q}$ and $F^{>q}=F-F^{\le q}$. By~\eqref{eq-af-23}, we have $\|W^{>q}\|_{3}+\|F^{>q}\|_{3}\le Cq^{-1/2}$. By Lemmas~\ref{lem:denominator-interface} and~\ref{prep:score}, we have $\|W\|_{p}+\|F\|_{p}+\|S_{\mathrm{ex}}\|_{p}\le C_{p}$ for $p\ge2$, and \eqref{eq:conc-core-moments} gives $\|W^{\le q}\|_{p}+\|F^{\le q}\|_{p}\le C_{p}$. Since
\[
 |Q-Q^{\le q}|=|\|F\|^{2}-\|F^{\le q}\|^{2}|
 \le\|F^{>q}\|(\|F\|+\|F^{\le q}\|),
\]
by H\"{o}lder's inequality, we have
\[
 \mathbb{E}(Q-Q^{\le q})^{2}
 \le\|\|F^{>q}\|^{2}\|_{3/2}
         \|(\|F\|+\|F^{\le q}\|)^{2}\|_{3}
 =\|F^{>q}\|_{3}^{2}\,\|\|F\|+\|F^{\le q}\|\|_{6}^{2}
 \le Cq^{-1}.
\]

Similarly,
\[
 \begin{aligned}
 \mathbb{E}[W^{2}(Q-Q^{\le q})^{2}]
 &\le\|F^{>q}\|_{3}^{2}
       \|W^{2}(\|F\|+\|F^{\le q}\|)^{2}\|_{3}\\
 &\le\|F^{>q}\|_{3}^{2}\,\|W^{2}\|_{6}
       \|(\|F\|+\|F^{\le q}\|)^{2}\|_{6}\\
 &=\|F^{>q}\|_{3}^{2}\,\|W\|_{12}^{2}
       \|\|F\|+\|F^{\le q}\|\|_{12}^{2}\le Cq^{-1}.
 \end{aligned}
\]
Taking $U=W^{\le q}$ or $U=S_{\mathrm{ex}}$, the same application
of H\"older's inequality gives
\[
 \mathbb{E}[U^{2}(Q-Q^{\le q})^{2}]
 \le \|F^{>q}\|_{3}^{2}\,\|U\|_{12}^{2}
      (\|F\|_{12}+\|F^{\le q}\|_{12})^{2}\le Cq^{-1}.
\]
Here $\|W^{\le q}\|_{12}\le C$ by \eqref{eq:conc-core-moments}, and
$\|S_{\mathrm{ex}}\|_{12}\le C$ by Lemma~\ref{prep:score}. Hence
\begin{equation}\label{eq-af-37}
 \mathbb{E}[(1+W^{2}+(W^{\le q})^{2}+S_{\mathrm{ex}}^{2})(Q-Q^{\le q})^{2}]\le Cq^{-1}.
\end{equation}
Moreover,
\begin{equation}\label{eq-af-38}
 \mathbb{E}[(W^{>q})^{2}(Q-1)^{2}]
 \le\|W^{>q}\|_{3}^{2}\|Q-1\|_{6}^{2}\le Cq^{-1},
\end{equation}
since $\|Q-1\|_{6}\le\|F\|_{12}^{2}+1\le C$.

By~\eqref{eq-rc-bias}, we have $|\mathbb{E}Q-1|\le Cn^{-1/2}$. Hence, by~\eqref{eq-af-37}, we have
\begin{equation}\label{eq-af-39}
 |\mathbb{E}Q^{\le q}-1|^{2}
 \le2|\mathbb{E}Q-1|^{2}+2|\mathbb{E}(Q^{\le q}-Q)|^{2}
 \le C(n^{-1}+q^{-1}).
\end{equation}

We now write
\[
 Q-1=(Q^{\le q}-\mathbb{E}Q^{\le q})+(Q-Q^{\le q})+(\mathbb{E}Q^{\le q}-1).
\]
Squaring and applying \eqref{eq-af-25}, \eqref{eq-af-37} and \eqref{eq-af-39}
to the three terms, respectively, we obtain
\begin{equation}\label{eq-af-40}
 \begin{aligned}
 \mathbb{E}(Q-1)^{2}
 &\le 3\operatorname{Var}(Q^{\le q})+3\mathbb{E}(Q-Q^{\le q})^{2}
         +3|\mathbb{E}Q^{\le q}-1|^{2}\\
 &\le C(n^{-1/2}+q^{-1}).
 \end{aligned}
\end{equation}
For the weight $S_{\mathrm{ex}}^{2}$, by \eqref{eq-af-36}, \eqref{eq-af-37},
\eqref{eq-af-39} and $\mathbb{E}S_{\mathrm{ex}}^{2}\le C$, we have
\begin{equation}\label{eq-af-41}
 \begin{aligned}
 \mathbb{E}\bigl[S_{\mathrm{ex}}^{2}(Q-1)^{2}\bigr]
 &\le 3\mathbb{E}\bigl[S_{\mathrm{ex}}^{2}(Q^{\le q}-\mathbb{E}Q^{\le q})^{2}\bigr]
      +3\mathbb{E}\bigl[S_{\mathrm{ex}}^{2}(Q-Q^{\le q})^{2}\bigr]\\
 &\quad+3\mathbb{E}S_{\mathrm{ex}}^{2}\,|\mathbb{E}Q^{\le q}-1|^{2}
 \le C(n^{-1/2}+q^{-1}).
 \end{aligned}
\end{equation}
For the weight $(W^{\le q})^{2}$, the corresponding bound on the first
term is \eqref{eq-af-26}. Using \eqref{eq-af-37}, \eqref{eq-af-39} and
$\mathbb{E}(W^{\le q})^{2}\le C$ for the other two terms, we obtain
\[
 \begin{aligned}
 \mathbb{E}\bigl[(W^{\le q})^{2}(Q-1)^{2}\bigr]
 &\le 3\mathbb{E}\bigl[(W^{\le q})^{2}(Q^{\le q}-\mathbb{E}Q^{\le q})^{2}\bigr]
       +3\mathbb{E}\bigl[(W^{\le q})^{2}(Q-Q^{\le q})^{2}\bigr]\\
 &\quad +3\mathbb{E}(W^{\le q})^{2}\,|\mathbb{E}Q^{\le q}-1|^{2}
 \le C(n^{-1/2}+q^{-1}).
 \end{aligned}
\]

It remains to replace $W^{\le q}$ by $W$. Since
$W^{2}\le 2(W^{\le q})^{2}+2(W^{>q})^{2}$, substituting the three
terms for the $W^{\le q}$ contribution and using \eqref{eq-af-38} for
the $W^{>q}$ contribution yields
\begin{equation}\label{eq-af-42}
\begin{aligned}
 \mathbb{E}[W^{2}(Q-1)^{2}]
 &\le 2\mathbb{E}[(W^{>q})^{2}(Q-1)^{2}]
       +6\mathbb{E}[(W^{\le q})^{2}(Q^{\le q}-\mathbb{E}Q^{\le q})^{2}]\\
 &\quad+6\mathbb{E}[(W^{\le q})^{2}(Q-Q^{\le q})^{2}]
       +6\mathbb{E}[(W^{\le q})^{2}]\,|\mathbb{E}Q^{\le q}-1|^{2}\\
 &\le C(n^{-1/2}+q^{-1}),
\end{aligned}
\end{equation}
where the four terms are bounded by \eqref{eq-af-38}, \eqref{eq-af-26},
\eqref{eq-af-37}, and \eqref{eq-af-39} together with
$\mathbb{E}[(W^{\le q})^{2}]\le C$, respectively.
Adding \eqref{eq-af-40}, \eqref{eq-af-41} and \eqref{eq-af-42}, and using
$q\ge\sqrt{n}/2$, we obtain \eqref{eq-ad-11}.
\end{proof}

\clearpage
\section{Proofs of auxiliary lemmas for Proposition~\ref{prop:linearized-normal}}
{\ifdefined\showkeyslabelformat\renewcommand{\showkeyslabelformat}[1]{}\fi
 \label{app:aux-stein}}
Throughout this appendix, we use the notation of Section~\ref{sec:stein-proof} and Appendix~\ref{app:concentration-lemmas}
and take $n$ sufficiently large that $v_{n}\ge1/2$ by Proposition~\ref{prop-01}.
Recall from Lemma~\ref{prep:endpoint} that
$d_{r}=\sum_{|h|<r}\min(\delta_{[r]},\delta_{h})$ for $r\in\mathcal{R}_{m}$.
By~\eqref{eq-ac-01a} and Lemma~\ref{prep:endpoint}, the sums of
$r\delta_{[r]}$ and $\sqrt{r}\,d_{r}$ over $r\in\mathcal{R}_{m}$ are bounded.
For $a\ge0$ and $1\le r\le m$, we have
$r^{a-1}\le\max(1,m^{a-1})$ and $r^{a-1/2}\le\max(1,m^{a-1/2})$.
Multiplying these two inequalities by $r\delta_{[r]}$ and $\sqrt{r}\,d_{r}$,
respectively, and summing over $r\in\mathcal{R}_{m}$, we obtain
\begin{equation}\label{eq-ag-01}
 \sum_{r\in\mathcal{R}_{m}}r^{a}\delta_{[r]}\le C\max(1,m^{a-1}),\qquad
 \sum_{r\in\mathcal{R}_{m}}r^{a}d_{r}\le C\max(1,m^{a-1/2}),
\end{equation}
and, by the Cauchy--Schwarz inequality, we have
\begin{equation}\label{eq-ag-02}
\begin{aligned}
 \sum_{r\in\mathcal{R}_{m}} r^{1/3}\sqrt{\delta_{[r]}}
 &=\sum_{r\in\mathcal{R}_{m}} r^{-1/6}\sqrt{r\,\delta_{[r]}}\\
 &\le\Bigl(\sum_{r\in\mathcal{R}_{m}} r^{-1/3}\Bigr)^{1/2}\Bigl(\sum_{r\in\mathcal{R}_{m}}r\,\delta_{[r]}\Bigr)^{1/2}\le C.
\end{aligned}
\end{equation}
Here $\sum_{r\in\mathcal{R}_{m}}r^{-1/3}\le\sum_{j=0}^{\infty}2^{-j/3}<\infty$.
For a $\mathscr{G}$-measurable random variable $U\in L^{p}$ and a finite set $\mathcal{D}\subset\mathbb{Z}$, let $U^{\mathcal{D}}$ denote $U$ with $\{\varepsilon_{k},k\in\mathcal{D}\}$ replaced by $\{\varepsilon_{k}',k\in\mathcal{D}\}$. By independence of the copies, $P_{\mathcal{D}}U=\mathbb{E}(U^{\mathcal{D}}\mid\mathscr{G})$.
Replace the coordinates in $\mathcal{D}$ one at a time. The change at coordinate $k$
has the same distribution as $\Delta_{k}U$, since the coordinates already
replaced have their original joint law and are independent of
$(\varepsilon_{k},\varepsilon_{k}')$. By conditional Jensen's inequality
and the triangle inequality, we have
\begin{equation}\label{eq-ag-03}
 \|(1-P_{\mathcal{D}})U\|_{p}\le\|U-U^{\mathcal{D}}\|_{p}\le\sum_{k\in\mathcal{D}}\|\Delta_{k}U\|_{p},\qquad p\ge1.
\end{equation}

In the proofs of Lemmas~\ref{lem:stein-moments} and~\ref{lem:weak-interval}--\ref{lem:far-interval}, for a pair $\alpha\preceq\beta$ we write $\alpha=(i,s)$ and $\beta=(i',r)$. Then $s\le r$, $|\mathcal{I}_{\alpha}|=2s-1$ and $|\mathcal{I}_{\beta}|=2r-1$. By~\eqref{eq:conc-shell} and Jensen's inequality, we have
\begin{equation}\label{eq-ag-04}
 \|\xi_{\alpha}\|_{3}+\|\eta_{\beta\alpha}\|_{3}\le C\delta_{[s]}n^{-1/2},\qquad
 \|\xi_{\beta}\|_{3}+\|P_{\mathcal{I}_{\alpha}}\xi_{\beta}\|_{3}\le C\delta_{[r]}n^{-1/2},
\end{equation}
and, by~\eqref{eq-ag-03} and \eqref{eq:rc-coordinate-shell}, we have
\begin{equation}\label{eq-ag-05}
 \|\eta_{\alpha\beta}\|_{3}\le Cn^{-1/2}\sum_{k\in\mathcal{I}_{\alpha}}\min(\delta_{[r]},\delta_{i'-k})\boldsymbol{1}_{\{|i'-k|<r\}}.
\end{equation}
Hence, for every $\alpha=(i,s)\in\mathcal{A}$ and every $r\in\mathcal{R}_{m}$ with $r\ge s$, we have
\begin{equation}\label{eq-ag-06}
 \sum_{\substack{\beta=(i',r)\in\mathcal{A}\\\beta\sim\alpha}}\|\eta_{\alpha\beta}\|_{3}
 \le Cn^{-1/2}\sum_{k\in\mathcal{I}_{\alpha}}\sum_{|l|<r}\min(\delta_{[r]},\delta_{l})
 \le Cn^{-1/2}s\,d_{r},
\end{equation}
where we used $|\mathcal{I}_{\alpha}|=2s-1\le2s$. Since $\beta\sim\alpha$ if and only if $|i-i'|\le r+s-2$, the number of $\beta=(i',r)\in\mathcal{A}$ with $\beta\sim\alpha$ is at most $2r+2s-3\le4r$.

\subsection{Proofs of Lemmas~\ref{lem:stein-path} and \ref{lem:stein-moments}}

\begin{proof}[Proof of Lemma~\ref{lem:stein-path}]
By~\citet*[Lemma~2.3]{chenGoldsteinShao2011}, $|h_{x}(y)|\le1$ and
$|f_{x}(y)|+|f_{x}'(y)|\le C$. The function $g_{x}$ in
\citet*[Lemmas~A.3 and~A.4]{leungShaoZhang2024} is $h_{x}'$ in our notation.
Those lemmas give $|h_{x}'(y)|\le C(1+x)$ for all $x\ge0$ and $y\in\mathbb{R}$.
If $x\le2(1+|w|)$, multiplying these bounds by $x^{j}$ gives~\eqref{eq-ae-06}.

If $x>2(1+|w|)$, then $q\ge0$ gives $y\le w+x/2<x-1$.
By~\citet*[Lemma~A.4, Eqs.~(A.4)--(A.5)]{leungShaoZhang2024},
$|f_{x}(y)|+|f_{x}'(y)|\le Ce^{-x}$. By~\eqref{eq-ae-01},
$h_{x}(y)=f_{x}'(y)-(1-\Phi(x))$, so $|h_{x}(y)|\le Ce^{-x}$ as well.
For $y\le0$, Eq.~(A.6) of the same lemma gives $|h_{x}'(y)|\le C(1-\Phi(x))$.
For $0<y<x-1$, the identity $h_{x}'(y)=f_{x}(y)+yf_{x}'(y)$ gives
$|h_{x}'(y)|\le C(1+x)e^{-x}$. Since $x^{j}(1+x)e^{-x}\le C_{j}$,
\eqref{eq-ae-06} follows in this case as well. This proves (i).

For (ii), every $y$ in the stated interval can be written as
$y=w_{t}-x(q_{t}-1)/2$, where $w_{t}=(1-t)w_{0}+tw_{1}$ and
$q_{t}=(1-t)q_{0}+tq_{1}$ for some $t\in[0,1]$.
Since $q_{t}\ge0$ and $|w_{t}|\le\max\{|w_{0}|,|w_{1}|\}$,
applying (i) with $(w,q)=(w_{t},q_{t})$ gives (ii).
\end{proof}

\begin{proof}[Proof of Lemma~\ref{lem:stein-moments}]
Let $n$ be sufficiently large. Let $\xi=(\xi_{1},\ldots,\xi_{n})^{\mathsf{T}}$ and $F=A^{1/2}\xi$ be the random vectors defined in Section~\ref{sec:concentration-proof}. For a finite set $\mathcal{D}\subset\mathbb{Z}$, let $C_{\mathcal{D}}=\langle F_{\mathcal{D}},F-F_{\mathcal{D}}\rangle$. Since $Q=\|F\|^{2}$ and $Q_{\mathcal{D}}=\|F_{\mathcal{D}}\|^{2}$, we have
\begin{equation}\label{eq-ag-08}
 Q-Q_{\mathcal{D}}=2C_{\mathcal{D}}+\|F-F_{\mathcal{D}}\|^{2}.
\end{equation}
Let $\mathcal{D}=\mathcal{I}_{\alpha}$ with $\alpha\in\mathcal{A}$, and let $\ell=|\mathcal{D}|$. By Lemma~\ref{prep:deletion}, applied with $h_{k,u}$ equal to the $k$th column of $A^{1/2}$, so that $\|h_{k,u}\|^{2}=A_{kk}\le2$ by~\eqref{eq-rc-matrix}, we have $\|F-F_{\mathcal{D}}\|_{3}\le C\sqrt{\ell/n}$. Hence, by Lemma~\ref{lem:denominator-interface}, we have
\begin{equation}\label{eq-ag-09}
 \|F-F_{\mathcal{D}}\|_{3}^{2}\le C\ell/n,\qquad
 \|F-F_{\mathcal{D}}\|_{6}^{2}\le C\{\ell/n+\ell^{1/3}n^{-1/2}\}.
\end{equation}

We first prove (i) and (ii). Let $\alpha\sim\beta$, and let $\mathcal{D}\subset\mathbb{Z}$ be a finite set. By~\eqref{eq-af-04} with $\mathcal{S}=\{\gamma\in\mathcal{A}:\mathcal{I}_{\gamma}\cap\mathcal{I}_{\alpha}=\varnothing\}$ and with $\mathcal{S}=\{\gamma\in\mathcal{A}:\mathcal{I}_{\gamma}\cap(\mathcal{I}_{\alpha}\cup\mathcal{I}_{\beta})=\varnothing\}$, by the bound for $\|L_{j}\|_{4}$ in~\eqref{eq-af-05} with $\mathcal{S}=\mathcal{A}$ and with $\xi_{i,[r]}$ replaced by $P_{\mathcal{D}}\xi_{i,[r]}$, and since $b\le\sqrt{n}$, we have
\begin{equation}\label{eq-ag-10}
 \|L_{\alpha}\|_{3}+\|L_{\alpha\beta}\|_{3}\le C\sqrt{b/n}\le Cn^{-1/4},\qquad
 \sup_{1\le j\le n}\|(AP_{\mathcal{D}}\xi)_{j}\|_{4}\le Cn^{-1/4}.
\end{equation}
This proves~\eqref{eq-ae-07}. For~\eqref{eq-ae-08}, let $\alpha=(i,r)$, $\mathcal{D}=\mathcal{I}_{\alpha}$ and $\ell=|\mathcal{D}|=2r-1$. By H\"{o}lder's inequality and~\eqref{eq-ag-09}, we have
\[
 \|F-F_{\mathcal{D}}\|_{24/7}^{2}
 \le\|F-F_{\mathcal{D}}\|_{3}^{3/2}\|F-F_{\mathcal{D}}\|_{6}^{1/2}
 \le C\{\ell/n+\ell^{5/6}n^{-7/8}\}.
\]
Moreover, $P_{\mathcal{D}}C_{\mathcal{D}}=0$, and for $k\in\mathcal{D}$ we have $\Delta_{k}C_{\mathcal{D}}=\langle F_{\mathcal{D}},\Delta_{k}F\rangle=\sum_{j=1}^{n}(\Delta_{k}\xi_{j})(AP_{\mathcal{D}}\xi)_{j}$. Hence, by H\"{o}lder's inequality, \eqref{eq-af-12}, \eqref{eq-ag-10} and Lemma~\ref{prep:endpoint}, we obtain
\[
 \|\Delta_{k}C_{\mathcal{D}}\|_{12/7}
 \le\sum_{j=1}^{n}\|\Delta_{k}\xi_{j}\|_{3}\|(AP_{\mathcal{D}}\xi)_{j}\|_{4}
 \le Cn^{-3/4}\sum_{j=1}^{n}\theta_{j-k}\le Cn^{-3/4}.
\]
By~\eqref{eq-af-10} and~\eqref{eq-af-11}, $C_{\mathcal{D}}$ is a sum of $\ell$ martingale differences for the filtration $\{\mathscr{F}_{l}^{\mathcal{D}}\}_{l=0}^{\ell}$ defined in the proof of Lemma~\ref{prep:cross}. Their $L^{12/7}$ norms are at most $\max_{k\in\mathcal{D}}\|\Delta_{k}C_{\mathcal{D}}\|_{12/7}$. Hence, by the von Bahr--Esseen inequality~\cite{vonbahresseen1965}
for these martingale differences, we have
\[
 \|C_{\mathcal{D}}\|_{12/7}
 \le C\biggl(\sum_{k\in\mathcal{D}}\|\Delta_{k}C_{\mathcal{D}}\|_{12/7}^{12/7}\biggr)^{7/12}
 \le C\ell^{7/12}n^{-3/4}.
\]
Since $\ell\le2r$ and $\|\|F-F_{\mathcal{D}}\|^{2}\|_{12/7}=\|F-F_{\mathcal{D}}\|_{24/7}^{2}$, \eqref{eq-ae-08} follows from~\eqref{eq-ag-08}.

To prove (iii), let $\alpha\sim\beta$. Since $P_{\mathcal{I}_{\alpha}}P_{\mathcal{I}_{\beta}}=P_{\mathcal{I}_{\alpha}\cup\mathcal{I}_{\beta}}$, replacing $\xi$ by $P_{\mathcal{I}_{\beta}}\xi$ changes $W-W_{\mathcal{I}_{\alpha}}$ and $Q-Q_{\mathcal{I}_{\alpha}}$ into $W_{\mathcal{I}_{\beta}}-W_{\mathcal{I}_{\alpha}\cup\mathcal{I}_{\beta}}$ and $Q_{\mathcal{I}_{\beta}}-Q_{\mathcal{I}_{\alpha}\cup\mathcal{I}_{\beta}}$. Since $|\mathcal{I}_{\alpha}|\le2m$, \eqref{eq-ae-09} follows from Lemma~\ref{prep:cross} with $\mathcal{D}=\mathcal{I}_{\alpha}$ and with $\xi$ replaced by $P_{\mathcal{I}_{\beta}}\xi$.

To prove (iv), let $\alpha\preceq\beta$, $\alpha=(i,s)$ and $\beta=(i',r)$. Note that $\xi_{\alpha}$ and $\eta_{\beta\alpha}$ are functions of $\{\varepsilon_{k},k\in\mathcal{I}_{\alpha}\}$, and hence independent of $P_{\mathcal{I}_{\alpha}}\xi_{\beta}$. By H\"{o}lder's inequality and~\eqref{eq-ag-04}, we have
\begin{equation}\label{eq-ag-11}
 \begin{aligned}
 \|\xi_{\alpha}\eta_{\alpha\beta}\|_{3/2}+\|\eta_{\beta\alpha}\eta_{\alpha\beta}\|_{3/2}&\le C\delta_{[s]}n^{-1/2}\|\eta_{\alpha\beta}\|_{3},\\
 \|\xi_{\alpha}P_{\mathcal{I}_{\alpha}}\xi_{\beta}\|_{3}+\|\eta_{\beta\alpha}P_{\mathcal{I}_{\alpha}}\xi_{\beta}\|_{3}&\le C\delta_{[s]}\delta_{[r]}n^{-1}.
 \end{aligned}
\end{equation}
For fixed $s,r\in\mathcal{R}_{m}$ with $s\le r$, the number of $\alpha=(i,s)\in\mathcal{A}$ is $n$. Hence, by~\eqref{eq-ag-06} and~\eqref{eq-ag-01}, we obtain
\begin{equation}\label{eq-ag-12}
\begin{aligned}
 &\sum_{\alpha\preceq\beta}\bigl\{\sqrt{r}\,\delta_{[s]}n^{-1/2}\|\eta_{\alpha\beta}\|_{3}+\sqrt{s}\,\delta_{[s]}\delta_{[r]}n^{-1}\bigr\}\\
 &\qquad\le C\sum_{\substack{s,r\in\mathcal{R}_{m}\\s\le r}}\{s\,\delta_{[s]}\sqrt{r}\,d_{r}+\sqrt{s}\,\delta_{[s]}\,r\,\delta_{[r]}\}\le C.
\end{aligned}
\end{equation}
For the last inequality, summing first over $s\le r$ gives an upper
bound of
\[
 C\biggl(\sum_{s\in\mathcal{R}_{m}}s\delta_{[s]}\biggr)
  \biggl(\sum_{r\in\mathcal{R}_{m}}\sqrt{r}\,d_{r}\biggr)
 +C\biggl(\sum_{s\in\mathcal{R}_{m}}\sqrt{s}\,\delta_{[s]}\biggr)
  \biggl(\sum_{r\in\mathcal{R}_{m}}r\delta_{[r]}\biggr)\le C
\]
by~\eqref{eq-ag-01}. Since $|\mathcal{I}_{\alpha}|\le2s$ and $|\mathcal{I}_{\beta}|\le2r$, \eqref{eq-ae-10} follows from~\eqref{eq-ag-11} and~\eqref{eq-ag-12}.

To prove (v), for $\alpha\sim\beta$, let
\[
 \widetilde{L}_{\alpha\beta}=\sum_{\substack{\gamma\in\mathcal{A}\\\mathcal{I}_{\gamma}\cap(\mathcal{I}_{\alpha}\cup\mathcal{I}_{\beta})\ne\varnothing}}
 A_{\beta\gamma}P_{\mathcal{I}_{\alpha}}\xi_{\gamma}.
\]
Since $P_{\mathcal{I}_{\alpha}}\xi_{\gamma}=\xi_{\gamma}$ if $\mathcal{I}_{\gamma}\cap\mathcal{I}_{\alpha}=\varnothing$, we have $\sum_{\gamma\in\mathcal{A}}A_{\beta\gamma}P_{\mathcal{I}_{\alpha}}\xi_{\gamma}=L_{\beta\alpha}+\widetilde{L}_{\alpha\beta}$. Moreover, since $F=A^{1/2}\xi$, we have
\[
 C_{\mathcal{I}_{\alpha}}=\sum_{\beta,\gamma\in\mathcal{A}}A_{\beta\gamma}(\xi_{\beta}-P_{\mathcal{I}_{\alpha}}\xi_{\beta})P_{\mathcal{I}_{\alpha}}\xi_{\gamma}
 =\sum_{\beta:\,\beta\sim\alpha}\eta_{\alpha\beta}(L_{\beta\alpha}+\widetilde{L}_{\alpha\beta}).
\]
Hence, by~\eqref{eq-ag-08} with $\mathcal{D}=\mathcal{I}_{\alpha}$, we have
\begin{equation}\label{eq-ag-13}
 Q-Q_{\mathcal{I}_{\alpha}}-2\sum_{\beta:\,\beta\sim\alpha}\eta_{\alpha\beta}L_{\beta\alpha}
 =2\sum_{\beta:\,\beta\sim\alpha}\eta_{\alpha\beta}\widetilde{L}_{\alpha\beta}+\|F-F_{\mathcal{I}_{\alpha}}\|^{2}.
\end{equation}
Let $L^{\sharp}_{\alpha\beta}$ be either $L_{\alpha}-L_{\alpha\beta}$ or $\widetilde{L}_{\alpha\beta}$. We shall prove that
\begin{equation}\label{eq-ag-14}
 \sum_{\alpha\sim\beta}\mathbb{E}\bigl[|\xi_{\alpha}\eta_{\alpha\beta}L^{\sharp}_{\alpha\beta}|
 (1+|W|+|W_{\mathcal{I}_{\alpha}}|)\bigr]\le Cn^{-1/2}.
\end{equation}
Let $\beta=(k,v)$. We first show that
\begin{equation}\label{eq-ag-15}
 \|L^{\sharp}_{\alpha\beta}\|_{3}\le C\sqrt{v/n}.
\end{equation}
By~\eqref{eq-ae-05}, $L_{\alpha}-L_{\alpha\beta}$ is the sum of $A_{\alpha\gamma}\xi_{\gamma}$ over $\gamma\in\mathcal{A}$ with $\mathcal{I}_{\gamma}\cap\mathcal{I}_{\alpha}=\varnothing$ and $\mathcal{I}_{\gamma}\cap\mathcal{I}_{\beta}\ne\varnothing$. For each $u\in\mathcal{R}_{m}$, the number of $\gamma=(l,u)\in\mathcal{A}$ with $\mathcal{I}_{\gamma}\cap\mathcal{I}_{\beta}\ne\varnothing$ is at most $2(v+u)$. Moreover, $P_{\mathcal{I}_{\alpha}}\xi_{\gamma}=0$ if $\mathcal{I}_{\gamma}\subset\mathcal{I}_{\alpha}$, and the number of $\gamma=(l,u)\in\mathcal{A}$ with $\mathcal{I}_{\gamma}\cap\mathcal{I}_{\alpha}\ne\varnothing$ and $\mathcal{I}_{\gamma}\not\subset\mathcal{I}_{\alpha}$ is at most $4u$. Hence, in both sums defining $L^{\sharp}_{\alpha\beta}$, the number of nonzero terms with $\gamma=(l,u)$ is at most $C(v+u)$. By Lemma~\ref{prep:hilbert} with $p=3$, \eqref{eq:conc-bartlett-matrix} and~\eqref{eq-ag-01}, we have
\[
 \|L^{\sharp}_{\alpha\beta}\|_{3}
 \le Cn^{-1/2}\sum_{u\in\mathcal{R}_{m}}\delta_{[u]}\sqrt{u(v+u)}
 \le Cn^{-1/2}\sum_{u\in\mathcal{R}_{m}}\delta_{[u]}(\sqrt{uv}+u)
 \le C\sqrt{v/n}.
\]
This proves~\eqref{eq-ag-15}. Next, $L^{\sharp}_{\alpha\beta}$ is a function of $\{\varepsilon_{k},k\notin\mathcal{I}_{\alpha}\}$, and hence $\xi_{\alpha}$ is independent of $(L^{\sharp}_{\alpha\beta},W_{\mathcal{I}_{\alpha}})$. In particular,
$\|\xi_{\alpha}L^{\sharp}_{\alpha\beta}\|_{3}
 =\|\xi_{\alpha}\|_{3}\|L^{\sharp}_{\alpha\beta}\|_{3}$.
Since $|W|\le|W_{\mathcal{I}_{\alpha}}|+|W-W_{\mathcal{I}_{\alpha}}|$, by H\"{o}lder's inequality and Lemma~\ref{lem:denominator-interface}, we have
\begin{equation}\label{eq-ag-16}
 \begin{aligned}
 &\mathbb{E}[|\xi_{\alpha}\eta_{\alpha\beta}L^{\sharp}_{\alpha\beta}|
       (1+|W|+|W_{\mathcal{I}_{\alpha}}|)]\\
 &\quad\le2\|\eta_{\alpha\beta}\|_{3}\|\xi_{\alpha}\|_{3}\|L^{\sharp}_{\alpha\beta}\|_{3}\|1+|W_{\mathcal{I}_{\alpha}}|\|_{3}
  +\|\xi_{\alpha}\|_{3}\|L^{\sharp}_{\alpha\beta}\|_{3}\|\eta_{\alpha\beta}\|_{3}\|W-W_{\mathcal{I}_{\alpha}}\|_{3}\\
 &\quad\le C\|\xi_{\alpha}\|_{3}\|\eta_{\alpha\beta}\|_{3}\|L^{\sharp}_{\alpha\beta}\|_{3}.
 \end{aligned}
\end{equation}
Let $\alpha\preceq\beta$, $\alpha=(i,s)$ and $\beta=(i',r)$. By~\eqref{eq-ag-16}, \eqref{eq-ag-15} and~\eqref{eq-ag-04}, we have
\[
 \begin{aligned}
 \mathbb{E}[|\xi_{\alpha}\eta_{\alpha\beta}L^{\sharp}_{\alpha\beta}|(1+|W|+|W_{\mathcal{I}_{\alpha}}|)]
 &\le C\delta_{[s]}n^{-1/2}\|\eta_{\alpha\beta}\|_{3}\sqrt{r/n},\\
 \mathbb{E}[|\xi_{\beta}\eta_{\beta\alpha}L^{\sharp}_{\beta\alpha}|(1+|W|+|W_{\mathcal{I}_{\beta}}|)]
 &\le C\delta_{[r]}n^{-1/2}\,\delta_{[s]}n^{-1/2}\sqrt{s/n}.
 \end{aligned}
\]
Every ordered pair $(\alpha',\beta')\in\mathcal{A}^{2}$ with $\alpha'\sim\beta'$ is of the form $(\alpha,\beta)$ or $(\beta,\alpha)$ with $\alpha\preceq\beta$. Hence, by~\eqref{eq-ag-12}, the left-hand side of~\eqref{eq-ag-14} is at most
\[
 Cn^{-1/2}\sum_{\alpha\preceq\beta}\bigl\{\sqrt{r}\,\delta_{[s]}n^{-1/2}\|\eta_{\alpha\beta}\|_{3}+\sqrt{s}\,\delta_{[s]}\delta_{[r]}n^{-1}\bigr\}\le Cn^{-1/2}.
\]
This proves~\eqref{eq-ag-14}. Finally, $\xi_{\alpha}$ is independent of $W_{\mathcal{I}_{\alpha}}$. Hence, for $\alpha=(i,r)$, by H\"{o}lder's inequality, \eqref{eq:conc-shell}, Lemma~\ref{lem:denominator-interface} and~\eqref{eq-ag-09}, we obtain
\[
 \mathbb{E}\bigl[|\xi_{\alpha}|\|F-F_{\mathcal{I}_{\alpha}}\|^{2}(1+|W_{\mathcal{I}_{\alpha}}|)\bigr]
 \le\|\xi_{\alpha}\|_{3}\|1+|W_{\mathcal{I}_{\alpha}}|\|_{3}\|F-F_{\mathcal{I}_{\alpha}}\|_{3}^{2}
 \le C\delta_{[r]}n^{-1/2}\,r/n.
\]
By~\eqref{eq-ag-13}, by~\eqref{eq-ag-14} with $L^{\sharp}_{\alpha\beta}=\widetilde{L}_{\alpha\beta}$, and by~\eqref{eq-ag-01}, we have
\[
 \begin{aligned}
 &\sum_{\alpha}\mathbb{E}\biggl[|\xi_{\alpha}|\,\biggl|Q-Q_{\mathcal{I}_{\alpha}}-2\sum_{\beta:\,\beta\sim\alpha}\eta_{\alpha\beta}L_{\beta\alpha}\biggr|(1+|W_{\mathcal{I}_{\alpha}}|)\biggr]\\
 &\qquad\le Cn^{-1/2}+Cn^{-1/2}\sum_{r\in\mathcal{R}_{m}}r\,\delta_{[r]}\le Cn^{-1/2}.
 \end{aligned}
\]
Together with~\eqref{eq-ag-14} for $L^{\sharp}_{\alpha\beta}=L_{\alpha}-L_{\alpha\beta}$, this proves~\eqref{eq-ae-11}.
\end{proof}
\subsection{Proof of Lemma~\ref{sep:main}}
The following lemma gives an $L^{2}$ bound for a sum of products
$V_{ij}Y_{j,[u]}$ when the two factors depend on disjoint sets of
coordinates. We use the bound in the proof of Lemma~\ref{sep:main}.

\begin{lemma}\label{sep:match}
Let $r,u\in\mathcal{R}_{m}$.
Let $V_{ij}$, $i,j\in\mathbb{Z}$, be random variables such that $\mathbb{E}V_{ij}=0$, $V_{ij}$ is a function of $\{\varepsilon_{k},k\in\mathcal{I}_{i,r}\}$, and $V_{ij}=0$ if $\mathcal{I}_{i,r}\cap \mathcal{I}_{j,u}\ne\varnothing$. Let $Y_{j,[u]}$, $j\in\mathbb{Z}$, be random variables such that $\mathbb{E}Y_{j,[u]}=0$, $Y_{j,[u]}$ is a function of $\{\varepsilon_{k},k\in\mathcal{I}_{j,u}\}$, and $\|Y_{j,[u]}\|_{2}\le C\delta_{[u]}$. Let
\[
 \sigma_{V}^{2}=\sum_{i=-\infty}^{\infty}\sum_{j=-\infty}^{\infty}\|V_{ij}\|_{2}^{2},\qquad
 \sigma_{V,d}^{2}=\sum_{i=-\infty}^{\infty}\sum_{j=-\infty}^{\infty}\|(1-P_{\mathcal{I}_{i+d,u}})V_{ij}\|_{2}^{2}.
\]
Suppose $\sigma_{V}<\infty$. Then
\begin{equation*}
 \biggl\|n^{-3/2}\sum_{i=-\infty}^{\infty}\sum_{j=-\infty}^{\infty}V_{ij}Y_{j,[u]}\biggr\|_{2}
 \le Cn^{-3/2}\delta_{[u]}
       \biggl\{\sqrt{u(r+u)}\sigma_{V}+\sum_{d=-\infty}^{\infty}\sigma_{V,d}\biggr\}.
\end{equation*}
The double sum converges in $L^{2}$ along the rectangles $([-N,N]\cap\mathbb{Z})^{2}$ as $N\to\infty$.
The same inequality holds if $\mathcal{I}_{i,r}$ is replaced by $\mathcal{J}_{i}=i+\mathcal{J}_{0}$, where $\mathcal{J}_{0}\subset[-3r+1,3r-1]$ is an interval of integers. In this case $V_{ij}$ is a function of $\{\varepsilon_{k},k\in\mathcal{J}_{i}\}$ and $V_{ij}=0$ if $\mathcal{J}_{i}\cap \mathcal{I}_{j,u}\ne\varnothing$.
\end{lemma}

\begin{proof}
We first take $V_{ij}=0$ outside a finite set of pairs $(i,j)$. Expanding
the square, we have
\[
 \mathbb{E}\biggl(\sum_{i=-\infty}^{\infty}\sum_{j=-\infty}^{\infty}V_{ij}Y_{j,[u]}\biggr)^{2}
 =\sum_{i=-\infty}^{\infty}\sum_{j=-\infty}^{\infty}\sum_{i'=-\infty}^{\infty}\sum_{j'=-\infty}^{\infty}\mathbb{E}(V_{ij}Y_{j,[u]}V_{i'j'}Y_{j',[u]}).
\]
Let $\mathcal{I}=\mathcal{I}_{i,r}$, $\mathcal{I}'=\mathcal{I}_{i',r}$, $\mathcal{H}=\mathcal{I}_{j,u}$ and $\mathcal{H}'=\mathcal{I}_{j',u}$. We may assume that $\mathcal{I}\cap \mathcal{H}=\mathcal{I}'\cap \mathcal{H}'=\varnothing$, since otherwise $V_{ij}V_{i'j'}=0$.

We first consider the terms with $\mathcal{H}\cap\mathcal{H}'\ne\varnothing$, that is, $|j-j'|\le2u-2$.
If $\mathcal{I}\cap \mathcal{I}'\ne\varnothing$, then $|i-i'|\le2r-2$.
If $\mathcal{I}\cap \mathcal{I}'=\varnothing$ and $\mathcal{I}\cap\mathcal{H}'=\varnothing$, then $V_{ij}$ is independent of $(Y_{j,[u]},V_{i'j'},Y_{j',[u]})$, and hence $\mathbb{E}(V_{ij}Y_{j,[u]}V_{i'j'}Y_{j',[u]})=0$. Similarly, the expectation vanishes if $\mathcal{I}\cap \mathcal{I}'=\varnothing$ and $\mathcal{I}'\cap\mathcal{H}=\varnothing$.
If $\mathcal{I}\cap\mathcal{H}'\ne\varnothing$ and $\mathcal{I}'\cap\mathcal{H}\ne\varnothing$, then
\[
 |i-i'|\le |i-j'|+|j'-j|+|j-i'|
 \le (r+u-2)+(2u-2)+(r+u-2)\le4(r+u).
\]
Hence $\mathbb{E}(V_{ij}Y_{j,[u]}V_{i'j'}Y_{j',[u]})=0$ if $|i-i'|>4(r+u)$, and the number of pairs $(i'-i,j'-j)$ for which the expectation does not vanish is at most $(4u-3)\{8(r+u)+1\}\le Cu(r+u)$.

Since $V_{ij}$ and $Y_{j,[u]}$ are independent, $V_{i'j'}$ and $Y_{j',[u]}$ are independent, and $\|Y_{j,[u]}\|_{2}\le C\delta_{[u]}$, by the Cauchy--Schwarz inequality, we have
\begin{equation}\label{eq-ag-17}
 |\mathbb{E}(V_{ij}Y_{j,[u]}V_{i'j'}Y_{j',[u]})|
 \le C\delta_{[u]}^{2}\|V_{ij}\|_{2}\|V_{i'j'}\|_{2}.
\end{equation}
Moreover, for fixed $a=i'-i$ and $c=j'-j$, by the Cauchy--Schwarz inequality, we have
\[
 \sum_{i=-\infty}^{\infty}\sum_{j=-\infty}^{\infty}\|V_{ij}\|_{2}\|V_{i+a,j+c}\|_{2}\le\sigma_{V}^{2}.
\]
Therefore,
\begin{equation}\label{eq-ag-18}
 \sum_{\substack{i,j,i',j'\in\mathbb{Z}\\ \mathcal{I}_{j,u}\cap \mathcal{I}_{j',u}\ne\varnothing}}
 |\mathbb{E}(V_{ij}Y_{j,[u]}V_{i'j'}Y_{j',[u]})|
 \le Cu(r+u)\delta_{[u]}^{2}\sigma_{V}^{2}.
\end{equation}

Next, we consider the terms with $\mathcal{H}\cap\mathcal{H}'=\varnothing$.
Since $P_{\mathcal{H}'}V_{ij}$, $Y_{j,[u]}$ and $V_{i'j'}$ are functions of $\{\varepsilon_{k},k\notin\mathcal{H}'\}$ and $\mathbb{E}Y_{j',[u]}=0$, we have $\mathbb{E}\{(P_{\mathcal{H}'}V_{ij})Y_{j,[u]}V_{i'j'}Y_{j',[u]}\}=0$.
Similarly, $\mathbb{E}\{V_{ij}Y_{j,[u]}(P_{\mathcal{H}}V_{i'j'})Y_{j',[u]}\}=0$ and $\mathbb{E}\{(P_{\mathcal{H}'}V_{ij})Y_{j,[u]}(P_{\mathcal{H}}V_{i'j'})Y_{j',[u]}\}=0$. Hence
\[
 \mathbb{E}(V_{ij}Y_{j,[u]}V_{i'j'}Y_{j',[u]})
 =\mathbb{E}\{[(1-P_{\mathcal{H}'})V_{ij}]Y_{j,[u]}
        [(1-P_{\mathcal{H}})V_{i'j'}]Y_{j',[u]}\}.
\]

Since $(1-P_{\mathcal{H}'})V_{ij}$ and $Y_{j,[u]}$ are independent, and $(1-P_{\mathcal{H}})V_{i'j'}$ and $Y_{j',[u]}$ are independent, as in~\eqref{eq-ag-17}, we have
\[
 |\mathbb{E}(V_{ij}Y_{j,[u]}V_{i'j'}Y_{j',[u]})|
 \le C\delta_{[u]}^{2}\|(1-P_{\mathcal{I}_{j',u}})V_{ij}\|_{2}\|(1-P_{\mathcal{I}_{j,u}})V_{i'j'}\|_{2}.
\]
Let $d=j'-i$ and $d'=j-i'$. For fixed $d$ and $d'$, the map $(i,j)\mapsto(i',j')=(j-d',i+d)$ is one-to-one.
Hence, by the Cauchy--Schwarz inequality, we have
\begin{align*}
 &\sum_{i=-\infty}^{\infty}\sum_{j=-\infty}^{\infty}
 \|(1-P_{\mathcal{I}_{i+d,u}})V_{ij}\|_{2}
 \|(1-P_{\mathcal{I}_{i'+d',u}})V_{i'j'}\|_{2}\\
 &\qquad\le
 \biggl(\sum_{i=-\infty}^{\infty}\sum_{j=-\infty}^{\infty}\|(1-P_{\mathcal{I}_{i+d,u}})V_{ij}\|_{2}^{2}\biggr)^{1/2}\\
 &\qquad\quad\times
 \biggl(\sum_{i'=-\infty}^{\infty}\sum_{j'=-\infty}^{\infty}\|(1-P_{\mathcal{I}_{i'+d',u}})V_{i'j'}\|_{2}^{2}\biggr)^{1/2}
 =\sigma_{V,d}\sigma_{V,d'}.
\end{align*}
Summing over $d$ and $d'$ and using~\eqref{eq-ag-18}, we obtain
\begin{align*}
 \biggl\|n^{-3/2}\sum_{i=-\infty}^{\infty}\sum_{j=-\infty}^{\infty}V_{ij}Y_{j,[u]}\biggr\|_{2}^{2}
 &\le Cn^{-3}\delta_{[u]}^{2}
 \biggl\{u(r+u)\sigma_{V}^{2}+\biggl(\sum_{d=-\infty}^{\infty}\sigma_{V,d}\biggr)^{2}\biggr\},\\
 \biggl\|n^{-3/2}\sum_{i=-\infty}^{\infty}\sum_{j=-\infty}^{\infty}V_{ij}Y_{j,[u]}\biggr\|_{2}
 &\le Cn^{-3/2}\delta_{[u]}
 \biggl\{\sqrt{u(r+u)}\sigma_{V}+\sum_{d=-\infty}^{\infty}\sigma_{V,d}\biggr\}.
\end{align*}
Finally, suppose that $V_{ij}$ is a function of $\{\varepsilon_{k},k\in\mathcal{J}_{i}\}$, where $\mathcal{J}_{i}=i+\mathcal{J}_{0}$ and $\mathcal{J}_{0}\subset[-3r+1,3r-1]$. If $\mathcal{J}_{i}\cap\mathcal{J}_{i'}\ne\varnothing$, then $|i-i'|\le6r-2$. If $\mathcal{J}_{i}\cap\mathcal{J}_{i'}=\varnothing$, $|j-j'|\le2u-2$ and $\mathbb{E}(V_{ij}Y_{j,[u]}V_{i'j'}Y_{j',[u]})\ne0$, then, as in the case $\mathcal{J}_{i}=\mathcal{I}_{i,r}$, $\mathcal{J}_{i}\cap \mathcal{I}_{j',u}\ne\varnothing$ and $\mathcal{J}_{i'}\cap \mathcal{I}_{j,u}\ne\varnothing$, and hence
\[
 |i-i'|\le(3r+u-2)+(2u-2)+(3r+u-2)
 \le6(r+u).
\]
Hence the number of pairs $(i'-i,j'-j)$ for which the expectation does not vanish is still at most $Cu(r+u)$.
This count gives~\eqref{eq-ag-18} with $\mathcal{I}_{i,r}$ replaced
by $\mathcal{J}_{i}$. When $\mathcal{H}\cap\mathcal{H}'=\varnothing$,
the two conditional expectations and the change of indices $(i,j)\mapsto(i',j')$
apply without change, because $V_{ij}$ and $Y_{j,[u]}$ still depend
on disjoint coordinate sets.

Finally, if $|d|>3r+u$, the set $\mathcal{I}_{i+d,u}$ is disjoint
from $\mathcal{J}_{i}$ and from $\mathcal{I}_{i,r}$, so $\sigma_{V,d}=0$.
For every other $d$, the $L^{2}$ contraction of the orthogonal projection
$1-P_{\mathcal{I}_{i+d,u}}$ gives $\sigma_{V,d}\le\sigma_{V}<\infty$.
Thus $\sum_{d\in\mathbb{Z}}\sigma_{V,d}<\infty$.
For the difference of two rectangular partial sums over $[-M,M]^{2}$ and
$[-N,N]^{2}$, $M>N$, apply the finite estimate to the array restricted to
$[-M,M]^{2}\setminus[-N,N]^{2}$. Its value of $\sigma_{V}$ tends to zero
uniformly in $M>N$ by square summability. Each corresponding
$\sigma_{V,d}$ also tends to zero and is bounded by the original
$\sigma_{V,d}$. Dominated convergence in the sum over $d$ thus gives
convergence of the partial sums in $L^{2}$ and the asserted bound.
\end{proof}

Now, we are ready to prove Lemma~\ref{sep:main}.

\begin{proof}[Proof of Lemma~\ref{sep:main}]

For $\alpha=(i,r)\in\mathcal{A}$, let $i_{\alpha}=i$ and write $Y_{\alpha}=Y_{i,[r]}=\sqrt{n}\,\xi_{\alpha}$. Let $\mu_{\alpha\beta}=\mathbb{E}(Y_{\alpha}Y_{\beta})$, and for $\iota\in\{0,1\}$ define
\begin{align*}
 T_{\iota}&=n^{-3/2}\sum_{\alpha\sim\beta}
 \sum_{\substack{\gamma\in\mathcal{A}\\\mathcal{I}_{\gamma}\cap(\mathcal{I}_{\alpha}\cup\mathcal{I}_{\beta})=\varnothing}}
 A_{i_{\alpha}+\iota(i_{\beta}-i_{\alpha}),i_{\gamma}}
 \{Y_{\alpha}(Y_{\beta}-P_{\mathcal{I}_{\alpha}}Y_{\beta})-\mu_{\alpha\beta}\}Y_{\gamma},\\
 V_{\iota}&=n^{-3/2}\sum_{\alpha\sim\beta}
 \sum_{\substack{\gamma\in\mathcal{A}\\\mathcal{I}_{\gamma}\cap(\mathcal{I}_{\alpha}\cup\mathcal{I}_{\beta})=\varnothing}}
 A_{i_{\alpha}+\iota(i_{\beta}-i_{\alpha}),i_{\gamma}}\,
 \mu_{\alpha\beta}Y_{\gamma}.
\end{align*}
Since $n\xi_{\alpha}\eta_{\alpha\beta}=Y_{\alpha}(Y_{\beta}-P_{\mathcal{I}_{\alpha}}Y_{\beta})$ and $\xi_{\gamma}=Y_{\gamma}/\sqrt{n}$, by~\eqref{eq-ae-05} we have
\[
 \sum_{\alpha\sim\beta}\xi_{\alpha}\eta_{\alpha\beta}L_{\alpha\beta}=T_{0}+V_{0},\qquad
 \sum_{\alpha\sim\beta}\xi_{\alpha}\eta_{\alpha\beta}L_{\beta\alpha}=T_{1}+V_{1}.
\]
Hence it suffices to prove that $\|T_{\iota}\|_{2}\le Cn^{-1/2}$ and $\|V_{\iota}\|_{2}\le Cn^{-1/2}$ for $\iota\in\{0,1\}$. Let $n$ be sufficiently large.

In Steps 1--4, fix $s,r,u\in\mathcal{R}_{m}$ with $s\le r$ and $\iota\in\{0,1\}$. Extend $A$ and $K$ by zero outside $\{1,\ldots,n\}^{2}$ and $Y_{i,[s]}$ by zero for $i\notin\{1,\ldots,n\}$. For $i,j,h\in\mathbb{Z}$, let
\[
 \begin{gathered}
 a_{ijh}=A_{i+\iota h,j}
   \boldsymbol{1}_{\{i,i+h,j\in[1,n]\}}
   \boldsymbol{1}_{\{\mathcal{I}_{j,u}\cap \mathcal{I}_{i,r}=\varnothing\}},\\
 \mathcal{K}_{d}=\mathcal{I}_{i+d,u},
 \qquad \mathcal{H}=\{h\in\mathbb{Z}:|h|\le r-s\}.
 \end{gathered}
\]
Note that $|\mathcal{H}|\le2r$ and that $\mathcal{I}_{i+h,s}\subset\mathcal{I}_{i,r}$ for $h\in\mathcal{H}$.

\medskip
\noindent\emph{Step 1. Preliminary bounds.} Let $\{\mathcal{H}_{i},1\le i\le n\}$ be subsets of $\mathcal{H}$ with $|\mathcal{H}_{i}|\le w$. We first prove that
\begin{align}
 \biggl(\sum_{i,j=1}^{n}\sum_{h\in \mathcal{H}_{i}}|a_{ijh}|^{2}\biggr)^{1/2}
 &\le C\sqrt{nb}\,w^{1/2},\label{eq-ag-19}\\
 \biggl\{\sum_{i,j=1}^{n}\biggl(\sum_{h\in \mathcal{H}_{i}}|a_{ijh}|^{6}\biggr)^{1/3}\biggr\}^{1/2}
 &\le C\sqrt{nb}\,w^{1/6}.\label{eq-ag-20}
\end{align}
By~\eqref{eq:conc-bartlett-matrix}, we have $\sum_{j=1}^{n}A_{kj}^{2}\le16b$ for every $k$, so
\[
 \sum_{i,j=1}^{n}\sum_{h\in\mathcal{H}_{i}}a_{ijh}^{2}
 \le\sum_{i=1}^{n}\sum_{h\in\mathcal{H}_{i}}
       \sum_{j=1}^{n}A_{i+\iota h,j}^{2}\le16nbw.
\]
Taking square roots gives~\eqref{eq-ag-19}. For~\eqref{eq-ag-20}, write $A=K+A'$, where $|A'_{kj}|\le Cb/n$. Then
\[
 \sum_{i,j=1}^{n}\biggl(\sum_{h\in \mathcal{H}_{i}}|A'_{i+\iota h,j}|^{6}\biggr)^{1/3}
 \le n^{2}\{w(Cb/n)^{6}\}^{1/3}=Cb^{2}w^{1/3}\le Cnbw^{1/3}.
\]
Moreover, $|K_{kj}|\le1$ and $K_{kj}=0$ for $|k-j|\ge b$. If $\mathcal{I}_{j,u}\cap\mathcal{I}_{i,r}=\varnothing$, then $j\le i-r-u+1$ or $j\ge i+r+u-1$, and if in addition $K_{i+\iota h,j}\ne0$, then $|i-j|<r+b$. For each $i$, the inequalities $r+u-1\le |j-i|<r+b$ allow at most $b$ integers on each side of $i$. Hence
\[
 \sum_{i=1}^{n}\sum_{\substack{1\le j\le n\\\mathcal{I}_{j,u}\cap \mathcal{I}_{i,r}=\varnothing}}
 \biggl(\sum_{h\in \mathcal{H}_{i}}|K_{i+\iota h,j}|^{6}\biggr)^{1/3}
 \le 2nb\,w^{1/3}.
\]
Applying the triangle inequality first in $\ell^{6}$ over $h$ and then
in $\ell^{2}$ over $(i,j)$ to $A=K+A'$, we obtain~\eqref{eq-ag-20}.

Next, let $\{a_{h},h\in\mathcal{H}_{i}\}$ be real numbers. For each $0\le\ell<2s-1$, the random variables $\{Y_{i+h,[s]}:h\equiv\ell\pmod{2s-1}\}$ are independent, since the sets $\mathcal{I}_{i+h,s}$ are disjoint. By~\eqref{eq:conc-shell}, we have $\|Y_{i+h,[s]}\|_{2}\le C\delta_{[s]}$ and $\mathbb{E}|Y_{i+h,[s]}|^{6}\le Cn^{3/2}s^{-3}\delta_{[s]}^{3}$. Hence, by Rosenthal's inequality (see, e.g., \citealp[Theorem~5.3]{pinelis}), we have
\[
 \begin{aligned}
 \biggl\|\sum_{\substack{h\in \mathcal{H}_{i}\\h\equiv\ell\,(\mathrm{mod}\,2s-1)}}a_{h}Y_{i+h,[s]}\biggr\|_{6}
 &\le C\delta_{[s]}\biggl(\sum_{\substack{h\in \mathcal{H}_{i}\\h\equiv\ell\,(\mathrm{mod}\,2s-1)}}|a_{h}|^{2}\biggr)^{1/2}\\
 &\quad+Cn^{1/4}s^{-1/2}\sqrt{\delta_{[s]}}\biggl(\sum_{\substack{h\in \mathcal{H}_{i}\\h\equiv\ell\,(\mathrm{mod}\,2s-1)}}|a_{h}|^{6}\biggr)^{1/6}.
 \end{aligned}
\]
There are $2s-1$ residue classes. By H\"{o}lder's inequality, the sum of
the square roots over these classes contributes a factor $(2s-1)^{1/2}$,
and the sum of the sixth roots contributes $(2s-1)^{5/6}$. Since
$s^{-1/2}(2s-1)^{5/6}\le C s^{1/3}$, we obtain
\begin{equation}\label{eq-ag-21}
 \biggl\|\sum_{h\in \mathcal{H}_{i}} a_{h}Y_{i+h,[s]}\biggr\|_{6}
 \le C\biggl\{\delta_{[s]}\sqrt{s}\biggl(\sum_{h\in \mathcal{H}_{i}}|a_{h}|^{2}\biggr)^{1/2}
              +n^{1/4}s^{1/3}\sqrt{\delta_{[s]}}\biggl(\sum_{h\in \mathcal{H}_{i}}|a_{h}|^{6}\biggr)^{1/6}\biggr\}.
\end{equation}
Let
\[
 \varpi_{s}(w)=\delta_{[s]}\sqrt{sw}+n^{1/4}s^{1/3}\sqrt{\delta_{[s]}}\,w^{1/6},
 \qquad U_{ij}=\sum_{h\in \mathcal{H}_{i}} a_{ijh}Y_{i+h,[s]}.
\]
By~\eqref{eq-ag-19}, \eqref{eq-ag-20} and~\eqref{eq-ag-21}, we have
\begin{equation}\label{eq-ag-22}
 \biggl(\sum_{i,j=1}^{n}\|U_{ij}\|_{6}^{2}\biggr)^{1/2}\le C\sqrt{nb}\,\varpi_{s}(w).
\end{equation}

We next prove that
\begin{align}
 \sum_{d=-\infty}^{\infty}\|Y_{i,[r]}-Y_{i,[r]}^{\mathcal{K}_{d}}\|_{3}&\le Cud_{r},\label{eq-ag-23}\\
 \sum_{h=-\infty}^{\infty}\sum_{d=-\infty}^{\infty}\|(1-P_{\mathcal{I}_{i+h,s}})(1-P_{\mathcal{K}_{d}})Y_{i,[r]}\|_{3}
 &\le Csu d_{r}^{(2)},\label{eq-ag-24}
\end{align}
where $d_{r}^{(2)}$ is defined in Lemma~\ref{prep:endpoint}. By~\eqref{eq-ag-03} and \eqref{eq:rc-coordinate-shell}, we have
\[
 \|Y_{i,[r]}-Y_{i,[r]}^{\mathcal{K}_{d}}\|_{3}
 \le C\sum_{k\in \mathcal{K}_{d}}
       \min(\delta_{[r]},\delta_{i-k})\boldsymbol{1}_{\{|i-k|<r\}}.
\]
Since each $k\in\mathbb{Z}$ belongs to $\mathcal{K}_{d}$ for exactly $2u-1$ values of $d$, summing over $d$ gives~\eqref{eq-ag-23}. In fact, writing $k=i+d+v$ with $|v|<u$,
the upper bound for each $d$ is independent of $i$.
For the second bound, order the elements of each of the two windows.
Telescoping $1-P_{\mathcal{D}}$ over the elements of $\mathcal{D}$
expresses it as a sum of terms of the form
$P_{\mathcal{J}}(1-P_{\{k\}})$, where $\mathcal{J}$ consists of
the elements preceding $k$. The projections commute and contract $L^{3}$.
Moreover,
\[
 \|(1-P_{\{k\}})(1-P_{\{l\}})Y_{i,[r]}\|_{3}
 \le 2\min\bigl(\|(1-P_{\{k\}})Y_{i,[r]}\|_{3},
                    \|(1-P_{\{l\}})Y_{i,[r]}\|_{3}\bigr).
\]
This inequality also holds for $k=l$, since $P_{\{k\}}^{2}=P_{\{k\}}$.
Expanding both window projections and applying~\eqref{eq-ag-03} and
\eqref{eq:rc-coordinate-shell} to the last two norms, we have
\[
 \|(1-P_{\mathcal{I}_{i+h,s}})(1-P_{\mathcal{K}_{d}})Y_{i,[r]}\|_{3}
 \le C\sum_{k\in\mathcal{I}_{i+h,s}}\sum_{l\in\mathcal{K}_{d}}\min(\delta_{[r]},\delta_{i-k},\delta_{i-l})\boldsymbol{1}_{\{|i-k|<r,\ |i-l|<r\}}.
\]
For each $(k,l)$ the number of admissible $(h,d)$ is $(2s-1)(2u-1)$.
Summing the last bound over $h$ and $d$, we obtain~\eqref{eq-ag-24}. The inequality~\eqref{eq-ag-23} also holds with $(u,\mathcal{K}_{d})$ replaced by $(s,\mathcal{I}_{i+d,s})$.

Finally, by~\eqref{eq:conc-shell} and \eqref{eq:rc-coordinate-shell}, we have
\[
 \|\Delta_{k}Y_{i+h,[s]}\|_{6}^{6}\le(C\sqrt{n}/s)^{3}\,\mathbb{E}|\Delta_{k}Y_{i+h,[s]}|^{3},
\]
and hence
\begin{equation}\label{eq-ag-25}
 \|\Delta_{k}Y_{i+h,[s]}\|_{6}
 \le Cn^{1/4}s^{-1/2}\sqrt{\min(\delta_{[s]},\delta_{i+h-k})}\,
       \boldsymbol{1}_{\{|i+h-k|<s\}}.
\end{equation}
By~\eqref{eq-ag-03}, \eqref{eq-ag-25}, Minkowski's inequality and $\sum_{i,j=1}^{n}a_{ijh}^{2}\le Cnb$, we have, for every $d$,
\begin{equation}\label{eq-ag-26}
 \begin{aligned}
 \biggl(\sum_{i,j=1}^{n}\|U_{ij}-U_{ij}^{\mathcal{K}_{d}}\|_{6}^{2}\biggr)^{1/2}
 &\le\sum_{|v|<u}\sum_{h\in\mathcal{H}}\biggl(\sum_{i,j=1}^{n}a_{ijh}^{2}\|\Delta_{i+d+v}Y_{i+h,[s]}\|_{6}^{2}\biggr)^{1/2}\\
 &\le C\sqrt{nb}\,n^{1/4}us^{-1/2}\tilde{d}_{s}.
 \end{aligned}
\end{equation}

\medskip
\noindent\emph{Step 2. The terms $Y_{i,[r]}Y_{i+h,[s]}$ with $|h|\le r-s$.} Let $U_{ij}=\sum_{h\in\mathcal{H}}a_{ijh}Y_{i+h,[s]}$ and
\[
 V_{ij}=Y_{i,[r]}U_{ij}-\mathbb{E}(Y_{i,[r]}U_{ij}).
\]
Then $\mathbb{E}V_{ij}=0$, $V_{ij}$ is a function of $\{\varepsilon_{k},k\in\mathcal{I}_{i,r}\}$, and $V_{ij}=0$ if $\mathcal{I}_{i,r}\cap\mathcal{I}_{j,u}\ne\varnothing$. By H\"{o}lder's inequality, \eqref{eq:conc-shell} and~\eqref{eq-ag-22} with $w=2r$, we have
\begin{equation}\label{eq-ag-27}
 \sigma_{V}\le2\biggl(\sum_{i,j=1}^{n}\|Y_{i,[r]}\|_{3}^{2}\|U_{ij}\|_{6}^{2}\biggr)^{1/2}
 \le C\sqrt{nb}\,\delta_{[r]}\varpi_{s}(r).
\end{equation}
By~\eqref{eq-ag-03} and H\"{o}lder's inequality, we have
\begin{equation}\label{eq-ag-28}
 \|(1-P_{\mathcal{K}_{d}})V_{ij}\|_{2}
 \le\|Y_{i,[r]}-Y_{i,[r]}^{\mathcal{K}_{d}}\|_{3}\|U_{ij}\|_{6}
  +\|Y_{i,[r]}\|_{3}\|U_{ij}-U_{ij}^{\mathcal{K}_{d}}\|_{6}.
\end{equation}
Note that $Y_{i+h,[s]}^{\mathcal{K}_{d}}=Y_{i+h,[s]}$ unless $\mathcal{I}_{i+h,s}\cap\mathcal{K}_{d}\ne\varnothing$, that is, unless $|h-d|\le s+u-2$. For each $d$, there are at most $C\min(r,s+u)$ such $h\in\mathcal{H}$, and there is no such $h\in\mathcal{H}$ if $|d|>r+u$. Hence, by~\eqref{eq-ag-22} with $w=C\min(r,s+u)$ and by~\eqref{eq-ag-26}, we obtain
\begin{equation}\label{eq-ag-29}
 \begin{aligned}
 &\sum_{d=-\infty}^{\infty}\biggl(\sum_{i,j=1}^{n}\|U_{ij}-U_{ij}^{\mathcal{K}_{d}}\|_{6}^{2}\biggr)^{1/2}\\
 &\qquad\le C\sqrt{nb}\,(r+u)\bigl\{\varpi_{s}(\min(r,s+u))\boldsymbol{1}_{\{u\ge s\}}+n^{1/4}us^{-1/2}\tilde{d}_{s}\boldsymbol{1}_{\{u<s\}}\bigr\}.
 \end{aligned}
\end{equation}
By~\eqref{eq-ag-23}, \eqref{eq-ag-22}, \eqref{eq-ag-28} and~\eqref{eq-ag-29}, we have
\begin{equation}\label{eq-ag-30}
 \begin{aligned}
 &\sum_{d=-\infty}^{\infty}\sigma_{V,d}\le C\sqrt{nb}\,ud_{r}\varpi_{s}(r)\\
 &\qquad+C\sqrt{nb}\,\delta_{[r]}(r+u)\bigl\{\varpi_{s}(\min(r,s+u))\boldsymbol{1}_{\{u\ge s\}}+n^{1/4}us^{-1/2}\tilde{d}_{s}\boldsymbol{1}_{\{u<s\}}\bigr\}.
 \end{aligned}
\end{equation}
By Lemma~\ref{sep:match}, \eqref{eq-ag-27} and~\eqref{eq-ag-30}, we have
\begin{equation}\label{eq-ag-31}
 \begin{aligned}
 &\biggl\|n^{-3/2}\sum_{i,j=1}^{n}V_{ij}Y_{j,[u]}\biggr\|_{2}
 \le\frac{C\sqrt{b}}{n}\delta_{[u]}\bigl[\delta_{[r]}\sqrt{u(r+u)}\,\varpi_{s}(r)
          +ud_{r}\varpi_{s}(r)\bigr]\\
 &\qquad+\frac{C\sqrt{b}}{n}\delta_{[u]}\delta_{[r]}(r+u)\bigl\{\varpi_{s}(\min(r,s+u))\boldsymbol{1}_{\{u\ge s\}}+n^{1/4}us^{-1/2}\tilde{d}_{s}\boldsymbol{1}_{\{u<s\}}\bigr\}.
 \end{aligned}
\end{equation}
We now sum the right-hand side of~\eqref{eq-ag-31} over $s\le r$ and $u$. In each sum we expand $\varpi_{s}$, drop the restriction $s\le r$ in each nonnegative product, and apply~\eqref{eq-ag-01}, \eqref{eq-ag-02} and Lemma~\ref{prep:endpoint} to each factor. Since $\sqrt{u(r+u)}\le\sqrt{ur}+u$, we have
\begin{equation}\label{eq-ag-32}
 \begin{aligned}
 \sum_{\substack{s,r,u\in\mathcal{R}_{m}\\s\le r}}\delta_{[u]}\delta_{[r]}\sqrt{u(r+u)}\,\varpi_{s}(r)
 &\le\sum_{\substack{s,r,u\in\mathcal{R}_{m}\\s\le r}}\delta_{[u]}\delta_{[r]}\delta_{[s]}\{u^{1/2}rs^{1/2}+ur^{1/2}s^{1/2}\}\\
 &\quad+n^{1/4}\sum_{\substack{s,r,u\in\mathcal{R}_{m}\\s\le r}}\delta_{[u]}\delta_{[r]}s^{1/3}\sqrt{\delta_{[s]}}\{u^{1/2}r^{2/3}+ur^{1/6}\}\\
 &\le Cn^{1/4},
 \end{aligned}
\end{equation}
and
\begin{equation}\label{eq-ag-33}
 \begin{aligned}
 &\sum_{\substack{s,r,u\in\mathcal{R}_{m}\\s\le r}}\delta_{[u]}u d_{r}\varpi_{s}(r)\\
 &\quad\le\biggl(\sum_{u\in\mathcal{R}_{m}}u \delta_{[u]}\biggr)
 \biggl\{\biggl(\sum_{r\in\mathcal{R}_{m}}\sqrt{r}\,d_{r}\biggr)
              \biggl(\sum_{s\in\mathcal{R}_{m}}\sqrt{s}\,\delta_{[s]}\biggr)
 + n^{1/4}\biggl(\sum_{r\in\mathcal{R}_{m}}r^{1/6}d_{r}\biggr)
              \biggl(\sum_{s\in\mathcal{R}_{m}}s^{1/3}\sqrt{\delta_{[s]}}\biggr)\biggr\}\\
 &\quad\le Cn^{1/4}.
 \end{aligned}
\end{equation}
For $u\ge s$, we have $\min(r,s+u)\le\min(r,2u)$, and hence
\[
 (r+u)\varpi_{s}(\min(r,s+u))
 \le C\delta_{[s]}\sqrt{s}\,(r\sqrt{u}+u\sqrt{r})+Cn^{1/4}s^{1/3}\sqrt{\delta_{[s]}}\,(ru^{1/6}+ur^{1/6}).
\]
For $u<s\le r$, we have $(r+u)n^{1/4}us^{-1/2}\tilde{d}_{s}\le2n^{1/4}rus^{-1/2}\tilde{d}_{s}$, and $\sum_{s\in\mathcal{R}_{m}}s^{-1/2}\tilde{d}_{s}\le C$ by Lemma~\ref{prep:endpoint}. Therefore,
\begin{equation}\label{eq-ag-34}
 \sum_{\substack{s,r,u\in\mathcal{R}_{m}\\s\le r}}\delta_{[u]}\delta_{[r]}(r+u)\bigl\{\varpi_{s}(\min(r,s+u))\boldsymbol{1}_{\{u\ge s\}}+n^{1/4}us^{-1/2}\tilde{d}_{s}\boldsymbol{1}_{\{u<s\}}\bigr\}
 \le Cn^{1/4}.
\end{equation}
Since $b\le\sqrt{n}$, by~\eqref{eq-ag-31}, \eqref{eq-ag-32}, \eqref{eq-ag-33} and~\eqref{eq-ag-34}, we have
\begin{equation}\label{eq-ag-35}
 \sum_{\substack{s,r,u\in\mathcal{R}_{m}\\s\le r}}\biggl\|n^{-3/2}\sum_{i,j=1}^{n}V_{ij}Y_{j,[u]}\biggr\|_{2}
 \le C\sqrt{b}\,n^{-3/4}\le Cn^{-1/2}.
\end{equation}

\medskip
\noindent\emph{Step 3. The terms $Y_{i+h,[s]}P_{\mathcal{I}_{i+h,s}}Y_{i,[r]}$ with $|h|\le r-s$.} Let $\mathcal{J}_{h}=\mathcal{I}_{i+h,s}$. We first prove the following inequality. Let $\widetilde{Y}$ be a random variable with $\mathbb{E}|\widetilde{Y}|^{3}<\infty$, let $f_{h}=\|(1-P_{\mathcal{J}_{h}})\widetilde{Y}\|_{3}$, and let $\{a_{h},h\in\mathcal{H}'\}$ be real numbers, where $\mathcal{H}'\subset\mathbb{Z}$ is finite. Then
\begin{equation}\label{eq-ag-36}
 \biggl\|\sum_{h\in \mathcal{H}'} a_{h}Y_{i+h,[s]}P_{\mathcal{J}_{h}}\widetilde{Y}\biggr\|_{2}
 \le C\delta_{[s]}\biggl\{\|\widetilde{Y}\|_{3}\sqrt{s}\biggl(\sum_{h\in \mathcal{H}'}a_{h}^{2}\biggr)^{1/2}+\sum_{h\in \mathcal{H}'}|a_{h}|f_{h}\biggr\}.
\end{equation}
To prove~\eqref{eq-ag-36}, we expand the square. Let $h,k\in\mathcal{H}'$. If $\mathcal{J}_{h}\cap\mathcal{J}_{k}\ne\varnothing$, then, since $Y_{i+h,[s]}$ and $P_{\mathcal{J}_{h}}\widetilde{Y}$ are independent, we have
\[
 |\mathbb{E}\{Y_{i+h,[s]}(P_{\mathcal{J}_{h}}\widetilde{Y})Y_{i+k,[s]}(P_{\mathcal{J}_{k}}\widetilde{Y})\}|
 \le\|Y_{i+h,[s]}\|_{2}\|Y_{i+k,[s]}\|_{2}\|\widetilde{Y}\|_{2}^{2}\le C\delta_{[s]}^{2}\|\widetilde{Y}\|_{3}^{2}.
\]
For each $h$, there are at most $4s-3$ such $k$. Since $2|a_{h}a_{k}|\le a_{h}^{2}+a_{k}^{2}$, the sum of these terms is at most $C\delta_{[s]}^{2}\|\widetilde{Y}\|_{3}^{2}s\sum_{h\in\mathcal{H}'}a_{h}^{2}$. If $\mathcal{J}_{h}\cap\mathcal{J}_{k}=\varnothing$, let $C_{hk}=P_{\mathcal{J}_{h}}P_{\mathcal{J}_{k}}\widetilde{Y}$. Since $Y_{i+k,[s]}$ is independent of $(Y_{i+h,[s]},C_{hk},P_{\mathcal{J}_{k}}\widetilde{Y})$, $Y_{i+h,[s]}$ is independent of $(Y_{i+k,[s]},C_{hk},P_{\mathcal{J}_{h}}\widetilde{Y})$, and $\mathbb{E}Y_{i+h,[s]}=\mathbb{E}Y_{i+k,[s]}=0$, we have
\[
 \mathbb{E}\{Y_{i+h,[s]}(P_{\mathcal{J}_{h}}\widetilde{Y})Y_{i+k,[s]}(P_{\mathcal{J}_{k}}\widetilde{Y})\}
 =\mathbb{E}\{Y_{i+h,[s]}Y_{i+k,[s]}
 (P_{\mathcal{J}_{h}}\widetilde{Y}-C_{hk})(P_{\mathcal{J}_{k}}\widetilde{Y}-C_{hk})\}.
\]
Moreover, $\|Y_{i+h,[s]}Y_{i+k,[s]}\|_{3}=\|Y_{i+h,[s]}\|_{3}\|Y_{i+k,[s]}\|_{3}\le C\delta_{[s]}^{2}$, and
\[
 \|P_{\mathcal{J}_{h}}\widetilde{Y}-C_{hk}\|_{3}
 =\|P_{\mathcal{J}_{h}}(\widetilde{Y}-P_{\mathcal{J}_{k}}\widetilde{Y})\|_{3}\le f_{k},\qquad
 \|P_{\mathcal{J}_{k}}\widetilde{Y}-C_{hk}\|_{3}\le f_{h}.
\]
By H\"{o}lder's inequality, the sum of these terms is at most $C\delta_{[s]}^{2}(\sum_{h\in\mathcal{H}'}|a_{h}|f_{h})^{2}$. This proves~\eqref{eq-ag-36}.

Now let
\[
 V_{ij}=\sum_{h\in\mathcal{H}}a_{ijh}Y_{i+h,[s]}P_{\mathcal{J}_{h}}Y_{i,[r]}.
\]
Then $\mathbb{E}V_{ij}=0$, $V_{ij}$ is a function of $\{\varepsilon_{k},k\in\mathcal{I}_{i,r}\}$, and $V_{ij}=0$ if $\mathcal{I}_{i,r}\cap\mathcal{I}_{j,u}\ne\varnothing$. Let $f_{h}=\|(1-P_{\mathcal{J}_{h}})Y_{i,[r]}\|_{3}$, $f_{d}'=\|(1-P_{\mathcal{K}_{d}})Y_{i,[r]}\|_{3}$ and $f_{h,d}=\|(1-P_{\mathcal{J}_{h}})(1-P_{\mathcal{K}_{d}})Y_{i,[r]}\|_{3}$. By~\eqref{eq-ag-23} and~\eqref{eq-ag-24}, we have $\sum_{h\in\mathbb{Z}}f_{h}\le Csd_{r}$, $\sum_{d\in\mathbb{Z}}f_{d}'\le Cud_{r}$ and $\sum_{h\in\mathbb{Z}}\sum_{d\in\mathbb{Z}}f_{h,d}\le Csud_{r}^{(2)}$, and the bounds for $f_{h}$, $f_{d}'$ and $f_{h,d}$ used in the proofs of~\eqref{eq-ag-23} and~\eqref{eq-ag-24} do not depend on $i$. By~\eqref{eq-ag-36} with $\widetilde{Y}=Y_{i,[r]}$, \eqref{eq-ag-19} and Minkowski's inequality, we have
\begin{equation}\label{eq-ag-37}
 \sigma_{V}\le C\sqrt{nb}\,\delta_{[s]}\{\delta_{[r]}\sqrt{sr}+sd_{r}\}.
\end{equation}
For $d\in\mathbb{Z}$, let $\mathcal{H}_{d}^{0}=\{h\in\mathcal{H}:\mathcal{J}_{h}\cap \mathcal{K}_{d}=\varnothing\}$ and $\mathcal{H}_{d}^{1}=\mathcal{H}\setminus\mathcal{H}_{d}^{0}$. For $h\in\mathcal{H}_{d}^{0}$, since $Y_{i+h,[s]}$ is a function of $\{\varepsilon_{k},k\notin\mathcal{K}_{d}\}$ and $P_{\mathcal{K}_{d}}P_{\mathcal{J}_{h}}=P_{\mathcal{J}_{h}}P_{\mathcal{K}_{d}}$, we have
\[
 (1-P_{\mathcal{K}_{d}})\{Y_{i+h,[s]}P_{\mathcal{J}_{h}}Y_{i,[r]}\}
 =Y_{i+h,[s]}P_{\mathcal{J}_{h}}\{(1-P_{\mathcal{K}_{d}})Y_{i,[r]}\}.
\]
Hence, by~\eqref{eq-ag-36} with $\widetilde{Y}=(1-P_{\mathcal{K}_{d}})Y_{i,[r]}$, \eqref{eq-ag-19} and Minkowski's inequality, we obtain
\[
 \sum_{d=-\infty}^{\infty}\biggl(\sum_{i,j=1}^{n}\biggl\|\sum_{h\in\mathcal{H}_{d}^{0}}a_{ijh}(1-P_{\mathcal{K}_{d}})\{Y_{i+h,[s]}P_{\mathcal{J}_{h}}Y_{i,[r]}\}\biggr\|_{2}^{2}\biggr)^{1/2}
 \le C\sqrt{nb}\,\delta_{[s]}
       \{u\sqrt{sr}\,d_{r}+su d_{r}^{(2)}\}.
\]
For $h\in\mathcal{H}_{d}^{1}$, since $Y_{i+h,[s]}$ and $P_{\mathcal{J}_{h}}Y_{i,[r]}$ are independent, we have
\[
 \|(1-P_{\mathcal{K}_{d}})\{Y_{i+h,[s]}P_{\mathcal{J}_{h}}Y_{i,[r]}\}\|_{2}
 \le2\|Y_{i+h,[s]}\|_{2}\|P_{\mathcal{J}_{h}}Y_{i,[r]}\|_{2}\le C\delta_{[s]}\delta_{[r]}.
\]
For each $h$, we have $h\in\mathcal{H}_{d}^{1}$ for at most $2(s+u)$ values of $d$. Since $|\mathcal{H}|\le2r$ and $\sum_{i,j=1}^{n}a_{ijh}^{2}\le Cnb$, it follows that
\begin{equation}\label{eq-ag-38}
 \sum_{d=-\infty}^{\infty}\sigma_{V,d}
 \le C\sqrt{nb}\,\delta_{[s]}\{u\sqrt{sr}\,d_{r}+su d_{r}^{(2)}+\delta_{[r]}r(s+u)\}.
\end{equation}
By Lemma~\ref{sep:match}, \eqref{eq-ag-37} and~\eqref{eq-ag-38}, we have
\[
 \begin{aligned}
 \biggl\|n^{-3/2}\sum_{i,j=1}^{n}V_{ij}Y_{j,[u]}\biggr\|_{2}
 &\le\frac{C\sqrt{b}}{n}\delta_{[u]}\delta_{[s]}
 \bigl\{\sqrt{u(r+u)}(\delta_{[r]}\sqrt{sr}+sd_{r})\\
 &\qquad+u\sqrt{sr}d_{r}+sud_{r}^{(2)}+\delta_{[r]}r(s+u)\bigr\}.
 \end{aligned}
\]
By~\eqref{eq-ag-01}, $\sqrt{u(r+u)}\le\sqrt{ur}+u$ and $\sum_{r\in\mathcal{R}_{m}}d_{r}^{(2)}\le C\ell_{m}$, we have
\[
 \begin{aligned}
 \sum_{\substack{s,r,u\in\mathcal{R}_{m}\\s\le r}}\delta_{[u]}\delta_{[s]}\sqrt{u(r+u)}(\delta_{[r]}\sqrt{sr}+sd_{r})
 &\le C,\\
 \sum_{\substack{s,r,u\in\mathcal{R}_{m}\\s\le r}}\delta_{[u]}\delta_{[s]}\{u\sqrt{sr}d_{r}+sud_{r}^{(2)}+\delta_{[r]}r(s+u)\}
 &\le C\ell_{m}.
 \end{aligned}
\]
Therefore,
\begin{equation}\label{eq-ag-39}
 \sum_{\substack{s,r,u\in\mathcal{R}_{m}\\s\le r}}\biggl\|n^{-3/2}\sum_{i,j=1}^{n}V_{ij}Y_{j,[u]}\biggr\|_{2}
 \le C\sqrt{b}\,n^{-1}\ell_{m}\le Cn^{-3/4}(1+\log n)\le Cn^{-1/2}.
\end{equation}

\medskip
\noindent\emph{Step 4. The terms with $r-s<|h|\le r+s-2$.} Fix $h$ with $r-s<|h|\le r+s-2$. There are at most $4s$ such $h$. Let $\mathcal{J}_{i}=\mathcal{I}_{i,r}\cup\mathcal{I}_{i+h,s}$. The two windows overlap because $|h|\le r+s-2$, so their union is an interval. Then $\mathcal{J}_{i}=i+\mathcal{J}_{0}$, where $\mathcal{J}_{0}\subset[-3r+1,3r-1]$ is an interval of integers. Let
\[
 a_{ij}'=A_{i+\iota h,j}
   \boldsymbol{1}_{\{i,i+h,j\in[1,n]\}}
   \boldsymbol{1}_{\{\mathcal{I}_{j,u}\cap \mathcal{J}_{i}=\varnothing\}},\qquad V_{ij}=a_{ij}'(B_{i}-\mathbb{E}B_{i}),
\]
where either $B_{i}=Y_{i,[r]}(Y_{i+h,[s]}-P_{\mathcal{I}_{i,r}}Y_{i+h,[s]})$ for all $i$, or $B_{i}=Y_{i+h,[s]}(Y_{i,[r]}-P_{\mathcal{I}_{i+h,s}}Y_{i,[r]})$ for all $i$. By~\eqref{eq:conc-shell}, we have $\|Y_{i+h,[s]}\|_{6}\le Cn^{1/4}s^{-1/2}\sqrt{\delta_{[s]}}$.
In either choice of $B_{i}$ we bound the factor at scale $r$ in $L^{3}$
and the factor at scale $s$ in $L^{6}$. The operators $P_{\mathcal{D}}$
and $1-P_{\mathcal{D}}$ have norms at most one and two, respectively.
Hence, by H\"{o}lder's inequality and~\eqref{eq:conc-bartlett-matrix}, we obtain
\[
 \sigma_{V}\le C\sqrt{nb}\,n^{1/4}\delta_{[r]}\sqrt{\delta_{[s]}/s}.
\]
Moreover, by~\eqref{eq-ag-03}, Jensen's inequality and H\"{o}lder's inequality, we have
\[
 \|(1-P_{\mathcal{K}_{d}})B_{i}\|_{2}
 \le2\|Y_{i,[r]}-Y_{i,[r]}^{\mathcal{K}_{d}}\|_{3}\|Y_{i+h,[s]}\|_{6}
  +2\|Y_{i,[r]}\|_{3}\|Y_{i+h,[s]}-Y_{i+h,[s]}^{\mathcal{K}_{d}}\|_{6}.
\]
For the first norm on the right, the bounds in~\eqref{eq-ag-23}
are summable over $d$ with sum at most $Cud_{r}$, uniformly in $i$.
For the last norm, by~\eqref{eq-ag-03} and~\eqref{eq-ag-25}, we have
\[
 \sum_{d\in\mathbb{Z}}\sup_{i}\|Y_{i+h,[s]}-Y_{i+h,[s]}^{\mathcal{K}_{d}}\|_{6}
 \le Cn^{1/4}s^{-1/2}\!
  \sum_{|v|<u}\sum_{|l|<s}\sqrt{\min(\delta_{[s]},\delta_{l})}
 \le Cn^{1/4}u s^{-1/2}\tilde{d}_{s}.
\]
Here $l=h-d-v$ when $k=i+d+v$. Since
$\sum_{i,j=1}^{n}|a_{ij}'|^{2}\le16nb$, it follows that
\[
 \sum_{d=-\infty}^{\infty}\sigma_{V,d}\le C\sqrt{nb}\,n^{1/4}
       \{ud_{r}\sqrt{\delta_{[s]}/s}+\delta_{[r]}us^{-1/2}\tilde{d}_{s}\}.
\]
By Lemma~\ref{sep:match} with $\mathcal{I}_{i,r}$ replaced by $\mathcal{J}_{i}$, and summing over $h$, we obtain
\begin{equation}\label{eq-ag-40}
 \begin{aligned}
 &\sum_{r-s<|h|\le r+s-2}\biggl\|n^{-3/2}\sum_{i,j=1}^{n}V_{ij}Y_{j,[u]}\biggr\|_{2}\\
 &\qquad\le C\sqrt{b}\,n^{-3/4}\delta_{[u]}
 \{\delta_{[r]}\sqrt{s\,\delta_{[s]}}\sqrt{u(r+u)}
                  +ud_{r}\sqrt{s\,\delta_{[s]}}+\delta_{[r]}u\sqrt{s}\, \tilde{d}_{s}\}.
 \end{aligned}
\end{equation}
By the Cauchy--Schwarz inequality, \eqref{eq-ac-01a} and Lemma~\ref{prep:endpoint}, we have
\[
 \begin{gathered}
 \sum_{\substack{s\in\mathcal{R}_{m}\\s\le r}}\sqrt{s\,\delta_{[s]}}
 \le\sqrt{1+\log_{2}r}\,\biggl(\sum_{s\in\mathcal{R}_{m}}s\,\delta_{[s]}\biggr)^{1/2}
 \le C\sqrt{1+\log(2r)},\\
 \sum_{\substack{s\in\mathcal{R}_{m}\\s\le r}}\sqrt{s}\, \tilde{d}_{s}\le C\sqrt{r}\sqrt{1+\log(2r)}.
 \end{gathered}
\]
Since $\sqrt{1+\log(2r)}\le C\sqrt{r}$, by~\eqref{eq-ag-01}, we have
\[
 \begin{aligned}
 \sum_{r,u\in\mathcal{R}_{m}}\delta_{[u]}\delta_{[r]}\sqrt{u(r+u)}\sqrt{1+\log(2r)}
 &\le C,\\
 \sum_{r,u\in\mathcal{R}_{m}}\delta_{[u]}\{ud_{r}+\delta_{[r]}u\sqrt{r}\}\sqrt{1+\log(2r)}
 &\le C.
 \end{aligned}
\]
Hence the sum of the right-hand side of~\eqref{eq-ag-40} over $s\le r$ and $u$ is at most $C\sqrt{b}\,n^{-3/4}\le Cn^{-1/2}$.

\medskip
\noindent\emph{Step 5. Proof of $\|T_{\iota}\|_{2}\le Cn^{-1/2}$.} Let $\alpha,\beta\in\mathcal{A}$ with $\alpha\sim\beta$, and let $\gamma=(j,u)$. Since $Y_{\alpha}$ and $P_{\mathcal{I}_{\alpha}}Y_{\beta}$ are independent and $\mathbb{E}Y_{\alpha}=0$, we have
\[
 \mathbb{E}\{Y_{\alpha}(Y_{\beta}-P_{\mathcal{I}_{\alpha}}Y_{\beta})\}
 =\mathbb{E}(Y_{\alpha} Y_{\beta})=\mu_{\alpha\beta}.
\]
We consider three cases.
\begin{enumerate}
\item[(i)] $\alpha=(i,r)$, $\beta=(i+h,s)$, $s\le r$ and $|h|\le r-s$. Then $\mathcal{I}_{\beta}\subset\mathcal{I}_{\alpha}$, $\mathcal{I}_{\alpha}\cup\mathcal{I}_{\beta}=\mathcal{I}_{i,r}$ and $P_{\mathcal{I}_{\alpha}}Y_{\beta}=\mathbb{E}Y_{\beta}=0$. Hence
\[
 Y_{\alpha}(Y_{\beta}-P_{\mathcal{I}_{\alpha}}Y_{\beta})-\mu_{\alpha\beta}
 =Y_{i,[r]}Y_{i+h,[s]}-\mathbb{E}(Y_{i,[r]}Y_{i+h,[s]}),
\]
and the coefficient in $T_{\iota}$ is $A_{i+\iota h,j}$.
\item[(ii)] $\alpha=(i+h,s)$, $\beta=(i,r)$, $s<r$ and $|h|\le r-s$. Then $\mathcal{I}_{\alpha}\cup\mathcal{I}_{\beta}=\mathcal{I}_{i,r}$,
\[
 Y_{\alpha}(Y_{\beta}-P_{\mathcal{I}_{\alpha}}Y_{\beta})-\mu_{\alpha\beta}
 =\{Y_{i,[r]}Y_{i+h,[s]}-\mathbb{E}(Y_{i,[r]}Y_{i+h,[s]})\}-Y_{i+h,[s]}P_{\mathcal{I}_{i+h,s}}Y_{i,[r]},
\]
and the coefficient in $T_{\iota}$ is $A_{i+(1-\iota)h,j}$.
\item[(iii)] $\{\alpha,\beta\}=\{(i,r),(i+h,s)\}$, $s\le r$ and $r-s<|h|\le r+s-2$. Then $\mathcal{I}_{\alpha}\cup\mathcal{I}_{\beta}=\mathcal{I}_{i,r}\cup\mathcal{I}_{i+h,s}$ and $Y_{\alpha}(Y_{\beta}-P_{\mathcal{I}_{\alpha}}Y_{\beta})-\mu_{\alpha\beta}=B_{i}-\mathbb{E}B_{i}$, where $B_{i}$ is one of the two random variables in Step~4.
\end{enumerate}
Every ordered pair $(\alpha,\beta)$ with $\alpha\sim\beta$ belongs to exactly one of these cases. By~\eqref{eq-ag-35} and~\eqref{eq-ag-39}, applied with $\iota$ and with $1-\iota$, and by Step~4, we have $\|T_{\iota}\|_{2}\le Cn^{-1/2}$.

\medskip
\noindent\emph{Step 6. Proof of $\|V_{\iota}\|_{2}\le Cn^{-1/2}$.} Fix $s,r,u\in\mathcal{R}_{m}$ with $s\le r$, and let $\mu_{i,h}=\mathbb{E}(Y_{i,[r]}Y_{i+h,[s]})$ and
\[
 a_{j}=\sum_{\substack{1\le i\le n,\ h\in\mathbb{Z}\\1\le i+h\le n,\ |h|\le r+s-2}}A_{i+\iota h,j}\mu_{i,h}
 \boldsymbol{1}_{\{\mathcal{I}_{j,u}\cap(\mathcal{I}_{i,r}\cup \mathcal{I}_{i+h,s})=\varnothing\}}.
\]
By~\eqref{eq:conc-shell}, we have $|\mu_{i,h}|\le\|Y_{i,[r]}\|_{2}\|Y_{i+h,[s]}\|_{2}\le C\delta_{[r]}\delta_{[s]}$. For fixed $k=i+\iota h$, there are at most $4r$ pairs $(i,h)$ with $|h|\le r+s-2$. Hence, by~\eqref{eq:conc-bartlett-matrix}, we have
\[
 |a_{j}|
 \le Cr\delta_{[r]}\delta_{[s]}\sum_{k=1}^{n}|A_{kj}|
 \le Cbr\delta_{[r]}\delta_{[s]},\qquad
 \biggl(\sum_{j=1}^{n}a_{j}^{2}\biggr)^{1/2}
 \le Cb\sqrt{n}\,r\,\delta_{[r]}\delta_{[s]}.
\]
For each $0\le a\le2u-2$, the random variables $\{Y_{j,[u]}:j\equiv a\pmod{2u-1}\}$ are independent with mean zero. Hence
\[
 \begin{aligned}
 \biggl\|\sum_{j=1}^{n}a_{j}Y_{j,[u]}\biggr\|_{2}
 &\le\sum_{a=0}^{2u-2}
       \biggl(\sum_{\substack{1\le j\le n\\j\equiv a\,(\mathrm{mod}\,2u-1)}}a_{j}^{2}\,\mathbb{E} Y_{j,[u]}^{2}\biggr)^{1/2}\\
 &\le C\delta_{[u]}\sqrt{u}
       \biggl(\sum_{j=1}^{n}a_{j}^{2}\biggr)^{1/2}
 \le Cb\sqrt{n}\,r\,\delta_{[r]}\delta_{[s]}\sqrt{u}\,\delta_{[u]}.
 \end{aligned}
\]
The same bound holds with $A_{i+\iota h,j}$ replaced by $A_{i+(1-\iota)h,j}$. Since $\mu_{\alpha\beta}=\mu_{\beta\alpha}$, summing over the scales and using~\eqref{eq-ag-01}, we obtain
\[
 \|V_{\iota}\|_{2}
 \le\frac{Cb}{n}\sum_{\substack{s,r,u\in\mathcal{R}_{m}\\s\le r}}r\,\delta_{[r]}\delta_{[s]}\sqrt{u}\,\delta_{[u]}
 \le\frac{Cb}{n}\le Cn^{-1/2}.
\]
By Steps~5 and~6, we have $\|T_{\iota}+V_{\iota}\|_{2}\le\|T_{\iota}\|_{2}+\|V_{\iota}\|_{2}\le Cn^{-1/2}$ for $\iota\in\{0,1\}$. This completes the proof.
\end{proof}

\subsection{Proofs of Lemmas~\ref{lem:weak-interval}--\ref{lem:far-interval}}

For each choice of $W_{*}$ and $W_{*}^{\le q}$ in~\eqref{eq-ad-03}, write
$\nu_{k}=\sqrt{n}\,\Delta_{k}(W_{*}-W_{*}^{\le q})$.
The next lemma bounds the weighted probability that $G_{*}$ lies in a random interval
about $x$ when the numerator and denominator are formed from projected samples.

\begin{lemma}\label{lem:interval-exchange}\label{appendix:intervals}

Let $x\ge0$. Let $\mathcal{D}_{1},\mathcal{D}_{2},\mathcal{J}_{1},\mathcal{J}_{2}\subset\mathbb{Z}$ be such that each of them is a union of at most two intervals of integers, $|\mathcal{D}_{1}\cup\mathcal{D}_{2}|\le4m$ and $|\mathcal{J}_{1}|,|\mathcal{J}_{2}|\le4m$, and let $w_{1},w_{2},w_{1}',w_{2}'\ge0$ with $w_{1}+w_{2}=w_{1}'+w_{2}'=1$. Let
\[
 W_{*}=\sum_{v=1}^{2}w_{v}W_{\mathcal{D}_{v}},\qquad
 Q_{*}=\sum_{u=1}^{2}w_{u}'Q_{\mathcal{J}_{u}},\qquad
 G_{*}=W_{*}-\frac{x}{2}(Q_{*}-1),
\]
and let $\Xi_{k}$, $S_{\mathrm{ex}}$, $B_{\mathrm{ex}}$, $c_{*}$ and $\mathcal{B}_{k}$ be defined as in Lemmas~\ref{prep:score} and~\ref{prep:bad-update} for this $W_{*}$. For a random variable $U$ and a fixed $k$, we write $U'=U^{(k)}$. Let $L_{k}^{*}$, $E_{k}^{\mathrm{mix}}$ and $E_{k}^{*}$ be random variables such that
\begin{equation}\label{eq-ah-01}
 \Delta_{k}Q_{*}=2L_{k}^{*}\Delta_{k}W_{*}+2E_{k}^{\mathrm{mix}}+E_{k}^{*},\qquad k\in\mathbb{Z}.
\end{equation}
Let $V\ge0$, $R\ge0$ and $M\ge0$ be $\mathscr{G}$-measurable random variables with $\mathbb{E}M^{2}<\infty$, and let $j\in\{0,1\}$. Put
\[
 H_{x}=\min(V+xR,1+x/8),\qquad \mathcal{C}=\{|G_{*}-x|\le H_{x}\}.
\]
Let $\kappa_{+}$ and $\kappa_{-}$ be the constants in Lemma~\ref{prep:score} for $W_{*}$ and set $s_{n}=(4\kappa_{+}+\kappa_{-})n^{-1/2}$. As in the proof of Proposition~\ref{prop:random-concentration}, define
\[
 \varphi_{x}(g;h)=
 \begin{cases}
 0,& g\le x-h-s_{n},\\
 g-x+h+s_{n},& x-h-s_{n}<g<x+h+s_{n},\\
 2(h+s_{n}),& g\ge x+h+s_{n},
 \end{cases}
 \qquad g\in\mathbb{R},\quad h\ge0,
\]
and put $\varphi_{*}=\varphi_{x}(G_{*};H_{x})$.
Define
\begin{align}
 J_{1}
 &=\frac{1}{n}\sum_{k\in \mathcal{N}_{q}}\mathbb{E}\bigl[M(1+|W_{*}|)^{j}(1+|W_{*}|+|W_{*}'|)^{2}(L_{k}^{*})^{2}\bigr],\label{eq-ah-02}\\
 J_{2}
 &=\sum_{k\in\mathbb{Z}}\mathbb{E}\bigl[M(1+|W_{*}|)^{j}(1+|W_{*}|+|W_{*}'|)|\Xi_{k}|(|E_{k}^{\mathrm{mix}}|+|E_{k}^{*}|)\bigr],\label{eq-ah-03}\\
 J_{3}
 &=\frac{1}{n}\sum_{k\in\mathbb{Z}}\mathbb{E}\bigl[M(1+|W_{*}|)^{j}(1+|\nu_{k}|)\boldsymbol{1}_{\mathcal{B}_{k}}\{1+(1+|W_{*}|+|W_{*}'|)|L_{k}^{*}|\}\bigr],
 \label{eq-ah-04}\\
 J_{4}
 &=\sum_{k\in\mathbb{Z}}\mathbb{E}\bigl[M(1+|W_{*}|)^{j}|\Xi_{k}|
       \{|\Delta_{k}V|+(1+|W_{*}|+|W_{*}'|)|\Delta_{k}R|\}\bigr],\label{eq-ah-05}\\
 J_{5}
 &=\sum_{k\in\mathbb{Z}}\mathbb{E}\bigl[|\Xi_{k}|\bigl\{M|\Delta_{k}(1+|W_{*}|)^{j}|+|\Delta_{k}M|(1+|W_{*}'|)^{j}\bigr\}\varphi_{*}'\bigr].\label{eq-ah-06}
\end{align}
Then, for sufficiently large $n$, we have
\begin{equation}\label{eq-ah-07}
 \begin{aligned}
 \mathbb{E}[M(1+|W_{*}|)^{j}\boldsymbol{1}_{\mathcal{C}}]
 \le C\bigl\{&|\mathbb{E}[S_{\mathrm{ex}}M(1+|W_{*}|)^{j}\varphi_{*}]|
   +J_{1}+J_{2}+J_{3}+J_{4}+J_{5}\\
   &+\mathbb{E}[M(1+|W_{*}|)^{j}\boldsymbol{1}_{\{B_{\mathrm{ex}}<c_{*}\}}]\bigr\},
 \end{aligned}
\end{equation}
and
\begin{equation}\label{eq-ah-08}
 \varphi_{*}\le C(V+R)(1+|W_{*}|)+Cs_{n}.
\end{equation}
Moreover, let $l\ge1$ and let $G_{a}=W_{a}-x(Q_{a}-1)/2$, $1\le a\le l$, where $W_{a}$ and $Q_{a}$ are random variables such that $Q_{a}\ge0$, $|W_{a}-W_{*}|\le V$ and $|Q_{a}-Q_{*}|\le2R$. Let $\mathcal{H}(x)=\{x\in\operatorname{co}\{G_{1},\ldots,G_{l}\}\}$. Then
\begin{align}
 \mathbb{E}[M\boldsymbol{1}_{\mathcal{H}(x)}]
 &\le \mathbb{E}[M\boldsymbol{1}_{\mathcal{C}}]+C\mathbb{E}[M(V+R)],\label{eq-ah-09}\\
 x\mathbb{E}[M\boldsymbol{1}_{\mathcal{H}(x)}]
 &\le C\mathbb{E}[M(1+|W_{*}|)\boldsymbol{1}_{\mathcal{C}}]
    +C\mathbb{E}[M(1+|W_{*}|)(V+R)]+C\mathbb{E}[MV].\label{eq-ah-10}
\end{align}
\end{lemma}
\begin{proof}

Since $Q_{\mathcal{J}_{u}}\ge0$, we have $Q_{*}\ge0$. We first note the following property of $\varphi_{x}$. Let $g=w-x(q-1)/2$ with $q\ge0$, and let $0\le h\le1+x/8$ and $|a|\le s_{n}$. If $\varphi_{x}(g+a;h)>0$, then
\begin{equation}\label{eq-ah-11}
 w=g+\frac{x}{2}(q-1)>\frac{x}{2}-h-s_{n}-a\ge\frac{3x}{8}-1-2s_{n},
 \qquad\text{and hence}\quad x\le C(1+|w|).
\end{equation}
Moreover, $\varphi_{x}(\cdot;h)$ is nondecreasing, $|\varphi_{x}(g;h)-\varphi_{x}(g';h')|\le|g-g'|+2|h-h'|$, and
\begin{equation}\label{eq-ah-12}
 \varphi_{x}(g+a;h)-\varphi_{x}(g;h)=a\quad\text{if }|g-x|\le h\text{ and }|a|\le s_{n}.
\end{equation}
By~\eqref{eq-ah-11}, we have $x\le C(1+|W_{*}|)$ on $\{\varphi_{*}>0\}$. In particular, $x\le C(1+|W_{*}|)$ on $\mathcal{C}$, since $\mathcal{C}\subset\{\varphi_{*}>0\}$. Since $\varphi_{*}\le2(H_{x}+s_{n})\le2(V+xR)+2s_{n}$, this proves~\eqref{eq-ah-08}.

Let $\Psi=M(1+|W_{*}|)^{j}\varphi_{*}$. For each fixed $x$, the bound
$\varphi_{*}\le2(1+x/8+s_{n})$, the condition $\mathbb{E}M^{2}<\infty$ and the
$L^{2}$ bound for $W_{*}$ in Lemma~\ref{lem:denominator-interface} give $\mathbb{E}|\Psi|<\infty$.
Since $\Psi$ is $\mathscr{G}$-measurable, the same interchange of $\varepsilon_{k}$
and $\varepsilon_{k}'$ used in~\eqref{eq-ad-15}, applied to $W_{*}^{\le q}$, gives
\begin{equation}\label{eq-ah-13}
 \mathbb{E}[S_{\mathrm{ex}}M(1+|W_{*}|)^{j}\varphi_{*}]
 =\frac{1}{2}\sum_{k\in\mathbb{Z}}\mathbb{E}\bigl[\Xi_{k}\Delta_{k}\{M(1+|W_{*}|)^{j}\varphi_{*}\}\bigr].
\end{equation}
Moreover,
\begin{equation}\label{eq-ah-14}
 \begin{aligned}
 \Delta_{k}\{M(1+|W_{*}|)^{j}\varphi_{*}\}
 &=M(1+|W_{*}|)^{j}\Delta_{k}\varphi_{*}
 +M\Delta_{k}(1+|W_{*}|)^{j}\,\varphi_{*}'\\
 &\quad+(1+|W_{*}'|)^{j}\Delta_{k}M\,\varphi_{*}'.
 \end{aligned}
\end{equation}
By~\eqref{eq-ah-13}, \eqref{eq-ah-14} and~\eqref{eq-ah-06}, we have
\begin{equation}\label{eq-ah-15}
 \frac{1}{2}\sum_{k\in\mathbb{Z}}\mathbb{E}[\Xi_{k}M(1+|W_{*}|)^{j}\Delta_{k}\varphi_{*}]
 \le|\mathbb{E}[S_{\mathrm{ex}}M(1+|W_{*}|)^{j}\varphi_{*}]|+J_{5}.
\end{equation}

To separate the change in $G_{*}$ from the change in $H_{x}$, write
\begin{equation}\label{eq-ah-16}
 \Delta_{k}\varphi_{*}
 =\{\varphi_{x}(G_{*}';H_{x})-\varphi_{x}(G_{*};H_{x})\}
  +\{\varphi_{x}(G_{*}';H_{x}')-\varphi_{x}(G_{*}';H_{x})\}.
\end{equation}
Since $|\Delta_{k}H_{x}|\le|\Delta_{k}V|+x|\Delta_{k}R|$, and since $x\le C(1+|W_{*}'|)\le C(1+|W_{*}|+|W_{*}'|)$ if $\varphi_{x}(G_{*}';H_{x}')\ne\varphi_{x}(G_{*}';H_{x})$ by~\eqref{eq-ah-11}, we have
\begin{equation}\label{eq-ah-17}
 |\Xi_{k}||\varphi_{x}(G_{*}';H_{x}')-\varphi_{x}(G_{*}';H_{x})|
 \le C|\Xi_{k}|\{|\Delta_{k}V|+(1+|W_{*}|+|W_{*}'|)|\Delta_{k}R|\}.
\end{equation}
Let $a_{k}=(1-xL_{k}^{*})\Delta_{k}W_{*}$. By~\eqref{eq-ah-01}, we have
\begin{equation}\label{eq-ah-18}
 \Delta_{k}G_{*}=a_{k}-xE_{k}^{\mathrm{mix}}-xE_{k}^{*}/2.
\end{equation}
If $\varphi_{x}(G_{*}';H_{x})\ne\varphi_{x}(G_{*};H_{x})$, then $x\le C(1+|W_{*}|+|W_{*}'|)$ by~\eqref{eq-ah-11}. We consider three cases.

(i) On $\mathcal{A}_{1,k}=\{\Xi_{k}\ne0\}\cap\mathcal{B}_{k}^{c}\cap\{|xL_{k}^{*}|\le1/4\}$, by Lemma~\ref{prep:bad-update}, we have $\Xi_{k}\Delta_{k}W_{*}\ge\tfrac{1}{2}\Xi_{k}\Delta_{k}W_{*}^{\le q}\ge0$ and $|\Delta_{k}W_{*}|\le(2\kappa_{+}+\kappa_{-}/2)n^{-1/2}$. Hence $\Xi_{k}a_{k}\ge\tfrac{3}{8}\Xi_{k}\Delta_{k}W_{*}^{\le q}$ and $|a_{k}|<s_{n}$. Since $\varphi_{x}(\cdot;H_{x})$ is nondecreasing, by~\eqref{eq-ah-12}, we have
\[
 \Xi_{k}\{\varphi_{x}(G_{*}+a_{k};H_{x})-\varphi_{x}(G_{*};H_{x})\}
 \ge\tfrac{3}{8}\,\Xi_{k}\Delta_{k}W_{*}^{\le q}\,\boldsymbol{1}_{\mathcal{C}}.
\]
If $\varphi_{x}(G_{*}';H_{x})\ne\varphi_{x}(G_{*}+a_{k};H_{x})$, one of the two values is positive. Applying~\eqref{eq-ah-11} to $(G_{*}',0)$ or $(G_{*},a_{k})$, respectively, gives $x\le C(1+|W_{*}|+|W_{*}'|)$. Also, $\varphi_{x}(\cdot;H_{x})$ is 1-Lipschitz. Thus, on the event where the two values differ, \eqref{eq-ah-18} gives
\[
 \begin{aligned}
 |\varphi_{x}(G_{*}';H_{x})-\varphi_{x}(G_{*}+a_{k};H_{x})|
 &\le x(|E_{k}^{\mathrm{mix}}|+|E_{k}^{*}|/2)\\
 &\le C(1+|W_{*}|+|W_{*}'|)(|E_{k}^{\mathrm{mix}}|+|E_{k}^{*}|).
 \end{aligned}
\]

The resulting upper bound for the absolute difference also holds when the two values agree.

(ii) On $\mathcal{A}_{2,k}=\{\Xi_{k}\ne0\}\cap\mathcal{B}_{k}^{c}\cap\{|xL_{k}^{*}|>1/4\}$, by Lemmas~\ref{prep:score} and~\ref{prep:bad-update}, we have $0\le\Xi_{k}\Delta_{k}W_{*}^{\le q}\le C/n$ and $|\Xi_{k}\Delta_{k}W_{*}|\le C/n$. Since $(1+|u|)\boldsymbol{1}_{\{|u|>1/4\}}\le20u^{2}$ and $x\le C(1+|W_{*}|)$ on $\mathcal{C}$, by~\eqref{eq-ah-18}, we have
\[
 \begin{aligned}
 |\Xi_{k}||\varphi_{x}(G_{*}';H_{x})-\varphi_{x}(G_{*};H_{x})|
 &\le\frac{C}{n}(1+|W_{*}|+|W_{*}'|)^{2}(L_{k}^{*})^{2}\\
 &\quad+C(1+|W_{*}|+|W_{*}'|)|\Xi_{k}|(|E_{k}^{\mathrm{mix}}|+|E_{k}^{*}|),\\
 \Xi_{k}\Delta_{k}W_{*}^{\le q}\,\boldsymbol{1}_{\mathcal{C}}
 &\le\frac{C}{n}(1+|W_{*}|+|W_{*}'|)^{2}(L_{k}^{*})^{2}.
 \end{aligned}
\]

(iii) On $\{\Xi_{k}\ne0\}\cap\mathcal{B}_{k}$, by Lemma~\ref{prep:bad-update}, $|\Xi_{k}\Delta_{k}W_{*}|\le Cn^{-1}(1+|\nu_{k}|)$. Hence, by~\eqref{eq-ah-18}, we have
\[
 \begin{aligned}
 |\Xi_{k}||\varphi_{x}(G_{*}';H_{x})-\varphi_{x}(G_{*};H_{x})|
 &\le\frac{C}{n}(1+|\nu_{k}|)\{1+(1+|W_{*}|+|W_{*}'|)|L_{k}^{*}|\}\\
 &\quad+C(1+|W_{*}|+|W_{*}'|)|\Xi_{k}|(|E_{k}^{\mathrm{mix}}|+|E_{k}^{*}|),\\
 \Xi_{k}\Delta_{k}W_{*}^{\le q}\,\boldsymbol{1}_{\mathcal{C}}
 &\le\frac{C}{n}(1+|\nu_{k}|).
 \end{aligned}
\]
If $\Xi_{k}=0$, both the test function difference multiplied by $\Xi_{k}$ and $\Xi_{k}\Delta_{k}W_{*}^{\le q}$ vanish. Combining the three cases, and recalling that $\Xi_{k}=0$ for $k\notin\mathcal{N}_{q}$, we obtain
\begin{equation}\label{eq-ah-19}
 \begin{aligned}
 &\Xi_{k}\{\varphi_{x}(G_{*}';H_{x})-\varphi_{x}(G_{*};H_{x})\}\\
 &\qquad\ge\tfrac{3}{8}\,\Xi_{k}\Delta_{k}W_{*}^{\le q}\,\boldsymbol{1}_{\mathcal{C}}
  -\frac{C}{n}(1+|W_{*}|+|W_{*}'|)^{2}(L_{k}^{*})^{2}\boldsymbol{1}_{\{k\in\mathcal{N}_{q}\}}\\
 &\qquad\quad-C(1+|W_{*}|+|W_{*}'|)|\Xi_{k}|(|E_{k}^{\mathrm{mix}}|+|E_{k}^{*}|)\\
 &\qquad\quad-\frac{C}{n}(1+|\nu_{k}|)\boldsymbol{1}_{\mathcal{B}_{k}}\{1+(1+|W_{*}|+|W_{*}'|)|L_{k}^{*}|\}.
 \end{aligned}
\end{equation}

We now sum the lower bound in~\eqref{eq-ah-19}. Since $M$, $W_{*}$ and $\boldsymbol{1}_{\mathcal{C}}$ are $\mathscr{G}$-measurable and $B_{\mathrm{ex}}=\sum_{k\in\mathbb{Z}}\mathbb{E}(\Xi_{k}\Delta_{k}W_{*}^{\le q}\mid\mathscr{G})\ge0$, we have
\[
 \begin{aligned}
 \sum_{k\in\mathbb{Z}}\mathbb{E}[M(1+|W_{*}|)^{j}\,\Xi_{k}\Delta_{k}W_{*}^{\le q}\,\boldsymbol{1}_{\mathcal{C}}]
 &=\mathbb{E}[M(1+|W_{*}|)^{j}B_{\mathrm{ex}}\boldsymbol{1}_{\mathcal{C}}]\\
 &\ge c_{*}\mathbb{E}[M(1+|W_{*}|)^{j}\boldsymbol{1}_{\mathcal{C}}]\\
 &\quad-c_{*}\mathbb{E}[M(1+|W_{*}|)^{j}\boldsymbol{1}_{\{B_{\mathrm{ex}}<c_{*}\}}].
 \end{aligned}
\]
Multiplying~\eqref{eq-ah-19} and~\eqref{eq-ah-17} by $M(1+|W_{*}|)^{j}$, taking expectations and summing over $k$, by~\eqref{eq-ah-16} we obtain
\[
 \begin{aligned}
 \tfrac{3}{8}c_{*}\mathbb{E}[M(1+|W_{*}|)^{j}\boldsymbol{1}_{\mathcal{C}}]
 &\le\sum_{k\in\mathbb{Z}}\mathbb{E}[\Xi_{k}M(1+|W_{*}|)^{j}\Delta_{k}\varphi_{*}]
 +C\{J_{1}+J_{2}+J_{3}+J_{4}\}\\
 &\quad+c_{*}\mathbb{E}[M(1+|W_{*}|)^{j}\boldsymbol{1}_{\{B_{\mathrm{ex}}<c_{*}\}}].
 \end{aligned}
\]
Together with~\eqref{eq-ah-15}, this proves~\eqref{eq-ah-07}.

To deduce~\eqref{eq-ah-09} and~\eqref{eq-ah-10}, let $\mathcal{O}=\{V>1/2\}\cup\{R>1/16\}$. Then $\boldsymbol{1}_{\mathcal{O}}\le16(V+R)$, and $H_{x}=V+xR$ on $\mathcal{O}^{c}$. Since $|G_{a}-G_{*}|\le V+xR$ for $1\le a\le l$, we have $|G_{*}-x|\le V+xR$ on $\mathcal{H}(x)$. Hence $\mathcal{H}(x)\cap\mathcal{O}^{c}\subset\mathcal{C}$, and~\eqref{eq-ah-09} follows. Next, on $\mathcal{H}(x)$, there exist $\lambda_{a}\ge0$ with $\sum_{a=1}^{l}\lambda_{a}=1$ and $x=\sum_{a=1}^{l}\lambda_{a}G_{a}$. Since $Q_{a}\ge0$, we have $x\le\sum_{a=1}^{l}\lambda_{a}W_{a}+x/2$, and hence
\begin{equation}\label{eq-ah-20}
 x\le2(|W_{*}|+V)\le2(1+|W_{*}|+V)\quad\text{on }\mathcal{H}(x).
\end{equation}
Therefore,
\[
 \begin{aligned}
 xM\boldsymbol{1}_{\mathcal{H}(x)\cap\mathcal{O}}
 &\le2M(1+|W_{*}|)\boldsymbol{1}_{\mathcal{O}}+2MV
 \le CM(1+|W_{*}|)(V+R)+2MV,\\
 xM\boldsymbol{1}_{\mathcal{H}(x)\cap\mathcal{O}^{c}}
 &\le3M(1+|W_{*}|)\boldsymbol{1}_{\mathcal{C}}.
 \end{aligned}
\]
This proves~\eqref{eq-ah-10}.
\end{proof}

Now, we give the proofs of Lemmas \ref{lem:weak-interval}--\ref{lem:far-interval}.
\begin{proof}[Proof of Lemma~\ref{lem:weak-interval}]
Let $(M,\mathcal{D})$, $L$ and $\mathcal{E}(x)$ be as in Lemma~\ref{lem:weak-interval}. Replacing all $X_{i}$ by $-X_{i}$ changes the signs of $W$, its projections, $\xi_{\alpha}$, $\eta_{\alpha\beta}$ and $L$, and leaves $Q$, its projections and $M$ unchanged. With $x$ replaced by $-x$, each point in either interval is therefore replaced by its negative, and the event of containing $x$ becomes the event of containing $-x$. Thus it suffices to consider $x\ge0$. Let $n$ be sufficiently large. We fix a pair $\alpha\preceq\beta$, and write $\alpha=(i,s)$ and $\beta=(i',r)$.

We first estimate the $L^{3/2}$, $L^{2}$ and $L^{12/5}$ norms of $M$. By~\eqref{eq:conc-shell} and Jensen's inequality, we have $|\xi_{\alpha}|+|\eta_{\beta\alpha}|\le C/s$. For $p\ge3$ we have $\|T\|_{p}\le\|T\|_{\infty}^{1-3/p}\|T\|_{3}^{3/p}$. Taking $p=6,12$ and using~\eqref{eq-ag-04}, we have
\[
 \|\xi_{\alpha}\|_{6}+\|\eta_{\beta\alpha}\|_{6}\le Cs^{-1/2}\delta_{[s]}^{1/2}n^{-1/4},\qquad
 \|\xi_{\alpha}\|_{12}+\|\eta_{\beta\alpha}\|_{12}\le Cs^{-3/4}\delta_{[s]}^{1/4}n^{-1/8}.
\]
By H\"{o}lder's inequality and $\|M-\mathbb{E}M\|_{p}\le2\|M\|_{p}$, we have
\begin{equation}\label{eq-ah-21}
 \begin{gathered}
 \|M\|_{3/2}\le C\delta_{[s]}n^{-1/2}\|\eta_{\alpha\beta}\|_{3},\\
 \|M\|_{2}\le\frac{C\delta_{[s]}^{1/2}\|\eta_{\alpha\beta}\|_{3}}{s^{1/2}n^{1/4}},\qquad
 \|M\|_{12/5}\le\frac{C\delta_{[s]}^{1/4}\|\eta_{\alpha\beta}\|_{3}}{s^{3/4}n^{1/8}}.
 \end{gathered}
\end{equation}
The set $\mathcal{R}_{m}$ has at most $C\ell_{m}$ elements. Hence, by~\eqref{eq-ac-01a} and H\"{o}lder's inequality, we have $\sum_{s\in\mathcal{R}_{m}}(s\,\delta_{[s]})^{\eta}\le C\ell_{m}^{1-\eta}$ for $0<\eta\le1$. For fixed $s$, the number of $\alpha=(i,s)\in\mathcal{A}$ is $n$.
For example, the $L^{2}$ bound in~\eqref{eq-ah-21} and the sum over $\beta$ in~\eqref{eq-ag-06} give
\[
 \sum_{\alpha\preceq\beta}\|M\|_{2}\,r^{a}
 \le Cn^{1/4}\sum_{r\in\mathcal{R}_{m}}r^{a}d_{r}
        \sum_{\substack{s\in\mathcal{R}_{m}\\s\le r}}(s\delta_{[s]})^{1/2}.
\]
Taking the $L^{3/2}$ and $L^{12/5}$ bounds instead replaces
$n^{1/4}(s\delta_{[s]})^{1/2}$ by $s\delta_{[s]}$ and
$n^{3/8}(s\delta_{[s]})^{1/4}$, respectively. Hence, for every $a\ge0$, we obtain
\begin{equation}\label{eq-ah-22}
 \begin{gathered}
 \sum_{\alpha\preceq\beta}\|M\|_{3/2}\,r^{a}\le C\sum_{r\in\mathcal{R}_{m}}r^{a}d_{r},\qquad
 \sum_{\alpha\preceq\beta}\|M\|_{2}\,r^{a}\le Cn^{1/4}\ell_{m}^{1/2}\sum_{r\in\mathcal{R}_{m}}r^{a}d_{r},\\
 \sum_{\alpha\preceq\beta}\|M\|_{12/5}\,r^{a}\le Cn^{3/8}\ell_{m}^{3/4}\sum_{r\in\mathcal{R}_{m}}r^{a}d_{r}.
 \end{gathered}
\end{equation}
In particular, by~\eqref{eq-ag-01}, we have
\begin{equation}\label{eq-ah-23}
 \sum_{\alpha\preceq\beta}\|M\|_{3/2}\le C,\qquad
 \sum_{\alpha\preceq\beta}\|M\|_{3/2}\sqrt{r/n}\le Cn^{-1/2}.
\end{equation}

We apply Lemma~\ref{lem:interval-exchange} with $W_{*}=W_{\mathcal{I}_{\alpha}\cup\mathcal{I}_{\beta}}$ and $Q_{*}=Q_{\mathcal{I}_{\alpha}\cup\mathcal{I}_{\beta}}$. With $L_{k}^{\mathcal{D}}$ and $E_{k}^{\mathcal{D}}$ given by~\eqref{eq:midpoint-construction}, Lemma~\ref{prep:midpoint} gives~\eqref{eq-ah-01} with $L_{k}^{*}=L_{k}^{\mathcal{I}_{\alpha}\cup\mathcal{I}_{\beta}}$, $E_{k}^{\mathrm{mix}}=0$ and $E_{k}^{*}=E_{k}^{\mathcal{I}_{\alpha}\cup\mathcal{I}_{\beta}}$. Let $\Xi_{k}$, $S_{\mathrm{ex}}$, $B_{\mathrm{ex}}$, $\mathcal{B}_{k}$ and $\omega_{k}$ be as in Lemmas~\ref{prep:score} and~\ref{prep:bad-update} for this $W_{*}$. Let
\begin{equation}\label{eq-ah-24}
 V=|W-W_{\mathcal{I}_{\alpha}\cup\mathcal{I}_{\beta}}|+|W_{\mathcal{D}}-W_{\mathcal{I}_{\alpha}\cup\mathcal{I}_{\beta}}|,\qquad
 R=\tfrac{1}{2}|Q-Q_{\mathcal{I}_{\alpha}\cup\mathcal{I}_{\beta}}|+\tfrac{1}{2}|Q_{\mathcal{D}}-Q_{\mathcal{I}_{\alpha}\cup\mathcal{I}_{\beta}}|.
\end{equation}
Note that $G_{x}-(W-W_{\mathcal{D}})=W_{\mathcal{D}}-x(Q-1)/2$, and that $Q\ge0$ and $Q_{\mathcal{D}}\ge0$. Hence $G_{x}$, $G_{\mathcal{I}_{\alpha}\cup\mathcal{I}_{\beta}}$, $G_{\mathcal{D}}$ and $G_{x}-(W-W_{\mathcal{D}})$ satisfy the conditions on $G_{a}$ in Lemma~\ref{lem:interval-exchange}, and each of the two events $\mathcal{E}(x)$ is of the form $\mathcal{H}(x)$. Since $\mathcal{D}\subset\mathcal{I}_{\alpha}\cup\mathcal{I}_{\beta}$ and $|\mathcal{I}_{\alpha}\cup\mathcal{I}_{\beta}|\le4r$, by Lemma~\ref{prep:cross}, applied to $\xi$ and to $P_{\mathcal{D}}\xi$, we have
\begin{equation}\label{eq-ah-25}
 \|V+R\|_{3}\le C\sqrt{r/n}.
\end{equation}
For the first inequality of Lemma~\ref{lem:weak-interval}, we take $j=0$, $U=1$ and $\vartheta=1$. For the second inequality, we take $j=1$, $U=|L|$ and $\vartheta=n^{-1/4}$. In both cases, we apply Lemma~\ref{lem:interval-exchange} with $|M|U$ in place of $M$. For each fixed $n$, the summands $\xi_{\alpha}$ are bounded by~\eqref{eq:conc-shell}. Their projections and the finite row sums defining $L$ are therefore bounded. In particular, $\mathbb{E}(|M|U)^{2}<\infty$.

Note that $M$ is a function of $\{\varepsilon_{l},l\in\mathcal{I}_{\alpha}\cup\mathcal{I}_{\beta}\}$, and that $\Xi_{k}=0$ for $k\in\mathcal{I}_{\alpha}\cup\mathcal{I}_{\beta}$, since $\Delta_{k}W_{\mathcal{I}_{\alpha}\cup\mathcal{I}_{\beta}}^{\le q}=0$. For $k\notin\mathcal{I}_{\alpha}\cup\mathcal{I}_{\beta}$, the random variables $W_{*}$, $W_{*}'$, $S_{\mathrm{ex}}$, $B_{\mathrm{ex}}$, $U$, $U'$, $\nu_{k}$, $L_{k}^{\mathcal{I}_{\alpha}\cup\mathcal{I}_{\beta}}$, $E_{k}^{\mathcal{I}_{\alpha}\cup\mathcal{I}_{\beta}}$ and $\Delta_{k}(P_{\mathcal{I}_{\alpha}\cup\mathcal{I}_{\beta}}\xi)$ are functions of $\{\varepsilon_{l},\varepsilon_{l}',l\notin\mathcal{I}_{\alpha}\cup\mathcal{I}_{\beta}\}$, and hence are independent of $M$. Below, $\Omega$ denotes a nonnegative function of $\{\varepsilon_{l},\varepsilon_{l}',l\notin\mathcal{I}_{\alpha}\cup\mathcal{I}_{\beta}\}$ with $\|\Omega\|_{p}\le C_{p}$ for every $p\ge1$, which may be different in different places. For example, $1+|W_{*}|$, $1+|W_{*}|+|W_{*}'|$ and $|S_{\mathrm{ex}}|$ are of this form. For $U=|L|$, apply~\eqref{eq-af-04} to the row of $A$ in~\eqref{eq-ae-05}, retaining precisely the windows disjoint from $\mathcal{I}_{\alpha}\cup\mathcal{I}_{\beta}$. This gives $\|U\|_{4}\le Cn^{-1/4}$, $\|U\|_{6}\le Cn^{-1/6}$ and $\|U\|_{8}\le Cn^{-1/8}$. Also $\|L_{k}^{\mathcal{I}_{\alpha}\cup\mathcal{I}_{\beta}}\|_{8}\le Cn^{-1/8}$ by Lemma~\ref{prep:midpoint}. For $U=1$ the three norms of $U$ equal one. Using $\|U\Omega\|_{3}\le\|U\|_{4}\|\Omega\|_{12}$ in both cases, we have
\begin{equation}\label{eq-ah-26}
 \|U\Omega\|_{p}\le C_{p}\vartheta\quad(1\le p\le3),\qquad
 \|U\|_{6}\le C\vartheta^{2/3},\qquad
 \|U\|_{8}\|L_{k}^{\mathcal{I}_{\alpha}\cup\mathcal{I}_{\beta}}\|_{8}\le C\vartheta,
\end{equation}
and, since $M$ is independent of $(U,\Omega)$, we have
\begin{equation}\label{eq-ah-27}
 \|MU\Omega\|_{p}=\|M\|_{p}\|U\Omega\|_{p}\le C_{p}\vartheta\|M\|_{p},\qquad 1\le p\le3.
\end{equation}

We estimate the terms in~\eqref{eq-ah-07}, starting with the expectation involving $S_{\mathrm{ex}}$. By~\eqref{eq-ah-08}, \eqref{eq-ah-27}, \eqref{eq-ah-25} and $s_{n}\le Cn^{-1/2}$, we have
\begin{equation}\label{eq-ah-28}
 \begin{aligned}
 |\mathbb{E}[S_{\mathrm{ex}}|M|U(1+|W_{*}|)^{j}\varphi_{*}]|
 &\le C\|MU\Omega\|_{3/2}\|V+R\|_{3}+Cs_{n}\|MU\Omega\|_{1}\\
 &\le C\vartheta\|M\|_{3/2}\{\sqrt{r/n}+n^{-1/2}\}.
 \end{aligned}
\end{equation}
Since $M$ is independent of $(U,\Omega,L_{k}^{\mathcal{I}_{\alpha}\cup\mathcal{I}_{\beta}},E_{k}^{\mathcal{I}_{\alpha}\cup\mathcal{I}_{\beta}},B_{\mathrm{ex}})$, by H\"{o}lder's inequality, Lemma~\ref{prep:midpoint}, Lemma~\ref{prep:score}, \eqref{eq-ah-26}, $|\Xi_{k}|\le Cn^{-1/2}$ and $b=\lfloor\sqrt{n}\rfloor$, we have
\begin{equation}\label{eq-ah-29}
 \begin{aligned}
 J_{1}&\le\frac{\mathbb{E}|M|}{n}\sum_{k\in \mathcal{N}_{q}}
 \|U\|_{3}\|L_{k}^{\mathcal{I}_{\alpha}\cup\mathcal{I}_{\beta}}\|_{4}^{2}\|\Omega\|_{6}\le C\vartheta n^{-1/2}\,\mathbb{E}|M|,\\
 J_{2}&\le Cn^{-1/2}\,\mathbb{E}|M|
      \sum_{k\in\mathbb{Z}}\|U\Omega\|_{2}\|E_{k}^{\mathcal{I}_{\alpha}\cup\mathcal{I}_{\beta}}\|_{2}
 \le C\vartheta\ell_{m} n^{-2/3}\,\mathbb{E}|M|,
 \end{aligned}
\end{equation}
and
\begin{equation}\label{eq-ah-30}
 \mathbb{E}[|M|U(1+|W_{*}|)^{j}\boldsymbol{1}_{\{B_{\mathrm{ex}}<c_{*}\}}]
 \le\mathbb{E}|M|\,\|U\Omega\|_{2}\,\mathbb{P}(B_{\mathrm{ex}}<c_{*})^{1/2}
 \le C\vartheta n^{-1/2}\,\mathbb{E}|M|.
\end{equation}
Since $M$ is independent of $(U,\Omega,\nu_{k},L_{k}^{\mathcal{I}_{\alpha}\cup\mathcal{I}_{\beta}})$, by~\eqref{eq-ad-10} with $p=3$ and $\gamma=2$, \eqref{eq-ah-26} and $d_{>q}\le Cn^{-1/4}$, we have
\begin{equation}\label{eq-ah-31}
 \begin{aligned}
 J_{3}&\le C\,\mathbb{E}|M|\,\sup_{k\in\mathbb{Z}}\bigl\|U(1+|W_{*}|)^{j}\{1+(1+|W_{*}|+|W_{*}'|)|L_{k}^{\mathcal{I}_{\alpha}\cup\mathcal{I}_{\beta}}|\}\bigr\|_{3}\,d_{>q}^{2}\\
 &\le C\vartheta n^{-1/2}\,\mathbb{E}|M|.
 \end{aligned}
\end{equation}
Since $\ell_{m} n^{-1/6}\le C$ and $\mathbb{E}|M|\le\|M\|_{3/2}$, by~\eqref{eq-ah-28}--\eqref{eq-ah-31} and~\eqref{eq-ah-23}, we have
\begin{equation}\label{eq-ah-32}
 \begin{aligned}
 \sum_{\alpha\preceq\beta}\bigl\{&|\mathbb{E}[S_{\mathrm{ex}}|M|U(1+|W_{*}|)^{j}\varphi_{*}]|+J_{1}+J_{2}+J_{3}\\
 &+\mathbb{E}[|M|U(1+|W_{*}|)^{j}\boldsymbol{1}_{\{B_{\mathrm{ex}}<c_{*}\}}]\bigr\}\le C\vartheta n^{-1/2}.
 \end{aligned}
\end{equation}

To bound $J_{4}$, let $\mathcal{D}'$ denote either $\varnothing$ or $\mathcal{D}$. Then $W_{\varnothing}=W$ and $Q_{\varnothing}=Q$. By~\eqref{eq-ah-24}, $|\Delta_{k}V|$ and $2|\Delta_{k}R|$ are at most the sums of $|\Delta_{k}(W_{\mathcal{D}'}-W_{\mathcal{I}_{\alpha}\cup\mathcal{I}_{\beta}})|$ and $|\Delta_{k}(Q_{\mathcal{D}'}-Q_{\mathcal{I}_{\alpha}\cup\mathcal{I}_{\beta}})|$ over $\mathcal{D}'\in\{\varnothing,\mathcal{D}\}$, respectively. Since $\Xi_{k}=0$ for $k\in\mathcal{I}_{\alpha}\cup\mathcal{I}_{\beta}$, we have
\begin{equation}\label{eq-ah-33}
 \begin{aligned}
 J_{4}\le\sum_{\mathcal{D}'\in\{\varnothing,\mathcal{D}\}}\ \sum_{k\notin\mathcal{I}_{\alpha}\cup\mathcal{I}_{\beta}}
 \mathbb{E}\bigl[|M|U\Omega|\Xi_{k}|\{&|\Delta_{k}(W_{\mathcal{D}'}-W_{\mathcal{I}_{\alpha}\cup\mathcal{I}_{\beta}})|\\
 &+|\Delta_{k}(Q_{\mathcal{D}'}-Q_{\mathcal{I}_{\alpha}\cup\mathcal{I}_{\beta}})|\}\bigr].
 \end{aligned}
\end{equation}
Let $\mathcal{D}'\in\{\varnothing,\mathcal{D}\}$ and $k\notin\mathcal{I}_{\alpha}\cup\mathcal{I}_{\beta}$. By~\eqref{eq-ad-04}, applied to $\mathcal{D}'$ and to $\mathcal{I}_{\alpha}\cup\mathcal{I}_{\beta}$, we have
\begin{equation}\label{eq-ah-34}
 \begin{aligned}
 \Delta_{k}(Q_{\mathcal{D}'}-Q_{\mathcal{I}_{\alpha}\cup\mathcal{I}_{\beta}})
 &=2(L_{k}^{\mathcal{D}'}-L_{k}^{\mathcal{I}_{\alpha}\cup\mathcal{I}_{\beta}})\Delta_{k}W_{\mathcal{I}_{\alpha}\cup\mathcal{I}_{\beta}}
 +2L_{k}^{\mathcal{D}'}\Delta_{k}(W_{\mathcal{D}'}-W_{\mathcal{I}_{\alpha}\cup\mathcal{I}_{\beta}})\\
 &\quad+E_{k}^{\mathcal{D}'}-E_{k}^{\mathcal{I}_{\alpha}\cup\mathcal{I}_{\beta}}.
 \end{aligned}
\end{equation}
By the formula for $E_{k}^{\mathcal{D}}$ in~\eqref{eq:midpoint-construction}, we have
\begin{equation}\label{eq-ah-35}
 \begin{aligned}
 &E_{k}^{\mathcal{D}'}-E_{k}^{\mathcal{I}_{\alpha}\cup\mathcal{I}_{\beta}}\\
 &\quad=2\sum_{l=1}^{n}\Delta_{k}(P_{\mathcal{D}'}\xi-P_{\mathcal{I}_{\alpha}\cup\mathcal{I}_{\beta}}\xi)_{l}
   \{(A\bar{\xi}^{\mathcal{D}',k})_{l}-(A\bar{\xi}^{\mathcal{D}',k})_{a(k)}\}\\
 &\qquad+2\sum_{l=1}^{n}\Delta_{k}(P_{\mathcal{I}_{\alpha}\cup\mathcal{I}_{\beta}}\xi)_{l}\,
   \langle A^{1/2}(\boldsymbol{e}_{l}-\boldsymbol{e}_{a(k)}),A^{1/2}(\bar{\xi}^{\mathcal{D}',k}-\bar{\xi}^{\mathcal{I}_{\alpha}\cup\mathcal{I}_{\beta},k})\rangle.
 \end{aligned}
\end{equation}
Since $\mathcal{D}'\subset\mathcal{I}_{\alpha}\cup\mathcal{I}_{\beta}$,
\[
 P_{\mathcal{D}'}\xi-P_{\mathcal{I}_{\alpha}\cup\mathcal{I}_{\beta}}\xi
 =P_{\mathcal{D}'}(I-P_{\mathcal{I}_{\alpha}\cup\mathcal{I}_{\beta}})\xi.
\]
For $k\notin\mathcal{I}_{\alpha}\cup\mathcal{I}_{\beta}$, $P_{\mathcal{D}'}$ commutes with $\Delta_{k}$ when the independent copy $\varepsilon_{k}'$ is kept fixed. The coordinate estimate preceding~\eqref{eq-af-14}, followed by conditional Jensen's inequality, bounds the $L^{3}$ norm of the $l$th coordinate of this difference after applying $\Delta_{k}$ by
\[
 Cn^{-1/2}\sum_{v\in\mathcal{I}_{\alpha}\cup\mathcal{I}_{\beta}}\min(\theta_{l-k},\theta_{l-v}).
\]
Summing first over $l,k$, the bound $\sum_{u,v\in\mathbb{Z}}\min(\theta_{u},\theta_{v})\le C\ell_{m}$ from the proof of~\eqref{eq-af-14} gives at most $C\ell_{m}|\mathcal{I}_{\alpha}\cup\mathcal{I}_{\beta}|/\sqrt{n}$. The sum for $W$ is bounded by the same coordinate sum. Since $|\mathcal{I}_{\alpha}\cup\mathcal{I}_{\beta}|\le4r$, we have
\begin{equation}\label{eq-ah-36}
 \sum_{k\notin\mathcal{I}_{\alpha}\cup\mathcal{I}_{\beta}}\Bigl\{\sum_{l=1}^{n}\|\Delta_{k}(P_{\mathcal{D}'}\xi-P_{\mathcal{I}_{\alpha}\cup\mathcal{I}_{\beta}}\xi)_{l}\|_{3}+\|\Delta_{k}(W_{\mathcal{D}'}-W_{\mathcal{I}_{\alpha}\cup\mathcal{I}_{\beta}})\|_{3}\Bigr\}
 \le C\ell_{m} r/\sqrt{n}.
\end{equation}
To bound the difference of the midpoints, apply Lemma~\ref{prep:deletion} to the projected input $P_{\mathcal{D}'}\xi$ with the set $\mathcal{I}_{\alpha}\cup\mathcal{I}_{\beta}$. Use the coefficients $A_{a(k),l}$ and $A^{1/2}\boldsymbol{e}_{l}$, whose norms are bounded by~\eqref{eq:conc-bartlett-matrix} and~\eqref{eq-rc-matrix}. The same bounds hold after replacing $\varepsilon_{k}$, so they hold for the average of the two samples. For the last two estimates use~\eqref{eq-af-04} with $p=4$ and $p=6$ for each row separately. Since $|\mathcal{I}_{\alpha}\cup\mathcal{I}_{\beta}|\le4r$, we have
\begin{equation}\label{eq-ah-37}
 \begin{gathered}
 \|L_{k}^{\mathcal{D}'}-L_{k}^{\mathcal{I}_{\alpha}\cup\mathcal{I}_{\beta}}\|_{3}+\|A^{1/2}(\bar{\xi}^{\mathcal{D}',k}-\bar{\xi}^{\mathcal{I}_{\alpha}\cup\mathcal{I}_{\beta},k})\|_{3}\le C\sqrt{r/n},\\
 \|L_{k}^{\mathcal{D}'}\|_{4}\le Cn^{-1/4},\qquad
 \sup_{1\le l\le n}\|(A\bar{\xi}^{\mathcal{D}',k})_{l}-(A\bar{\xi}^{\mathcal{D}',k})_{a(k)}\|_{6}\le Cn^{-1/6}.
 \end{gathered}
\end{equation}
We now bound the five terms in~\eqref{eq-ah-33}, \eqref{eq-ah-34} and~\eqref{eq-ah-35}.

(a) By H\"{o}lder's inequality, \eqref{eq-ah-27}, \eqref{eq-ah-36} and $|\Xi_{k}|\le Cn^{-1/2}$, we have
\begin{equation}\label{eq-ah-38}
 \begin{aligned}
 &\sum_{k\notin\mathcal{I}_{\alpha}\cup\mathcal{I}_{\beta}}\mathbb{E}[|M|U\Omega|\Xi_{k}||\Delta_{k}(W_{\mathcal{D}'}-W_{\mathcal{I}_{\alpha}\cup\mathcal{I}_{\beta}})|]\\
 &\qquad\le Cn^{-1/2}\|MU\Omega\|_{3/2}\sum_{k\notin\mathcal{I}_{\alpha}\cup\mathcal{I}_{\beta}}\|\Delta_{k}(W_{\mathcal{D}'}-W_{\mathcal{I}_{\alpha}\cup\mathcal{I}_{\beta}})\|_{3}\\
 &\qquad\le C\vartheta\ell_{m} n^{-1}\|M\|_{3/2}\,r.
 \end{aligned}
\end{equation}

(b) By Lemma~\ref{prep:bad-update}, $|\Xi_{k}\Delta_{k}W_{\mathcal{I}_{\alpha}\cup\mathcal{I}_{\beta}}|\le Cn^{-1}\{1+(1+|\nu_{k}|)\boldsymbol{1}_{\mathcal{B}_{k}}\}$ and $\|(1+|\nu_{k}|)\boldsymbol{1}_{\mathcal{B}_{k}}\|_{3}\le C\omega_{k}$. Indeed, on $\mathcal{B}_{k}$ one has $1\le 2|\nu_{k}|/\kappa_{-}$, so the latter bound follows from $\|\nu_{k}\|_{3}\le\omega_{k}$. Separate $L_{k}^{\mathcal{D}'}-L_{k}^{\mathcal{I}_{\alpha}\cup\mathcal{I}_{\beta}}$ in $L^{3}$. In the remaining $L^{3/2}$ norm, $M$ is independent of $(U,\Omega,\nu_{k})$ when $k\notin\mathcal{I}_{\alpha}\cup\mathcal{I}_{\beta}$. Hence, by H\"{o}lder's inequality, \eqref{eq-ah-26}, \eqref{eq-ah-27}, \eqref{eq-ah-37}, $\sum_{k\in\mathbb{Z}}\omega_{k}\le nd_{>q}$ and $d_{>q}\le Cn^{-1/4}$, we obtain
\begin{equation}\label{eq-ah-39}
 \begin{aligned}
 &\sum_{k\notin\mathcal{I}_{\alpha}\cup\mathcal{I}_{\beta}}\mathbb{E}[|M|U\Omega|\Xi_{k}\Delta_{k}W_{\mathcal{I}_{\alpha}\cup\mathcal{I}_{\beta}}||L_{k}^{\mathcal{D}'}-L_{k}^{\mathcal{I}_{\alpha}\cup\mathcal{I}_{\beta}}|]\\
 &\qquad\le\frac{C}{n}\sum_{k\in\mathcal{N}_{q}}\|M\|_{3/2}\{\|U\Omega\|_{3/2}+\|U\|_{6}\|\Omega\|_{6}\omega_{k}\}\|L_{k}^{\mathcal{D}'}-L_{k}^{\mathcal{I}_{\alpha}\cup\mathcal{I}_{\beta}}\|_{3}\\
 &\qquad\le C\|M\|_{3/2}\sqrt{r/n}\,\{\vartheta+\vartheta^{2/3}d_{>q}\}
 \le C\vartheta\|M\|_{3/2}\sqrt{r/n}.
 \end{aligned}
\end{equation}

(c) By H\"{o}lder's inequality with $1=5/12+1/4+1/3$, \eqref{eq-ah-27}, \eqref{eq-ah-37} and~\eqref{eq-ah-36}, we have
\begin{equation}\label{eq-ah-40}
 \begin{aligned}
 &\sum_{k\notin\mathcal{I}_{\alpha}\cup\mathcal{I}_{\beta}}\mathbb{E}[|M|U\Omega|\Xi_{k}||L_{k}^{\mathcal{D}'}||\Delta_{k}(W_{\mathcal{D}'}-W_{\mathcal{I}_{\alpha}\cup\mathcal{I}_{\beta}})|]\\
 &\qquad\le Cn^{-1/2}\|MU\Omega\|_{12/5}\,n^{-1/4}\sum_{k\notin\mathcal{I}_{\alpha}\cup\mathcal{I}_{\beta}}\|\Delta_{k}(W_{\mathcal{D}'}-W_{\mathcal{I}_{\alpha}\cup\mathcal{I}_{\beta}})\|_{3}\\
 &\qquad\le C\vartheta\ell_{m} n^{-5/4}\|M\|_{12/5}\,r.
 \end{aligned}
\end{equation}

(d) By H\"{o}lder's inequality with $1=1/2+1/3+1/6$, \eqref{eq-ah-27}, \eqref{eq-ah-37} and~\eqref{eq-ah-36}, we have
\begin{equation}\label{eq-ah-41}
 \begin{aligned}
 &\sum_{k\notin\mathcal{I}_{\alpha}\cup\mathcal{I}_{\beta}}\sum_{l=1}^{n}\mathbb{E}\bigl[|M|U\Omega|\Xi_{k}||\Delta_{k}(P_{\mathcal{D}'}\xi-P_{\mathcal{I}_{\alpha}\cup\mathcal{I}_{\beta}}\xi)_{l}|
   |(A\bar{\xi}^{\mathcal{D}',k})_{l}-(A\bar{\xi}^{\mathcal{D}',k})_{a(k)}|\bigr]\\
 &\qquad\le Cn^{-1/2}\|MU\Omega\|_{2}\,n^{-1/6}\sum_{k\notin\mathcal{I}_{\alpha}\cup\mathcal{I}_{\beta}}\sum_{l=1}^{n}\|\Delta_{k}(P_{\mathcal{D}'}\xi-P_{\mathcal{I}_{\alpha}\cup\mathcal{I}_{\beta}}\xi)_{l}\|_{3}\\
 &\qquad\le C\vartheta\ell_{m} n^{-7/6}\|M\|_{2}\,r.
 \end{aligned}
\end{equation}

(e) Note that $\|A^{1/2}(\boldsymbol{e}_{l}-\boldsymbol{e}_{a(k)})\|^{2}=2\min(|l-a(k)|/b,1)$ and $|l-a(k)|\le|l-k|$ for $1\le l\le n$. Since $M$ is independent of $(\Delta_{k}(P_{\mathcal{I}_{\alpha}\cup\mathcal{I}_{\beta}}\xi)_{l},U,\Omega)$ and $\|\Delta_{k}(P_{\mathcal{I}_{\alpha}\cup\mathcal{I}_{\beta}}\xi)_{l}\|_{3}\le Cn^{-1/2}\theta_{l-k}$ by~\eqref{eq-af-12}, by H\"{o}lder's inequality, \eqref{eq-ah-26}, \eqref{eq-ah-37} and Lemma~\ref{prep:endpoint}, we have
\begin{equation}\label{eq-ah-42}
 \begin{aligned}
 &\sum_{k\notin\mathcal{I}_{\alpha}\cup\mathcal{I}_{\beta}}\sum_{l=1}^{n}\mathbb{E}\bigl[|M|U\Omega|\Xi_{k}||\Delta_{k}(P_{\mathcal{I}_{\alpha}\cup\mathcal{I}_{\beta}}\xi)_{l}|\\
 &\qquad\qquad\qquad\times|\langle A^{1/2}(\boldsymbol{e}_{l}-\boldsymbol{e}_{a(k)}),A^{1/2}(\bar{\xi}^{\mathcal{D}',k}-\bar{\xi}^{\mathcal{I}_{\alpha}\cup\mathcal{I}_{\beta},k})\rangle|\bigr]\\
 &\qquad\le Cn^{-1/2}\|M\|_{3/2}\sqrt{r/n}\sum_{k\in\mathbb{Z}}\sum_{l=1}^{n}\|\Delta_{k}(P_{\mathcal{I}_{\alpha}\cup\mathcal{I}_{\beta}}\xi)_{l}\|_{3}\|U\Omega\|_{3}\sqrt{|l-k|/b}\\
 &\qquad\le C\vartheta n^{-1}\|M\|_{3/2}\sqrt{r/n}\;\frac{n}{\sqrt{b}}\sum_{h\in\mathbb{Z}}\sqrt{|h|}\,\theta_{h}
 \le C\vartheta b^{-1/2}\|M\|_{3/2}\sqrt{r/n}.
 \end{aligned}
\end{equation}
We now sum~\eqref{eq-ah-38}--\eqref{eq-ah-42} over $\alpha\preceq\beta$. By~\eqref{eq-ag-01}, $\sum_{r\in\mathcal{R}_{m}}r d_{r}\le C\sqrt{m}\le Cn^{1/3}$. Thus~\eqref{eq-ah-22} with $a=1$ bounds $\sum_{\alpha\preceq\beta}r\|M\|_{p}$ by $Cn^{1/3}$ for $p=3/2$, $Cn^{7/12}\ell_{m}^{1/2}$ for $p=2$, and $Cn^{17/24}\ell_{m}^{3/4}$ for $p=12/5$. For the two terms containing $\sqrt{r/n}$, apply~\eqref{eq-ah-23}. Substituting these estimates, the sums of the five right-hand sides are at most
\[
 C\vartheta\ell_{m} n^{-2/3},\qquad
 C\vartheta n^{-1/2},\qquad
 C\vartheta\ell_{m}^{7/4}n^{-13/24},\qquad
 C\vartheta\ell_{m}^{3/2}n^{-7/12},\qquad
 C\vartheta b^{-1/2}n^{-1/2},
\]
respectively. Since $\ell_{m}\le C\log n$, by~\eqref{eq-ah-33}, \eqref{eq-ah-34} and~\eqref{eq-ah-35} we obtain
\begin{equation}\label{eq-ah-43}
 \sum_{\alpha\preceq\beta}J_{4}\le C\vartheta n^{-1/2}.
\end{equation}

It remains to bound $J_{5}$. For $k\notin\mathcal{I}_{\alpha}\cup\mathcal{I}_{\beta}$, we have $\Delta_{k}M=0$, and hence $\Delta_{k}(|M|U)=|M|\Delta_{k}U$. If $j=0$, then $U=1$, and hence $J_{5}=0$. Let $j=1$. By~\eqref{eq-ah-08} with $\varepsilon_{k}$ replaced by $\varepsilon_{k}'$, we have $\varphi_{*}'\le C(V'+R')(1+|W_{*}'|)+Cs_{n}$, and $\|V'+R'\|_{3}=\|V+R\|_{3}$. By Lemma~\ref{prep:bad-update}, we have $|\Xi_{k}||\Delta_{k}|W_{*}||\le|\Xi_{k}\Delta_{k}W_{*}|\le Cn^{-1}(1+|\nu_{k}|)$ and $\|\nu_{k}\|_{3}\le \omega_{k}$. Hence, by H\"{o}lder's inequality, \eqref{eq-ah-26} and~\eqref{eq-ah-25}, we obtain
\begin{equation}\label{eq-ah-44}
 \begin{aligned}
 &\sum_{k\in\mathbb{Z}}\mathbb{E}[|\Xi_{k}||M|U|\Delta_{k}|W_{*}||\varphi_{*}']\\
 &\qquad\le\frac{C}{n}\sum_{k\in\mathcal{N}_{q}}\|M\|_{3/2}\{\|U\Omega\|_{3/2}+\|U\|_{6}\|\Omega\|_{6}\omega_{k}\}\{\|V+R\|_{3}+s_{n}\}\\
 &\qquad\le C\|M\|_{3/2}\{\sqrt{r/n}+n^{-1/2}\}\{n^{-1/4}+n^{-1/6}d_{>q}\}.
 \end{aligned}
\end{equation}
By \eqref{eq:rc-coordinate-shell}, \eqref{eq:conc-bartlett-matrix} and~\eqref{eq-ag-01}, we have
\begin{equation}\label{eq-ah-45}
 \begin{aligned}
 \sum_{k\in\mathbb{Z}}\|\Delta_{k}U\|_{3}
 \le\sum_{k\in\mathbb{Z}}\|\Delta_{k}L\|_{3}
 &\le Cn^{-1/2}\sup_{1\le a\le n}\sum_{u\in\mathcal{R}_{m}}\sum_{l=1}^{n}|A_{al}|\sum_{|h|<u}\min(\delta_{[u]},\delta_{h})\\
 &\le Cb/\sqrt{n}.
 \end{aligned}
\end{equation}
Since $M$ is independent of $(\Delta_{k}U,\Omega)$, by H\"{o}lder's inequality, \eqref{eq-ah-45} and~\eqref{eq-ah-25}, we have
\begin{equation}\label{eq-ah-46}
 \begin{aligned}
 &\sum_{k\in\mathbb{Z}}\mathbb{E}[|\Xi_{k}||M||\Delta_{k}U|(1+|W_{*}'|)\varphi_{*}']\\
 &\qquad\le Cn^{-1/2}\sum_{k\notin\mathcal{I}_{\alpha}\cup\mathcal{I}_{\beta}}\|M\|_{3/2}\|\Delta_{k}U\|_{3}\{\|V+R\|_{3}+s_{n}\}\\
 &\qquad\le Cbn^{-1}\|M\|_{3/2}\{\sqrt{r/n}+n^{-1/2}\}.
 \end{aligned}
\end{equation}
By~\eqref{eq-ah-44}, \eqref{eq-ah-46}, \eqref{eq-ah-23}, $d_{>q}\le Cn^{-1/4}$ and $b\le\sqrt{n}$, we have
\begin{equation}\label{eq-ah-47}
 \sum_{\alpha\preceq\beta}J_{5}\le Cn^{-1/2}\{n^{-1/4}+n^{-1/6}d_{>q}+b/n\}\le C\vartheta n^{-1/2}.
\end{equation}

We now return to the two probabilities in Lemma~\ref{lem:weak-interval}. By~\eqref{eq-ah-07}, \eqref{eq-ah-32}, \eqref{eq-ah-43} and~\eqref{eq-ah-47}, we obtain
\[
 \sum_{\alpha\preceq\beta}\mathbb{E}[|M|U(1+|W_{*}|)^{j}\boldsymbol{1}_{\mathcal{C}}]\le C\vartheta n^{-1/2}.
\]
By~\eqref{eq-ah-27}, \eqref{eq-ah-25} and~\eqref{eq-ah-23}, we have
\[
 \begin{aligned}
 &\sum_{\alpha\preceq\beta}\bigl\{\mathbb{E}[|M|U(V+R)]+\mathbb{E}[|M|U(1+|W_{*}|)(V+R)]+\mathbb{E}[|M|UV]\bigr\}\\
 &\qquad\le C\vartheta\sum_{\alpha\preceq\beta}\|M\|_{3/2}\sqrt{r/n}\le C\vartheta n^{-1/2}.
 \end{aligned}
\]
Hence, by~\eqref{eq-ah-09} with $U=1$ and by~\eqref{eq-ah-10} with $U=|L|$, we obtain
\begin{equation}\label{eq-ah-48}
 \sum_{\alpha\preceq\beta}\mathbb{E}[|M|\boldsymbol{1}_{\mathcal{E}(x)}]\le Cn^{-1/2},\qquad
 x\sum_{\alpha\preceq\beta}\mathbb{E}[|ML|\boldsymbol{1}_{\mathcal{E}(x)}]\le Cn^{-3/4}.
\end{equation}
Taking the supremum over $x\ge0$ completes the proof.
\end{proof}

\begin{proof}[Proof of Lemma~\ref{lem:compensated-interval}]
Replacing each $X_{i}$ by $-X_{i}$ changes the sign of each numerator and
preserves the quadratic forms. With $x$ replaced by $-x$, both endpoints in
\eqref{eq-ae-13} then change sign, and the absolute value of the weight is unchanged.
Thus it suffices to consider $x\ge0$. Fix $0\le t\le1$ and let $n$ be
sufficiently large. All the estimates below are uniform in $x$ and $t$.
Fix $\alpha=(i,s)\preceq\beta=(i',r)$.

We consider the two choices
\begin{equation}\label{eq-ah-49}
 \begin{aligned}
 (W_{*},Q_{*})&=\bigl((1-t)W_{\mathcal{I}_{\alpha}}+tW_{\mathcal{I}_{\alpha}\cup\mathcal{I}_{\beta}},\ Q_{\mathcal{I}_{\alpha}}\bigr),\\
 (W_{*},Q_{*})&=\bigl(W_{\mathcal{I}_{\alpha}\cup\mathcal{I}_{\beta}},\ (1-t)Q_{\mathcal{I}_{\alpha}\cup\mathcal{I}_{\beta}}+tQ_{\mathcal{I}_{\alpha}}\bigr).
 \end{aligned}
\end{equation}
The first case is used in this proof, and the second case is used in the proof of Lemma~\ref{lem:far-interval}. In both cases, $(W_{*},Q_{*})$ is of the form in Lemma~\ref{lem:interval-exchange}. Let $\Xi_{k}$, $S_{\mathrm{ex}}$, $B_{\mathrm{ex}}$, $\mathcal{B}_{k}$ and $\omega_{k}$ be as in Lemmas~\ref{prep:score} and~\ref{prep:bad-update} for $W_{*}$. Since $W_{*}^{\le q}$ is a convex combination of $P_{\mathcal{I}_{\alpha}}W^{\le q}$ and $P_{\mathcal{I}_{\alpha}\cup\mathcal{I}_{\beta}}W^{\le q}$, we have $\Xi_{k}=0$ for $k\in\mathcal{I}_{\alpha}$. By Lemma~\ref{prep:midpoint}, we have
\begin{equation}\label{eq-ah-50}
 \begin{aligned}
 &\Delta_{k}Q_{\mathcal{I}_{\alpha}}
 =2L_{k}^{\mathcal{I}_{\alpha}}\Delta_{k}\{(1-t)W_{\mathcal{I}_{\alpha}}+tW_{\mathcal{I}_{\alpha}\cup\mathcal{I}_{\beta}}\}\\
 &\qquad\qquad+2tL_{k}^{\mathcal{I}_{\alpha}}\Delta_{k}(W_{\mathcal{I}_{\alpha}}-W_{\mathcal{I}_{\alpha}\cup\mathcal{I}_{\beta}})+E_{k}^{\mathcal{I}_{\alpha}},\\
 &\Delta_{k}\{(1-t)Q_{\mathcal{I}_{\alpha}\cup\mathcal{I}_{\beta}}+tQ_{\mathcal{I}_{\alpha}}\}
 =2\{(1-t)L_{k}^{\mathcal{I}_{\alpha}\cup\mathcal{I}_{\beta}}+tL_{k}^{\mathcal{I}_{\alpha}}\}\Delta_{k}W_{\mathcal{I}_{\alpha}\cup\mathcal{I}_{\beta}}\\
 &\qquad\qquad+2tL_{k}^{\mathcal{I}_{\alpha}}\Delta_{k}(W_{\mathcal{I}_{\alpha}}-W_{\mathcal{I}_{\alpha}\cup\mathcal{I}_{\beta}})
 +(1-t)E_{k}^{\mathcal{I}_{\alpha}\cup\mathcal{I}_{\beta}}+tE_{k}^{\mathcal{I}_{\alpha}}.
 \end{aligned}
\end{equation}
Hence, in both cases, \eqref{eq-ah-01} holds with $E_{k}^{\mathrm{mix}}=tL_{k}^{\mathcal{I}_{\alpha}}\Delta_{k}(W_{\mathcal{I}_{\alpha}}-W_{\mathcal{I}_{\alpha}\cup\mathcal{I}_{\beta}})$, where $L_{k}^{*}$ is a convex combination of $L_{k}^{\mathcal{I}_{\alpha}}$ and $L_{k}^{\mathcal{I}_{\alpha}\cup\mathcal{I}_{\beta}}$, and $E_{k}^{*}$ is a convex combination of $E_{k}^{\mathcal{I}_{\alpha}}$ and $E_{k}^{\mathcal{I}_{\alpha}\cup\mathcal{I}_{\beta}}$. By Lemma~\ref{prep:midpoint} and $b=\lfloor\sqrt{n}\rfloor$, we have
\begin{equation}\label{eq-ah-51}
 \sup_{k\in\mathbb{Z}}\{\|L_{k}^{*}\|_{4}+\|L_{k}^{\mathcal{I}_{\alpha}}\|_{4}\}\le Cn^{-1/4},\qquad
 \sum_{k\in\mathbb{Z}}\|E_{k}^{*}\|_{2}\le C\ell_{m} n^{-1/6}.
\end{equation}
Let
\begin{equation}\label{eq-ah-52}
 V=|W-W_{\mathcal{I}_{\alpha}}|+|W_{\mathcal{I}_{\beta}}-W_{\mathcal{I}_{\alpha}\cup\mathcal{I}_{\beta}}|,\qquad
 R=\tfrac{1}{2}|Q-Q_{\mathcal{I}_{\alpha}}|+\tfrac{1}{2}|Q_{\mathcal{I}_{\beta}}-Q_{\mathcal{I}_{\alpha}\cup\mathcal{I}_{\beta}}|.
\end{equation}
Apply Lemma~\ref{prep:cross} with $\mathcal{D}=\mathcal{I}_{\alpha}$,
first to $\xi$ and then to $P_{\mathcal{I}_{\beta}}\xi$.
Since $P_{\mathcal{I}_{\alpha}}P_{\mathcal{I}_{\beta}}
=P_{\mathcal{I}_{\alpha}\cup\mathcal{I}_{\beta}}$ and
$|\mathcal{I}_{\alpha}|=2s-1$, we obtain
\begin{equation}\label{eq-ah-53}
 \|V+R\|_{3}\le C\sqrt{s/n}.
\end{equation}
In what follows, $\mathcal{D}'$ denotes either $\varnothing$ or $\mathcal{I}_{\beta}$. Thus $V$ and $2R$ are the sums of $|W_{\mathcal{D}'}-W_{\mathcal{D}'\cup\mathcal{I}_{\alpha}}|$ and $|Q_{\mathcal{D}'}-Q_{\mathcal{D}'\cup\mathcal{I}_{\alpha}}|$ over $\mathcal{D}'\in\{\varnothing,\mathcal{I}_{\beta}\}$, respectively. By~\eqref{eq-af-14}, applied to $\xi$ and to $P_{\mathcal{I}_{\beta}}\xi$, and by~\eqref{eq-af-15}, we have
\begin{equation}\label{eq-ah-54}
 \sum_{k\notin\mathcal{I}_{\alpha}}\|\Delta_{k}(W_{\mathcal{D}'}-W_{\mathcal{D}'\cup\mathcal{I}_{\alpha}})\|_{3}\le\frac{C\ell_{m} s}{\sqrt{n}},\qquad
 \sum_{k\notin\mathcal{I}_{\alpha}}\|\Delta_{k}(W_{\mathcal{I}_{\alpha}}-W_{\mathcal{I}_{\alpha}\cup\mathcal{I}_{\beta}})\|_{3}\le\frac{C\ell_{m} r}{\sqrt{n}}.
\end{equation}
By~\eqref{eq-ad-04}, applied to $\mathcal{D}'$ and to $\mathcal{D}'\cup\mathcal{I}_{\alpha}$, we have
\begin{equation}\label{eq-ah-55}
 \begin{aligned}
 \Delta_{k}(Q_{\mathcal{D}'}-Q_{\mathcal{D}'\cup\mathcal{I}_{\alpha}})
 &=2(L_{k}^{\mathcal{D}'}-L_{k}^{\mathcal{D}'\cup\mathcal{I}_{\alpha}})\Delta_{k}W_{\mathcal{D}'\cup\mathcal{I}_{\alpha}}\\
 &\quad+2L_{k}^{\mathcal{D}'}\Delta_{k}(W_{\mathcal{D}'}-W_{\mathcal{D}'\cup\mathcal{I}_{\alpha}})+E_{k}^{\mathcal{D}'}-E_{k}^{\mathcal{D}'\cup\mathcal{I}_{\alpha}},
 \end{aligned}
\end{equation}
and, in both cases of~\eqref{eq-ah-49}, $\Delta_{k}W_{\mathcal{D}'\cup\mathcal{I}_{\alpha}}=\Delta_{k}W_{*}+\zeta\Delta_{k}(W_{\mathcal{I}_{\alpha}}-W_{\mathcal{I}_{\alpha}\cup\mathcal{I}_{\beta}})$ for some $|\zeta|\le1$. Indeed, in the first case of~\eqref{eq-ah-49},
subtracting $W_{*}$ from $W_{\mathcal{I}_{\alpha}}$ or
$W_{\mathcal{I}_{\alpha}\cup\mathcal{I}_{\beta}}$ gives $\zeta=t$
or $\zeta=-(1-t)$, respectively. In the second case, the corresponding
coefficients are $1$ and $0$.
By the formula for $L_{k}^{\mathcal{D}}$ in~\eqref{eq:midpoint-construction}, the difference
$L_{k}^{\mathcal{D}'}-L_{k}^{\mathcal{D}'\cup\mathcal{I}_{\alpha}}$
is the average of the linear form with coefficients $A_{a(k),i}$ in
$(1-P_{\mathcal{I}_{\alpha}})P_{\mathcal{D}'}\xi$ and the same linear
form after replacing $\varepsilon_{k}$. These two linear forms have the same
distribution. Applying Lemma~\ref{prep:deletion} with
$h_{i,u}=A_{a(k),i}$, which is bounded by~\eqref{eq:conc-bartlett-matrix},
gives the first two bounds below. For the last two we apply
Lemma~\ref{prep:midpoint} and use $b=\lfloor\sqrt{n}\rfloor$. Thus
\begin{equation}\label{eq-ah-56}
 \begin{gathered}
 \|L_{k}^{\mathcal{D}'}-L_{k}^{\mathcal{D}'\cup\mathcal{I}_{\alpha}}\|_{3}\le C\sqrt{s/n},\qquad
 \|L_{k}^{\mathcal{D}'}-L_{k}^{\mathcal{D}'\cup\mathcal{I}_{\alpha}}\|_{6}\le C\{\sqrt{s/n}+s^{1/6}n^{-1/4}\},\\
 \|L_{k}^{\mathcal{D}'}\|_{4}\le Cn^{-1/4},\qquad
 \sum_{k\in\mathbb{Z}}\|E_{k}^{\mathcal{D}'}\|_{2}+\sum_{k\in\mathbb{Z}}\|E_{k}^{\mathcal{D}'\cup\mathcal{I}_{\alpha}}\|_{2}\le C\ell_{m} n^{-1/6}.
 \end{gathered}
\end{equation}
Finally, for fixed $s\le r$, the number of pairs $\alpha\preceq\beta$ with $\alpha=(i,s)$ and $\beta=(i',r)$ is at most $4nr$. Hence, by~\eqref{eq-ag-01}, we have
\begin{equation}\label{eq-ah-57}
 \sum_{\alpha\preceq\beta}\frac{\delta_{[s]}\delta_{[r]}}{n}\le4\sum_{\substack{s,r\in\mathcal{R}_{m}\\ s\le r}}\delta_{[s]}\,r\,\delta_{[r]}\le C,\qquad
 \sum_{\alpha\preceq\beta}\frac{\delta_{[s]}\delta_{[r]}}{n}\sqrt{\frac{s}{n}}\le\frac{4}{\sqrt{n}}\sum_{\substack{s,r\in\mathcal{R}_{m}\\ s\le r}}\sqrt{s}\,\delta_{[s]}\,r\,\delta_{[r]}\le Cn^{-1/2}.
\end{equation}

We first estimate $J_{1}$, $J_{2}$ and $J_{4}$ for a general weight.
Let $M'\ge0$ be a $\mathscr{G}$-measurable random variable with $\|M'\|_{3}<\infty$, and let $j\in\{0,1\}$. Below, $\Omega$ denotes a nonnegative random variable with $\|\Omega\|_{p}\le C_{p}$ for every $p\ge1$, uniformly in $k$, $\alpha$, $\beta$ and $t$. Its value may vary
between estimates. For example, $(1+|W_{*}|)^{j}$, $(1+|W_{*}'|)^{j}$, $1+|W_{*}|+|W_{*}'|$ and $|S_{\mathrm{ex}}|$ have this property by Lemmas~\ref{lem:denominator-interface}
and~\ref{prep:score}. For $1\le p<3$, H\"{o}lder's inequality with
$1/p=1/3+(3-p)/(3p)$ gives
\begin{equation}\label{eq-ah-58}
 \|M'\Omega\|_{p}\le C_{p}\|M'\|_{3},\qquad1\le p<3.
\end{equation}
We prove that, in both cases of~\eqref{eq-ah-49}, with $M'$ in place of $M$ in Lemma~\ref{lem:interval-exchange},
\begin{equation}\label{eq-ah-59}
 \begin{aligned}
 &|\mathbb{E}[S_{\mathrm{ex}}M'(1+|W_{*}|)^{j}\varphi_{*}]|+J_{1}+J_{2}+J_{4}\\
 &\qquad+\mathbb{E}[M'(1+|W_{*}|)^{j}\boldsymbol{1}_{\{B_{\mathrm{ex}}<c_{*}\}}]\le C\|M'\|_{3}\sqrt{s/n}.
 \end{aligned}
\end{equation}
By~\eqref{eq-ah-08}, \eqref{eq-ah-58}, \eqref{eq-ah-53}, \eqref{eq-ah-51}, Lemma~\ref{prep:score}, H\"{o}lder's inequality and $s_{n}\le Cn^{-1/2}$, we have
\begin{equation}\label{eq-ah-60}
 \begin{aligned}
 |\mathbb{E}[S_{\mathrm{ex}}M'(1+|W_{*}|)^{j}\varphi_{*}]|
 &\le C\|M'\Omega\|_{3/2}\|V+R\|_{3}+Cs_{n}\|M'\Omega\|_{1}\\
 &\le C\|M'\|_{3}\{\sqrt{s/n}+n^{-1/2}\},\\
 J_{1}&\le2\sup_{k\in\mathbb{Z}}\|M'\Omega\|_{2}\|L_{k}^{*}\|_{4}^{2}\le C\|M'\|_{3}n^{-1/2},\\
 \mathbb{E}[M'(1+|W_{*}|)^{j}\boldsymbol{1}_{\{B_{\mathrm{ex}}<c_{*}\}}]
 &\le\|M'\Omega\|_{2}\,\mathbb{P}(B_{\mathrm{ex}}<c_{*})^{1/2}\le C\|M'\|_{3}n^{-1/2}.
 \end{aligned}
\end{equation}
Since $\Xi_{k}=0$ for $k\in\mathcal{I}_{\alpha}$ and $|\Xi_{k}|\le Cn^{-1/2}$, by H\"{o}lder's inequality with $1=5/12+1/4+1/3$, \eqref{eq-ah-58}, \eqref{eq-ah-51} and~\eqref{eq-ah-54}, we have
\begin{equation}\label{eq-ah-61}
 \begin{aligned}
 J_{2}
 &\le\frac{C}{\sqrt{n}}\sum_{k\notin\mathcal{I}_{\alpha}}\bigl\{\|M'\Omega\|_{2}\|E_{k}^{*}\|_{2}
 +\|M'\Omega\|_{12/5}\|L_{k}^{\mathcal{I}_{\alpha}}\|_{4}\|\Delta_{k}(W_{\mathcal{I}_{\alpha}}-W_{\mathcal{I}_{\alpha}\cup\mathcal{I}_{\beta}})\|_{3}\bigr\}\\
 &\le C\|M'\|_{3}\{\ell_{m} n^{-2/3}+\ell_{m} rn^{-5/4}\}.
 \end{aligned}
\end{equation}
It remains to consider $J_{4}$. By~\eqref{eq-ah-52}, $|\Delta_{k}V|$ and $2|\Delta_{k}R|$ are at most the sums of $|\Delta_{k}(W_{\mathcal{D}'}-W_{\mathcal{D}'\cup\mathcal{I}_{\alpha}})|$ and $|\Delta_{k}(Q_{\mathcal{D}'}-Q_{\mathcal{D}'\cup\mathcal{I}_{\alpha}})|$ over $\mathcal{D}'\in\{\varnothing,\mathcal{I}_{\beta}\}$, respectively. By Lemma~\ref{prep:bad-update}, we have $|\Xi_{k}\Delta_{k}W_{*}|\le Cn^{-1}(1+|\nu_{k}|)$ and $\|\nu_{k}\|_{3}\le \omega_{k}$. Hence, by~\eqref{eq-ah-55}, we have
\begin{equation}\label{eq-ah-62}
 \begin{aligned}
 &|\Xi_{k}|\bigl\{|\Delta_{k}(W_{\mathcal{D}'}-W_{\mathcal{D}'\cup\mathcal{I}_{\alpha}})|+|\Delta_{k}(Q_{\mathcal{D}'}-Q_{\mathcal{D}'\cup\mathcal{I}_{\alpha}})|\bigr\}\\
 &\qquad\le\frac{C}{n}(1+|\nu_{k}|)|L_{k}^{\mathcal{D}'}-L_{k}^{\mathcal{D}'\cup\mathcal{I}_{\alpha}}|
 +\frac{C}{\sqrt{n}}|L_{k}^{\mathcal{D}'}-L_{k}^{\mathcal{D}'\cup\mathcal{I}_{\alpha}}||\Delta_{k}(W_{\mathcal{I}_{\alpha}}-W_{\mathcal{I}_{\alpha}\cup\mathcal{I}_{\beta}})|\\
 &\qquad\quad+\frac{C}{\sqrt{n}}(1+|L_{k}^{\mathcal{D}'}|)|\Delta_{k}(W_{\mathcal{D}'}-W_{\mathcal{D}'\cup\mathcal{I}_{\alpha}})|
 +\frac{C}{\sqrt{n}}(|E_{k}^{\mathcal{D}'}|+|E_{k}^{\mathcal{D}'\cup\mathcal{I}_{\alpha}}|).
 \end{aligned}
\end{equation}
By H\"{o}lder's inequality, \eqref{eq-ah-58}, \eqref{eq-ah-56}, \eqref{eq-ah-54} and $\sum_{k\in\mathbb{Z}}\omega_{k}\le nd_{>q}$, we have
\begin{equation}\label{eq-ah-63}
 \begin{aligned}
 &\frac{1}{n}\sum_{k\in\mathcal{N}_{q}}\mathbb{E}\bigl[M'\Omega(1+|\nu_{k}|)|L_{k}^{\mathcal{D}'}-L_{k}^{\mathcal{D}'\cup\mathcal{I}_{\alpha}}|\bigr]\\
 &\qquad\le\frac{C}{n}\sum_{k\in\mathcal{N}_{q}}\bigl\{\|M'\Omega\|_{3/2}\sqrt{s/n}+\|M'\Omega\|_{2}\,\omega_{k}(\sqrt{s/n}+s^{1/6}n^{-1/4})\bigr\}\\
 &\qquad\le C\|M'\|_{3}\bigl\{\sqrt{s/n}+d_{>q}(\sqrt{s/n}+s^{1/6}n^{-1/4})\bigr\},\\
 &\frac{1}{\sqrt{n}}\sum_{k\notin\mathcal{I}_{\alpha}}\mathbb{E}\bigl[M'\Omega|L_{k}^{\mathcal{D}'}-L_{k}^{\mathcal{D}'\cup\mathcal{I}_{\alpha}}||\Delta_{k}(W_{\mathcal{I}_{\alpha}}-W_{\mathcal{I}_{\alpha}\cup\mathcal{I}_{\beta}})|\bigr]\\
 &\qquad\le\frac{C}{\sqrt{n}}\|M'\Omega\|_{2}(\sqrt{s/n}+s^{1/6}n^{-1/4})\sum_{k\notin\mathcal{I}_{\alpha}}\|\Delta_{k}(W_{\mathcal{I}_{\alpha}}-W_{\mathcal{I}_{\alpha}\cup\mathcal{I}_{\beta}})\|_{3}\\
 &\qquad\le C\ell_{m}\|M'\|_{3}\,rn^{-1}(\sqrt{s/n}+s^{1/6}n^{-1/4}),\\
 &\frac{1}{\sqrt{n}}\sum_{k\notin\mathcal{I}_{\alpha}}\mathbb{E}\bigl[M'\Omega(1+|L_{k}^{\mathcal{D}'}|)|\Delta_{k}(W_{\mathcal{D}'}-W_{\mathcal{D}'\cup\mathcal{I}_{\alpha}})|\bigr]\\
 &\qquad\le\frac{C}{\sqrt{n}}\{\|M'\Omega\|_{3/2}+\|M'\Omega\|_{12/5}\}\sum_{k\notin\mathcal{I}_{\alpha}}\|\Delta_{k}(W_{\mathcal{D}'}-W_{\mathcal{D}'\cup\mathcal{I}_{\alpha}})\|_{3}\\
 &\qquad\le C\ell_{m}\|M'\|_{3}\,s/n,\\
 &\frac{1}{\sqrt{n}}\sum_{k\in\mathbb{Z}}\mathbb{E}\bigl[M'\Omega(|E_{k}^{\mathcal{D}'}|+|E_{k}^{\mathcal{D}'\cup\mathcal{I}_{\alpha}}|)\bigr]\\
 &\qquad\le\frac{C}{\sqrt{n}}\|M'\Omega\|_{2}\,\ell_{m} n^{-1/6}\le C\|M'\|_{3}\ell_{m} n^{-2/3}.
 \end{aligned}
\end{equation}
To compare these bounds with $\sqrt{s/n}$, use
$1\le s\le r\le m\le2n^{2/3}$, $\ell_{m}\le C\log n$ and
$d_{>q}\le Cn^{-1/4}$. In particular,
\[
\begin{aligned}
 \frac{\ell_{m}n^{-2/3}+\ell_{m}rn^{-5/4}}{\sqrt{s/n}}
 &\le C\ell_{m}(n^{-1/6}+n^{-1/12}),\\
 \frac{d_{>q}s^{1/6}n^{-1/4}}{\sqrt{s/n}}
 &\le C s^{-1/3},\\
 \frac{\ell_{m}rn^{-1}(\sqrt{s/n}+s^{1/6}n^{-1/4})}{\sqrt{s/n}}
 &\le C\ell_{m}(n^{-1/3}+n^{-1/12}),\\
 \frac{\ell_{m}s/n}{\sqrt{s/n}}&\le C\ell_{m}n^{-1/6}.
\end{aligned}
\]
Thus every right-hand side of~\eqref{eq-ah-60}, \eqref{eq-ah-61}
and~\eqref{eq-ah-63} is at most $C\|M'\|_{3}\sqrt{s/n}$. Hence~\eqref{eq-ah-59} follows from~\eqref{eq-ah-60}, \eqref{eq-ah-61}, \eqref{eq-ah-62} and~\eqref{eq-ah-63}.

To estimate $J_{3}$ and $J_{5}$, we now apply Lemma~\ref{lem:interval-exchange} with $(W_{*},Q_{*})=((1-t)W_{\mathcal{I}_{\alpha}}+tW_{\mathcal{I}_{\alpha}\cup\mathcal{I}_{\beta}},Q_{\mathcal{I}_{\alpha}})$, $j=0$ and $M=|\eta_{\beta\alpha}P_{\mathcal{I}_{\alpha}}\xi_{\beta}|$. Since $\eta_{\beta\alpha}$ is a function of $\{\varepsilon_{k},k\in\mathcal{I}_{\alpha}\}$ and $P_{\mathcal{I}_{\alpha}}\xi_{\beta}$ is a function of $\{\varepsilon_{k},k\in\mathcal{I}_{\beta}\setminus\mathcal{I}_{\alpha}\}$, they are independent, and by~\eqref{eq-ag-04}, we have
\begin{equation}\label{eq-ah-64}
 \|M\|_{3}=\|\eta_{\beta\alpha}\|_{3}\|P_{\mathcal{I}_{\alpha}}\xi_{\beta}\|_{3}\le\frac{C\delta_{[s]}\delta_{[r]}}{n}.
\end{equation}
In this case, $L_{k}^{*}=L_{k}^{\mathcal{I}_{\alpha}}$. By~\eqref{eq-ad-10} with $p=3$ and with $p=5/3$, and since
\[
 \|M(1+|W_{*}|+|W_{*}'|)L_{k}^{\mathcal{I}_{\alpha}}\|_{5/3}\le\|M\|_{3}\|L_{k}^{\mathcal{I}_{\alpha}}\|_{4}\|1+|W_{*}|+|W_{*}'|\|_{60}\le\frac{C\delta_{[s]}\delta_{[r]}}{n}\,n^{-1/4},
\]
we have
\begin{equation}\label{eq-ah-65}
 J_{3}\le\frac{C\delta_{[s]}\delta_{[r]}}{n}\{d_{>q}^{2}+n^{-1/4}d_{>q}^{6/5}\}\le\frac{C\delta_{[s]}\delta_{[r]}}{n}\,n^{-1/2}.
\end{equation}
Since $j=0$, we have $\Delta_{k}(1+|W_{*}|)^{j}=0$. By~\eqref{eq-ah-08} with $\varepsilon_{k}$ replaced by $\varepsilon_{k}'$, we have $\varphi_{*}'\le C(V'+R')(1+|W_{*}'|)+Cs_{n}$, and $\|V'+R'\|_{3}=\|V+R\|_{3}$. For $k\notin\mathcal{I}_{\alpha}$, we have $\Delta_{k}\eta_{\beta\alpha}=0$, and hence $|\Delta_{k}M|\le|\eta_{\beta\alpha}||\Delta_{k}P_{\mathcal{I}_{\alpha}}\xi_{\beta}|$. Since $\eta_{\beta\alpha}$ is independent of $(\Delta_{k}P_{\mathcal{I}_{\alpha}}\xi_{\beta},W_{*}')$, by H\"{o}lder's inequality, Jensen's inequality and \eqref{eq:rc-coordinate-shell}, we have
\[
 \|\Delta_{k}M\,(1+|W_{*}'|)\|_{3/2}
 \le\|\eta_{\beta\alpha}\|_{3}\|\Delta_{k}\xi_{\beta}\|_{3}\|1+|W_{*}'|\|_{3}
 \le\frac{C\delta_{[s]}}{n}\min(\delta_{[r]},\delta_{i'-k})\boldsymbol{1}_{\{|i'-k|<r\}}.
\]
Hence, by~\eqref{eq-ah-53}, we have
\begin{equation}\label{eq-ah-66}
 \begin{aligned}
 J_{5}=\sum_{k\notin\mathcal{I}_{\alpha}}\mathbb{E}[|\Xi_{k}||\Delta_{k}M|\varphi_{*}']
 &\le\frac{C}{\sqrt{n}}\sum_{k\notin\mathcal{I}_{\alpha}}\|\Delta_{k}M\,(1+|W_{*}'|)\|_{3/2}\{\|V+R\|_{3}+s_{n}\}\\
 &\le C\delta_{[s]}d_{r}n^{-3/2}\{\sqrt{s/n}+n^{-1/2}\}.
 \end{aligned}
\end{equation}

It remains to sum the bounds over $\alpha\preceq\beta$. For fixed
$s,r\in\mathcal{R}_{m}$ with $s\le r$, the number of pairs $\alpha\preceq\beta$ with $\alpha=(i,s)$ and $\beta=(i',r)$ is at most $4nr$. Hence, by~\eqref{eq-ah-66}, \eqref{eq-ag-01} and $m\le2n^{2/3}$, we obtain
\[
 \sum_{\alpha\preceq\beta}J_{5}\le\frac{C}{n}\sum_{\substack{s,r\in\mathcal{R}_{m}\\ s\le r}}\sqrt{s}\,\delta_{[s]}\,r\,d_{r}
 \le\frac{C\sqrt{m}}{n}\le Cn^{-2/3}.
\]
By~\eqref{eq-ah-07}, \eqref{eq-ah-59} with $M'=M$, \eqref{eq-ah-64}, \eqref{eq-ah-65} and~\eqref{eq-ah-57}, we obtain
\[
 \sum_{\alpha\preceq\beta}\mathbb{E}[M\boldsymbol{1}_{\mathcal{C}}]
 \le C\sum_{\alpha\preceq\beta}\frac{\delta_{[s]}\delta_{[r]}}{n}\Bigl\{\sqrt{\frac{s}{n}}+n^{-1/2}\Bigr\}+Cn^{-2/3}\le Cn^{-1/2}.
\]
Note that $G_{*}=G_{\mathcal{I}_{\alpha}}-t(W_{\mathcal{I}_{\alpha}}-W_{\mathcal{I}_{\alpha}\cup\mathcal{I}_{\beta}})$, and that $G_{x}-t(W-W_{\mathcal{I}_{\beta}})=W_{1}-x(Q-1)/2$ with $W_{1}=(1-t)W+tW_{\mathcal{I}_{\beta}}$, $|W_{1}-W_{*}|\le V$, $|Q-Q_{\mathcal{I}_{\alpha}}|\le2R$ and $Q\ge0$. Hence $\mathcal{E}_{t}^{\mathrm{num}}(x)$ is of the form $\mathcal{H}(x)$ in Lemma~\ref{lem:interval-exchange}, and by~\eqref{eq-ah-09}, \eqref{eq-ah-64}, \eqref{eq-ah-53} and~\eqref{eq-ah-57}, we obtain
\begin{equation}\label{eq-ah-67}
 \sum_{\alpha\preceq\beta}\mathbb{E}[M\boldsymbol{1}_{\mathcal{E}_{t}^{\mathrm{num}}(x)}]
 \le\sum_{\alpha\preceq\beta}\mathbb{E}[M\boldsymbol{1}_{\mathcal{C}}]+C\sum_{\alpha\preceq\beta}\|M\|_{3/2}\|V+R\|_{3}
 \le Cn^{-1/2}.
\end{equation}
This completes the proof.
\end{proof}

\begin{proof}[Proof of Lemma~\ref{lem:far-interval}]
Under the sign change $X_{i}\mapsto-X_{i}$ and $x\mapsto-x$, both
endpoints of each of the events in~\eqref{eq-ae-13} and~\eqref{eq:stein-denominator-event} change sign and the absolute
weight is preserved. Hence it suffices to consider $x\ge0$.
Let $n$ be sufficiently large and $0\le t\le1$. We use
\eqref{eq-ah-49}--\eqref{eq-ah-63} from the proof of
Lemma~\ref{lem:compensated-interval}. For $\alpha\preceq\beta$, let $L$ be either $L_{\alpha\beta}$ or $L_{\beta\alpha}$, and let $\mathcal{E}_{t}(x)$ be either $\mathcal{E}_{t}^{\mathrm{num}}(x)$ or $\mathcal{E}_{t}^{\mathrm{den}}(x)$, where the same choice is made for all pairs. We shall prove that
\begin{equation}\label{eq-ah-68}
 x\sum_{\alpha\preceq\beta}
 \mathbb{E}\bigl[|\eta_{\beta\alpha}P_{\mathcal{I}_{\alpha}}\xi_{\beta}L|\boldsymbol{1}_{\mathcal{E}_{t}(x)}\bigr]\le Cn^{-5/8}.
\end{equation}
For each of the two bounds in the statement, take the indicated $L$
and integrate~\eqref{eq-ah-68} with the corresponding event over
$t\in[0,1]$. Add~\eqref{eq-ah-68} with the same $L$ and
$\mathcal{E}_{0}^{\mathrm{num}}(x)$ at $t=0$. Tonelli's theorem applies
because every integrand is nonnegative. The resulting bound
$2Cn^{-5/8}$ is at most $2Cn^{-1/2}$. To prove~\eqref{eq-ah-68}, fix
a pair $\alpha\preceq\beta$, write $\alpha=(i,s)$ and $\beta=(i',r)$, and let $M=|\eta_{\beta\alpha}P_{\mathcal{I}_{\alpha}}\xi_{\beta}L|$.

Since $\eta_{\beta\alpha}$, $P_{\mathcal{I}_{\alpha}}\xi_{\beta}$ and $L$ are functions of $\{\varepsilon_{k},k\in\mathcal{I}_{\alpha}\}$, $\{\varepsilon_{k},k\in\mathcal{I}_{\beta}\setminus\mathcal{I}_{\alpha}\}$ and $\{\varepsilon_{k},k\notin\mathcal{I}_{\alpha}\cup\mathcal{I}_{\beta}\}$, respectively, they are independent. Hence, by~\eqref{eq-ag-04} and~\eqref{eq-af-04}, we obtain
\begin{equation}\label{eq-ah-69}
 \|M\|_{3}=\|\eta_{\beta\alpha}\|_{3}\|P_{\mathcal{I}_{\alpha}}\xi_{\beta}\|_{3}\|L\|_{3}\le C\delta_{[s]}\delta_{[r]}n^{-5/4}.
\end{equation}
We apply Lemma~\ref{lem:interval-exchange} with $j=1$, and with $(W_{*},Q_{*})$ equal to the first case of~\eqref{eq-ah-49} if $\mathcal{E}_{t}(x)=\mathcal{E}_{t}^{\mathrm{num}}(x)$, and to the second case if $\mathcal{E}_{t}(x)=\mathcal{E}_{t}^{\mathrm{den}}(x)$. Then $G_{*}$ is the second point in~\eqref{eq-ae-13} for $\mathcal{E}_{t}^{\mathrm{num}}(x)$ and in~\eqref{eq:stein-denominator-event} for $\mathcal{E}_{t}^{\mathrm{den}}(x)$. For the first points, we have
\[
 \begin{aligned}
 G_{x}-t(W-W_{\mathcal{I}_{\beta}})&=W_{1}-\tfrac{x}{2}(Q-1),&W_{1}&=(1-t)W+tW_{\mathcal{I}_{\beta}},\\
 G_{\mathcal{I}_{\beta}}-\tfrac{tx}{2}(Q-Q_{\mathcal{I}_{\beta}})&=W_{\mathcal{I}_{\beta}}-\tfrac{x}{2}(Q_{1}-1),&Q_{1}&=(1-t)Q_{\mathcal{I}_{\beta}}+tQ\ge0.
 \end{aligned}
\]
For the numerator event, the difference between $W_{1}$ and $W_{*}$
is at most $(1-t)|W-W_{\mathcal{I}_{\alpha}}|
+t|W_{\mathcal{I}_{\beta}}-W_{\mathcal{I}_{\alpha}\cup\mathcal{I}_{\beta}}|\le V$,
and the difference between $Q$ and $Q_{*}$ is at most $2R$.
For the denominator event, $|W_{\mathcal{I}_{\beta}}-W_{*}|\le V$, and
\[
 |Q_{1}-Q_{*}|\le
 (1-t)|Q_{\mathcal{I}_{\beta}}-Q_{\mathcal{I}_{\alpha}\cup\mathcal{I}_{\beta}}|
 +t|Q-Q_{\mathcal{I}_{\alpha}}|\le2R.
\]
Consequently, each of the two events satisfies the hypotheses on
$\mathcal{H}(x)$ in Lemma~\ref{lem:interval-exchange}. By~\eqref{eq-ah-59} with $M'=M$ and~\eqref{eq-ah-69}, we have
\begin{equation}\label{eq-ah-70}
 \begin{aligned}
 &|\mathbb{E}[S_{\mathrm{ex}}M(1+|W_{*}|)\varphi_{*}]|+J_{1}+J_{2}+J_{4}\\
 &\qquad+\mathbb{E}[M(1+|W_{*}|)\boldsymbol{1}_{\{B_{\mathrm{ex}}<c_{*}\}}]\le C\delta_{[s]}\delta_{[r]}n^{-5/4}\sqrt{s/n}.
 \end{aligned}
\end{equation}

To estimate $J_{3}$, by~\eqref{eq-ah-69}, \eqref{eq-ah-58} and~\eqref{eq-ah-51}, we have
\[
 \begin{aligned}
 \|M(1+|W_{*}|)\|_{2}&\le C\delta_{[s]}\delta_{[r]}n^{-5/4},\\
 \|M(1+|W_{*}|)(1+|W_{*}|+|W_{*}'|)L_{k}^{*}\|_{5/3}
 &\le\|M\|_{3}\|L_{k}^{*}\|_{4}\|(1+|W_{*}|)(1+|W_{*}|+|W_{*}'|)\|_{60}\\
 &\le C\delta_{[s]}\delta_{[r]}n^{-3/2}.
 \end{aligned}
\]
Hence, by~\eqref{eq-ad-10} with $p=2$ and with $p=5/3$, we have
\begin{equation}\label{eq-ah-71}
 J_{3}\le C\delta_{[s]}\delta_{[r]}n^{-5/4}\{d_{>q}^{3/2}+n^{-1/4}d_{>q}^{6/5}\}\le C\delta_{[s]}\delta_{[r]}n^{-5/4}\,n^{-3/8}.
\end{equation}

To estimate $J_{5}$ we use both bounds for $\varphi_{*}'$ below. By~\eqref{eq-ah-08} with $\varepsilon_{k}$ replaced by $\varepsilon_{k}'$, we have $\varphi_{*}'\le C(V'+R')(1+|W_{*}'|)+Cs_{n}$, and $\|V'+R'\|_{3}=\|V+R\|_{3}\le C\sqrt{s/n}$ by~\eqref{eq-ah-53}. Moreover, $\varphi_{*}'\le2(1+x/8+s_{n})$, and
$x\le C(1+|W_{*}'|)$ on $\{\varphi_{*}'>0\}$ by~\eqref{eq-ah-11}.
It follows that $\varphi_{*}'\le C(1+|W_{*}'|)$. On
$\mathcal{B}_{k}=\{|\nu_{k}|>\kappa_{-}/2\}$ we have
$(1+|\nu_{k}|)^{2}\le C|\nu_{k}|^{3}$, with $C$ depending on
$\kappa_{-}$. Using $\|\nu_{k}\|_{3}\le\omega_{k}$ and
Lemma~\ref{prep:bad-update}, we obtain
\[
 |\Xi_{k}||\Delta_{k}|W_{*}||\le|\Xi_{k}\Delta_{k}W_{*}|\le\frac{C}{n}\{1+(1+|\nu_{k}|)\boldsymbol{1}_{\mathcal{B}_{k}}\},\qquad
 \|(1+|\nu_{k}|)\boldsymbol{1}_{\mathcal{B}_{k}}\|_{2}\le C\omega_{k}^{3/2}.
\]
Hence, by H\"{o}lder's inequality, \eqref{eq-ah-58}, \eqref{eq-ah-69} and $\sum_{k\in\mathbb{Z}}\omega_{k}^{3/2}\le nd_{>q}^{3/2}$, we obtain
\begin{equation}\label{eq-ah-72}
 \begin{aligned}
 &\sum_{k\in\mathbb{Z}}\mathbb{E}[|\Xi_{k}|M|\Delta_{k}|W_{*}||\varphi_{*}']\\
 &\qquad\le\frac{C}{n}\sum_{k\in\mathcal{N}_{q}}\bigl\{\|M(1+|W_{*}'|)\|_{3/2}\|V+R\|_{3}+s_{n}\|M\|_{1}\\
 &\qquad\qquad\qquad\qquad+\|M(1+|W_{*}'|)\|_{2}\,\omega_{k}^{3/2}\bigr\}\\
 &\qquad\le C\delta_{[s]}\delta_{[r]}n^{-5/4}\{\sqrt{s/n}+n^{-1/2}+d_{>q}^{3/2}\}.
 \end{aligned}
\end{equation}
Next, note that $\Xi_{k}=0$ for $k\in\mathcal{I}_{\alpha}$, that $\Delta_{k}\eta_{\beta\alpha}=0$ for $k\notin\mathcal{I}_{\alpha}$, that $\Delta_{k}P_{\mathcal{I}_{\alpha}}\xi_{\beta}=0$ for $k\notin\mathcal{I}_{\beta}\setminus\mathcal{I}_{\alpha}$, and that $\Delta_{k}L=0$ for $k\in\mathcal{I}_{\alpha}\cup\mathcal{I}_{\beta}$. Hence, for $k\notin\mathcal{I}_{\alpha}$, we have
\[
 |\Delta_{k}M|\le|\eta_{\beta\alpha}|
 \{|\Delta_{k}P_{\mathcal{I}_{\alpha}}\xi_{\beta}|\,|L|+|P_{\mathcal{I}_{\alpha}}\xi_{\beta}|\,|\Delta_{k}L|\},
\]
and the three factors in each product are independent. By \eqref{eq:rc-coordinate-shell}, \eqref{eq-ag-04}, \eqref{eq-af-04} and~\eqref{eq-ah-45}, we have
\[
 \begin{aligned}
 \sum_{k\notin\mathcal{I}_{\alpha}}\|\Delta_{k}M\|_{3}
 &\le\frac{C\delta_{[s]}}{n}\Bigl\{n^{-1/4}\sum_{|h|<r}\min(\delta_{[r]},\delta_{h})+\delta_{[r]}\sum_{k\in\mathbb{Z}}\|\Delta_{k}L\|_{3}\Bigr\}\\
 &\le\frac{C\delta_{[s]}}{n}\{d_{r}n^{-1/4}+\delta_{[r]}bn^{-1/2}\}.
 \end{aligned}
\]
In the term containing $V'+R'$, apply H\"{o}lder's inequality at
exponents $3,3,3$ to $|\Delta_{k}M|$, $V'+R'$ and
$(1+|W_{*}'|)^{2}$, respectively. The last factor has uniformly bounded
$L^{3}$ norm by Lemma~\ref{lem:denominator-interface} and the definition
of $W_{*}$. In the term containing $s_{n}$, it suffices to use
$\|1+|W_{*}'|\|_{3/2}\le C$. Thus
\begin{equation}\label{eq-ah-73}
 \begin{aligned}
 &\sum_{k\in\mathbb{Z}}\mathbb{E}[|\Xi_{k}||\Delta_{k}M|(1+|W_{*}'|)\varphi_{*}']\\
 &\qquad\le\frac{C}{\sqrt{n}}\sum_{k\notin\mathcal{I}_{\alpha}}\|\Delta_{k}M\|_{3}\{\|V+R\|_{3}+s_{n}\}\\
 &\qquad\le C\delta_{[s]}n^{-3/2}\{d_{r}n^{-1/4}+\delta_{[r]}bn^{-1/2}\}\{\sqrt{s/n}+n^{-1/2}\}.
 \end{aligned}
\end{equation}

It remains to sum the bounds over $\alpha\preceq\beta$. For fixed
$s,r\in\mathcal{R}_{m}$ with $s\le r$, the number of pairs $\alpha\preceq\beta$ with $\alpha=(i,s)$ and $\beta=(i',r)$ is at most $4nr$. Hence, by~\eqref{eq-ag-01}, $m\le2n^{2/3}$ and $b\le\sqrt{n}$, the sum of the right-hand side of~\eqref{eq-ah-73} over $\alpha\preceq\beta$ is at most
\[
 Cn^{-5/4}\sum_{\substack{s,r\in\mathcal{R}_{m}\\ s\le r}}\sqrt{s}\,\delta_{[s]}\,r\,d_{r}+Cbn^{-3/2}\sum_{\substack{s,r\in\mathcal{R}_{m}\\ s\le r}}\sqrt{s}\,\delta_{[s]}\,r\,\delta_{[r]}
 \le Cn^{-5/4}\sqrt{m}+Cbn^{-3/2}\le Cn^{-11/12}.
\]
Hence, by~\eqref{eq-ah-07}, \eqref{eq-ah-70}, \eqref{eq-ah-71}, \eqref{eq-ah-72}, \eqref{eq-ah-57} and $d_{>q}\le Cn^{-1/4}$, we obtain
\[
 \sum_{\alpha\preceq\beta}\mathbb{E}[M(1+|W_{*}|)\boldsymbol{1}_{\mathcal{C}}]
 \le Cn^{-1/4}\sum_{\alpha\preceq\beta}\frac{\delta_{[s]}\delta_{[r]}}{n}\Bigl\{\sqrt{\frac{s}{n}}+n^{-3/8}\Bigr\}+Cn^{-11/12}\le Cn^{-5/8}.
\]
By~\eqref{eq-ah-10}, \eqref{eq-ah-58}, \eqref{eq-ah-53}, \eqref{eq-ah-69} and~\eqref{eq-ah-57}, we obtain
\[
 \begin{aligned}
 x\sum_{\alpha\preceq\beta}
 \mathbb{E}\bigl[M\boldsymbol{1}_{\mathcal{E}_{t}(x)}\bigr]
 &\le C\sum_{\alpha\preceq\beta}\mathbb{E}[M(1+|W_{*}|)\boldsymbol{1}_{\mathcal{C}}]+C\sum_{\alpha\preceq\beta}\|M(1+|W_{*}|)\|_{3/2}\|V+R\|_{3}\\
 &\le Cn^{-5/8}.
 \end{aligned}
\]
This proves~\eqref{eq-ah-68}, and completes the proof.
\end{proof}

\end{document}